\documentclass[a4paper, 11pt]{article}
\usepackage{style_yano}
\usepackage{natbib}

\begin{document}
\title{Quasi-likelihood analysis for adaptive estimation of a degenerate
diffusion process under relaxed balance conditions}
\author[1,2]{Masayuki Uchida}
\author[2]{Shota Yano}
\author[2]{Nakahiro Yoshida}
\affil[1]{Graduate School of Engineering Science and Center for Mathematical Modeling and Data Science, The University of Osaka%
    \footnote{1-3 Machikaneyama-cho, Toyonaka, Osaka 560-8531, Japan.}}
\affil[2]{Graduate School of Mathematical Sciences, The University of Tokyo%
    \footnote{3-8-1 Komaba, Meguro-ku, Tokyo 153-8914, Japan.
    E-mail (Nakahiro Yoshida): nakahiro@ms.u-tokyo.ac.jp}}
\date{December 13, 2026}
\maketitle
\vspace{\baselineskip}
\noindent{\it Summary}
{The adaptive quasi-likelihood analysis is developed for a degenerate diffusion process under the relaxed balance condition $nh_{n}^{p} \to 0$. Asymptotic normality and moment convergence are established for hybrid estimators that combine the quasi-maximum likelihood estimator, quasi-Bayesian estimator, and multi-step estimator in a unified manner. }
\par\vspace{\baselineskip}
\noindent{\it Keywords and phrases } {Degenerate diffusion, adaptive estimator, quasi-maximum likelihood \mbox{estimator}, quasi-Bayesian estimator, multi-step estimator, hybrid estimator, relaxed balance condition }
\par\vspace{\baselineskip}

\section{Introduction}
Let $(\Omega,\mathcal{F},(\mathcal{F}_t)_{t\in \mathbb{R}_+ } ,P)$ be a standard stochastic basis. We will consider an $(\mathcal{F}_t)_{t\in \mathbb{R}_+ }$-adapted process $Z_t = (X_t,Y_t)$ satisfying the following stochastic differential equation (SDE):
\begin{align} \label{eq}
    dZ_t = \begin{pmatrix}
        dX_t \\ d Y_t
    \end{pmatrix} = \begin{pmatrix}
        A(Z_t,\theta_2) \\ H(Z_t,\theta_3)
    \end{pmatrix}dt + \begin{pmatrix}
        B(Z_t, \theta_1)\\O
    \end{pmatrix}dw_t,
\end{align}
with $A \in \Map(\mathbb{R}^{d_z} \times \overline{\Theta}_2; \mathbb{R}^{d_x})$, $B \in \Map(\mathbb{R}^{d_z}\times \overline{\Theta}_1 ; \mathbb{R}^{d_x} \otimes \mathbb{R}^r )$, and $H\in \Map(\mathbb{R}^{d_z} \times \overline{\Theta}_3; \mathbb{R}^{d_y})$, where $d_z=d_x+d_y$. The process $w = (w_t)_{t\in \mathbb{R}_+ }$ is an $r$-dimensional Brownian motion. The parameter spaces ${\Theta}_l \,(l =1,2,3)$ are open bounded convex subsets of $\mathbb{R}^{p_l}$, respectively. We write $\Theta$ for the product set $\prod_{l=1}^3 \Theta_l $. We use $\theta$ or $\bar{\theta}$ for a running index in $\Theta$ and $\boldsymbol{\theta}=(\theta,\bar{\theta})$ for a running index in $\Theta^2$. The set $\Theta^2$ is assumed such that the Sobolev inequality holds: for all $M > 2(\sum_{l=1}^3 p_l) $, there exists $C>0$ such that
\begin{align}
 \sup_{ \boldsymbol{\theta} \in \Theta^2}|f (\boldsymbol{\theta}) |^{M} \leq C\sum_{l =0,1} \int_{\Theta^2}|\partial_ {\boldsymbol{\theta}}^l
 f(\boldsymbol{\theta})|^{M} d\boldsymbol{\theta}  \text{  for all $f(\boldsymbol{\theta}) \in C^1(\Theta^2)$.}
\end{align}
Let $\theta^* = (\theta_1^*,\theta_2^*,\theta_3^*) \in \Theta$ denote the true value of $\theta = (\theta_1,\theta_2,\theta_3) \in \Theta$ to be estimated. We aim to estimate $\theta = (\theta_1,\theta_2,\theta_3)$ from the data $(Z_{t_{n,j} })_{j =0,\cdots,n}$ with $t_{n,j} = jh_n$, where $h_n$ satisfies $h_n  \to 0$ and $nh_n \to \infty$ as $n \to \infty$.

The statistical inference of stochastic differential equation models under discrete observation schemes has been actively studied since the 1980s. \cite{PrakasaRao1983,PrakasaRao1988} showed that the least-squares estimators are asymptotically normal under the condition $nh_n^2 \to 0$ as $n \to \infty$, known as the "rapidly increasing experimental design" condition.

Notably, \cite{Florens-Zmirou1989} proposed an estimation method using the likelihood of a discretely approximated model created by the Euler-Maruyama method as a quasi-likelihood for stochastic differential equation models, which has become a standard approach for constructing quasi-likelihoods in subsequent research.

\cite{Florens-Zmirou1989} and \cite{Yoshida1992b} showed that asymptotic normality of their estimators holds under the relaxed balance condition $nh_n^3 \to 0$, and \cite{Kessler1997} further relaxed this to $nh_n^p \to 0$ $(p\geq 3)$.

Furthermore, the theory of quasi-likelihood analysis established by \cite{yoshida2011polynomial} made it possible to construct a wide range of estimators beyond the conventional quasi-maximum likelihood estimator (QMLE), including quasi-Bayesian estimator (QBE) and to prove their asymptotic normality with moment convergence in a unified framework. Under this theoretical framework, various estimation methods have been developed under the relaxed observation scheme $nh_n^p \to 0$, including the Bayesian-type estimator by \cite{UchidaYoshida2012Adaptive} and the multi-step estimator (MSE) by \cite{KamataniUchida2015}. Their method involves creating multiple types of quasi-likelihood functions and improving estimator accuracy by using them adaptively - a technique known as adaptive inference. According to numerical experiments in \cite{KamataniUchida2015}, superior performance can be achieved in adaptive inference by constructing initial estimators through Bayesian estimation and then iteratively applying multi-step estimation methods.

However, all the literature mentioned above dealt with non-degenerate diffusion processes. Although there are many important degenerate equations, such as the harmonic oscillator and the FitzHugh-Nagumo model, their statistical inference involves fundamental difficulties compared to the non-degenerate case. For the degenerate diffusion process \eqref{eq}, the Euler-Maruyama approximation of the increment $Z_{t_{n,j}} - Z_{t_{n,j-1}}$ follows
\begin{align}
Z_{t_{n,j}} - Z_{t_{n,j-1}} \approx \begin{pmatrix}
  A(Z_{t_{n,j-1}},\theta_2) \\ H(Z_{t_{n,j-1}},\theta_3)
\end{pmatrix}h_n + \begin{pmatrix}
  B(Z_{t_{n,j-1}}, \theta_1)\\O
\end{pmatrix}(w_{t_{n,j}} - w_{t_{n,j-1}}).
\end{align}
Due to the degeneracy in the diffusion coefficient matrix, this standard Euler-Maruyama discretization fails to capture the underlying structure of the degenerate system: the distribution of this approximation is not absolutely continuous with respect to the Lebesgue measure, resulting in a singular measure. This makes it impossible to construct a quasi-likelihood function using the conventional local Gaussian approximation approach.

Recent studies by \cite{ditlevsen2019hypoelliptic}, \cite{gloter2020adaptive,gloter2021adaptive,gloter2024non,gloter2024quasi}, \cite{iguchi2023parameter,iguchi2024parameter,iguchi2025parameter}, \cite{samson2025inference} have shown that this difficulty can be addressed through higher-order approximations based on the It\^{o}-Taylor expansion, which introduces additional Gaussian terms with order $O(h_n^{3/2})$. \cite{gloter2020adaptive,gloter2021adaptive,gloter2024non} constructed adaptive and non-adaptive QMLE under the observation scheme $nh_n^2 \to 0$ by incorporating these higher-order It\^{o}-Taylor expansion terms. Recently, \cite{iguchi2023parameter} extended the approach to construct adaptive QMLE for degenerate diffusion processes under the more general condition $nh_n^p \to 0$.

Furthermore, \cite{iguchi2025parameter} conducted Bayesian inference in the low-frequency context and \cite{samson2025inference} discusses Bayesian inference for the FitzHugh-Nagumo model. In the high-frequency setting, \cite{gloter2024quasi} established asymptotic normality and moment convergence for adaptive QMLE and QBE under the balance condition $nh_n^2 \to 0$.

In this paper, we extend adaptive quasi-likelihood analysis for degenerate SDEs to the relaxed balance condition $nh_n^p \to 0$. The estimation schemes defined in Section 3 use QMLE or QBE for the first updates and allow QMLE, QBE, or MSE at the subsequent steps. We establish asymptotic normality and moment convergence for these hybrid estimators under the stated assumptions.

This paper is organized as follows. First, in Section 2, we explain all necessary notation and assumptions. In Section 3,  the methods to construct our estimators and our main theorem (Theorem \ref{thm:main}) are introduced. In Section 4, we present simulations for a linear model and the FitzHugh-Nagumo model. Section 5 and beyond are devoted to proving the main theorem. Section 5 introduces an appropriately modified version of quasi-likelihood analysis for this paper. In Section 6, we prove the main theorem using quasi-likelihood analysis assuming a central limit theorem (Proposition \ref{prop:clt}) and asymptotic analyses of our quasi-likelihoods (Proposition \ref{prop:adaptive-estimation-error}). In Section 7, we prepare basic estimations utilized in the following sections. In Section 8, we conduct the It\^{o}-Taylor expansion for the degenerate diffusion process, and Proposition \ref{prop:clt} is proved. In Section 9, using the results of Sections 7 and 8, Proposition \ref{prop:adaptive-estimation-error} is proved.

\section{Notation and Assumptions}
Let $ p$ be some integer larger than or equal to 2 and write $k_0$ for $\lfloor p/2 \rfloor $.
Hereafter, we assume [A1]--[A6] below.

\begin{enumerate}[label = {[{A\arabic*}]},ref=  {[{A\arabic*}]}]
\item    $h_n \to 0,nh_n \to \infty,nh_n^p \to 0$ and there exists an $\epsilon>0$ such that $n^\epsilon \leq nh_n$.
    \item  For any $M >0$,\begin{align}
      \sup_{t \in \mathbb{R}_+ } E[|Z_t|^M ]< \infty.
  \end{align}
\end{enumerate}
We write $C_\uparrow(\mathbb{R}^{m}) $ for the set of all continuous functions of polynomial growth on some Euclidean space $\mathbb{R}^{m} $.
    \begin{enumerate}[label = {[{A\arabic*}]},ref=  {[{A\arabic*}]}]\setcounter{enumi}{2}
    \item There exist a probability measure $\nu^*$ on $\mathbb{R}^{d_z} $ and an $\epsilon >0$ such that \begin{align}
\sup_n     E\left[\left(\frac{\left| \frac{1}{nh_n}\int_0^{nh_n} f(Z_t) \,dt - \int_{\mathbb{R}^{d_z} } f(z) \,d\nu^*(z)\right| }{\frac{1}{(nh_n)^\epsilon }} \right)^M  \right]< \infty
\end{align}
for all $M>0$ and $f \in C_\uparrow(\mathbb{R}^{d_z}) $.
\end{enumerate}

\begin{remark}\label{rem:nu-moment}
By \textup{[A2]}--\textup{[A3]}, the measure $\nu^*$ in [A3] admits moments of all orders:
$\int |f(z)|\,\nu^*(dz)<\infty$ for all $f\in C_\uparrow(\mathbb R^{d_z})$.
\end{remark}

Let $E,F$ be finite-dimensional vector spaces and $U$ a bounded open subset of some Euclidean space. We define two function spaces:

\begin{enumerate}
    \item Let $C^m(E;F)$ denote the set of $m$-times continuously differentiable functions from $E$ to $F$.
  We define $C^m_\uparrow(E;F)\subset C^m(E;F)$ as the set of all $f\in C^m(E;F)$ such that
  for every $m'\in\mathbb{Z}$ with $0\le m'\le m$, the derivative $\partial_z^{m'}f$ is of at most
  polynomial growth in $z$ on $E$.
    \item  Let $C^{m,l}(E\times U;F)$ denote the set of functions $f:E\times U\to F$ that are $m$-times
  continuously differentiable in $z$ and $l$-times continuously differentiable in $u$
  (with all mixed derivatives continuous). We define $C^{m,l}_\uparrow(E\times U;F)\subset C^{m,l}(E\times U;F)$ as the set of all $f\in C^{m,l}(E\times U;F)$ such that for every $m',l'\in\mathbb{Z}$ with
  $0\le m'\le m$ and $0\le l'\le l$, the mixed derivative $\partial_z^{m'}\partial_u^{l'}f$ is continuous on $E\times\bar U$ and is of at most polynomial growth in $z$ uniformly in $u\in\bar U$.
\end{enumerate}

 When the domain and codomain of a given function are clear from the context, we may abbreviate $f \in C_\uparrow^{m,l}(E \times U;F)$ as $f \in C_\uparrow^{m,l}$ and $f \in C^m_\uparrow(E;F)$ as $f \in C^m_\uparrow$.
\begin{enumerate}[label = {[{A\arabic*}]},ref=  {[{A\arabic*}]}]\setcounter{enumi}{3}
    \item  $A \in C_\uparrow^{2k_0,3 }(\mathbb{R}^{d_z} \times \Theta_2 ; \mathbb{R}^{d_x}),B \in C_\uparrow^{2k_0+1,3}( \mathbb{R}^{d_z} \times \Theta_1; \mathbb{R}^{d_x} \otimes \mathbb{R}^r) , \text{ and } H \in C_\uparrow^{2k_0+2,3}(\mathbb{R}^{d_z} \times \Theta_3; \mathbb{R}^{d_y})$.\label{assump:coefficients-a2}
\end{enumerate}
Let
\begin{align}
\label{def:cv}
C(z,\theta_1):=B(z,\theta_1)B(z,\theta_1)^\star,
\qquad
V(z,\theta_1,\theta_3):=(\partial_x H)(z,\theta_3)\,C(z,\theta_1)\,(\partial_x H)(z,\theta_3)^\star,
\end{align}
where $\star$ denotes the transpose.
\begin{enumerate}[label = {[{A\arabic*}]},ref=  {[{A\arabic*}]}]\setcounter{enumi}{4}
    \item $\inf_{(z,\theta_1) \in \mathbb{R}^{d_z} \times \Theta_1 } \det C(z,\theta_1)>0$ and $\inf_{(z,\theta_1,\theta_3) \in \mathbb{R}^{d_z} \times \Theta_1 \times \Theta_3 }\det V(z,\theta_1,\theta_3)  >0 $.
\end{enumerate}

Let
\begin{align} &\mathbb{Y}^{1'}(\theta_1) :=  - \frac{1}{2} \int \Big(\Tr\big(C^{-1}(z,\theta_1)C(z,\theta^*_1) \big) -d_x + \log \frac{\det C(z,\theta_1) }{\det C(z,\theta_1^*)} \Big)d \nu^*(z),\\
    &    \mathbb{Y}^1(\theta_1) := \mathbb{Y}^{1'}(\theta_1)  -\frac{1}{2} \int \Big(\Tr\big(V^{-1}(z,\theta_1,\theta_3^*)V(z,\theta_1^*,\theta_3^*)\big) -d_y +\log \frac{ \det V(z,\theta_1,\theta_3^*) }{\det V(z,\theta^*_1,\theta_3^*)} \Big) d\nu^*(z)
, \\&\mathbb{Y}^2(\theta_2) := -\frac{1}{2}\int C^{-1}(z,\theta_1^*)\big[\big(A(z,\theta_2) - A(z,\theta_2^*)\big)^{\otimes 2} \big] \nu^*(dz),
    \\ & \mathbb{Y}^3(\theta_3| \bar{\theta}_3)   := - \int 6V^{-1}(z, \theta_1^*,\bar{\theta}_3) \big[\big(H(z,\theta_3) - H(z,\theta_3^*)\big)^{\otimes 2} \big] d \nu^*(z),
\end{align}
where $\bar{\theta} = (\bar{\theta}_1,\bar{\theta}_2,\bar{\theta}_3)$ is a variable moving in $\Theta$.
\begin{enumerate}[label = {[{A\arabic*}]},ref=  {[{A\arabic*}]}]\setcounter{enumi}{5}
    \item There exists an $\epsilon>0$ such that the following inequalities hold.
    \begin{enumerate}
        \item[($1'$)] $\mathbb{Y}^{1'} (\theta_1) \leq  -\epsilon|\theta_1 - \theta_1^*|^2 $ for all $\theta_1 \in \Theta_1$.
        \item[(2)] $\mathbb{Y}^2(\theta_2 ) \leq -\epsilon|\theta_2 - \theta_2^*|^2 $ for all $\theta_2 \in \Theta_2$.
        \item[(3)]  $\mathbb{Y}^3(\theta_3 | \bar{\theta}_3) \leq - \epsilon|\theta_3 - \theta_3^*|^2 $ for all $\theta_3,\bar{\theta}_3 \in \Theta_3$.
    \end{enumerate}
\end{enumerate}
\begin{remark}\label{rem:identification-y1}
    Since $V(z,\theta_1,\theta^*_3)$ is a $d_y \times d_y $ positive definite matrix for all $\theta_1 \in \Theta_1$, it follows from a standard argument that\begin{align}
        \Tr\big(V^{-1}(z,\theta_1,\theta_3^*)V(z,\theta_1^*,\theta_3^*)\big) -d_y +\log \frac{ \det V(z,\theta_1,\theta_3^*) }{\det V(z,\theta^*_1,\theta_3^*)} \ge 0.
    \end{align}
    Thus, under \textup{[A6]($1'$)}, there exists an $\epsilon>0$ such that
    \begin{enumerate}
\item[(1)] $\mathbb{Y}^{1} (\theta_1) \leq  -\epsilon|\theta_1 - \theta_1^*|^2 $ for all $\theta_1 \in \Theta_1$.
    \end{enumerate}
\end{remark}

Given a function $f(z,\boldsymbol{\theta})$ on $\mathbb{R}^{d_z} \times \Theta^2$, we write $f_{n,j}(\boldsymbol{\theta}) = f(Z_{t_{n,j}},\boldsymbol{\theta})$ and we use simplified notation: $Z_{n,j} = Z_{t_{n,j}}$, $X_{n,j} = X_{t_{n,j}}$, $Y_{n,j} = Y_{t_{n,j}}$ and $E_{n,j}[ \cdot] = E[\cdot | \mathcal{F}_{t_{n,j}} ]$.

We write $\mathcal{A}[\mathcal{B}]$ or $\mathcal{A} \cdot \mathcal{B}$ for the tensor inner product.
For instance,
\begin{align}
C_{n,j-1}(\theta_1) [(X_{n,j}  - X_{n,j-1} )^{\otimes 2} ] = \sum_{l,m} (C_{n,j-1}(\theta_1))_{l,m} (X_{n,j} - X_{n,j-1})_l (X_{n,j} - X_{{n,j-1}})_m,
\end{align}
where $((C_{n,j-1}(\theta_1))_{l,m}) $ is the $(l,m)$-component of $C_{n,j-1}(\theta_1)  = C(Z_{n,j-1},\theta_1) $ and $(X_{n,j} - X_{n,j-1})_l $ is the $l$-component of $(X_{n,j} -X_{n,j-1}) $, respectively. The symmetrized tensor product is defined as
\begin{align}
\mathcal{A} \odot \mathcal{B} =\frac{1}{2} (\mathcal{A} \otimes \mathcal{B} + \mathcal{B} \otimes \mathcal{A}).
\end{align}

Let $f(z,\theta)=f(x,y,\theta)$ be a function such that, for each fixed $\theta\in\Theta$,
the map $z\mapsto f(z,\theta)$ is twice continuously differentiable on $\mathbb{R}^{d_z}$. We define the operator $L$ by
\begin{align}
Lf(z,\theta)
= A(z,\theta_2)\cdot \partial_x f(z,\theta)
+ H(z,\theta_3)\cdot \partial_y f(z,\theta)
+ \frac12\, C(z,\theta_1)\cdot \partial_x^2 f(z,\theta), \label{def:generator}
\end{align}
and set, for sufficiently smooth $f$ in the above sense and integers $l$,
\begin{align}
L_0^l f
=\begin{cases}
L^l f / l! & (l\ge 0),\\
0 & (l<0).
\end{cases} \label{eq:l0-definition}
\end{align}

Let $\pi_x,\pi_y$ be projections from $\mathbb{R}^{d_z} $ onto $\mathbb{R}^{d_x},\mathbb{R}^{d_y} $ respectively:
\begin{align}
    \pi_x : (x,y) \mapsto x, \qquad \pi_y:(x,y) \mapsto y.\label{def:proj}
\end{align}

\section{Construction of estimators and the main theorem}
Note that
\begin{align}
    L  \pi_x = A, \qquad L \pi_y = H.
\end{align}
Let
\begin{align}
\label{def:g}
    G_{n,j-1} (\bar\theta_1,\bar\theta_2,\theta_3) := H_{n,j-1} (\theta_3) +  \frac{h_n}{2}  LH_{n,j-1} (\bar\theta_1,\bar\theta_2,\theta_3).
\end{align}

For $k =0,\cdots, k_0$, we define the following random fields under [A4]:
\begin{align}\label{def:dk}
    \begin{aligned}
        \mathcal{D}^{k}_{n,j}(\theta_2,\theta_3,\bar{\theta}) &:= \begin{pmatrix}
    \mathcal{D}^{k,x}_{n,j}(\theta_2,\bar{\theta}) \\ \mathcal{D}^{k,y}_{n,j}(\theta_3,\bar{\theta})
\end{pmatrix}\\
&:= \begin{cases}
    \begin{pmatrix}
        h_n^{-1/2}(X_{n,j} - X_{n,j-1}) \\
        h_n^{-3/2}(Y_{n,j} - Y_{n,j-1}-h_n H_{n,j-1}(\theta_3))
    \end{pmatrix} & (k = 0) \\[2ex]
    \begin{pmatrix}
        h_n^{-1/2}(X_{n,j} - X_{n,j-1} - h_nA_{n,j-1}(\theta_2)) \\
        h_n^{-3/2}(Y_{n,j} - Y_{n,j-1} - h_nG_{n,j-1}(\bar\theta_1,\bar \theta_2,\theta_3) )
    \end{pmatrix} & (k = 1) \\[2ex]
    \begin{pmatrix}
        h_n^{-1/2}(X_{n,j} - X_{n,j-1} - h_nA_{n,j-1}(\theta_2) - \sum_{m=2}^k h_n^m(L_0^m\pi_x)_{n,j-1}(\bar{\theta})) \\
        h_n^{-3/2}
            (Y_{n,j} - Y_{n,j-1} - h_nG_{n,j-1}(\bar{\theta}_1,\bar\theta_2 ,\theta_3) - \sum_{m=3}^{k+1}h_n^m(L_0^m\pi_y)_{n,j-1}(\bar{\theta}))
    \end{pmatrix} & (k \geq 2)
\end{cases},
    \end{aligned}
\end{align}
\begin{align}
\label{def:dkbar}
\begin{aligned}
    \mathcal{D}_{n,j}^k(\bar{\theta})&: =     \begin{pmatrix}
        \mathcal{D}_{n,j}^{k,x} (\bar{\theta}) \\ \mathcal{D}_{n,j}^{k,y} (\bar{\theta})
    \end{pmatrix} \\ &: = \mathcal{D}^{k}_{n,j}(\bar{\theta}_2,\bar{\theta}_3,\bar{\theta}) .
\end{aligned}
\end{align}
Consequently,
\begin{align}
    \mathcal{D}_{n,j}^k(\bar{\theta})= \begin{pmatrix}
h_n^{-1/2}\Big(X_{n,j}-\sum_{m=0}^{k}h_n^{m}(L_0^{m}\pi_x)_{n,j-1}(\bar\theta)\Big)\\
h_n^{-3/2}\Big(Y_{n,j}-\sum_{m=0}^{k+1}h_n^{m}(L_0^{m}\pi_y)_{n,j-1}(\bar \theta)\Big)
\end{pmatrix}.\label{def:dkbar-}
\end{align}
For $l = -3,-2,\cdots,k_0$, we define the following formal matrix-valued polynomials constructed from formal variables representing partial derivatives $\{\partial_z^{l_A} A, \partial_z^{l_B} B, \partial_z^{l_H} H\}_{l_A,l_B,l_H =0}^{\infty}$ and $z$:
\begin{align}
\begin{aligned}
     \mathscr{T}^l&: =\begin{pmatrix}
       \mathscr{T}^{l,xx} & \mathscr{T}^{l,xy} \\ \mathscr{T}^{l,yx} & \mathscr{T}^{l,yy}
   \end{pmatrix} \\ & :=\begin{pmatrix}
       L_0^{l+1} \pi_x^{\otimes  2} & L_0^{l+2}  (\pi_x \otimes \pi_y )\\
       L_0^{l+2}( \pi_y \otimes \pi_x)  &  L_0^{l+3} \pi_y^{\otimes 2}
   \end{pmatrix}, \\
   \mathscr{U}^l&:= \begin{pmatrix}
       \mathscr{U}^{l,xx} & \mathscr{U}^{l,xy} \\ \mathscr{U}^{l,yx} & \mathscr{U}^{l,yy}
   \end{pmatrix}\\ & := \begin{pmatrix}
       \sum_{\substack{m_1,m_2\geq  0;\\ m_1 +m_2 = l +1}} L_0^{m_1} \pi_x \otimes L_0^{m_2} \pi_x & \sum_{\substack{m_1,m_2\geq 0;\\ m_1+m_2 = l +2}} L_0^{m_1}\pi_x \otimes  L_0^{m_2} \pi_y  \\
       \sum_{\substack{m_1,m_2 \geq 0;\\ m_1+m_2 = l +2} } L_0^{m_1}\pi_y \otimes L_0^{m_2} \pi_x & \sum_{\substack{m_1,m_2\ge 0;\\m_1 +m_2  = l +3 } } L_0^{m_1}\pi_y \otimes L_0^{m_2}\pi_y
   \end{pmatrix}, \\
   \mathscr{S}^l &  := \begin{pmatrix}
       \mathscr{S}^{l,xx} & \mathscr{S}^{l,xy} \\ \mathscr{S}^{l,yx} & \mathscr{S}^{l,yy}
   \end{pmatrix} \\ & := \mathscr{T}^l -\mathscr{U}^l,
\end{aligned}
  \label{eq:tu-formal-polynomials}
\end{align}
where  the tensor products are taken in the range space. For instance, $\pi_x^{\otimes 2} $ means $z = (x,y) \mapsto x^{\otimes 2} $. Then, $T^l(z,\theta),U^l(z,\theta)$ and $S^l(z,\theta)$ are defined as the evaluation of the formal polynomials $\mathscr{T}^l,\mathscr{U}^l$ and $\mathscr{S}^l$ in $\{\partial_z^{l_A} A(z,\theta), \partial_z^{l_B} B(z,\theta), \partial_z^{l_H} H(z , \theta)\}_{l_A,l_B,l_H =0}^{\infty}$ and $z$, respectively, where in this substitution we adopt the formal convention that any derivative not required to exist by Assumption~[A4] is set to $0$. We write the $(x,x),(x,y),(y,x)$ and $(y,y)$-components of $T^l(z,\theta)$ as $T^{l,xx}(z,\theta),T^{l,xy}(z,\theta),T^{l,yx}(z,\theta) $ and $T^{l,yy}(z,\theta) $,
respectively. We use the same notation for $U^l(z,\theta)$ and $S^l(z,\theta)$:
\begin{align}
\begin{aligned}
    T^l(z,\theta) &= \begin{pmatrix}
    T^{l,xx}(z,\theta) & T^{l,xy}(z,\theta) \\ T^{l,yx}(z,\theta) & T^{l,yy}(z,\theta)
\end{pmatrix} ,   \\U^l(z,\theta) &= \begin{pmatrix}
U^{l,xx}(z,\theta) & U^{l,xy}(z,\theta) \\ U^{l,yx}(z,\theta) & U^{l,yy}(z,\theta)
\end{pmatrix}, \\
S^l(z,\theta) &= \begin{pmatrix}
S^{l,xx}(z,\theta) & S^{l,xy}(z,\theta) \\ S^{l,yx}(z,\theta) & S^{l,yy}(z,\theta)
\end{pmatrix}.
\end{aligned}
 \label{eq:s-formal-polynomial}
\end{align}
For instance, when $d_x = d_y = r = 1, p =2$,
\begin{align}
      \mathscr{T}^{0,xy} = \mathscr{T}^{0,yx} &  = \begin{aligned}[t]
&  AH + \frac{1}{2} B^2 \partial_x H \\&+ x ( \frac{1}{2}A  \partial_x H  + \frac{1}{4} B^2 \partial_x^2 H + \frac{1}{2} H \partial_y H) \\ & + y (  \frac{1}{2}A \partial_x A + \frac{1}{4}B^2 \partial_x^2 A  +  \frac{1}{2}H \partial_y A),
\end{aligned}\label{eq:t0-xy}
\\  \mathscr{U}^{0,xy} = \mathscr{U}^{0,yx} &= \begin{aligned}[t] & AH\\&+ x ( \frac{1}{2}A  \partial_x H  + \frac{1}{4} B^2 \partial_x^2 H + \frac{1}{2} H \partial_y H) \\ & + y (  \frac{1}{2}A \partial_x A + \frac{1}{4}B^2 \partial_x^2 A  +  \frac{1}{2}H \partial_y A),
\end{aligned} \label{eq:u0-xy}\\ \mathscr{S}^{0,xy}  = \mathscr{S}^{0,yx} = & \frac{1}{2} B^2 \partial_x H. \label{eq:s0-xy}
\end{align}
The formal polynomials $\mathscr{T}^l$ and $\mathscr{U}^l$ are written in terms of formal variables $\{\partial_z^{l_A} A, \partial_z^{l_B} B, \partial_z^{l_H} H\}_{l_A,l_B,l_H =0}^{\infty}$, and hence they may involve derivatives of orders higher than those assumed in Assumption~[A4]. However, the higher-order terms cancel in the difference
\begin{align}
    \mathscr{S}^l = \mathscr{T}^l-\mathscr{U}^l, \label{eq:s-tu-difference}
\end{align}
so that $\mathscr{S}^l$ is in fact a polynomial depending only on derivatives of $A$, $B$, and $H$
up to the orders required by Assumption~[A4] (the cancellation in \eqref{eq:t0-xy}--\eqref{eq:s0-xy}\noeqref{eq:u0-xy} is a simple example, involving only derivatives already available under [A4]). See Lemma~\ref{lem:increment-decomposition}(iii) and Remark \ref{rem:formal-polynomial} for the fact that $\mathscr{S}^l$ can be computed using only those derivatives available under Assumption~[A4].

From simple calculations, we have $\mathscr{S}^l = 0$ for $l <0$ and
\begin{align}
    \mathscr{S}^0 & = \begin{pmatrix}
        C  & 2^{-1} C(\partial_x H)^{\star} \\ 2^{-1} (\partial_x H )C& 3^{-1}( \partial_x H)C( \partial_x H)^{\star}
    \end{pmatrix},\\  S^0 &= \begin{pmatrix}
        C  & 2^{-1} C(\partial_x H)^{\star} \\ 2^{-1} (\partial_x H )C& 3^{-1}( \partial_x H)C( \partial_x H)^{\star}
    \end{pmatrix} \label{eq:s0-matrix}
\end{align}
so from [A5], we have $\inf_{z,\theta_1,\theta_3} \det S^0(z,\theta_1,\theta_3)>0$. Also,
\begin{align}
    (S^0)^{-1} =   \begin{pmatrix}
        C^{-1}  + 3( \partial_x H)^\star V^{-1}\partial_x H & -6 (\partial_x H)^\star V^{-1} \\ -6 V^{-1} \partial_x H & 12 V^{-1}
    \end{pmatrix} \label{14sita}
\end{align}
where $    V = (\partial_x H) C (\partial_x H)^\star $ and $C = BB^\star $.

For $k=1,\dots,k_0$ (and for $k=1,\dots,k_0+1$ in the cases of $V_n^{1',k}$ and $V_n^{1,k}$), we define the quasi-likelihood functions as follows:
\begin{equation}\label{def:vnk}
\begin{aligned}
V^{1',k}_n(\theta_1  | \bar{\theta}) &:= \begin{aligned}[t]
  &  -\frac{1}{2n} \sum_{j=1}^n C^{-1}_{n,j-1}(\theta_1 ) \Big[       (\mathcal{D}_{n,j}^{k-1,x})^{\otimes 2}(\bar{\theta}) -\sum_{l=1}^{k - 1} h_n^l S^{l,xx}  _{n,j-1} (\bar{\theta}) \Big] \\  & -\frac{1}{2n} \sum_{j=1}^n\log \det C_{n,j-1} (\theta_1) ,
\end{aligned}\\
V^{1,k}_n(\theta_1 | \bar{\theta}) & :=
\begin{aligned}[t] & -\frac{1}{2n} \sum_{j=1}^n  (S^0)^{-1}_{n,j-1}(\theta_1 ,\bar{\theta}_3) \Big[       (\mathcal{D}_{n,j}^{k -1} )^{\otimes 2}(\bar{\theta})-\sum_{l=1}^{k-1} h_n^l S^l_{n,j-1} (\bar{\theta}) \Big]  \\ & -\frac{1}{2n} \sum_{j=1}^n\log \det S^0_{n,j-1} (\theta_1,\bar{\theta}_3),
\end{aligned}\\
V^{2,k}_n (\theta_2 | \bar{\theta}) &:= -\frac{1}{2nh_n} \sum_{j=1}^n C^{-1}_{n,j-1} (\bar{\theta}_1)[(\mathcal{D}^{k,x})_{n,j}^{\otimes 2} (\theta_2,\bar{\theta}) ], \\
   V^{3,k}_n(\theta_3| \bar{\theta}) &:=\begin{aligned}[t]
       &-\frac{h_n}{2n}\sum_{j=1}^n 12 V^{-1}_{n,j-1} (\bar{\theta}_1,\bar{\theta}_3)[(\mathcal{D}^{k,y})^{\otimes 2 }_{n,j} (\theta_3,\bar{\theta})] \\ &+\frac{h_n}{2n} \sum_{j=1}^n 12 ((\partial_x H)^\star V^{-1})_{n,j-1} (\bar{\theta}_1,\bar{\theta}_3)[\mathcal{D}^{k,x}_{n,j}(\bar{\theta}_2,\bar{\theta}) \otimes \mathcal{D}_{n,j}^{k,y}(\theta_3,\bar{\theta}) ].
   \end{aligned}
\end{aligned}
\end{equation}

Fix $(i',i)\in\{(1',1),(1,1),(2,2),(3,3)\}$. Let
\begin{align}
    a_n & :  = \text{diag}[a_n^1 I_{p_1} ,a_n^2 I_{p_2},a_n^3 I_{p_3} ] \\ & :=\text{diag} \Big[\frac{1}{n^{1/2}} I_{p_1} , \frac{1}{(nh_n)^{1/2}} I_{p_2}, \frac{h_n^{1/2}}{n^{1/2}}  I_{p_3} \Big],
\end{align}
where $I_{p_1}$, $I_{p_2}$ and $I_{p_3}$ are identity matrices of dimensions $p_1$, $p_2$ and $p_3$, respectively. Fix some continuous prior density ${\pi}_i $ for $\theta_i$ satisfying  $0 < \inf_{\theta_i \in \Theta_i} \pi_i(\theta_i) \leq \sup_{\theta_i \in \Theta_i} \pi_i(\theta_i)<\infty$. For $1\le k\le k_0+1$ if $i'\in\{1',1\}$ and $1\le k\le k_0$ if $i'\in\{2,3\}$, let $\hat{\theta}_{i',n}^{\text{M},k}:\Theta \to \Theta_i$ be a Borel measurable function such that if $\argmax_{\theta_i \in \Theta_i} V_n^{i',k}(\theta_i |\bar{\theta} )$ is not empty, $\hat{\theta}_{i',n}^{\text{M},k}(\bar{\theta} ) \in \argmax_{\theta_i \in \Theta_i} V_n^{i',k}(\theta_i | \bar{\theta} )$ holds. Furthermore, we define two $\Theta_i$-valued measurable functions as
\begin{align}
      \hat{\theta}_{i',n} ^{\text{B},k}(\bar{\theta} ) &:= \frac{\int_{\Theta_i} \theta_i \exp( (a_n^i + h_n^{k + \delta_{i,3} }) ^{-2} V_n^{i',k}(\theta_i| \bar{\theta})) \pi_{i}(\theta_i) d\theta_i }{\int_{\Theta_i} \exp( (a_n^i + h_n^{k + \delta_{i,3} }) ^{-2}V_n^{i',k}(\theta_i| \bar{\theta})) \pi_{i}(\theta_i) d\theta_i}, \\  \hat{\theta}_{i',n} ^{\text{S},k}(\bar{\theta}) &:=  \begin{cases}
        \bar{\theta}_i - (\partial_{\theta_i}^2 V_n^ {i',k}(\bar{\theta}_{i}|\bar{\theta}))^{-1}[\partial_{\theta_i} V_n^{i',k}(\bar{\theta}_{i}|\bar{\theta}) ] & \left(\substack{\text{if $\partial_{\theta _i}^2 V_n^{i',k} (\bar{\theta}_{i}|\bar{\theta} ) $ is invertible } \\ \text{and the update lies in $\Theta_i$}}\right) \\ \bar{\theta}_i & (\text{otherwise})
        \end{cases},
\end{align}
where $\delta_{i,3} $ is the Kronecker delta and $\bar{\theta}_i  $ is the $i$-th component of $\bar{\theta} $.

Let $ \hat{\theta}^{0,0}_n : =  (\hat{\theta}^{0,0} _{1,n} ,\hat{\theta}^{0,0} _{2,n},\hat{\theta}^{0,0} _{3,n} )  \in \Theta$ be any measurable functions (can be constant) and $\text{A} = (\text{A}_1^{1} ,\text{A}_2^{1},\text{A}_3^{1} ,\text{A}_1^{2} ,\text{A}_2^{2} ,\text{A}_3^{2} ,\cdots) \in \{\text{M},\text{B}\}^3 \times \{\text{M},\text{B},\text{S}\}^{3k_0 } $. We call this sequence $\text{A}$ the \textit{loop plan}, which determines the type of estimator used for each parameter component at every step. For any integer $k =1,\cdots, k_0$, we construct the estimators $\hat{\theta}^{k}_n = (\hat{\theta}_{1,n}^{k}, \hat{\theta}_{2,n}^{k}, \hat{\theta}_{3,n}^{k})$ using the following algorithm:
\begin{enumerate}
    \item Define the following estimators inductively:\begin{align}
         \hat{\theta}^{k,0}_{1,n} &:= \hat{\theta}^{\text{A}_{1}^{k},k }_{1',n}(\hat{\theta}^{k- 1,0}_{1,n} ,\hat{\theta}^{k- 1,0}_{2,n},\hat{\theta}^{k- 1,0}_{3,n} ),  \\     \hat{\theta}^{k,0}_{2,n} &:= \hat{\theta}^{\text{A}_{2}^{k},k }_{2,n}(\hat{\theta}^{k,0}_{1,n},\hat{\theta}^{k- 1,0}_{2,n} ,\hat{\theta}^{k- 1,0}_{3,n} ) ,\\    \hat{\theta}^{k,0}_{3,n} &:= \hat{\theta}^{\text{A}_{3}^{k},k }_{3,n}(\hat{\theta}^{k,0}_{1,n},\hat{\theta}^{k,0}_{2,n},\hat{\theta}^{k- 1,0}_{3,n} ), \\ \hat{\theta}^{k,0}_n &: = (   \hat{\theta}^{k,0}_{1,n},\hat{\theta}^{k,0}_{2,n},\hat{\theta}^{k,0}_{3,n} ).
    \end{align}
    \item Let\begin{align}
     \hat{\theta}_{2,n}  ^{k} &: = \hat{\theta}^{k,0}_{2,n} , \\ \hat{\theta}_{3,n} ^{k} &: = \begin{cases}
        \hat{\theta}_{3,n} ^{k,0}  & k \geq 2 \\ \hat{\theta}_{3,n} ^{\text{A}_3^{2},1 }(\hat{\theta}_{1,n} ^{1,0},\hat{\theta}_{2,n} ^{1,0},\hat{\theta}_{3,n} ^{1,0}) & k =1
    \end{cases},\\ \hat{\theta}_{1,n}  ^{k} &:= \hat{\theta}_ {1,n} ^{\text{A}_1^{k +1},k+1}(\hat{\theta}_{1,n} ^{k,0},\hat{\theta}_{2,n} ^{k},\hat{\theta}_{3,n} ^{k}),\\ \hat{\theta}^{k}_n  &: = (\hat{\theta}^{k} _{1,n},\hat{\theta}^{k} _{2,n},\hat{\theta}^{k} _{3,n} ).
\end{align}

\end{enumerate}

\paragraph{Example (explicit construction for $p=4$).}
Assume $p=4$ and hence $k_0=2$. In this case a loop plan is a sequence
$A=(A^1,A^2,A^3)$ with $A^k=(A_1^k,A_2^k,A_3^k)$, where
$A_i^1\in\{\mathrm{M},\mathrm{B}\}$ and $A_i^k\in\{\mathrm{M},\mathrm{B},\mathrm{S}\}$ for $k=2,3$. Starting from an initial value
$\hat\theta_n^{0,0}=(\hat\theta_{1,n}^{0,0},\hat\theta_{2,n}^{0,0},\hat\theta_{3,n}^{0,0})$, we construct $\hat\theta_n^{2}$ by the following explicit sequence of updates.

\medskip
\noindent\textbf{Step 1 (update of $\theta_1$ at level $k=1$).}
\[
\hat\theta_{1,n}^{1,0}
:=\hat\theta_{1',n}^{A_1^1,1}\!\left(\hat\theta_{1,n}^{0,0},\hat\theta_{2,n}^{0,0},\hat\theta_{3,n}^{0,0}\right).
\]

\noindent\textbf{Step 2 (update of $\theta_2$ at level $k=1$).}
\[
\hat\theta_{2,n}^{1,0}
:=\hat\theta_{2,n}^{A_2^1,1}\!\left(\hat\theta_{1,n}^{1,0},\hat\theta_{2,n}^{0,0},\hat\theta_{3,n}^{0,0}\right).
\]

\noindent\textbf{Step 3 (update of $\theta_3$ at level $k=1$).}
\[
\hat\theta_{3,n}^{1,0}
:=\hat\theta_{3,n}^{A_3^1,1}\!\left(\hat\theta_{1,n}^{1,0},\hat\theta_{2,n}^{1,0},\hat\theta_{3,n}^{0,0}\right).
\]

\noindent\textbf{Step 4 (update of $\theta_1$ at level $k=2$).}
\[
\hat\theta_{1,n}^{2,0}
:=\hat\theta_{1',n}^{A_1^2,2}\!\left(\hat\theta_{1,n}^{1,0},\hat\theta_{2,n}^{1,0},\hat\theta_{3,n}^{1,0}\right).
\]

\noindent\textbf{Step 5 (update of $\theta_2$ at level $k=2$).}
\[
\hat\theta_{2,n}^{2,0}
:=\hat\theta_{2,n}^{A_2^2,2}\!\left(\hat\theta_{1,n}^{2,0},\hat\theta_{2,n}^{1,0},\hat\theta_{3,n}^{1,0}\right).
\]

\noindent\textbf{Step 6 (update of $\theta_3$ at level $k=2$).}
\[
\hat\theta_{3,n}^{2,0}
:=\hat\theta_{3,n}^{A_3^2,2}\!\left(\hat\theta_{1,n}^{2,0},\hat\theta_{2,n}^{2,0},\hat\theta_{3,n}^{1,0}\right)
.
\]
\noindent\textbf{Step 7 (final update of $\theta_1$).}
Set $\hat\theta_{2,n}^{2}:=\hat\theta_{2,n}^{2,0}$ and $\hat\theta_{3,n}^{2}:=\hat\theta_{3,n}^{2,0}$, and perform the final update of $\theta_1$ using level $2+1=3$:
\[
\hat\theta_{1,n}^{2}
:=\hat\theta_{1,n}^{A_1^{3},3}\!\left(\hat\theta_{1,n}^{2,0},\hat\theta_{2,n}^{2},\hat\theta_{3,n}^{2}\right).
\]
Finally set $\hat\theta_n^{2}:=(\hat\theta_{1,n}^{2},\hat\theta_{2,n}^{2},\hat\theta_{3,n}^{2})$.

\medskip

\noindent
Note that the final update of $\theta_1$ at $k=2$ uses the quasi-likelihood level $k+1=3$, which is why $V_n^{1',k}$ and $V_n^{1,k}$ are defined up to $k=k_0+1=3$.

Let
\begin{align}\label{def:gamma}
\begin{aligned}
    \Gamma^{1'} &  :=  \frac{1}{2} \int
        \Tr\Bigl( C^{-1}(\partial_{\theta_1}C)C^{-1}(\partial_{\theta_1}C)(z,\theta_1^*)\Bigr)  \nu^*(dz), \\
    \Gamma^{1}&: = \Gamma^{1'} + \frac{1}{2} \int  \Tr\Bigl( V^{-1}(\partial_{\theta_1}V) V^{-1} (\partial_{\theta_1} V )(z,\theta_1^*,\theta_3^*)\Bigr)\nu^*(dz),
    \\
    \Gamma^{2}& := \int C^{-1}(z,\theta_1^*)[(\partial_{\theta_2}A)^{\otimes 2}(z,{\theta}^*_2) ] \nu^*(dz),
    \\
    \Gamma^{3}(\bar{\theta}_3) & := \int 12V^{-1}(z,\theta^*_1,\bar{\theta}_3)[(\partial_{\theta_3} H)^{\otimes 2}(z,\theta_3^*) ] \nu^*(dz)
\end{aligned}
\end{align}
and $\Gamma^3 := \Gamma^3(\theta_3^*) ,\Gamma:= \diag[\Gamma^1,\Gamma^2,\Gamma^3] $. Their non-degeneracy will be established in Lemma \ref{lem:non-dege} in Section~6. Let $\mathbb E$ denote the expectation with respect to $N(0,\Gamma^{-1})$.

Recall that the scaling matrix is \begin{align}
    a_n &   = \text{diag}[a_n^1 I_{p_1} ,a_n^2 I_{p_2},a_n^3 I_{p_3} ] \\ & :=\text{diag} \Big[\frac{1}{n^{1/2}} I_{p_1} , \frac{1}{(nh_n)^{1/2}} I_{p_2}, \frac{h_n^{1/2}}{n^{1/2}}  I_{p_3} \Big].
\end{align}

\begin{theorem}\label{thm:main}
The convergence
\begin{align}
    E[f(a_n^{-1}( \hat{\theta  }_n^{k_0  }  - \theta^*) )] \to \mathbb{E}[f]
\end{align}
holds as $n $ tends to $\infty$ for all $f\in C_\uparrow(\mathbb{R}^{p_1+ p_2+p_3}) $.
\end{theorem}

The proof of Theorem \ref{thm:main} will be given in Section 6.
\begin{remark}
    If $\text{A}_3^k \in \{\text{M},\text{B} \} $ for any $k \geq 1$, the regularity assumption on $H$ in [A4] can be relaxed to $H \in C^{p+1,2}_\uparrow(\mathbb{R}^{d_z} \times \Theta_3 ;\mathbb{R}^{d_y})$.
\end{remark}

\section{Simulation}

We investigate the performance of the proposed adaptive estimators through simulation studies of two models: a linear model and the FitzHugh-Nagumo model. We focus on how different \textit{loop plans} and initialization strategies affect the finite-sample errors of the computed estimates.

\subsection{Implementation Details}
All estimators were implemented using the JAX framework, a Python package for high-performance numerical computing, and compiled for efficiency. Computations were performed using 32-bit single-precision floating-point arithmetic (float32). For each experimental setting, we conducted 1000 independent Monte Carlo simulations to compute the sample means and standard deviations reported in the tables. The specific configurations for the estimators are as follows:
The tables report five successive update levels, $k=1,\ldots,5$, at fixed $(n,h_n)$.

\paragraph{M-estimator}
We compute each M-estimate by local numerical maximization of the corresponding quasi-likelihood.
At each iteration, we take a damped Newton step if the Hessian is negative definite and an AdamW step otherwise.
After either step, we enforce the parameter bounds by projecting each coordinate onto its prescribed closed interval.
The intervals are given in Table~\ref{tab:sim-config-linear} for the linear model and Table~\ref{tab:sim-config-fhn} for the FitzHugh--Nagumo model.
The Newton damping factor is $0.1$, and the AdamW learning rate is $10^{-5}$.
The solver stops when the gradient norm falls below $10^{-6}$ or the iteration count reaches 100.

\paragraph{Bayes-estimator}
The quasi-Bayesian estimator is defined as the posterior mean, computed using the No-U-Turn Sampler (NUTS) via the BlackJAX library.
As a prior distribution, we adopted the uniform distribution on the search bounds specified in each simulation setting.
We configured the sampler with 1000 warmup iterations followed by 3000 sampling iterations.
The target acceptance rate during adaptation was set to $0.75$, with an initial step size of $0.1$.

\paragraph{S-estimator}
The S-estimator is not included in the simulation comparisons; the reported schemes use only M- and Bayes updates.

\subsection{Linear model}

First, we consider the following linear model:
\begin{align}
    dX_t &= (-\theta_{2,0} X_t - \theta_{2,1} Y_t) dt + \theta_{1,0} dw_t, \\
    dY_t &= \theta_{3,0} X_t dt.
\end{align}

We performed numerical simulations with the true parameter values and configuration summarized in Table \ref{tab:sim-config-linear}. The total observation time used for estimation was set to $nh_n = 100.0$ with a sampling interval of $h_n = 0.5$, yielding a sample size of $n = 200$. The synthetic data was generated using the Euler-Maruyama scheme with a fine discretization step $dt = 10^{-4}$. A burn-in period of $T_{burn}=50.0$ was used before data collection to reduce the effect of the initial state.

\begin{table}[htbp]
\centering
\caption{Simulation Configuration for Linear Model}
\label{tab:sim-config-linear}
\begin{tabular}{ll}
\toprule
\textbf{Parameter} & \textbf{Value} \\
\midrule
True Parameters $\theta^*$ & $\theta_{1,0}=1.0, \quad \theta_{2,0}=1.0, \quad \theta_{2,1}=1.0, \quad \theta_{3,0}=1.0$ \\
Initial Guess $\theta^{(0)}$ & $\theta_{1,0}=0.5, \quad \theta_{2,0}=0.5, \quad \theta_{2,1}=0.5, \quad \theta_{3,0}=0.5$ \\
Time Horizon & $nh_n = 100.0$ \\
Burn-in Period & $T_{burn} = 50.0$ \\
Sampling Interval & $h_n = 0.5$ \\
Euler-Maruyama Step & $dt = 0.0001$ \\
Search Bounds & $\theta_1 \in [0.1, 2.0], \quad \theta_2 \in [0.1, 2.0]^2, \quad \theta_3 \in [0.1, 2.0]$ \\
\bottomrule
\end{tabular}
\end{table}

We compared three cases based on different loop plans $A$:

\begin{itemize}
    \item \textbf{Case L-1 (Pure M-estimator):} The loop plan is set to $A^k = (\text{M, M, M})$ for all $k$.
    \item \textbf{Case L-2 (Hybrid):} A hybrid loop plan where $A^1 = (\text{B, B, B})$ for the first step and $A^k = (\text{M, M, M})$ for $k \ge 2$.
    \item \textbf{Case L-3 (Pure Bayes):} The loop plan is set to $A^k = (\text{B, B, B})$ for all $k$.
\end{itemize}

The results are summarized in Tables \ref{tab:res-linear-m}, \ref{tab:res-linear-hybrid}, and \ref{tab:res-linear-bayes}.

\begin{table}[H]
\centering
\caption{Linear Model \textbf{Case L-1} (Pure M-estimator). Mean (SD).}
\label{tab:res-linear-m}
\begin{tabular}{cccccc}
\toprule
$k$ & $\theta^{k,0}_{1,0}$ & $\theta^{k}_{1,0}$ & $\theta^{k}_{2,0}$ & $\theta^{k}_{2,1}$ & $\theta^{k}_{3,0}$ \\
\midrule
true & 1.000 & 1.000 & 1.000 & 1.000 & 1.000 \\
1 & 0.979 (0.052) & 1.016 (0.040) & 0.970 (0.109) & 0.764 (0.107) & 1.000 (0.026) \\
2 & 1.022 (0.058) & 1.003 (0.039) & 1.018 (0.166) & 0.949 (0.135) & 0.998 (0.027) \\
3 & 1.006 (0.057) & 1.000 (0.040) & 1.032 (0.184) & 1.001 (0.145) & 1.002 (0.027) \\
4 & 1.000 (0.060) & 1.000 (0.041) & 1.026 (0.191) & 1.014 (0.147) & 1.001 (0.027) \\
5 & 0.999 (0.062) & 0.999 (0.041) & 1.021 (0.194) & 1.017 (0.147) & 1.001 (0.027) \\
\bottomrule
\end{tabular}
\end{table}

\begin{table}[H]
\centering
\caption{Linear Model \textbf{Case L-2} (Hybrid: Bayes $\to$ M). Mean (SD).}
\label{tab:res-linear-hybrid}
\begin{tabular}{cccccc}
\toprule
$k$ & $\theta^{k,0}_{1,0}$ & $\theta^{k}_{1,0}$ & $\theta^{k}_{2,0}$ & $\theta^{k}_{2,1}$ & $\theta^{k}_{3,0}$ \\
\midrule
true & 1.000 & 1.000 & 1.000 & 1.000 & 1.000 \\
1 & 1.206 (0.037) & 1.086 (0.035) & 1.028 (0.037) & 0.974 (0.042) & 1.002 (0.026) \\
2 & 1.159 (0.044) & 1.032 (0.037) & 0.991 (0.123) & 1.014 (0.117) & 0.994 (0.026) \\
3 & 1.067 (0.050) & 1.011 (0.039) & 1.009 (0.165) & 1.016 (0.142) & 1.001 (0.027) \\
4 & 1.023 (0.056) & 1.003 (0.040) & 1.012 (0.182) & 1.014 (0.147) & 1.000 (0.027) \\
5 & 1.007 (0.060) & 1.001 (0.041) & 1.014 (0.190) & 1.015 (0.147) & 1.001 (0.027) \\
\bottomrule
\end{tabular}
\end{table}

\begin{table}[H]
\centering
\caption{Linear Model \textbf{Case L-3} (Pure Bayes). Mean (SD).}
\label{tab:res-linear-bayes}
\begin{tabular}{cccccc}
\toprule
$k$ & $\theta^{k,0}_{1,0}$ & $\theta^{k}_{1,0}$ & $\theta^{k}_{2,0}$ & $\theta^{k}_{2,1}$ & $\theta^{k}_{3,0}$ \\
\midrule
true & 1.000 & 1.000 & 1.000 & 1.000 & 1.000 \\
1 & 1.206 (0.037) & 1.161 (0.038) & 1.028 (0.037) & 0.974 (0.042) & 1.002 (0.026) \\
2 & 1.284 (0.040) & 1.089 (0.036) & 1.012 (0.070) & 1.026 (0.066) & 0.994 (0.026) \\
3 & 1.187 (0.048) & 1.049 (0.039) & 1.014 (0.124) & 1.022 (0.112) & 1.001 (0.026) \\
4 & 1.101 (0.055) & 1.027 (0.041) & 1.011 (0.161) & 1.017 (0.137) & 1.000 (0.027) \\
5 & 1.054 (0.060) & 1.015 (0.042) & 1.012 (0.179) & 1.015 (0.145) & 1.000 (0.027) \\
\bottomrule
\end{tabular}
\end{table}

\subsubsection*{Discussion}
The observation interval $h_n=0.5$ is very coarse for this model.
In \textbf{Case L-1}, the Monte Carlo mean of $\theta_{2,1}^{k}$ is $0.764$ at $k=1$, well below the true value of $1$.
The next two updates bring the mean to $0.949$ at $k=2$ and $1.001$ at $k=3$.
In Cases L-2 and L-3, the initial Bayes estimate of $\theta_{2,1}$ already has mean $0.974$.
In \textbf{Case L-3}, the bias of $\theta_{1,0}^{k}$ decreases with each update but persists through $k=5$.
The mean of $\theta_{1,0}^{5}$ is $1.015$ in Case L-3, compared with $0.999$ in Case L-1 and $1.001$ in Case L-2.

\subsection{FitzHugh-Nagumo model}

Next, we consider the FitzHugh-Nagumo model, a well-known non-linear system used to model the behaviour of neurons. The model is defined by the following stochastic differential equations:
\begin{align}
    dX_t &= (\theta_{2,0} Y_t - X_t + \theta_{2,1} ) dt + \theta_{1,0} dw_t, \\
    dY_t &= \frac{1}{\theta_{3,0} }(Y_t  - Y_t^3 - X_t + \theta_{3,1}) dt.
\end{align}

The simulation configuration and search bounds are summarized in Table \ref{tab:sim-config-fhn}. We used a smaller sampling interval $h_n = 0.05$ compared to the linear model, reflecting the non-linear nature of the process. As with the linear model, a burn-in period of $T_{burn}=50.0$ was used to reduce the effect of the initial state.

\begin{table}[htbp]
\centering
\caption{Simulation Configuration for FitzHugh-Nagumo Model}
\label{tab:sim-config-fhn}
\begin{tabular}{ll}
\toprule
\textbf{Parameter} & \textbf{Value} \\
\midrule
True Parameters $\theta^*$ & $\theta_{1,0}=0.3, \theta_{2,0}=1.5, \theta_{2,1}=0.8, \theta_{3,0}=0.1, \theta_{3,1}=0$ \\
Time Horizon & $nh_n = 100.0$ \\
Burn-in Period & $T_{burn} = 50.0$ \\
Sampling Interval & $h_n = 0.05$ \\
Euler-Maruyama Step & $dt = 0.0001$ \\
Search Bounds & $\theta_1 \in [0.1, 0.5], \quad \theta_2 \in [0.5, 2.5]\times[0.5, 1.5]$ \\
              & $\theta_3 \in [0.01, 0.3]\times[-1.0, 1.0]$ \\
\bottomrule
\end{tabular}
\end{table}

For this non-linear model, we examined the sensitivity of the estimators to initialization. We compared three cases:
\begin{itemize}
    \item \textbf{Case FN-1:} Pure M-estimator (Loop plan $A^k = (\text{M, M, M})$) with a \textit{biased} initial guess: $\theta^{(0)} = (0.4, 0.5, 0.5, 0.2, 0.1)$.
    \item \textbf{Case FN-2:} Pure M-estimator (Loop plan $A^k = (\text{M, M, M})$) initialized at the \textit{true} parameter values.
    \item \textbf{Case FN-3:} Hybrid estimator (Loop plan $A^1 = (\text{B, B, B}), A^{k\ge2} = (\text{M, M, M})$) with the same \textit{biased} initial guess as Case FN-1.
\end{itemize}

The results are shown in Tables \ref{tab:res-fhn-a}, \ref{tab:res-fhn-b}, and \ref{tab:res-fhn-c}.

\begin{table}[H]
\centering
\caption{\textbf{Case FN-1}: Pure M-estimator with \textbf{biased} initialization. Mean (SD).}
\label{tab:res-fhn-a}
\resizebox{\textwidth}{!}{
\begin{tabular}{ccccccc}
\toprule
$k$ & $\theta^{{k,0}}_{1,0}$ & $\theta^{{k}}_{1,0}$ & $\theta^{{k}}_{2,0}$ & $\theta^{{k}}_{2,1}$ & $\theta^{{k}}_{3,0}$ & $\theta^{{k}}_{3,1}$ \\
\midrule
true & 0.300 & 0.300 & 1.500 & 0.800 & 0.100 & 0.000 \\
1 & 0.338 (0.008) & 0.500 (0.000) & 1.461 (0.058) & 0.776 (0.048) & 0.198 (0.000) & 0.098 (0.000) \\
2 & 0.301 (0.005) & 0.500 (0.000) & 1.495 (0.059) & 0.779 (0.049) & 0.197 (0.000) & 0.097 (0.000) \\
3 & 0.299 (0.005) & 0.500 (0.000) & 1.498 (0.059) & 0.782 (0.049) & 0.196 (0.000) & 0.096 (0.000) \\
4 & 0.299 (0.005) & 0.500 (0.000) & 1.498 (0.059) & 0.782 (0.049) & 0.195 (0.000) & 0.095 (0.000) \\
5 & 0.299 (0.005) & 0.500 (0.000) & 1.498 (0.059) & 0.782 (0.049) & 0.194 (0.000) & 0.094 (0.000) \\
\bottomrule
\end{tabular}
}
\end{table}

\begin{table}[H]
\centering
\caption{\textbf{Case FN-2}: Pure M-estimator initialized at \textbf{true} values. Mean (SD).}
\label{tab:res-fhn-b}
\resizebox{\textwidth}{!}{
\begin{tabular}{ccccccc}
\toprule
$k$ & $\theta^{{k,0}}_{1,0}$ & $\theta^{{k}}_{1,0}$ & $\theta^{{k}}_{2,0}$ & $\theta^{{k}}_{2,1}$ & $\theta^{{k}}_{3,0}$ & $\theta^{{k}}_{3,1}$ \\
\midrule
true & 0.300 & 0.300 & 1.500 & 0.800 & 0.100 & 0.000 \\
1 & 0.338 (0.008) & 0.378 (0.012) & 1.461 (0.058) & 0.776 (0.048) & 0.104 (3.3e-4 )& 6.4e-4 (4.9e-4)\\
2 & 0.301 (0.005) & 0.303 (0.004) & 1.495 (0.059) & 0.797 (0.049) & 0.101 (2.8e-4)& 5.9e-5 (4.8e-4)\\
3 & 0.300 (0.005) & 0.307 (0.004) & 1.503 (0.060) & 0.802 (0.050) & 0.100 (2.7e-4)& -1.8e-5 (4.9e-4)\\
4 & 0.300 (0.005) & 0.299 (0.004) & 1.503 (0.060) & 0.803 (0.050) & 0.100 (2.7e-4)& -3.7e-5 (4.8e-4)\\
5 & 0.300 (0.005) & 0.301 (0.004) & 1.503 (0.060) & 0.803 (0.050) & 0.100 (2.7e-4)& -2.5e-5 (4.8e-4)\\
\bottomrule
\end{tabular}
}
\end{table}

\begin{table}[H]
\centering
\caption{\textbf{Case FN-3}: \textbf{Hybrid} (Bayes initialization) with biased initial guess. Mean (SD).}
\label{tab:res-fhn-c}
\resizebox{\textwidth}{!}{
\begin{tabular}{ccccccc}
\toprule
$k$ & $\theta^{{k,0}}_{1,0}$ & $\theta^{{k}}_{1,0}$ & $\theta^{{k}}_{2,0}$ & $\theta^{{k}}_{2,1}$ & $\theta^{{k}}_{3,0}$ & $\theta^{{k}}_{3,1}$ \\
\midrule
true & 0.300 & 0.300 & 1.500 & 0.800 & 0.100 & 0.000 \\
1 & 0.340 (0.008) & 0.379 (0.012) & 1.461 (0.057) & 0.776 (0.048) & 0.104 (3.3e-4 )& 6.4e-4 (4.9e-4)\\
2 & 0.301 (0.005) & 0.303 (0.004) & 1.495 (0.059) & 0.797 (0.049) & 0.101 (2.8e-4)& 5.9e-5 (4.8e-4)\\
3 & 0.300 (0.005) & 0.307 (0.004) & 1.503 (0.060) & 0.802 (0.050) & 0.100 (2.8e-4)& -1.8e-5 (4.9e-4)\\
4 & 0.300 (0.005) & 0.299 (0.004) & 1.503 (0.060) & 0.803 (0.050) & 0.100 (2.7e-4)& -3.7e-5 (4.8e-4)\\
5 & 0.300 (0.005) & 0.301 (0.004) & 1.503 (0.060) & 0.803 (0.050) & 0.100 (2.7e-4)& -2.5e-5 (4.8e-4)\\
\bottomrule
\end{tabular}
}
\end{table}
\subsubsection*{Discussion}
The simulations for the FitzHugh-Nagumo model highlight a critical challenge in estimating parameters for non-linear degenerate diffusion processes: the sensitivity to initialization.

In \textbf{Case FN-1}, numerical maximization over $\theta_3$ makes little progress from the starting value $(0.2,0.1)$.
Even at $k=5$, the mean of $(\theta_{3,0}^{5},\theta_{3,1}^{5})$ is $(0.194,0.094)$, still far from the true value $(0.1,0)$.
The mean of $\theta_{1,0}^{5,0}$ is $0.299$, close to the true value of $0.3$.
The estimator $\theta_{1,0}^{k}$, computed using $\theta_3^{k}$, has a reported mean of $0.500$, the upper search bound, at all five levels.
The persistent error in $\theta_3^{k}$ may explain this difference.
\citet[Section~8]{gloter2024quasi} also observed that their estimate of the diffusion coefficient was sensitive to the accuracy of their Bayes estimate of $\theta_3$.

In \textbf{Case FN-2}, initialization at the true parameter gives mean estimates of $\theta_{3,0}$ and $\theta_{3,1}$ close to 0.1 and 0 after five updates. The comparison with Case FN-1 shows sensitivity of the numerical procedure to initialization in this experiment.

\textbf{Case FN-3} uses the same starting values as Case FN-1.
We first compute Bayes estimates for the three parameter blocks and then use M-estimation for the remaining steps.
The first M-estimates of $\theta_{3,0}$ and $\theta_{3,1}$, reported at $k=1$, have means $0.104$ and $6.4\times10^{-4}$, already close to the true values $0.1$ and $0$.
For $k=2,\ldots,5$, nearly all corresponding means and standard deviations in Tables~\ref{tab:res-fhn-b} and~\ref{tab:res-fhn-c} agree to the number of significant figures shown.
With Bayes initialization, Case FN-3 gives results comparable to those in Case FN-2, where M-estimation starts at the true parameter values.
These results suggest that Bayes estimators are an effective choice for the initial step in this setting.

For comparison, \citet{gloter2024quasi} used $10^6$ Metropolis--Hastings iterations to estimate the drift parameters in their FitzHugh--Nagumo experiment.
In Case FN-3, we used 1,000 warmup iterations followed by 3,000 NUTS draws for the initial Bayes estimates.
In their quasi-likelihood for $\theta_3$, the covariance weights vary with the candidate value of $\theta_3$.
In our quasi-likelihood $V_n^{3,k}(\theta_3\mid\bar\theta)$, the weights are evaluated at $(\bar\theta_1,\bar\theta_3)$ and remain fixed as $\theta_3$ varies.
This simplification may have made sampling easier.

\section{Modified version of quasi-likelihood analysis}
\begin{definition}\label{def:uniform-moment-o}
We adopt $0/0 = 0$ in this definition.
For a family of functions $\Xi_{\lambda_1,\cdots,\lambda_m}:\Omega \to \mathbb{R} $ (not necessarily measurable function) and non-random $\alpha_{\lambda_1,\cdots,\lambda_m} \geq 0$ dependent on indices $\lambda_1,\cdots,\lambda_{m_0},\cdots ,\lambda_m$, we write $\Xi_{\lambda_1,\cdots,\lambda_m} = {O}_{{\lambda_1,\cdots,\lambda_{m_0}}}^{{\lambda_{m_0+1},\cdots,\lambda_m}}(\alpha_{\lambda_1,\cdots,\lambda_m})$ if, for any $M>0$,
\begin{align}
\sup_{\lambda_1,\cdots,\lambda_{m_0}}  E^*\left[\sup_{\lambda_{m_0+1},\cdots,\lambda_m} \left(\frac{|\Xi_{\lambda_1,\cdots,\lambda_m}|}{\alpha_{\lambda_1,\cdots,\lambda_m}}\right)^M\right]<\infty,\label{eq:random-field-moment-condition}
\end{align}
where $E^*$ denotes the outer expectation: for any (not necessarily measurable) non-negative function $X:\Omega \to [0,\infty]$,
\begin{align}
    E^*[X] =  \inf\{E[Y] \mid 0 \leq X\leq Y  , Y : \Omega \to [0,\infty], \text{measurable}\}.
\end{align}
In particular we write $\Xi_{\lambda_1,\cdots,\lambda_m} = O_{\lambda_1,\cdots,\lambda_m}(\alpha_{\lambda_1,\cdots,\lambda_m})$ if for any $M>0$,
\begin{align}
\sup_{\lambda_1,\cdots,\lambda_m}  E^*\left[\left(\frac{|\Xi_{\lambda_1,\cdots,\lambda_m}|}{\alpha_{\lambda_1,\cdots,\lambda_m}}\right)^M\right]<\infty
\end{align}
and $\Xi_{\lambda_1,\cdots,\lambda_m} = O^{\lambda_1,\cdots,\lambda_m}(\alpha_{\lambda_1,\cdots,\lambda_m})$ if for any $M>0$,
\begin{align}
E^*\left[\sup_{\lambda_1,\cdots,\lambda_m} \left(\frac{|\Xi_{\lambda_1,\cdots,\lambda_m}|}{\alpha_{\lambda_1,\cdots,\lambda_m}}\right)^M\right]<\infty.
\end{align}
\end{definition}
\begin{lemma}\label{lem:random-field-rate}
Let $0\le m_0\le m_1\le m$.
Assume \(
\Xi_{\lambda_1,\ldots,\lambda_m}
=O^{\lambda_{m_0+1},\ldots,\lambda_{m_1},\cdots, \lambda_m}_{\lambda_1,\ldots,\lambda_{m_0}}
(\alpha_{\lambda_1,\ldots,\lambda_m})
\). Let $\hat\lambda_{m_1+1},\ldots,\hat\lambda_m$ be random indices taking values in the ranges of $\lambda_{m_1+1},\ldots,\lambda_m$ and assume
\[
\alpha_{\lambda_1,\ldots,\lambda_{m_1},\hat \lambda_{m_1+1},\ldots,\hat\lambda_m}
=O_{\lambda_1,\ldots,\lambda_{m_0}}^{\lambda_{m_0+1},\cdots,\lambda_{m_1} } (\beta_{\lambda_1,\ldots,\lambda_{m_1 }})
\quad\text{and}\quad
\alpha_{\lambda_1,\ldots,\lambda_{m_1},\hat\lambda_{m_1+1},\ldots,\hat\lambda_m }>0\ \text{a.s.}
\]
Then
\[
\Xi_{\lambda_1,\ldots,\lambda_{m_1},\hat \lambda_{m_1+1},\ldots,\hat\lambda_m}
=O_{\lambda_1,\ldots,\lambda_{m_0}}^{\lambda_{m_0+1},\cdots,\lambda_{m_1} } (\beta_{\lambda_1,\ldots,\lambda_{m_1 }}).
\]
\end{lemma}
\begin{proof}
For any $M>0$, a.s.,
\begingroup
\thinmuskip=1mu \medmuskip=2mu \thickmuskip=3mu
\begin{align}
\sup_{\lambda_{m_{0}+1},\cdots,\lambda_{m_1} }     \left|\frac{\Xi_{\lambda_1,\cdots,\lambda_{m_1},\hat{\lambda}_{m_1+1} ,\cdots,\hat{\lambda}_m  } }{\beta_{\lambda_1,\cdots,\lambda_{m_1} } }  \right|^M  &=\sup_{\lambda_{m_{0}+1},\cdots,\lambda_{m_1} }     \left|\frac{\Xi_{\lambda_1,\cdots,\lambda_{m_1},\hat{\lambda}_{m_1+1} ,\cdots,\hat{\lambda}_m  } }{\alpha_{\lambda_1,\cdots,\lambda_{m_1},\hat{\lambda}_{m_1+1},\cdots,\hat{\lambda}_m  } }  \right|^M \left| \frac{\alpha_{\lambda_1,\cdots,\lambda_{m_1},\hat{\lambda}_{m_1+1},\cdots,\hat{\lambda}_m  } }{\beta_{\lambda_1,\cdots,\lambda_{m_1} } }\right|^M\\ &\leq \sup_{\lambda_{m_0+1},\cdots,\lambda_m }       \left|\frac{\Xi_{\lambda_1,\cdots,\lambda_{m}} }{\alpha_{\lambda_1,\cdots,\lambda_{m} } }  \right|^M \times \sup_{\lambda_{m_{0}+1},\cdots,\lambda_{m_1} }     \left| \frac{\alpha_{\lambda_1,\cdots,\lambda_{m_1},\hat{\lambda}_{m_1+1},\cdots,\hat{\lambda}_m  } }{\beta_{\lambda_1,\cdots,\lambda_{m_1} } }\right|^M  \\ & \leq \frac{1}{2}  \left(\sup_{\lambda_{m_0+1},\cdots,\lambda_m }       \left|\frac{\Xi_{\lambda_1,\cdots,\lambda_{m}} }{\alpha_{\lambda_1,\cdots,\lambda_{m} } }  \right|^{2M} + \sup_{\lambda_{m_{0}+1},\cdots,\lambda_{m_1} }     \left| \frac{\alpha_{\lambda_1,\cdots,\lambda_{m_1},\hat{\lambda}_{m_1+1},\cdots,\hat{\lambda}_m  } }{\beta_{\lambda_1,\cdots,\lambda_{m_1} } }\right|^{2M}  \right).
    \end{align}
\endgroup
Taking $E^*$ and $\sup_{\lambda_1,\ldots,\lambda_{m_0}}$ and using the defining bounds yields the claim.
\end{proof}

The proof of Theorem \ref{thm:main} relies on quasi-likelihood analysis. We present a modified version of the framework (Theorem \ref{thm:qla}) adapted to our setting (see \cite{yoshida2011polynomial,yoshida2025simplified} for general results). Since our formulation is not a straightforward specialization of the cited results, deriving it from their general statements would require substantial notational and technical translation. For the reader's convenience, we therefore provide a proof of Theorem \ref{thm:qla} in Appendix~A.

Fix \(d\in\mathbb{N}\) and consider a bounded open set \(\Theta_\circ\subset\mathbb{R}^d\) with a fixed point \(\theta_\circ^*\in\Theta_\circ\), where \(\theta_\circ\) denotes a variable in \(\Theta_\circ\). Let \(a_n^\circ\) and \(b_n^\circ\) be sequences of positive real numbers satisfying \(a_n^\circ\to0\) as \(n\to\infty\), and let \(\Gamma_n\) be a random symmetric \(d\times d\) matrix. Let \(\mathbb{Y}_n\) be a \(C^2\) random field and \(Y_n\) a continuous random field on \(\Theta_\circ\), with \(\mathbb{Y}_n(\theta_\circ^*)=0\).
Let \(\hat{\theta}_{\circ,n}^{\mathrm{M}}\) be a \(\Theta_\circ\)-valued measurable function such that if \(\argmax_{\theta_\circ \in \Theta_\circ} \mathbb{Y}_n(\theta_\circ)\) is non-empty, then \(
\hat{\theta}_{\circ,n}^{\mathrm{M}} \in \argmax_{\theta_\circ \in \Theta_\circ} \mathbb{Y}_n(\theta_\circ)
\) holds. Assume \(\pi\) is a continuous prior density on \(\Theta_\circ\) satisfying \(
0 < \inf_{\theta_\circ \in \Theta_\circ} \pi(\theta_\circ) \leq \sup_{\theta_\circ \in \Theta_\circ} \pi(\theta_\circ) < \infty.
\) Define
\[
\hat{\theta}_{\circ,n} ^{\mathrm{B}} := \frac{\int_{\Theta_\circ} \theta_\circ \exp((a_n^\circ) ^{-2}\mathbb{Y}_n (\theta_\circ)) \pi(\theta_\circ) d\theta_\circ }{\int_{\Theta_\circ} \exp( (a_n^\circ)^{-2}\mathbb{Y}_n (\theta_\circ)) \pi(\theta_\circ) d\theta_\circ}.
\]Given a \(\Theta_\circ\)-valued measurable function \(\hat{\theta}_{\circ,n} ^0\), set
\[
\hat{\theta}_{\circ,n} ^{\text{S}} :=  \begin{cases}
            \hat{\theta}_{\circ,n}^0 - (\partial_{\theta_\circ}^2\mathbb{Y}_n(\hat{\theta}_{\circ,n}^0) )^{-1}[\partial_{\theta_\circ} \mathbb{Y}_n(\hat{\theta}_{\circ,n}^0)] & (\text{if $\partial_{\theta_\circ }^2 \mathbb{Y}_n(\hat{\theta}_{\circ,n}^0) $ is invertible and the update lies in $\Theta_\circ$}), \\
            \hat{\theta}^0_{\circ,n} & (\text{otherwise}).
        \end{cases}
\]

Let \textup{[R1]}--\textup{[R9]} denote the following conditions:
\begin{enumerate}[label=\textup{[R\arabic*]}]
\item There exists an $\epsilon_\circ>0$ such that $Y_n(\theta_\circ)\le -\epsilon_\circ|\theta_\circ-\theta_\circ^*|^2$.
\item There exists an $\epsilon_\circ>0$ such that $\mathbb{Y}_n(\theta_\circ)=Y_n(\theta_\circ)+O_n^{\theta_\circ}((a_n^\circ)^{\epsilon_\circ})$.
\item $\partial_{\theta_\circ}\mathbb{Y}_n(\theta_\circ^*)=O_n(a_n^\circ)$.
\item There exists an $\epsilon_\circ>0$ such that $\lambda_{\min}(\Gamma_n)\ge \epsilon_\circ$ a.s.
\item $\Gamma_n=O_n(1)$.
\item There exists an $\epsilon_\circ>0$ such that $\partial_{\theta_\circ}^2\mathbb{Y}_n(\theta_\circ)
= -\Gamma_n + O_n^{\theta_\circ}\big((a_n^\circ)^{\epsilon_\circ}+|\theta_\circ-\theta_\circ^*|\big)$.
\item $\partial_{\theta_\circ}^2\mathbb{Y}_n(\theta_\circ)
= \partial_{\theta_\circ}^2\mathbb{Y}_n(\theta_\circ^*)
  + O_n^{\theta_\circ}\big(b_n^\circ+|\theta_\circ-\theta_\circ^*|\big)$.
\item $|\hat{\theta}_{\circ,n}^0-\theta_\circ^*|^2
+ b_n^\circ|\hat{\theta}_{\circ,n}^0-\theta_\circ^*|
= O_n(a_n^\circ)$.
\item $|\hat{\theta}_{\circ,n}^0-\theta_\circ^*|^2
+ b_n^\circ|\hat{\theta}_{\circ,n}^0-\theta_\circ^*|
= o_P(a_n^\circ)$.
\end{enumerate}

Let $\mathrm{A}\in\{\mathrm{M},\mathrm{B},\mathrm{S}\}$. We consider the following properties for the estimator $\hat{\theta}_{\circ,n}^{\mathrm A}$:
\begin{enumerate}[label=\textup{[Q\arabic*]}]
\item $\hat{\theta}_{\circ,n}^{\mathrm A}-\theta_\circ^* = O_n(a_n^\circ)$.
\item $(a_n^\circ)^{-1}\big(\hat{\theta}_{\circ,n}^{\mathrm A}-\theta_\circ^*\big)
-\Gamma_n^{-1}(a_n^\circ)^{-1}\partial_{\theta_\circ}\mathbb{Y}_n(\theta_\circ^*)
\xrightarrow{P}0$.
\end{enumerate}

\begin{theorem}\label{thm:qla}
\begin{enumerate}[label=(\roman*)]
\item \textbf{(M- and B-estimators).}
Assume \textup{[R1]}--\textup{[R6]}.
Then, for each $\mathrm A\in\{\mathrm M,\mathrm B\}$, the properties \textup{[Q1]} and \textup{[Q2]} hold.

\item \textbf{(One-step estimator).}
Assume \textup{[R3]}, \textup{[R4]}, \textup{[R6]}, \textup{[R7]}, and \textup{[R8]}.
Then \textup{[Q1]} holds for $\mathrm A=\mathrm S$.
If, in addition, \textup{[R9]} holds, then \textup{[Q2]} holds for $\mathrm A=\mathrm S$.
\end{enumerate}
\end{theorem}

\section{The proof of Theorem \ref{thm:main}}
The following lemma ensures non-degeneracy of the information matrices. We can obtain it by the standard argument from [A6], so we omit the proof.
\begin{lemma}\label{lem:non-dege}
We have
\begin{align}
\Gamma^{1'} &= -\partial_{\theta_1}^2 \mathbb{Y}^{1'}(\theta_1^*), &
\Gamma^{1}  &= -\partial_{\theta_1}^2 \mathbb{Y}^{1}(\theta_1^*), \label{eq:information-matrices-12}\\
\Gamma^{2}  &=- \partial_{\theta_2}^2 \mathbb{Y}^{2}(\theta_2^*), &
\Gamma^{3}(\bar{\theta}_3) &=- \partial_{\theta_3}^2 \mathbb{Y}^{3}(\theta_3^* \mid \bar{\theta}_3). \label{eq:information-matrix-3}
\end{align}
Consequently, there exists an $\epsilon>0$ such that
\begin{align}
\lambda_{\min}(\Gamma^{1'}),\ \lambda_{\min}(\Gamma^{1}),\
\lambda_{\min}(\Gamma^{2}),\ \inf_{\bar \theta_3 \in \Theta_3} \lambda_{\min}(\Gamma^{3}(\bar{\theta}_3)) \ge \epsilon .
\end{align}
\end{lemma}

Let
\begin{align}
   M^{1'}_n &:= \begin{aligned}[t]
       &-\frac{1}{2n^{1/2} } \sum_{j=1}^n \partial_{\theta_1} (C^{-1})_{n,j-1}(\theta^*_1) \\ &\qquad  \cdot [(h_n^{-1/2}(X_{n,j} - E_{n,j-1}[X_{n,j}]))^{\otimes 2}  -E_{n,j-1}[(h_n^{-1/2}(X_{n,j} - E_{n,j-1}[X_{n,j}]))^{\otimes 2}] ],
   \end{aligned} \label{def:M1'}\\
     M_n^1 &:=\begin{aligned}[t]
       &  - \frac{1}{2n^{1/2}} \sum_{j=1}^n (\partial_{\theta_1} (S^0)^{-1})_{n,j-1}(\theta_1^*,\theta^*_3)\\ &\qquad \cdot  \left[      \begin{pmatrix}         h_n^{-1/2}(X_{n,j} - E_{n,j-1}[X_{n,j}]) \\ h_n^{-3/2} (Y_{n,j} - E_{n,j-1}[Y_{n,j}])     \end{pmatrix}^{\otimes 2} - E_{n,j-1}\left[   \begin{pmatrix}         h_n^{-1/2}(X_{n,j} - E_{n,j-1}[X_{n,j}]) \\ h_n^{-3/2} (Y_{n,j} - E_{n,j-1}[Y_{n,j}])     \end{pmatrix}^{\otimes 2} \right] \right] ,
     \end{aligned}\label{def:M1}  \\
      M^2_n &:= \frac{1}{n^{1/2} } \sum_{j=1}^n C^{-1}_{n,j-1} (\theta_1^*) [ \partial_{\theta_2} A_{n,j-1}(\theta_2^*) \odot h_n^{-1/2}(X_{n,j} - E_{n,j-1}[X_{n,j}]) ],\label{def:M2}  \\
       M_n^3 &:= \begin{aligned}[t]
      &   \frac{ 1}{n^{1/2}} \sum_{j=1}^n  12 V^{-1}_{n,j-1} (\theta_1^*,\theta_3^*)[\partial_{\theta_3} H_{n,j-1}(\theta_3^*) \odot h_n^{-3/2}(Y_{n,j} - E_{n,j-1}[Y_{n,j}]) ] \\ & -\frac{1}{n^{1/2}} \sum_{j=1}^n    6(\partial_x H)^\star V^{-1}_{n,j-1}(\theta_1^*,\theta_3^*)[h_n^{-1/2} (X_{n,j} - E_{n,j-1}[X_{n,j}]) \otimes \partial_{\theta_3} H_{n,j-1} (\theta_3^*) ]
    \end{aligned}\label{def:M3}
\end{align}
and let $M_n:= (M_n^1,M_n^2,M_n^3)$. The following proposition is a central limit theorem and its proof is given in Section 8.

\begin{proposition}\label{prop:clt}
The convergence \begin{align}
M_n \xrightarrow{d} N(0,\Gamma)
\end{align}holds as $n$ tends to $\infty$.
\end{proposition}

For $(i',i) \in \{(1',1),(1,1),( 2,2),(3,3)\}$ and $k \geq 1$, let
\begin{align}
\label{def:centered-y}    \mathbb{Y}^{i',k}_n (\theta_{i} | \bar{\theta}) := V_n^{i',k} (\theta_i | \bar{\theta})- V_{n}^{i',k}(\theta^*_i|\bar \theta).
\end{align}
and we write $\delta_i := |\theta_ i - \theta^*_i|,\bar{\delta}_i  = |\bar{\theta}_i - \theta_i^*|$ and $\bar{\delta} = |\bar{\theta} - \theta ^*|$. The proof of the following proposition is given in Section 9.
\begin{proposition}\label{prop:adaptive-estimation-error}
There exists an $\epsilon>0$ such that the following hold.
The assertions \textup{($1'$)} and \textup{($1$)} hold for
$k=1,\ldots,k_0+1$, while the assertions \textup{($2$)} and
\textup{($3$)} hold for $k=1,\ldots,k_0$.
\begin{enumerate}
\item[($1'$)]
\begin{enumerate}[label=(\alph*)]
\item \(\displaystyle \mathbb Y_n^{1',k}(\theta_1\mid\bar\theta)=\mathbb Y^{1'}(\theta_1)+O_n^{\theta_1,\bar\theta}(h_n^\epsilon).\)
\item \(\begin{aligned}[t]
\partial_{\theta_1}\mathbb Y_n^{1',k}(\theta_1^*\mid\bar\theta)
&=n^{-1/2}M_n^{1'}+O_n^{\bar\theta}\Bigl(
h_n\bar\delta\,1_{\{k\ge2\}}
+\frac{h_n^{1/2}}{n^{1/2}}1_{\{k\ge2\}}
+h_n^{(p/2)\wedge k}\Bigr)\\
&=O_n^{\bar\theta}\Bigl(h_n\bar\delta\,1_{\{k\ge2\}}
+h_n^{(p/2)\wedge k}+\frac1{n^{1/2}}\Bigr).
\end{aligned}\)
\item \(\begin{aligned}[t]
\partial_{\theta_1}^2\mathbb Y_n^{1',k}(\theta_1\mid\bar\theta)
&=\partial_{\theta_1}^2\mathbb Y_n^{1',k}(\theta_1^*\mid\bar\theta)+O_n^{\theta_1,\bar\theta}\Bigl(h_n^{(p/2)\wedge k}
+h_n\bar\delta\,1_{\{k\ge2\}}+\delta_1+\frac1{n^{1/2}}\Bigr)\\
&=-\Gamma^{1'}+O_n^{\theta_1,\bar\theta}
\Bigl(h_n^\epsilon+\delta_1+\bar\delta\,1_{\{k\ge2\}}\Bigr).
\end{aligned}\)
\end{enumerate}
\item[($1$)]
\begin{enumerate}[label=(\alph*)]
\item \(\displaystyle \mathbb Y_n^{1,k}(\theta_1\mid\bar\theta)=\mathbb Y^1(\theta_1)+O_n^{\theta_1,\bar\theta}(h_n^{-1}\bar\delta_3^2+\bar\delta_3+h_n^\epsilon).\)
\item \(\begin{aligned}[t]
\partial_{\theta_1}\mathbb Y_n^{1,k}(\theta_1^*\mid\bar\theta)
&=n^{-1/2}M_n^1+O_n^{\bar\theta}\Bigl(h_n^{-1}\bar\delta_3^2+\bar\delta_3+h_n\bar\delta
+h_n^{(p/2)\wedge k}+\frac{h_n^{1/2}}{n^{1/2}}\bar\delta\Bigr)\\
&=O_n^{\bar\theta}\Bigl(h_n^{-1}\bar\delta_3^2+\bar\delta_3+h_n\bar\delta
+h_n^{(p/2)\wedge k}+\frac1{n^{1/2}}\Bigr).
\end{aligned}\)
\item \(\begin{aligned}[t]
\partial_{\theta_1}^2\mathbb Y_n^{1,k}(\theta_1\mid\bar\theta)
&=\partial_{\theta_1}^2\mathbb Y_n^{1,k}(\theta_1^*\mid\bar\theta)+O_n^{\theta_1,\bar\theta}\Bigl(h_n^{(p/2)\wedge k}
+h_n^{-1}\bar\delta_3^2+\delta_1+\bar\delta_3+h_n\bar\delta+\frac1{n^{1/2}}\Bigr)\\
&=-\Gamma^1+O_n^{\theta_1,\bar\theta}\Bigl(
h_n^\epsilon+\delta_1+\bar\delta_3+h_n^{-1}\bar\delta_3^2\Bigr).
\end{aligned}\)
\end{enumerate}
\item[($2$)]
\begin{enumerate}[label=(\alph*)]
\item \(\displaystyle \mathbb Y_n^{2,k}(\theta_2\mid\bar\theta)=\mathbb Y^2(\theta_2)+O_n^{\theta_2,\bar\theta}(\bar\delta_1+h_n^\epsilon).\)
\item \(\begin{aligned}[t]
\partial_{\theta_2}\mathbb Y_n^{2,k}(\theta_2^*\mid\bar\theta)
&=\frac1{(nh_n)^{1/2}}M_n^2
+O_n^{\bar\theta}\Bigl(h_n^k+h_n\bar\delta
+\frac{\bar\delta_1}{(nh_n)^{1/2}}\Bigr)\\
&=O_n^{\bar\theta}\Bigl(h_n^k+h_n\bar\delta+\frac1{(nh_n)^{1/2}}\Bigr).
\end{aligned}\)
\item \(\begin{aligned}[t]
\partial_{\theta_2}^2\mathbb Y_n^{2,k}(\theta_2\mid\bar\theta)
&=\partial_{\theta_2}^2\mathbb Y_n^{2,k}(\theta_2^*\mid\bar\theta)+O_n^{\theta_2,\bar\theta}\Bigl(h_n^k+h_n\bar\delta
+\frac1{(nh_n)^{1/2}}+\delta_2\Bigr)\\
&=-\Gamma^2+O_n^{\theta_2,\bar\theta}
\bigl(h_n^\epsilon+\delta_2+\bar\delta_1\bigr).
\end{aligned}\)
\end{enumerate}
\item[($3$)]
\begin{enumerate}[label=(\alph*)]
\item \(\displaystyle \mathbb Y_n^{3,k}(\theta_3\mid\bar\theta)=\mathbb Y^3(\theta_3\mid\bar\theta_3)+O_n^{\theta_3,\bar\theta}(\bar\delta_1+h_n^\epsilon).\)
\item \(\begin{aligned}[t]
\partial_{\theta_3}\mathbb Y_n^{3,k}(\theta_3^*\mid\bar\theta)
&=\frac{h_n^{1/2}}{n^{1/2}}M_n^3+O_n^{\bar\theta}\Bigl(h_n\bar\delta_1+h_n\bar\delta_2\bar\delta_3
+h_n^2\bar\delta+h_n^{k+1}
+\frac{h_n^{1/2}}{n^{1/2}}(h_n+\bar\delta)\Bigr)\\
&=O_n^{\bar\theta}\Bigl(h_n\bar\delta_1+h_n\bar\delta_2\bar\delta_3
+h_n^2\bar\delta+h_n^{k+1}+\frac{h_n^{1/2}}{n^{1/2}}\Bigr).
\end{aligned}\)
\item \(\begin{aligned}[t]
\partial_{\theta_3}^2\mathbb Y_n^{3,k}(\theta_3\mid\bar\theta)
&=\partial_{\theta_3}^2\mathbb Y_n^{3,k}(\theta_3^*\mid\bar\theta)+O_n^{\theta_3,\bar\theta}\Bigl(\delta_3+h_n+\frac{h_n^{1/2}}{n^{1/2}}\Bigr)\\
&=-\Gamma^3(\bar\theta_3)
+O_n^{\theta_3,\bar\theta}\bigl(h_n^\epsilon+\bar\delta_1+\delta_3\bigr).
\end{aligned}\)
\end{enumerate}
\end{enumerate}
\end{proposition}

\begin{definition}
Let $\alpha=(\alpha_n)$ and $\beta=(\beta_n)$ be sequences of positive real numbers that tend to $0$ as $n \to \infty$.
We write $\alpha_n \Bumpeq \beta_n$ if there exist $\epsilon,\mathcal E,c,C>0$ and $n_0\in\mathbb N$ such that for all $n\ge n_0$,
\begin{align}\label{eq:bumpeq-def}
c\,\alpha_n^{\mathcal E}\le \beta_n \le C\,\alpha_n^{\epsilon}.
\end{align}
\end{definition}

\begin{lemma}\label{lem:bumpeq-basic}
Let $\mathcal S$ be the class of sequences of positive real numbers converging to $0$. Then $\Bumpeq$ is an equivalence relation on $\mathcal S$. Moreover, for any $\alpha,\beta,\gamma\in\mathcal S$ the following hold:
\begin{enumerate}
\item[(i)] (Scaling) For any $a>0$, $\alpha\Bumpeq a\alpha$. If $\alpha\Bumpeq\beta$, then $\alpha\Bumpeq a\beta$.
\item[(ii)] (Addition) If $\alpha\Bumpeq\beta$ and $\alpha\Bumpeq\gamma$, then
$\alpha\Bumpeq(\beta+\gamma)$.
\item[(iii)] (Multiplication) If $\alpha\Bumpeq\beta$ and $\alpha\Bumpeq\gamma$, then $\alpha\Bumpeq(\beta\gamma)$.
\end{enumerate}
\end{lemma}
\begin{proof}
We begin with the equivalence relation. Reflexivity is immediate from \eqref{eq:bumpeq-def} with $c=C=1$ and $\epsilon=\mathcal E=1$.
For symmetry, from $\beta_n\le C\alpha_n^\epsilon$ we get
$\alpha_n\ge (\beta_n/C)^{1/\epsilon}$, and from $c\alpha_n^{\mathcal E}\le \beta_n$ we get
$\alpha_n\le (\beta_n/c)^{1/\mathcal E}$, hence $\beta\Bumpeq\alpha$.
For transitivity, assume $\alpha\Bumpeq\beta$ and $\beta\Bumpeq\gamma$, i.e.
\[
c_1\alpha_n^{\mathcal E_1}\le \beta_n \le C_1\alpha_n^{\epsilon_1},\qquad
c_2\beta_n^{\mathcal E_2}\le \gamma_n \le C_2\beta_n^{\epsilon_2}
\]
for all large $n$. Then
\[
(c_2c_1^{\mathcal E_2})\,\alpha_n^{\mathcal E_1\mathcal E_2}\le \gamma_n
\le (C_2C_1^{\epsilon_2})\,\alpha_n^{\epsilon_1\epsilon_2},
\]
so $\alpha\Bumpeq\gamma$.
\step{(i) Scaling}
The scaling property is immediate: multiplying both sides of \eqref{eq:bumpeq-def} by $a$ simply rescales $c$ and $C$.
\step{(ii) Addition}
Assume $\alpha\Bumpeq\beta$ and $\alpha\Bumpeq\gamma$. Take exponents/constants so that
\[
c_1\alpha_n^{\mathcal E_1}\le \beta_n \le C_1\alpha_n^{\epsilon_1},\qquad
c_2\alpha_n^{\mathcal E_2}\le \gamma_n \le C_2\alpha_n^{\epsilon_2}
\]
for all $n\ge n_0$. Since $\alpha_n\to0$, there exists an $n_1$ such that $\alpha_n\le 1$ for $n\ge n_1$.
Put $\tilde\epsilon:=\min\{1,\epsilon_1,\epsilon_2\}$. Then for $n\ge n_0\vee n_1$,
\[
\beta_n+\gamma_n \le C_1\alpha_n^{\epsilon_1}+C_2\alpha_n^{\epsilon_2}
\le (C_1+C_2)\alpha_n^{\tilde\epsilon},
\]
and also $\beta_n+\gamma_n\ge \beta_n\ge c_1\alpha_n^{\mathcal E_1}$.
Hence $\alpha\Bumpeq(\beta+\gamma)$.

\step{(iii) Multiplication}
From the same bounds,
\[
(c_1c_2)\alpha_n^{\mathcal E_1+\mathcal E_2}\le \beta_n\gamma_n
\le (C_1C_2)\alpha_n^{\epsilon_1+\epsilon_2}
\]
for all large $n$, hence $\alpha\Bumpeq(\beta\gamma)$.
\end{proof}
Recall \textup{[A1]}: $h_n\to0$, $nh_n\to\infty$, $nh_n^p\to0$, and there exists an $\eta>0$ such that
$n^\eta\le nh_n$. Under \textup{[A1]}, for all sufficiently large $n$ we have $h_n\le 1$ and
\[
h_n^p \le \frac1n \le h_n,
\qquad
\frac1n \le \frac{1}{nh_n}\le \frac{1}{n^\eta},
\qquad
\frac{1}{n^2}\le \frac{h_n}{n}\le \frac1n.
\]
Therefore,
\begin{align}\label{eq:bumpeq-consequence}
h_n \Bumpeq \frac1n \Bumpeq \frac{1}{nh_n} \Bumpeq \frac{h_n}{n}.
\end{align}
Indeed, $h_n\Bumpeq n^{-1}$ follows from $h_n^p\le n^{-1}\le h_n$ (take $\mathcal E=p$, $\epsilon=1$),
$n^{-1}\Bumpeq (nh_n)^{-1}$ follows from $n^{-1}\le (nh_n)^{-1}\le n^{-\eta}$ (take $\mathcal E=1$, $\epsilon=\eta$),
and $n^{-1}\Bumpeq h_n/n$ follows from $n^{-2}\le h_n/n\le n^{-1}$ (take $\mathcal E=2$, $\epsilon=1$).
Transitivity yields \eqref{eq:bumpeq-consequence}.

\begin{proof}[Proof of Theorem \ref{thm:main}]
In this proof, for integers $k_1,k_2,k_3 \geq 0$, we write $\hat{\theta}_n^{(k_1,k_2,k_3),0}$ for
$(\hat{\theta}_{1,n}^{k_1 ,0},\hat{\theta}_{2,n}^{k_2,0},\hat{\theta}_{3,n}^{k_3,0})$. For notational convenience, set
\begin{align}
\hat{\delta }_{n}^{(k_1,k_2,k_3),0}
:=|\hat{\theta}_n^{(k_1,k_2,k_3),0} - \theta^*|,
\qquad
\hat{\delta}_{i,n}^{(k_1,k_2,k_3),0}
:=|\hat{\theta}_{i,n}^{k_i,0} - \theta^*_i|
\quad (i =1,2,3).
\end{align}
Note that $\hat{\delta}_n^{(k_1,k_2,k_3),0} \leq \text{diam}(\Theta)$, hence
$\hat{\delta }_n^{(k_1,k_2,k_3),0}=O_n(1)$.

\step{Part (I). QLA for $\hat{\theta}^{1,0}_n,\ldots,\hat{\theta}^{k_0,0}_n$}

We prove by induction on $k\in\{0,1,\ldots,k_0\}$ that
\begin{enumerate}
    \item[\(\textup{[C1]}_k\)]
    $\begin{aligned}[t]
    \hat{\theta}_{1,n}^{k,0}-\theta_1^*
    &=
    O_n\left(n^{-1/2}+h_n^k\right).
    \end{aligned}$

    \item[\(\textup{[C2]}_k\)]
    $\begin{aligned}[t]
    \hat{\theta}_{2,n}^{k,0}-\theta_2^*
    &=
    O_n\left((nh_n)^{-1/2}+h_n^k\right).
    \end{aligned}$

    \item[\(\textup{[C3]}_k\)]
    $\begin{aligned}[t]
    \hat{\theta}_{3,n}^{k,0}-\theta_3^*
    &=
    O_n\left(
        \left(\frac{h_n}{n}\right)^{1/2}
        +h_n^{k+1}
        +1_{\{k=0\}}
    \right).
    \end{aligned}$
\end{enumerate}
The case $k=0$ is immediate since $\hat\theta_n^{0,0}$ is $\Theta$-valued and $\Theta$ is bounded.
Fix $k\ge1$ and assume that
\(\textup{[C1]}_{k-1}\), \(\textup{[C2]}_{k-1}\), and \(\textup{[C3]}_{k-1}\) hold.
For each $i\in\{1,2,3\}$, the update at level $k$ employs an estimator of type $\mathrm A_i^k$,
where $\mathrm{A}_i^1\in\{\mathrm M,\mathrm B\}$ and
$\mathrm{A}_i^k\in\{\mathrm M,\mathrm B,\mathrm S\}$ for $k\ge2$.
Accordingly, we separately establish
\(\textup{[C1]}_k\), \(\textup{[C2]}_k\), and \(\textup{[C3]}_k\)
when $\mathrm{A}_i^k \in \{\mathrm{M},\mathrm{B}\}$ and $\mathrm{A}_i^k = \mathrm{S}$.
Note that $\mathrm{A}_i^k = \mathrm{S}$ implies $k \ge 2$.

\substep{Part (I):
\(\textup{[C1]}_{k-1},\textup{[C2]}_{k-1},\textup{[C3]}_{k-1}
\Rightarrow\textup{[C1]}_k\)}

By the induction hypothesis,
\begin{align}
    \hat{\delta }^{(k-1,k-1,k-1),0}_n
    =
    O_n\left(
        \frac{1}{(nh_n)^{1/2}}
        +
        h_n^{k-1}
    \right).
    \label{eq:clt-block1-bound}
\end{align}
Since \(k\le k_0\), we have \((p/2)\wedge k=k\). Hence Proposition
\ref{prop:adaptive-estimation-error}\textup{($1'$)} with Lemma \ref{lem:random-field-rate}, \eqref{eq:bumpeq-consequence} and \eqref{eq:clt-block1-bound}
implies that there exists an $\epsilon>0$ such that

\begin{enumerate}[label=(\alph*)]
    \item $\begin{aligned}[t]
    \mathbb{Y}_n^{1',k}
    (\theta_1|\hat{\theta}^{(k-1,k-1,k-1),0}_n)
    &=
    \mathbb{Y}^{1'}(\theta_1)
    +
    O_n^{\theta_1}(h_n^\epsilon).
    \end{aligned}$

    \item $\begin{aligned}[t]
    \partial_{\theta_1}
    \mathbb{Y}_n^{1',k}
    (\theta_1^*|\hat{\theta}^{(k-1,k-1,k-1),0}_n)
    &=
    O_n\left(n^{-1/2}+h_n^k\right).
    \end{aligned}$

    \item $\begin{aligned}[t]
    \partial_{\theta_1}^2
    \mathbb{Y}_n^{1',k}
    (\theta_1|\hat{\theta}^{(k-1,k-1,k-1),0}_n)
    &=     \partial_{\theta_1}^2
    \mathbb{Y}_n^{1',k}
    (\theta_1^*|\hat{\theta}^{(k-1,k-1,k-1),0}_n) + O_{n}^{\theta_1 } (h_n^k + n^{-1/2} + \delta_1) \\& =
    -\Gamma^{1'}
    +
    O_n^{\theta_1}
    (h_n^\epsilon+\delta_1).
    \end{aligned}$
\end{enumerate}

If $\mathrm A_1^k\in\{\mathrm M,\mathrm B\}$, we apply Theorem
\ref{thm:qla}(i) with
\[
\Theta_\circ=\Theta_1,\quad
\theta_\circ=\theta_1,\quad
\theta_\circ^*=\theta_1^*,\quad
\mathbb{Y}_n(\theta_1)
=
\mathbb{Y}^{1',k}_n
(\theta_1|\hat\theta_n^{(k-1,k-1,k-1),0}),
\]
\[
Y_n(\theta_1)=\mathbb{Y}^{1'}(\theta_1),
\qquad
\Gamma_n=\Gamma^{1'},
\qquad
a_n^\circ=n^{-1/2}+h_n^k.
\]
By \eqref{eq:bumpeq-consequence},
\begin{align}
 \frac{1}{n^{1/2} } + h_n^k
 \Bumpeq h_n.
 \label{eq:bumpeq-example}
\end{align}
Condition \textup{[R1]} follows from the identification condition \textup{[A6]($1'$)}.
Conditions \textup{[R2]}, \textup{[R3]}, and \textup{[R6]} are ensured by the above (a)--(c) with \eqref{eq:bumpeq-example}. Condition \textup{[R4]} follows from Lemma~\ref{lem:non-dege}, and \textup{[R5]} is immediate.
Therefore Theorem~\ref{thm:qla}(i) yields \(\textup{[C1]}_k\).

If $\mathrm A_1^k=\mathrm S$, then $k\ge2$. We use Theorem
\ref{thm:qla}(ii) with the same setting and
\[
b_n^\circ=a_n^\circ=n^{-1/2}+h_n^k,
\qquad
\hat\theta_{\circ,n}^0=\hat\theta_{1,n}^{k-1,0}.
\]
The condition \textup{[R7]} is obvious from the above estimate \textup{(c)}. By \(\textup{[C1]}_{k-1}\),
\begin{align}
|\hat\theta_{\circ,n}^0-\theta_\circ^*|^2
+
b_n^\circ|\hat\theta_{\circ,n}^0-\theta_\circ^*|
&=
O_n\left(
    (n^{-1/2}+h_n^{k-1})^2
    +
    (n^{-1/2}+h_n^k)\cdot 1
\right)
\notag\\
&=
O_n(n^{-1/2}+h_n^k),
\end{align}
where we use \(k\ge2\). Hence \textup{[R8]} holds, and Theorem
\ref{thm:qla}(ii) yields \(\textup{[C1]}_k\).
\substep{Part (I):
\(\textup{[C1]}_k,\textup{[C2]}_{k-1},\textup{[C3]}_{k-1}
\Rightarrow\textup{[C2]}_k\)}

By \(\textup{[C1]}_k\), \(\textup{[C2]}_{k-1}\), and
\(\textup{[C3]}_{k-1}\),
\begin{align}
    \hat{\delta}^{(k,k-1,k-1),0}_n
    &=
    O_n\left(
        \frac{1}{(nh_n)^{1/2}}
        +
        h_n^{k-1}
    \right),
    \label{eq:clt-block2-bound-1}
    \\
    \hat{\delta}_{1,n}^{(k,k-1,k-1),0}
    &=
    O_n\left(n^{-1/2}+h_n^k\right).
    \label{eq:clt-block2-bound-2}
\end{align}
Thus Proposition \ref{prop:adaptive-estimation-error}\textup{(2)} with Lemma \ref{lem:random-field-rate}, \eqref{eq:bumpeq-consequence}, \eqref{eq:clt-block2-bound-1}, and \eqref{eq:clt-block2-bound-2} implies that there exists an $\epsilon>0$ such that
\begin{enumerate}[label=(\alph*)]
    \item $\begin{aligned}[t]
    \mathbb{Y}_n^{2,k}
    (\theta_2|\hat\theta_n^{(k,k-1,k-1),0})
    &=
    \mathbb{Y}^2(\theta_2)
    +
    O_n^{\theta_2}(h_n^\epsilon).
    \end{aligned}$

    \item $\begin{aligned}[t]
    \partial_{\theta_2}
    \mathbb{Y}_n^{2,k}
    (\theta_2^*|\hat\theta_n^{(k,k-1,k-1),0})
    &=
    O_n\left(
        \frac{1}{(nh_n)^{1/2}}
        +
        h_n^k
    \right).
    \end{aligned}$

    \item $\begin{aligned}[t]
    \partial_{\theta_2}^2
    \mathbb{Y}_n^{2,k}
    (\theta_2|\hat\theta_n^{(k,k-1,k-1),0})
 & =\partial_{\theta_2}^2   \mathbb{Y}_n^{2,k}
    (\theta_2^*|\hat\theta_n^{(k,k-1,k-1),0})  + O_n^{\theta_2}(h_n^k + (nh_n)^{-1/2} + \delta_2)  \\     &=
    -\Gamma^2
    +
    O_n^{\theta_2}(h_n^\epsilon+\delta_2).
    \end{aligned}$
\end{enumerate}
If $\mathrm A_2^k\in\{\mathrm M,\mathrm B\}$, apply Theorem
\ref{thm:qla}(i) with
\[
\Theta_\circ=\Theta_2,\quad
\theta_\circ=\theta_2,\quad
\theta_\circ^*=\theta_2^*,\quad
\mathbb{Y}_n(\theta_2)
=
\mathbb{Y}^{2,k}_n
(\theta_2|\hat\theta_n^{(k,k-1,k-1),0}),
\]
\[
Y_n(\theta_2)=\mathbb{Y}^2(\theta_2),
\qquad
\Gamma_n=\Gamma^2,
\qquad
a_n^\circ=(nh_n)^{-1/2}+h_n^k.
\]
Condition \textup{[R1]} follows from the identification condition \textup{[A6]($2$)}.
Conditions \textup{[R2]--[R6]} are verified in the same way as in Part (I): \(\textup{[C1]}_{k-1},\textup{[C2]}_{k-1},\textup{[C3]}_{k-1}
\Rightarrow\textup{[C1]}_k\). Then Theorem \ref{thm:qla}(i) yields \(\textup{[C2]}_k\).

If $\mathrm A_2^k=\mathrm S$, then $k\ge2$. We use Theorem
\ref{thm:qla}(ii) with the same setting and
\[
b_n^\circ=a_n^\circ=(nh_n)^{-1/2}+h_n^k,
\qquad
\hat\theta_{\circ,n}^0=\hat\theta_{2,n}^{k-1,0}.
\]
The condition \textup{[R7]} is obvious from the above \textup{(c)}. Put
\[
r_n:=(nh_n)^{-1/2},\qquad
a_{k,n}:=r_n+h_n^k,\qquad
d_{k-1,n}:=r_n+h_n^{k-1}.
\]
By \(\textup{[C2]}_{k-1}\),
\begin{align}
|\hat\theta_{\circ,n}^0-\theta_\circ^*|^2
+
b_n^\circ|\hat\theta_{\circ,n}^0-\theta_\circ^*|
&=O_n\bigl(d_{k-1,n}^2+a_{k,n}d_{k-1,n}\bigr).
\label{eq:block2-one-step-pre}
\end{align}
For every $k\ge2$,
\begin{align}
d_{k-1,n}^2
&=O\bigl(r_n+h_n^k\bigr)=O(a_{k,n}),
\\
a_{k,n}d_{k-1,n}
&=O\bigl(r_n+h_n^k\bigr)=O(a_{k,n}).
\label{eq:block2-r8}
\end{align}
Indeed, $r_n^2=O(r_n)$,
$r_nh_n^{k-1}=O(r_n)$, and
$h_n^{2k-2}\le h_n^k$ for all sufficiently large $n$.
Thus \textup{[R8]} holds, and Theorem \ref{thm:qla}(ii) yields
\(\textup{[C2]}_k\).

For the final one-step update, the stronger condition \textup{[R9]} also
holds. More precisely, if $k=k_0$ and $\mathrm A_2^{k_0}=\mathrm S$, then
$k_0\ge2$ and
\begin{align}
\frac{d_{k_0-1,n}^2}{r_n}
&=O\left(
 r_n+h_n^{k_0-1}
 +\frac{h_n^{2k_0-2}}{r_n}
\right)
=o(1),
\label{eq:block2-r9-core}
\end{align}
because
\begin{align}
\frac{h_n^{2k_0-2}}{r_n}
=
\bigl(nh_n^{4k_0-3}\bigr)^{1/2}
\longrightarrow0.
\end{align}
Here $4k_0-3\ge p$ when $k_0\ge2$, so the last convergence follows from
\textup{[A1]}. Also,
$h_n^{k_0}/r_n=(nh_n^{2k_0+1})^{1/2}\to0$, hence
$a_{k_0,n}\sim r_n$. Since $a_{k_0,n}\le d_{k_0-1,n}$,
\begin{align}
d_{k_0-1,n}^2+a_{k_0,n}d_{k_0-1,n}
=o(a_{k_0,n}).
\label{eq:block2-r9}
\end{align}
This proves \textup{[R9]} at the only step where it is needed.
\substep{Part (I):
\(\textup{[C1]}_k,\textup{[C2]}_k,\textup{[C3]}_{k-1}
\Rightarrow\textup{[C3]}_k\)}

By \(\textup{[C1]}_k\), \(\textup{[C2]}_k\), and
\(\textup{[C3]}_{k-1}\),
\begin{align}
    \hat{\delta}^{(k,k,k-1),0}_n
    &=
    O_n\left(
        1_{\{k=1\}}
        +
        \frac{1}{(nh_n)^{1/2}}
        +
        h_n^k
    \right),
    \label{eq:clt-block3-bound-1}
    \\
    \hat{\delta}_{1,n}^{(k,k,k-1),0}
    &=
    O_n\left(n^{-1/2}+h_n^k\right),
    \label{eq:clt-block3-bound-2}
\end{align}
Moreover,
\begin{align}
 h_n
 \hat\delta_{2,n}^{(k,k,k-1),0}
 \hat\delta_{3,n}^{(k,k,k-1),0}
 =
 O_n\left(
     \frac{h_n^{1/2}}{n^{1/2}}+h_n^{k+1}
 \right).
 \label{eq:clt-block3-product}
\end{align}
To see this explicitly, write
\[
r_n=(nh_n)^{-1/2},
\qquad
s_n=(h_n/n)^{1/2}=h_nr_n.
\]
For $k=1$, boundedness of $\Theta_3$ and \textup{[C2]}$_1$ give
\begin{align}
h_n\hat\delta_{2,n}^{(1,1,0),0}
\hat\delta_{3,n}^{(1,1,0),0}
&=O_n\bigl(h_n(r_n+h_n)\bigr)
=O_n(s_n+h_n^2).
\end{align}
For $k\ge2$, \textup{[C2]}$_k$ and \textup{[C3]}$_{k-1}$ give

\begin{align*}
h_n\hat\delta_{2,n}^{(k,k,k-1),0}
\hat\delta_{3,n}^{(k,k,k-1),0}
&=O_n\bigl(h_n(r_n+h_n^k)(s_n+h_n^k)\bigr)\\
&=O_n\bigl(
h_nr_ns_n+h_n^{k+1}r_n+h_n^{k+1}s_n+h_n^{2k+1}
\bigr)\\
&=O_n(s_n+h_n^{k+1}).
\end{align*}

where we use $r_n,s_n\to0$ and $h_n\le1$. This proves
\eqref{eq:clt-block3-product} in both cases.
Therefore Proposition \ref{prop:adaptive-estimation-error}\textup{(3)}, Lemma \ref{lem:random-field-rate}, \eqref{eq:bumpeq-consequence}, \eqref{eq:clt-block3-bound-1}, \eqref{eq:clt-block3-bound-2}, and \eqref{eq:clt-block3-product} imply that there exists an $\epsilon>0$ such that

\begin{enumerate}[label=(\alph*)]
    \item $\begin{aligned}[t]
    \mathbb{Y}_n^{3,k}
    (\theta_3|\hat\theta_n^{(k,k,k-1),0})
    &=
    \mathbb{Y}^3
    (\theta_3|\hat\theta_{3,n}^{k-1,0})
    +
    O_n^{\theta_3}(h_n^\epsilon).
    \end{aligned}$

    \item $\begin{aligned}[t]
    \partial_{\theta_3}
    \mathbb{Y}_n^{3,k}
    (\theta_3^*|\hat\theta_n^{(k,k,k-1),0})
    &=
    O_n\left(
        \frac{h_n^{1/2}}{n^{1/2}}
        +
        h_n^{k+1}
    \right).
    \end{aligned}$

    \item $\begin{aligned}[t]
    \partial_{\theta_3}^2
    \mathbb{Y}_n^{3,k}
    (\theta_3|\hat\theta_n^{(k,k,k-1),0})
   & =  \partial_{\theta_3}^2
    \mathbb{Y}_n^{3,k}
    (\theta_3^*|\hat\theta_n^{(k,k,k-1),0})  + O_n^{\theta_3}(\delta_3+h_n + \frac{h_n^{1/2}}{n^{1/2}} ) \\  &=
    -\Gamma^3(\hat\theta_{3,n}^{k-1,0})
    +
    O_n^{\theta_3}(h_n^\epsilon+\delta_3).
    \end{aligned}$
\end{enumerate}

If $\mathrm A_3^k\in\{\mathrm M,\mathrm B\}$, apply Theorem
\ref{thm:qla}(i) with
\[
\Theta_\circ=\Theta_3,\quad
\theta_\circ=\theta_3,\quad
\theta_\circ^*=\theta_3^*,\quad
\mathbb{Y}_n(\theta_3)
=
\mathbb{Y}_n^{3,k}
(\theta_3|\hat\theta_n^{(k,k,k-1),0}),
\]
\[
Y_n(\theta_3)
=
\mathbb{Y}^3(\theta_3|\hat\theta_{3,n}^{k-1,0}),
\qquad
\Gamma_n=\Gamma^3(\hat\theta_{3,n}^{k-1,0}),
\]
\[
a_n^\circ=
\frac{h_n^{1/2}}{n^{1/2}}+h_n^{k+1}.
\]
Condition \textup{[R1]} follows from the identification condition \textup{[A6]($3$)}. Conditions \textup{[R2]--[R6]} are verified in the same way as in Part (I): \(\textup{[C1]}_{k-1},\textup{[C2]}_{k-1},\textup{[C3]}_{k-1}
\Rightarrow\textup{[C1]}_k\). Then Theorem \ref{thm:qla}(i) yields \(\textup{[C3]}_k\).

If $\mathrm A_3^k=\mathrm S$, then $k\ge2$. We use Theorem
\ref{thm:qla}(ii) with the same setting and
\[
b_n^\circ=h_n+\frac{h_n^{1/2}}{n^{1/2}},
\qquad
\hat\theta_{\circ,n}^0=\hat\theta_{3,n}^{k-1,0}.
\]
The condition \textup{[R7]} is obvious. By \(\textup{[C3]}_{k-1}\),
\begin{align}
|\hat\theta_{\circ,n}^0-\theta_\circ^*|^2
+
b_n^\circ|\hat\theta_{\circ,n}^0-\theta_\circ^*|
&=
O_n\left[
    \left(
        \frac{h_n^{1/2}}{n^{1/2}}+h_n^k
    \right)^2
    +
    \left(
        h_n+\frac{h_n^{1/2}}{n^{1/2}}
    \right)
    \left(
        \frac{h_n^{1/2}}{n^{1/2}}+h_n^k
    \right)
\right]
\notag\\
&=
O_n\left(
    \frac{h_n^{1/2}}{n^{1/2}}
    +
    h_n^{k+1}
\right).
\end{align}
Hence \textup{[R8]} holds, and Theorem \ref{thm:qla}(ii) yields
\(\textup{[C3]}_k\).
\step{Part (II). QLA for $\hat{\theta}^{k_0}_n$}

We prove
\begin{enumerate}[label=\textup{[D\arabic*]}]
    \item $\begin{aligned}[t]
    &\hat{\theta}_{1,n}^{k_0}-\theta_1^*
    =
    O_n(n^{-1/2}),
    \\
   & n^{1/2}(\hat{\theta}_{1,n}^{k_0}-\theta_1^*)
    -
    (\Gamma^1)^{-1}M_n^1
    \xrightarrow{P}0.
    \end{aligned}$

    \item $\begin{aligned}[t]
    &\hat{\theta}_{2,n}^{k_0}-\theta_2^*
    =
    O_n((nh_n)^{-1/2}),
    \\
    &(nh_n)^{1/2}(\hat{\theta}_{2,n}^{k_0}-\theta_2^*)
    -
    (\Gamma^2)^{-1}M_n^2
    \xrightarrow{P}0.
    \end{aligned}$

    \item $\begin{aligned}[t]
    &\hat{\theta}_{3,n}^{k_0}-\theta_3^*
    =
    O_n\left(\left(\frac{h_n}{n}\right)^{1/2}\right),
    \\
    &\left(\frac{h_n}{n}\right)^{-1/2}
    (\hat{\theta}_{3,n}^{k_0}-\theta_3^*)
    -
    (\Gamma^3)^{-1}M_n^3
    \xrightarrow{P}0.
    \end{aligned}$
\end{enumerate}
\substep{Part (II)-[D2]}

Since $\hat\theta_{2,n}^{k_0}=\hat\theta_{2,n}^{k_0,0}$, by \(\textup{[C2]}_{k_0}\),
\[
\hat\theta_{2,n}^{k_0}-\theta_2^*
=
O_n\left((nh_n)^{-1/2}+h_n^{k_0}\right).
\]
Moreover,
\begin{align}
\frac{h_n^{k_0}}{(nh_n)^{-1/2}}
=
(nh_n^{2k_0+1})^{1/2}
\to0,    \label{eq:rate-vanishing}
\end{align}
since \(2k_0+1\ge p\), together with \textup{[A1]}. Hence
\[
\hat\theta_{2,n}^{k_0}-\theta_2^*
=
O_n((nh_n)^{-1/2}).
\]
Set
\begin{align}
a_{2,n}:=(nh_n)^{-1/2}+h_n^{k_0}.
\label{eq:block2-final-scale}
\end{align}
In the setting of the proof of \(\textup{[C2]}_{k_0}\), conditions
\textup{[R1]}--\textup{[R6]} have already been verified. If the selected
update is one-step, then necessarily $k_0\ge2$, and
\textup{[R7]} follows from its preceding verification, while \eqref{eq:block2-r8} and \eqref{eq:block2-r9} give \textup{[R8]} and \textup{[R9]}, respectively. Consequently, Theorem \ref{thm:qla}
gives, for the estimator selected by the loop plan,
\begin{align}
a_{2,n}^{-1}(\hat\theta_{2,n}^{k_0}-\theta_2^*)
-
(\Gamma^2)^{-1}a_{2,n}^{-1}
\partial_{\theta_2}\mathbb Y_n^{2,k_0}
(\theta_2^*|\hat\theta_n^{(k_0,k_0-1,k_0-1),0})
\xrightarrow{P}0.
\label{eq:clt-block2-qla-pre}
\end{align}
Since $a_{2,n}/(nh_n)^{-1/2}\to1$ by \eqref{eq:rate-vanishing}, this is equivalent to
\begin{align}
(nh_n)^{1/2}(\hat\theta_{2,n}^{k_0}-\theta_2^*)
-
(\Gamma^2)^{-1}(nh_n)^{1/2}
\partial_{\theta_2}\mathbb Y_n^{2,k_0}
(\theta_2^*|\hat\theta_n^{(k_0,k_0-1,k_0-1),0})
\xrightarrow{P}0.
\label{eq:clt-block2-qla}
\end{align}
Setting $k=k_0$ in \eqref{eq:clt-block2-bound-1} and \eqref{eq:clt-block2-bound-2}, we have
\begin{align}
        \hat{\delta}^{(k_0,k_0-1,k_0-1),0}_n
    &=
    O_n\left(
        \frac{1}{(nh_n)^{1/2}}
        +
        h_n^{k_0-1}
    \right),
    \label{eq:clt-block2-k0-bound-1}
    \\
    \hat{\delta}_{1,n}^{(k_0,k_0-1,k_0-1),0}
    &=
    O_n\left(n^{-1/2}+h_n^{k_0}\right).
    \label{eq:clt-block2-k0-bound-2}
\end{align}
On the other hand, Proposition \ref{prop:adaptive-estimation-error}\textup{(2)} with \eqref{eq:clt-block2-k0-bound-1} and \eqref{eq:clt-block2-k0-bound-2} gives
\begin{align}
    \partial_{\theta_2}
    \mathbb{Y}_n^{2,k_0}
    (\theta_2^*|\hat\theta_n^{(k_0,k_0-1,k_0-1),0})
    =
    \frac{1}{(nh_n)^{1/2}}M_n^2
    + O_n\left(
        h_n^{k_0}
        +\frac{h_n}{(nh_n)^{1/2}}
        +\frac{n^{-1/2}+h_n^{k_0}}{(nh_n)^{1/2}}
      \right).
    \label{eq:clt-block2-score}
\end{align}
Furthermore, by \eqref{eq:rate-vanishing}, $h_n\to0$, and $n^{-1/2}+h_n^{k_0}\to0$,
\begin{align}
\frac{
        h_n^{k_0}
        +\frac{h_n}{(nh_n)^{1/2}}
        +\frac{n^{-1/2}+h_n^{k_0}}{(nh_n)^{1/2}}
     }{(nh_n)^{-1/2}}
\longrightarrow0.
\label{eq:block2-score-remainder-small}
\end{align}
Combining \eqref{eq:clt-block2-qla} and \eqref{eq:clt-block2-score}, we obtain
\[
(nh_n)^{1/2}
(\hat\theta_{2,n}^{k_0}-\theta_2^*)
-
(\Gamma^2)^{-1}M_n^2
\xrightarrow{P}0.
\]
\substep{Part (II)-[D3]}
The final estimator $\hat\theta_{3,n}^{k_0}$ is obtained from
\[
\mathbb{Y}_n^{3,k_0}
\left(
    \theta_3
    \mid
    \hat\theta_n^{(k_0,k_0,(k_0-1)\vee1),0}
\right).
\]
By \(\textup{[C1]}_{k_0}\), \(\textup{[C2]}_{k_0}\), and \(\textup{[C3]}_{(k_0-1)\vee1}\),
\begin{align}
    \hat     \delta_n^{(k_0,k_0,(k_0-1)\vee 1),0}  &= O_n((nh_n)^{-1/2} + h_n^{k_0}), \label{eq:block3-estimate-1}\\ \hat \delta_{1,n}^{(k_0,k_0,(k_0-1)\vee 1),0} &= O_n(n^{-1/2} + h_n^{k_0}).\label{eq:block3-estimate-2}
\end{align}
Note that
\begin{align}
h_n^{k_0+1  } = \frac{h_n^{1/2} }{n^{1/2} } (nh_n^{2k_0+1})^{1/2} = o( \frac{h_n^{1/2} }{n^{1/2} }) \label{eq:block3-rate-comparison}
\end{align}
by \textup{[A1]} and $2k_0+1 \ge p$. Moreover,
\begin{align}
h_n
\hat\delta_{2,n}^{(k_0,k_0,(k_0-1)\vee1),0}
\hat\delta_{3,n}^{(k_0,k_0,(k_0-1)\vee1),0}
=o_P\left(\frac{h_n^{1/2}}{n^{1/2}}\right).
\label{eq:block3-product}
\end{align}
Indeed, \textup{[D2]} and \textup{[C3]}$_{(k_0-1)\vee1}$ give the left-hand side as
\[
O_n\left[
 h_n(nh_n)^{-1/2}
 \left\{(h_n/n)^{1/2}+h_n^{k_0}\right\}
\right]
=O_n\left(
 \frac{h_n}{n}
 +\frac{h_n^{k_0+1}}{(nh_n)^{1/2}}
\right),
\]
which is $o_P((h_n/n)^{1/2})$ by $nh_n\to\infty$ and \eqref{eq:block3-rate-comparison}.
Therefore Proposition \ref{prop:adaptive-estimation-error}\textup{(3)}, Lemma \ref{lem:random-field-rate}, \eqref{eq:bumpeq-consequence},
\eqref{eq:block3-estimate-1}, \eqref{eq:block3-estimate-2}, \eqref{eq:block3-rate-comparison}, and
\eqref{eq:block3-product} imply that there exists an $\epsilon>0$ such that
\begin{enumerate}[label=(\alph*)]
    \item $\begin{aligned}[t]
    &\mathbb{Y}_n^{3,k_0}
    \left(
        \theta_3
        \mid
        \hat\theta_n^{(k_0,k_0,(k_0-1)\vee1),0}
    \right)
=
    \mathbb{Y}^3
    \left(
        \theta_3
        \mid
        \hat\theta_{3,n}^{(k_0-1)\vee1,0}
    \right)
    +
    O_n^{\theta_3}(h_n^\epsilon).
    \end{aligned}$

    \item $\begin{aligned}[t]
    \partial_{\theta_3}
    \mathbb{Y}_n^{3,k_0}
    \left(
        \theta_3^*
        \mid
        \hat\theta_n^{(k_0,k_0,(k_0-1)\vee1),0}
    \right) & =
    \frac{h_n^{1/2}}{n^{1/2}}M_n^3
    +
    o_P\left(\frac{h_n^{1/2}}{n^{1/2}}\right) \\
    & = O_n\left(\frac{h_n^{1/2}}{n^{1/2}}\right) .
    \end{aligned}$
    \item $\begin{aligned}[t]
    \partial_{\theta_3}^2
    \mathbb{Y}_n^{3,k_0}
    \left(
        \theta_3
        \mid
        \hat\theta_n^{(k_0,k_0,(k_0-1)\vee1),0}
    \right)
    & =
    \partial_{\theta_3}^2
    \mathbb{Y}_n^{3,k_0}
    \left(
        \theta_3^*
        \mid
        \hat\theta_n^{(k_0,k_0,(k_0-1)\vee1),0}
    \right)
    +
    O_n^{\theta_3}
    \left(
        \delta_3+h_n+\frac{h_n^{1/2}}{n^{1/2}}
    \right)
    \\
    & =
    -\Gamma^3(\hat\theta_{3,n}^{(k_0-1)\vee1,0})
    +
    O_n^{\theta_3}(h_n^\epsilon+\delta_3).
    \end{aligned}$
\end{enumerate}
Put
\begin{align}
\widetilde a_{3,n}
:=
\left(\frac{h_n}{n}\right)^{1/2}+h_n^{k_0+1}.
\label{eq:block3-exact-scale}
\end{align}
By \eqref{eq:block3-rate-comparison},
\begin{align}
\frac{\widetilde a_{3,n}}{(h_n/n)^{1/2}}\longrightarrow1.
\label{eq:block3-exact-scale-equivalence}
\end{align}
For the Bayes update, $\widetilde a_{3,n}$ is the scale appearing in its definition.
We apply Theorem \ref{thm:qla} with
\[
\Theta_\circ=\Theta_3,\quad
\theta_\circ=\theta_3,\quad
\theta_\circ^*=\theta_3^*,
\]
\[
\mathbb{Y}_n(\theta_3)
=
\mathbb{Y}_n^{3,k_0}
\left(
    \theta_3
    \mid
    \hat\theta_n^{(k_0,k_0,(k_0-1)\vee1),0}
\right),
\]
\[
Y_n(\theta_3)
=
\mathbb{Y}^3
\left(
    \theta_3
    \mid
    \hat\theta_{3,n}^{(k_0-1)\vee1,0}
\right),
\qquad
\Gamma_n
=
\Gamma^3(\hat\theta_{3,n}^{(k_0-1)\vee1,0}),
\]
\[
a_n^\circ=\widetilde a_{3,n},
\qquad
b_n^\circ=h_n+\frac{h_n^{1/2}}{n^{1/2}},
\qquad
\hat\theta_{\circ,n}^0
=
\hat\theta_{3,n}^{(k_0-1)\vee1,0}.
\]
The justification of [R1]--[R7] proceeds in the same way as in Part~(I),
using \eqref{eq:block3-exact-scale-equivalence} whenever the QLA scale is involved. For
the one-step case, we need to justify \textup{[R8]} and \textup{[R9]}. By
\(\textup{[C3]}_{(k_0-1)\vee 1} \),
\[
\hat\theta_{3,n}^{(k_0-1)\vee1,0}-\theta_3^*
=
O_n\left(
    \frac{h_n^{1/2}}{n^{1/2}}
    +
    h_n^{k_0}
\right).
\]
Thus,
\begin{align}
    |\hat\theta_{\circ,n}^0-\theta_\circ^*|^2
+
b_n^\circ|\hat\theta_{\circ,n}^0-\theta_\circ^*| &  =O_n\left(
 \Big(   \frac{h_n^{1/2}}{n^{1/2}}
    +
    h_n^{k_0} \Big)^2 + \Big(h_n+\frac{h_n^{1/2}}{n^{1/2}} \Big)\Big(   \frac{h_n^{1/2}}{n^{1/2}}
    +
    h_n^{k_0} \Big)
\right) \\ & =O_n\left(
 \Big(h_n+\frac{h_n^{1/2}}{n^{1/2}} \Big)\Big(   \frac{h_n^{1/2}}{n^{1/2}}
    +
    h_n^{k_0} \Big)
\right)
\end{align}
and by \eqref{eq:block3-rate-comparison},
\[
 \Big(h_n+\frac{h_n^{1/2}}{n^{1/2}} \Big)\Big(   \frac{h_n^{1/2}}{n^{1/2}}
    +
    h_n^{k_0} \Big) = o(1) \frac{h_n^{1/2}}{n^{1/2}} + h_n^{k_0+1} =  o(\frac{h_n^{1/2}}{n^{1/2}} ).
\]
Thus Theorem \ref{thm:qla} yields \textup{[Q1]}:
\[
\hat\theta_{3,n}^{k_0}-\theta_3^*
=
O_n(\widetilde a_{3,n})
=
O_n\left(\frac{h_n^{1/2}}{n^{1/2}}\right)
\]
and \textup{[Q2]}:
\begin{align}
    \widetilde a_{3,n}^{-1}
    (\hat\theta_{3,n}^{k_0}-\theta_3^*)
    -
    \Gamma^3(\hat\theta_{3,n}^{(k_0-1)\vee1,0})^{-1}
    \widetilde a_{3,n}^{-1}
    \partial_{\theta_3}
    \mathbb{Y}_n^{3,k_0}
    \left(
        \theta_3^*
        \mid
        \hat\theta_n^{(k_0,k_0,(k_0-1)\vee1),0}
    \right)
    \xrightarrow{P}0.
\label{eq:block3-qla-exact-scale}
\end{align}
By \eqref{eq:block3-exact-scale-equivalence}, the preceding expansion is equivalent to
the corresponding expansion with scale $(h_n/n)^{1/2}$. Since
\[
\left(\frac{h_n}{n}\right)^{-1/2}
\partial_{\theta_3}
\mathbb{Y}_n^{3,k_0}
\left(
    \theta_3^*
    \mid
    \hat\theta_n^{(k_0,k_0,(k_0-1)\vee1),0}
\right)
=
M_n^3+o_P(1),
\]
and
\[
\Gamma^3(\hat\theta_{3,n}^{(k_0-1)\vee1,0})^{-1}
\xrightarrow{P}
(\Gamma^3)^{-1},
\]
we conclude that
\[
\left(\frac{h_n}{n}\right)^{-1/2}
(\hat\theta_{3,n}^{k_0}-\theta_3^*)
-
(\Gamma^3)^{-1}M_n^3
\xrightarrow{P}0.
\]
\substep{Part (II)-[D1]}
The final estimator $\hat\theta_{1,n}^{k_0}$ is obtained from
\[
\mathbb{Y}_n^{1,k_0+1}
\left(
    \theta_1
    \mid
    \hat\theta_{1,n}^{k_0,0},
    \hat\theta_{2,n}^{k_0},
    \hat\theta_{3,n}^{k_0}
\right).
\]
From \(\textup{[C1]}_{k_0}\), \(\textup{[D2]}\), and \(\textup{[D3]}\), we have
\begingroup
\interdisplaylinepenalty=10000
\begin{align}
    |  \hat\theta_{1,n}^{k_0,0} - \theta_1^* | =O_n(n^{-1/2} + h_n^{k_0}), \label{eq:block1-estimate-1}\\  |    \hat\theta_{2,n}^{k_0} -\theta_2^*| = O_n((nh_n)^{-1/2})  , \label{eq:block1-estimate-2} \\     |\hat\theta_{3,n}^{k_0} -\theta_3^* |  = O_n( (h_n/n)^{1/2}) \label{eq:block1-estimate-3}.
\end{align}
\endgroup
Furthermore, by \textup{[A1]},
\begin{align}
h_n^{(p/2)\wedge(k_0+1)} = n^{-1/2}   \frac{h_n^{(p/2)\wedge(k_0+1)}}{n^{-1/2}}
=
(nh_n^p)^{1/2} n^{-1/2} = o(n^{-1/2}). \label{eq:block1-rate-comparison}
\end{align}
Therefore Proposition \ref{prop:adaptive-estimation-error}\textup{(1)}, Lemma \ref{lem:random-field-rate}, \eqref{eq:bumpeq-consequence}, \eqref{eq:block1-estimate-1}, \eqref{eq:block1-estimate-2}, \eqref{eq:block1-estimate-3}, and \eqref{eq:block1-rate-comparison} imply that there exists an $\epsilon>0$ such that
\begin{enumerate}[label=(\alph*)]
    \item $\begin{aligned}[t]
    &\mathbb{Y}_n^{1,k_0+1}
    \left(
        \theta_1
        \mid
        \hat\theta_{1,n}^{k_0,0},
        \hat\theta_{2,n}^{k_0},
        \hat\theta_{3,n}^{k_0}
    \right)
=
    \mathbb{Y}^1(\theta_1)
    +
    O_n^{\theta_1}(h_n^\epsilon).
    \end{aligned}$

    \item $\begin{aligned}[t]
    \partial_{\theta_1}
    \mathbb{Y}_n^{1,k_0+1}
    \left(
        \theta_1^*
        \mid
        \hat\theta_{1,n}^{k_0,0},
        \hat\theta_{2,n}^{k_0},
        \hat\theta_{3,n}^{k_0}
    \right)
& =
    n^{-1/2}M_n^1
    +
    o_P(n^{-1/2})\\
& = O_n(n^{-1/2}).
    \end{aligned}$

    \item $\begin{aligned}[t]
    &\partial_{\theta_1}^2
    \mathbb{Y}_n^{1,k_0+1}
    \left(
        \theta_1
        \mid
        \hat\theta_{1,n}^{k_0,0},
        \hat\theta_{2,n}^{k_0},
        \hat\theta_{3,n}^{k_0}
    \right)
    \\
    &\qquad =
    \partial_{\theta_1}^2
    \mathbb{Y}_n^{1,k_0+1}
    \left(
        \theta_1^*
        \mid
        \hat\theta_{1,n}^{k_0,0},
        \hat\theta_{2,n}^{k_0},
        \hat\theta_{3,n}^{k_0}
    \right)
    +
    O_n^{\theta_1}
    \left(
        n^{-1/2}
        +
        \delta_1
    \right)
    \\
    &\qquad =
    -\Gamma^1
    +
    O_n^{\theta_1}(h_n^\epsilon+\delta_1).
    \end{aligned}$
\end{enumerate}
Put
\begin{align}
\widetilde a_{1,n}:=n^{-1/2}+h_n^{k_0+1}.
\label{eq:block1-exact-scale}
\end{align}
Since $k_0+1\ge p/2$, \textup{[A1]} gives
\begin{align}
\frac{h_n^{k_0+1}}{n^{-1/2}}
\le
\frac{h_n^{p/2}}{n^{-1/2}}
=(nh_n^p)^{1/2}\longrightarrow0,
\qquad
\frac{\widetilde a_{1,n}}{n^{-1/2}}\longrightarrow1.
\label{eq:block1-exact-scale-equivalence}
\end{align}
For the Bayes update, $\widetilde a_{1,n}$ is the scale appearing in its definition.
We apply Theorem \ref{thm:qla} with
\[
\Theta_\circ=\Theta_1,\quad
\theta_\circ=\theta_1,\quad
\theta_\circ^*=\theta_1^*,
\]
\[
\mathbb{Y}_n(\theta_1)
=
\mathbb{Y}_n^{1,k_0+1}
\left(
    \theta_1
    \mid
    \hat\theta_{1,n}^{k_0,0},
    \hat\theta_{2,n}^{k_0},
    \hat\theta_{3,n}^{k_0}
\right),
\]
\[
Y_n(\theta_1)=\mathbb{Y}^1(\theta_1),
\qquad
\Gamma_n=\Gamma^1,
\qquad
a_n^\circ=\widetilde a_{1,n},
\qquad
b_n^\circ=n^{-1/2},
\qquad
\hat\theta_{\circ,n}^0=\hat\theta_{1,n}^{k_0,0}.
\]
Condition [R1] for $\mathbb Y^1$ follows from Remark~\ref{rem:identification-y1}. The justification of [R2]--[R7] proceeds in the same way as in Part~(I), using \eqref{eq:block1-exact-scale-equivalence} whenever the QLA scale is involved. For
the one-step case, we need to justify \textup{[R8]} and \textup{[R9]}. By
\eqref{eq:block1-estimate-1} and \eqref{eq:block1-rate-comparison},
\begin{align}
      |\hat\theta_{\circ,n}^0-\theta_\circ^*|^2
+
b_n^\circ|\hat\theta_{\circ,n}^0-\theta_\circ^*| &  =O_n((n^{-1/2} + h_n^{k_0})^ 2 + n^{-1/2}(n^{-1/2} + h_n^{k_0})  )
\end{align}
and
\begin{align}
    (n^{-1/2} + h_n^{k_0})^ 2 + n^{-1/2}(n^{-1/2} + h_n^{k_0}) = o(n^{-1/2}).
\end{align}
Thus \textup{[R8]} and \textup{[R9]} are satisfied. Therefore Theorem
\ref{thm:qla} gives \textup{[Q1]}:
\[
\hat\theta_{1,n}^{k_0}-\theta_1^*
=
O_n(\widetilde a_{1,n})
=
O_n(n^{-1/2})
\]
and \textup{[Q2]}:
\begin{align}
\widetilde a_{1,n}^{-1}(\hat\theta_{1,n}^{k_0}-\theta_1^*)
-
(\Gamma^1)^{-1}\widetilde a_{1,n}^{-1}
\partial_{\theta_1}\mathbb Y_n^{1,k_0+1}
\left(
\theta_1^*\mid
\hat\theta_{1,n}^{k_0,0},
\hat\theta_{2,n}^{k_0},
\hat\theta_{3,n}^{k_0}
\right)
\xrightarrow{P}0.
\label{eq:block1-qla-exact-scale}
\end{align}
Using \eqref{eq:block1-exact-scale-equivalence} and the score expansion in part
\textup{(b)} above, we conclude that
\[
n^{1/2}(\hat\theta_{1,n}^{k_0}-\theta_1^*)
-
(\Gamma^1)^{-1}M_n^1
\xrightarrow{P}0.
\]
\step{Part (III)}
Recall that
\begin{align}
    a_n
    & = \text{diag}[a_n^1 I_{p_1} ,a_n^2 I_{p_2},a_n^3 I_{p_3} ] \\
    & :=\text{diag} \Big[\frac{1}{n^{1/2}} I_{p_1} ,
    \frac{1}{(nh_n)^{1/2}} I_{p_2},
    \frac{h_n^{1/2}}{n^{1/2}}  I_{p_3} \Big].
\end{align}
Combining \textup{[D1]--[D3]}, we have
\begin{align}
   & a_n^{-1}(\hat{\theta}_n^{k_0} -\theta^*) = O_n(1) , \\
   & a_n^{-1}(\hat{\theta}_n^{k_0} -\theta^*)
   - \text{diag}[\Gamma^1,\Gamma^2,\Gamma^3 ] ^{-1}
   \begin{pmatrix}
        M^1_n \\ M_n^2 \\ M_n^3
    \end{pmatrix}
    \xrightarrow{P} 0,
\end{align}
which yields Theorem \ref{thm:main} with Proposition \ref{prop:clt}.
\end{proof}

\section{Basic estimates with $O$-notation}
In this section, we introduce a notation and basic techniques used in later sections.
\begin{remark}
If \eqref{eq:random-field-moment-condition} holds for any \(M\) larger than some $M_0>0$, then, by the monotonicity of the \(L^p\)-norm, it follows that
\begin{align}
    \Xi_{\lambda_1,\cdots,\lambda_m} = O_{{\lambda_1,\cdots,\lambda_{m_0}}}^{{\lambda_{m_0+1},\cdots,\lambda_m}}(\alpha_{\lambda_1,\cdots,\lambda_m}).
\end{align}
\end{remark}
We can paraphrase [A2] and [A3], respectively, as follows:
\begin{enumerate}[label = {[{A\arabic*}]},ref=  {[{A\arabic*}]}]\setcounter{enumi}{1}
    \item $Z_t = O_t(1)$.
    \item There exist a probability measure $\nu^*$ on $\mathbb{R}^{d_z} $ and an $\epsilon >0$ such that
    \begin{align}
        \frac{1}{nh_n}\int_0^{nh_n} f(Z_t)\,dt
        -
        \int_{\mathbb{R}^{d_z}} f(z)\,d\nu^*(z)
        =
        O_n\Big(\frac{1}{(nh_n)^\epsilon}\Big)
    \end{align}
    for all $f \in C_\uparrow(\mathbb{R}^{d_z})$.
\end{enumerate}
For $f \in C^{0,0}_\uparrow(\mathbb{R}^{d_z}\times\Theta^2)$, the family of random variables
$f(Z_t,\boldsymbol{\theta})$, indexed by $t\in[0,\infty)$ and
$\boldsymbol{\theta}\in\Theta^2$, satisfies
\begin{align}
    \sup_{t \in \mathbb{R}_+}
    E\left[\sup_{\boldsymbol{\theta}\in\Theta^2}
    |f(Z_t,\boldsymbol{\theta})|^M\right]<\infty
\end{align}
for all $M>0$ by [A2]. Hence we can write
\begin{align}
    f(Z_t,\boldsymbol{\theta}) = O_{t}^{\boldsymbol{\theta}}(1). \label{eq:basic-process-bound}
\end{align}
\begin{lemma}\label{lem:basic-process-bound}
\begin{enumerate}[label = (\roman*)]
\item Let $(\Lambda_1,\mathcal B,\mu)$ be a measure space, and let
$\mathcal B_0$ be a collection of sets $A\in\mathcal B$ with
$\mu(A)<\infty$. Assume
\[
\Xi_{\lambda_1,\ldots,\lambda_m}
=
O^{\lambda_{m_0+1},\ldots,\lambda_m}_{\lambda_1,\ldots,\lambda_{m_0}}
(\alpha_{\lambda_1,\ldots,\lambda_m}).
\]
Assume moreover that, for each fixed $\lambda_2,\ldots,\lambda_m$ and
$\omega\in\Omega$, the map
\[
\Lambda_1\ni\lambda_1\longmapsto
\Xi_{\lambda_1,\ldots,\lambda_m}(\omega)
\]
is $\mathcal B$-measurable, and that, for each fixed
$\lambda_2,\ldots,\lambda_{m_0}$,
\[
\Lambda_1\times\Omega\ni(\lambda_1,\omega)\longmapsto
\sup_{\lambda_{m_0+1},\ldots,\lambda_m}
\left|
\frac{\Xi_{\lambda_1,\ldots,\lambda_m}}
{\alpha_{\lambda_1,\ldots,\lambda_m}}
\right|(\omega)
\]
is $\mathcal B\otimes\mathcal F$-measurable. Then, for every
$A\in\mathcal B_0$ and every fixed $\lambda_2,\ldots,\lambda_m$ such that
\[
\sup_{\lambda_1\in A}
\alpha_{\lambda_1,\ldots,\lambda_m}<\infty,
\]
we have
\[
\int_A|\Xi_{\lambda_1,\ldots,\lambda_m}|\,d\mu(\lambda_1)<\infty
\quad\text{a.s.},
\]
and
\[
\int_A\Xi_{\lambda_1,\ldots,\lambda_m}\,d\mu(\lambda_1)
=
O^{\lambda_{m_0+1},\ldots,\lambda_m}_{A,\lambda_2,\ldots,\lambda_{m_0}}
\Bigl(
\mu(A)\sup_{\lambda_1\in A}
\alpha_{\lambda_1,\ldots,\lambda_m}
\Bigr).
\]

\item Let $I$ be a fixed nonempty finite set whose cardinality does not
depend on $n$, $j$, or any other asymptotic index. For a family of random
variables $\Xi_{\lambda_1,\ldots,\lambda_m}^i$, $i\in I$, if
\[
\Xi_{\lambda_1,\ldots,\lambda_m}^i
=
O^{\lambda_{m_0+1},\ldots,\lambda_m}_{\lambda_1,\ldots,\lambda_{m_0}}
(\alpha_{\lambda_1,\ldots,\lambda_m}^i)
\qquad(i\in I),
\]
then
\begin{align}
\sum_{i\in I}\Xi_{\lambda_1,\ldots,\lambda_m}^i
&=
O^{\lambda_{m_0+1},\ldots,\lambda_m}_{\lambda_1,\ldots,\lambda_{m_0}}
\Bigl(\sum_{i\in I}\alpha_{\lambda_1,\ldots,\lambda_m}^i\Bigr),
\label{eq:multi-index-sum}\\
\prod_{i\in I}\Xi_{\lambda_1,\ldots,\lambda_m}^i
&=
O^{\lambda_{m_0+1},\ldots,\lambda_m}_{\lambda_1,\ldots,\lambda_{m_0}}
\Bigl(\prod_{i\in I}\alpha_{\lambda_1,\ldots,\lambda_m}^i\Bigr).
\label{eq:multi-index-product}
\end{align}
\end{enumerate}
\end{lemma}

\begin{proof}
\step{(i)}
Fix $\lambda_2,\ldots,\lambda_{m_0}$, $A\in\mathcal B_0$, and $M>1$.
Set
\[
G_{\lambda_1}
:=
\sup_{\lambda_{m_0+1},\ldots,\lambda_m}
\left|
\frac{\Xi_{\lambda_1,\ldots,\lambda_m}}
{\alpha_{\lambda_1,\ldots,\lambda_m}}
\right|.
\]
By the assumed product measurability, $G_{\lambda_1}$ is measurable. Hence
$E[G_{\lambda_1}^M]=E^*[G_{\lambda_1}^M]$. Tonelli's theorem and the
$O$-assumption give
\begin{align}
E\left[\int_A G_{\lambda_1}^M\,d\mu(\lambda_1)\right]
&=
\int_A E[G_{\lambda_1}^M]\,d\mu(\lambda_1)\\
&=
\int_A E^*[G_{\lambda_1}^M]\,d\mu(\lambda_1)<\infty.
\end{align}
Consequently,
\[
\int_A G_{\lambda_1}^M\,d\mu(\lambda_1)<\infty
\quad\text{a.s.}
\]
If $\mu(A)=0$, all the integrals over $A$ vanish, and the conclusion is
immediate under the convention $0/0=0$. Suppose henceforth that $\mu(A)>0$.
H\"{o}lder's inequality yields
\[
\int_A G_{\lambda_1}\,d\mu(\lambda_1)
\le
\mu(A)^{1-1/M}
\left(\int_A G_{\lambda_1}^M\,d\mu(\lambda_1)\right)^{1/M}
<\infty
\quad\text{a.s.}
\]

For fixed $\lambda_{m_0+1},\ldots,\lambda_m$, put
\[
a_{\lambda_2,\ldots,\lambda_m}
:=
\sup_{\lambda_1\in A}
\alpha_{\lambda_1,\ldots,\lambda_m},
\]
which is finite by assumption. If
$a_{\lambda_2,\ldots,\lambda_m}=0$, then
$\alpha_{\lambda_1,\ldots,\lambda_m}=0$ on $A$. On the probability-one
set on which $G_{\lambda_1}$ is finite for $\mu$-almost every $\lambda_1$,
the finiteness of the normalized ratio and the convention $0/0=0$ imply
$\Xi_{\lambda_1,\ldots,\lambda_m}=0$ for $\mu$-almost every
$\lambda_1\in A$. Thus the integral is zero.

If $a_{\lambda_2,\ldots,\lambda_m}>0$, then
\[
\int_A|\Xi_{\lambda_1,\ldots,\lambda_m}|\,d\mu(\lambda_1)
\le
a_{\lambda_2,\ldots,\lambda_m}
\int_A G_{\lambda_1}\,d\mu(\lambda_1)<\infty
\quad\text{a.s.}
\]
Jensen's inequality yields:
\begin{align}
&\sup_{\lambda_{m_0+1},\ldots,\lambda_m}
\left|
\frac{
\int_A\Xi_{\lambda_1,\ldots,\lambda_m}\,d\mu(\lambda_1)
}{
\mu(A)\sup_{\lambda_1\in A}
\alpha_{\lambda_1,\ldots,\lambda_m}
}
\right|^M\\
&\qquad\le
\left(
\frac1{\mu(A)}\int_A G_{\lambda_1}\,d\mu(\lambda_1)
\right)^M
\le
\frac1{\mu(A)}
\int_A G_{\lambda_1}^M\,d\mu(\lambda_1).
\end{align}
Taking expectations and using Tonelli's theorem once more gives
\begin{align}
&E^*\left[
\sup_{\lambda_{m_0+1},\ldots,\lambda_m}
\left|
\frac{
\int_A\Xi_{\lambda_1,\ldots,\lambda_m}\,d\mu(\lambda_1)
}{
\mu(A)\sup_{\lambda_1\in A}
\alpha_{\lambda_1,\ldots,\lambda_m}
}
\right|^M
\right]\\
&\qquad\le
\frac1{\mu(A)}
\int_A E[G_{\lambda_1}^M]\,d\mu(\lambda_1)\\
&\qquad\le
\sup_{\lambda_1,\ldots,\lambda_{m_0}}
E^*\left[
\sup_{\lambda_{m_0+1},\ldots,\lambda_m}
\left|
\frac{\Xi_{\lambda_1,\ldots,\lambda_m}}{\alpha_{\lambda_1,\ldots,\lambda_m}}
\right|^M
\right]<\infty.
\end{align}
This proves the desired estimate.

\step{(ii)}
By the preceding remark, it suffices to prove the estimates for $M\ge1$.
Write $N:=|I|\ge1$, which is fixed independently of all asymptotic indices.
For the sum, set
\[
D:=\sum_{k\in I}\alpha_{\lambda_1,\ldots,\lambda_m}^k.
\]
If $D=0$, then every $\alpha_{\lambda_1,\ldots,\lambda_m}^i=0$.
The finiteness of the normalized variables in the $O$-assumption, together
with $0/0=0$, implies
$\Xi_{\lambda_1,\ldots,\lambda_m}^i=0$ for every $i\in I$, so the sum
vanishes. If $D>0$, the weighted Jensen inequality gives
\begin{align}
\frac{\left|\sum_{i\in I}\Xi_{\lambda_1,\ldots,\lambda_m}^i\right|}{D}
&\le
\sum_{i\in I}
\frac{\alpha_{\lambda_1,\ldots,\lambda_m}^i}{D}
\left|
\frac{\Xi_{\lambda_1,\ldots,\lambda_m}^i}{\alpha_{\lambda_1,\ldots,\lambda_m}^i}
\right|,\\
\left(
\frac{\left|\sum_{i\in I}\Xi_{\lambda_1,\ldots,\lambda_m}^i\right|}{D}
\right)^M
&\le
\sum_{i\in I}
\frac{\alpha_{\lambda_1,\ldots,\lambda_m}^i}{D}
\left|
\frac{\Xi_{\lambda_1,\ldots,\lambda_m}^i}{\alpha_{\lambda_1,\ldots,\lambda_m}^i}
\right|^M.
\end{align}
Taking $E^*$ and the relevant suprema proves \eqref{eq:multi-index-sum}, with a constant
that may depend on the fixed set $I$ but on no asymptotic index.

For the product, the arithmetic--geometric mean inequality yields
\[
\prod_{i\in I}
\left|
\frac{\Xi_{\lambda_1,\ldots,\lambda_m}^i}
{\alpha_{\lambda_1,\ldots,\lambda_m}^i}
\right|^M
\le
\frac1N\sum_{i\in I}
\left|
\frac{\Xi_{\lambda_1,\ldots,\lambda_m}^i}
{\alpha_{\lambda_1,\ldots,\lambda_m}^i}
\right|^{MN}.
\]
The required moments of order $MN$ are available from the $O$-assumption.
Taking $E^*$ and the relevant suprema proves \eqref{eq:multi-index-product}.
\end{proof}

\begin{lemma}\label{lem:uniform-difference}
\begin{enumerate}[label = (\roman*)]
\item Let
\[
\Phi^{\lambda_2,\ldots,\lambda_m}
=
\{\Phi_t^{\lambda_2,\ldots,\lambda_m}\}_{t\ge0}
\]
be a family of
processes progressively measurable with respect to
$(\mathcal F_t)_{t\ge0}$, and let
$\alpha_{t,\lambda_2,\ldots,\lambda_m}\ge0$ be non-random. Assume that
\[
\Phi_t^{\lambda_2,\ldots,\lambda_m}
=
O_{t,\lambda_2,\ldots,\lambda_m}
\bigl(\alpha_{t,\lambda_2,\ldots,\lambda_m}\bigr).
\]
Assume also that, for every fixed $\lambda_2,\ldots,\lambda_m$ and every
finite interval $[s,t]$,
\[
\sup_{s\le u\le t}
\alpha_{u,\lambda_2,\ldots,\lambda_m}<\infty.
\]
For
$0\le s\le t<\infty$,
\begin{align}
\int_s^t\Phi_u^{\lambda_2,\ldots,\lambda_m}\,du
&=
O_{s,t,\lambda_2,\ldots,\lambda_m}
\left(
|t-s|\sup_{s\le u\le t}
\alpha_{u,\lambda_2,\ldots,\lambda_m}
\right),\label{eq:alpha-sum-bound}\\
\int_s^t\Phi_u^{\lambda_2,\ldots,\lambda_m}\,dw_u
&=
O_{s,t,\lambda_2,\ldots,\lambda_m}
\left(
|t-s|^{1/2}\sup_{s\le u\le t}
\alpha_{u,\lambda_2,\ldots,\lambda_m}
\right).\label{eq:alpha-product-bound}
\end{align}

\item For $f\in C^{1,0}_\uparrow(\mathbb R^{d_z}\times\Theta^2)$,
\[
f(Z_t,\boldsymbol\theta)-f(Z_s,\boldsymbol\theta)
=
O_{s,t}^{\boldsymbol\theta}(|t-s|^{1/2})
\]
for $0\le s\le t<\infty$.
\end{enumerate}
\end{lemma}

\begin{proof}
\step{(i)}
For $M\ge1$, Minkowski's inequality gives
\begin{align}
\left\|
\int_s^t\Phi_u^{\lambda_2,\ldots,\lambda_m}\,du
\right\|_{L^M}
&\le
\int_s^t
\left\|\Phi_u^{\lambda_2,\ldots,\lambda_m}\right\|_{L^M}\,du\\
&\lesssim
|t-s|\sup_{s\le u\le t}
\alpha_{u,\lambda_2,\ldots,\lambda_m},
\end{align}
which proves \eqref{eq:alpha-sum-bound}.

For the stochastic integral, first let $M\ge2$. The
Burkholder--Davis--Gundy inequality and H\"{o}lder's inequality give
\begin{align}
E\left[
\left|
\int_s^t\Phi_u^{\lambda_2,\ldots,\lambda_m}\,dw_u
\right|^M
\right]
&\lesssim
E\left[
\left(
\int_s^t
|\Phi_u^{\lambda_2,\ldots,\lambda_m}|^2\,du
\right)^{M/2}
\right]\\
&\le
|t-s|^{M/2-1}
\int_s^t
E\left[
|\Phi_u^{\lambda_2,\ldots,\lambda_m}|^M
\right]du\\
&\lesssim
|t-s|^{M/2}
\sup_{s\le u\le t}
\alpha_{u,\lambda_2,\ldots,\lambda_m}^{M}.
\end{align}
This proves \eqref{eq:alpha-product-bound} for $M\ge2$. The preceding remark on the
monotonicity of $L^p$-norms extends the estimate to every $M>0$.

\step{(ii)}
By the fundamental theorem of calculus,
\[
f(Z_t,\boldsymbol\theta)-f(Z_s,\boldsymbol\theta)
=
\left(
\int_0^1
\partial_z f\bigl((1-r)Z_s+rZ_t,\boldsymbol\theta\bigr)\,dr
\right)[Z_t-Z_s].
\]
The polynomial growth of $\partial_zf$, uniformly in
$\boldsymbol\theta$, implies that there are $q\ge0$ and $C>0$ such that
\[
\sup_{\boldsymbol\theta\in\Theta^2}
|\partial_zf(z,\boldsymbol\theta)|
\le C(1+|z|^q).
\]
Moreover,
\[
|(1-r)Z_s+rZ_t|^q
\lesssim 1+|Z_s|^q+|Z_t|^q.
\]
Therefore [A2], applied directly to $Z_s$ and $Z_t$, yields
\[
\partial_zf\bigl((1-r)Z_s+rZ_t,\boldsymbol\theta\bigr)
=
O_{r,s,t}^{\boldsymbol\theta}(1).
\]
Lemma \ref{lem:basic-process-bound}(i), applied to the fixed interval $[0,1]$, then gives
\begin{equation}
\label{eq:uniform-difference-integrated-derivative}
\int_0^1
\partial_zf\bigl((1-r)Z_s+rZ_t,\boldsymbol\theta\bigr)\,dr
=
O_{s,t}^{\boldsymbol\theta}(1).
\end{equation}

Let
\[
\boldsymbol A(z)
:=
\begin{pmatrix}
A(z,\theta_2^*)\\
H(z,\theta_3^*)
\end{pmatrix},
\qquad
\boldsymbol B(z)
:=
\begin{pmatrix}
B(z,\theta_1^*)\\
O
\end{pmatrix}.
\]
By [A2],
$\boldsymbol A(Z_u)=O_u(1)$ and $\boldsymbol B(Z_u)=O_u(1)$. Since
\[
Z_t-Z_s
=
\int_s^t\boldsymbol A(Z_u)\,du
+
\int_s^t\boldsymbol B(Z_u)\,dw_u,
\]
part (i) implies
\[
Z_t-Z_s
=
O_{s,t}(|t-s|+|t-s|^{1/2}).
\]
Also, [A2] gives $Z_t-Z_s=O_{s,t}(1)$. If $0\le t-s\le1$, then
$|t-s|\le|t-s|^{1/2}$, and the first estimate yields
$Z_t-Z_s=O_{s,t}(|t-s|^{1/2})$. If $t-s>1$, then
$1\le|t-s|^{1/2}$, and the second estimate yields the same conclusion.
Thus, in all cases,
\begin{equation}
\label{eq:uniform-difference-state-increment}
Z_t-Z_s=O_{s,t}(|t-s|^{1/2}).
\end{equation}
The claim follows from \eqref{eq:uniform-difference-integrated-derivative} and
\eqref{eq:uniform-difference-state-increment} by H\"older's inequality.
\end{proof}

The following lemmas are utilized only in Section 9. Let
$\Xi_\lambda(\boldsymbol\theta)$ be a family of random variables depending
on an index $\lambda$ and a parameter $\boldsymbol\theta\in\Theta^2$.
In the following lemma, we write $\boldsymbol\theta^*$ for $(\theta^*,\theta^*)$.

\begin{lemma}\label{lem:ito-taylor-remainder}
\begin{enumerate}[label = (\roman*)]
\item Suppose that
$\boldsymbol\theta\mapsto\Xi_\lambda(\boldsymbol\theta)$ belongs to
$C^1$ and that
\[
\partial_{\boldsymbol\theta}^l\Xi_\lambda(\boldsymbol\theta)
=
O_{\lambda,\boldsymbol\theta}(1),
\qquad l=0,1.
\]
Then
$\Xi_\lambda(\boldsymbol\theta)=O_\lambda^{\boldsymbol\theta}(1)$.

\item Suppose that
$\boldsymbol\theta\mapsto\Xi_\lambda(\boldsymbol\theta)$ belongs to
$C^2$ and that
\[
\partial_{\boldsymbol\theta}^l\Xi_\lambda(\boldsymbol\theta)
=
O_{\lambda,\boldsymbol\theta}(1),
\qquad l=0,1,2.
\]
Then
\[
\Xi_\lambda(\boldsymbol\theta)-\Xi_\lambda(\boldsymbol\theta^*)
=
O_\lambda^{\boldsymbol\theta}
(|\boldsymbol\theta-\boldsymbol\theta^*|).
\]
\end{enumerate}
\end{lemma}

\begin{remark}
Without using the $O$-notation, the claims can be expressed as follows:
\begin{enumerate}[label = (\roman*)]
\item For every $M>0$,
\[
\sup_{\lambda,\boldsymbol\theta}
E\left[
|\partial_{\boldsymbol\theta}^l
\Xi_\lambda(\boldsymbol\theta)|^M
\right]<\infty
\quad(l=0,1)
\]
implies
\[
\sup_\lambda
E\left[
\sup_{\boldsymbol\theta\in\Theta^2}
|\Xi_\lambda(\boldsymbol\theta)|^M
\right]<\infty.
\]

\item For every $M>0$,
\[
\sup_{\lambda,\boldsymbol\theta}
E\left[
|\partial_{\boldsymbol\theta}^l
\Xi_\lambda(\boldsymbol\theta)|^M
\right]<\infty
\quad(l=0,1,2)
\]
implies
\[
\sup_\lambda
E\left[
\sup_{\boldsymbol\theta\ne\boldsymbol\theta^*}
\left(
\frac{
|\Xi_\lambda(\boldsymbol\theta)
-\Xi_\lambda(\boldsymbol\theta^*)|
}{
|\boldsymbol\theta-\boldsymbol\theta^*|
}
\right)^M
\right]<\infty.
\]
\end{enumerate}
\end{remark}

\begin{proof}[Proof of Lemma \ref{lem:ito-taylor-remainder}]
\step{(i)}
Put $q_\Theta:=\dim(\Theta^2)$. For $M>q_\Theta$, the Sobolev inequality
gives
\begin{align}
\sup_\lambda
E\left[
\sup_{\boldsymbol\theta\in\Theta^2}
|\Xi_\lambda(\boldsymbol\theta)|^M
\right]
&\le
C\sup_\lambda\sum_{l=0,1}
E\left[
\int_{\Theta^2}
|\partial_{\boldsymbol\theta}^l
\Xi_\lambda(\boldsymbol\theta)|^M
\,d\boldsymbol\theta
\right]\\
&\le
C\sum_{l=0,1}
\sup_{\lambda,\boldsymbol\theta}
E\left[
|\partial_{\boldsymbol\theta}^l
\Xi_\lambda(\boldsymbol\theta)|^M
\right]
\int_{\Theta^2}d\boldsymbol\theta
<\infty.
\end{align}
For any prescribed $M>0$, choose
$p>\max\{M,q_\Theta\}$. The estimate at order $p$ and the preceding
remark on the monotonicity of $L^p$-norms give the conclusion at order $M$.

\step{(ii)}
Choose $\rho>0$ so that
$B(\boldsymbol\theta^*,\rho)\subset\Theta^2$. The mean value theorem
inside this ball and the elementary estimate outside it give, pathwise,
\[
\sup_{\boldsymbol\theta\ne\boldsymbol\theta^*}
\frac{
|\Xi_\lambda(\boldsymbol\theta)
-\Xi_\lambda(\boldsymbol\theta^*)|
}{
|\boldsymbol\theta-\boldsymbol\theta^*|
}
\le
\sup_{\boldsymbol\theta\in\Theta^2}
|\partial_{\boldsymbol\theta}
\Xi_\lambda(\boldsymbol\theta)|
+
\frac2\rho
\sup_{\boldsymbol\theta\in\Theta^2}
|\Xi_\lambda(\boldsymbol\theta)|.
\]
Let $M>0$. Raising both sides to the $M$th power and taking expectations,
with $(a+b)^M\le C_M(a^M+b^M)$, gives
\begin{align}
&\sup_\lambda
E\left[
\sup_{\boldsymbol\theta\ne\boldsymbol\theta^*}
\left(
\frac{
|\Xi_\lambda(\boldsymbol\theta)
-\Xi_\lambda(\boldsymbol\theta^*)|
}{
|\boldsymbol\theta-\boldsymbol\theta^*|
}
\right)^M
\right]\\
&\quad\le
C_M\sup_\lambda
E\left[
\sup_{\boldsymbol\theta\in\Theta^2}
|\partial_{\boldsymbol\theta}
\Xi_\lambda(\boldsymbol\theta)|^M
\right]
+
C_M\left(\frac2\rho\right)^M
\sup_\lambda
E\left[
\sup_{\boldsymbol\theta\in\Theta^2}
|\Xi_\lambda(\boldsymbol\theta)|^M
\right]
<\infty.
\end{align}
Here Lemma \ref{lem:ito-taylor-remainder}(i) applies directly to $\Xi_\lambda$. It also
applies to $\partial_{\boldsymbol\theta}\Xi_\lambda$, whose zeroth- and
first-order derivatives are
$\partial_{\boldsymbol\theta}\Xi_\lambda$ and
$\partial_{\boldsymbol\theta}^2\Xi_\lambda$, respectively. Thus the
estimate holds for every $M>0$.
\end{proof}

\begin{lemma}\label{lem:high-frequency-order}
Let $\alpha_n$ and $\beta_n$ be deterministic non-negative numbers.
Let $\xi_{n,j}(\boldsymbol{\theta})$ be a family of random variables depending on
$n,j\ge1$ and $\boldsymbol{\theta}\in\Theta^2$. Assume that, for each $\boldsymbol{\theta}\in\Theta^2$, the random variable
$\xi_{n,j}(\boldsymbol{\theta})$ is $\mathcal F_{t_{n,j}}$-measurable.

\begin{enumerate}[label = (\roman*)]
    \item   Suppose that $\boldsymbol{\theta}\mapsto \xi_{n,j}(\boldsymbol{\theta})$
belongs to $C^1$ and for $l=0,1$,
    \begin{align}
        E_{n,j-1}\!\left[\partial_{\boldsymbol{\theta}}^l
        \xi_{n,j}(\boldsymbol{\theta})\right]
        &=
        O_{n,j,\boldsymbol{\theta}}(\alpha_n), \label{eq:high-frequency-condition-1}\\
        \partial_{\boldsymbol{\theta}}^l \xi_{n,j}(\boldsymbol{\theta})
        -
        E_{n,j-1}\!\left[\partial_{\boldsymbol{\theta}}^l
        \xi_{n,j}(\boldsymbol{\theta})\right]
        &=
        O_{n,j,\boldsymbol{\theta}}(\beta_n). \label{eq:high-frequency-condition-2}
    \end{align}
    Then
    \begin{align}
        \sum_{j=1}^n \xi_{n,j}(\boldsymbol{\theta})
        =
        O_n^{\boldsymbol{\theta}}(n\alpha_n+n^{1/2}\beta_n).
    \end{align}

    \item
    Suppose that  $\boldsymbol{\theta}\mapsto \xi_{n,j}(\boldsymbol{\theta})$
belongs to $C^2$ and \eqref{eq:high-frequency-condition-1} and \eqref{eq:high-frequency-condition-2} hold for $l=0,1,2$.
    Then
    \begin{align}
        \sum_{j=1}^n \xi_{n,j}(\boldsymbol{\theta})
        -
        \sum_{j=1}^n \xi_{n,j}(\boldsymbol{\theta}^*)
        =
        O_n^{\boldsymbol{\theta}}
        \bigl(
            |\boldsymbol{\theta}-\boldsymbol{\theta}^*|
            (n\alpha_n+n^{1/2}\beta_n)
        \bigr).
    \end{align}
\end{enumerate}
\end{lemma}

\begin{proof}
For a fixed $0\le l\le2$, define
\[
S_n^{(l)}(\boldsymbol\theta)
:=
\sum_{j=1}^n
\partial_{\boldsymbol\theta}^l
\xi_{n,j}(\boldsymbol\theta).
\]
Suppose that \eqref{eq:high-frequency-condition-1} and \eqref{eq:high-frequency-condition-2} hold for this $l$.
We first prove the required bounds for a fixed $M\ge2$. By Minkowski's
inequality and \eqref{eq:high-frequency-condition-1},
\begin{align}
\left\|
\sum_{j=1}^n
E_{n,j-1}\left[
\partial_{\boldsymbol\theta}^l
\xi_{n,j}(\boldsymbol\theta)
\right]
\right\|_{L^M}
&\le
\sum_{j=1}^n
\left\|
E_{n,j-1}\left[
\partial_{\boldsymbol\theta}^l
\xi_{n,j}(\boldsymbol\theta)
\right]
\right\|_{L^M}\\
&\lesssim n\alpha_n.
\end{align}

Set
\[
\eta_{n,j}^{(l)}(\boldsymbol\theta)
:=
\partial_{\boldsymbol\theta}^l
\xi_{n,j}(\boldsymbol\theta)
-
E_{n,j-1}\left[
\partial_{\boldsymbol\theta}^l
\xi_{n,j}(\boldsymbol\theta)
\right].
\]
Then
$\{\eta_{n,j}^{(l)}(\boldsymbol\theta)\}_{j=1}^n$
is a martingale difference array, and \eqref{eq:high-frequency-condition-2} gives
\[
\|\eta_{n,j}^{(l)}(\boldsymbol\theta)\|_{L^M}
\lesssim\beta_n
\]
uniformly in $n,j$, and $\boldsymbol\theta$. The discrete-time
Burkholder--Davis--Gundy inequality followed by Minkowski's inequality in
$L^{M/2}$ gives
\begin{align}
\left\|
\sum_{j=1}^n
\eta_{n,j}^{(l)}(\boldsymbol\theta)
\right\|_{L^M}
&\lesssim
\left\|
\left(
\sum_{j=1}^n
|\eta_{n,j}^{(l)}(\boldsymbol\theta)|^2
\right)^{1/2}
\right\|_{L^M}\\
&=
\left\|
\sum_{j=1}^n
|\eta_{n,j}^{(l)}(\boldsymbol\theta)|^2
\right\|_{L^{M/2}}^{1/2}\\
&\le
\left(
\sum_{j=1}^n
\|\eta_{n,j}^{(l)}(\boldsymbol\theta)\|_{L^M}^2
\right)^{1/2}\\
&\lesssim n^{1/2}\beta_n.
\label{eq:eta-square}
\end{align}
Combining the two estimates yields
\begin{align}
S_n^{(l)}(\boldsymbol\theta)
=
O_{n,\boldsymbol\theta}
(n\alpha_n+n^{1/2}\beta_n).
\label{eq:snl-order}
\end{align}
All constants above are independent of $n$. The preceding remark on the
monotonicity of $L^p$-norms extends this conclusion from $M\ge2$ to every
$M>0$.

\step{(i)}
Applying \eqref{eq:snl-order} for $l=0,1$ and then
Lemma \ref{lem:ito-taylor-remainder}(i) to
\[
\Xi_n(\boldsymbol\theta)
:=
\frac{
\sum_{j=1}^n\xi_{n,j}(\boldsymbol\theta)
}{
n\alpha_n+n^{1/2}\beta_n
}
\]
gives
\[
\sum_{j=1}^n\xi_{n,j}(\boldsymbol\theta)
=
O_n^{\boldsymbol\theta}
(n\alpha_n+n^{1/2}\beta_n).
\]
If the normalization is zero, \eqref{eq:high-frequency-condition-1} and \eqref{eq:high-frequency-condition-2},
together with the convention $0/0=0$, imply that all corresponding terms
vanish, so the same conclusion holds.

\step{(ii)}
Applying \eqref{eq:snl-order} for $l=0,1,2$ and then
Lemma \ref{lem:ito-taylor-remainder}(ii) to the same normalized field gives
\[
\sum_{j=1}^n\xi_{n,j}(\boldsymbol\theta)
-
\sum_{j=1}^n\xi_{n,j}(\boldsymbol\theta^*)
=
O_n^{\boldsymbol\theta}
\left(
|\boldsymbol\theta-\boldsymbol\theta^*|
(n\alpha_n+n^{1/2}\beta_n)
\right).
\]
The zero-normalization case is handled as in part (i).
\end{proof}

\begin{lemma}\label{lem:predictable-martingale-field}
Let $\zeta_{n,j}$ be an $\mathcal F_{t_{n,j}}$-measurable random tensor taking
values in a fixed finite-dimensional space, and let $\sigma_n\ge0$ be
deterministic. Suppose that
\begin{align}
E_{n,j-1}[\zeta_{n,j}]=0,
\qquad
\zeta_{n,j}=O_{n,j}(\sigma_n).
\label{eq:predictable-martingale-field-zeta}
\end{align}
Let $\boldsymbol\theta$ denote the full parameter. All tensor contractions
below are interpreted componentwise.
\begin{enumerate}[label = (\roman*)]
\item Let $F_{n,j-1}(\boldsymbol\theta)$ be predictable and continuously
differentiable in $\boldsymbol\theta$. If, for $r=0,1$,
\begin{align}
\partial_{\boldsymbol\theta}^rF_{n,j-1}(\boldsymbol\theta)
=
O_{n,j,\boldsymbol\theta}(\rho_n)
\label{eq:predictable-martingale-field-f}
\end{align}
for some deterministic $\rho_n\ge0$, then
\begin{align}
\frac1n\sum_{j=1}^n
F_{n,j-1}(\boldsymbol\theta)[\zeta_{n,j}]
=
O_n^{\boldsymbol\theta}
\left(
\frac{\rho_n\sigma_n}{n^{1/2}}
\right).
\label{eq:predictable-martingale-field-value}
\end{align}

\item Write $\boldsymbol\theta=(\boldsymbol\theta_{\mathrm{ext}},\boldsymbol\theta_{\mathrm{diff}})$,
reordering the parameter blocks if necessary.
Let $\boldsymbol\theta_{\mathrm{diff}}^*$ denote the corresponding subvector of $(\theta^*,\theta^*)$.
For example, if $\boldsymbol\theta_{\mathrm{diff}}=\bar\theta_3$, then
\[
\boldsymbol\theta_{\mathrm{ext}}
=(\theta_1,\theta_2,\theta_3,\bar\theta_1,\bar\theta_2),
\qquad
\boldsymbol\theta_{\mathrm{diff}}^*=\theta_3^*.
\]

Let
$F_{n,j-1}(\boldsymbol\theta_{\mathrm{ext}},
\boldsymbol\theta_{\mathrm{diff}})$ be predictable and suppose that
\begin{align}
F_{n,j-1}
\bigl(
\boldsymbol\theta_{\mathrm{ext}},
\boldsymbol\theta_{\mathrm{diff}}^*
\bigr)
=0
\quad\text{for every }\boldsymbol\theta_{\mathrm{ext}}.
\label{eq:predictable-martingale-field-zero}
\end{align}
Assume that $F_{n,j-1}$ is once continuously differentiable in
$\boldsymbol\theta_{\mathrm{ext}}$ and twice continuously differentiable in
$\boldsymbol\theta_{\mathrm{diff}}$, and that, for $r=0,1$ and $s=0,1,2$,
\begin{align}
\partial_{\boldsymbol\theta_{\mathrm{ext}}}^r
\partial_{\boldsymbol\theta_{\mathrm{diff}}}^s
F_{n,j-1}
\bigl(
\boldsymbol\theta_{\mathrm{ext}},
\boldsymbol\theta_{\mathrm{diff}}
\bigr)
=
O_{n,j,\boldsymbol\theta}(\rho_n).
\label{eq:predictable-martingale-field-difference-coefficient}
\end{align}
When no $\boldsymbol\theta_{\mathrm{ext}}$ coordinates are present, the corresponding derivatives and indices are omitted. Then
\begin{align}
\frac1n\sum_{j=1}^n
F_{n,j-1}
\bigl(
\boldsymbol\theta_{\mathrm{ext}},
\boldsymbol\theta_{\mathrm{diff}}
\bigr)
[\zeta_{n,j}]
=
O_n^{\boldsymbol\theta}
\left(
\frac{\rho_n\sigma_n}{n^{1/2}}
\left|
\boldsymbol\theta_{\mathrm{diff}}
-
\boldsymbol\theta_{\mathrm{diff}}^*
\right|
\right).
\label{eq:predictable-martingale-field-difference}
\end{align}
\end{enumerate}
\end{lemma}

\begin{proof}
\step{(i)}
Since $F_{n,j-1}(\boldsymbol\theta)$ is predictable and $\zeta_{n,j}$ is
centered, for $r=0,1$,
\[
E_{n,j-1}\!\left[
\partial_{\boldsymbol\theta}^r
\left\{
F_{n,j-1}(\boldsymbol\theta)[\zeta_{n,j}]
\right\}
\right]=0.
\]
Moreover, \eqref{eq:predictable-martingale-field-zeta},
\eqref{eq:predictable-martingale-field-f}, and H\"older's inequality give
\[
\partial_{\boldsymbol\theta}^r
\left\{
F_{n,j-1}(\boldsymbol\theta)[\zeta_{n,j}]
\right\}
=
O_{n,j,\boldsymbol\theta}(\rho_n\sigma_n),
\qquad r=0,1.
\]
Lemma~\ref{lem:high-frequency-order}(i), with $\alpha_n=0$ and
$\beta_n=\rho_n\sigma_n$, proves
\eqref{eq:predictable-martingale-field-value}.

\step{(ii)}
Part~\textup{(i)}, applied with the full parameter
$\boldsymbol\theta=(\boldsymbol\theta_{\mathrm{ext}},
\boldsymbol\theta_{\mathrm{diff}})$ first to $F_{n,j-1}$ and then
componentwise to
$\partial_{\boldsymbol\theta_{\mathrm{diff}}}F_{n,j-1}$, gives
\begin{align*}
\frac1n\sum_{j=1}^n
F_{n,j-1}
\bigl(
\boldsymbol\theta_{\mathrm{ext}},
\boldsymbol\theta_{\mathrm{diff}}
\bigr)
[\zeta_{n,j}]
&=
O_n^{\boldsymbol\theta}
\left(
\frac{\rho_n\sigma_n}{n^{1/2}}
\right),
\\
\partial_{\boldsymbol\theta_{\mathrm{diff}}}
\left\{
\frac1n\sum_{j=1}^n
F_{n,j-1}
\bigl(
\boldsymbol\theta_{\mathrm{ext}},
\boldsymbol\theta_{\mathrm{diff}}
\bigr)
[\zeta_{n,j}]
\right\}
&=
O_n^{\boldsymbol\theta}
\left(
\frac{\rho_n\sigma_n}{n^{1/2}}
\right).
\end{align*}
The second application is valid because the first derivatives of
$\partial_{\boldsymbol\theta_{\mathrm{diff}}}F_{n,j-1}$ are among the
mixed derivatives in
\eqref{eq:predictable-martingale-field-difference-coefficient}. By
\eqref{eq:predictable-martingale-field-zero}, the first sum vanishes when
$\boldsymbol\theta_{\mathrm{diff}}
=\boldsymbol\theta_{\mathrm{diff}}^*$. Applying the same pathwise
mean-value estimate as in the proof of
Lemma~\ref{lem:ito-taylor-remainder}(ii), with
$\boldsymbol\theta_{\mathrm{ext}}$ fixed, proves
\eqref{eq:predictable-martingale-field-difference}. The cases in which a
normalizing factor is zero are understood under the convention $0/0=0$.
\end{proof}

We first record a uniform version of [A3] that will be used below. For
$q\ge0$, let
\[
\mathcal C_q
:=
\left\{
g\in C(\mathbb R^{d_z});
\quad
\|g\|_q
:=
\sup_z\frac{|g(z)|}{1+|z|^q}<\infty
\right\}.
\]
The space $(\mathcal C_q,\|\cdot\|_q)$ is Banach, since $g\mapsto g/(1+|\cdot|^q)$ is an isometric isomorphism onto $C_b(\mathbb R^{d_z})$.
Let $\epsilon_0>0$ be the exponent in [A3], and define
\[
T_ng
:=
(nh_n)^{\epsilon_0}
\left[
\frac1{nh_n}\int_0^{nh_n}g(Z_t)\,dt
-
\int g(z)\,\nu^*(dz)
\right].
\]
Fix a sufficiently large $M\ge1$. For every $n$, $T_n$ is a linear
operator from $\mathcal C_q$ to $L^M$. Moreover, [A2] and
Remark \ref{rem:nu-moment} give
\begin{align}
\|T_ng\|_{L^M}
&\le
(nh_n)^{\epsilon_0}
\left[
\frac1{nh_n}\int_0^{nh_n}
\|g(Z_t)\|_{L^M}\,dt
+
\int|g(z)|\,\nu^*(dz)
\right]\\
&\le
(nh_n)^{\epsilon_0}
\left[
2+\sup_{t\ge0}\bigl(E[|Z_t|^{qM}]\bigr)^{1/M}
+\int |z|^q\,\nu^*(dz)
\right]\|g\|_q\\
&\lesssim\|g\|_q.
\end{align}
Here the implicit constant may depend on $n,M,q$, but not on $g$.
Thus each $T_n:\mathcal C_q\to L^M$ is continuous. By [A3], for every
fixed $g\in\mathcal C_q$,
\[
\sup_n\|T_ng\|_{L^M}<\infty.
\]
The uniform boundedness principle therefore yields
\[
\sup_n\|T_n\|_{\mathcal C_q\to L^M}<\infty.
\]
If $f\in C_\uparrow^{0,1}(\mathbb R^{d_z}\times\Theta^2)$, then $q$ can be
chosen sufficiently large so that
\[
\sup_{\boldsymbol\theta\in\Theta^2}
\left\|
\partial_{\boldsymbol\theta}^l
f(\cdot,\boldsymbol\theta)
\right\|_q<\infty,
\qquad l=0,1.
\]
Consequently,
\begin{align}
\partial_{\boldsymbol\theta}^l
\left[
\frac1{nh_n}\int_0^{nh_n}
f(Z_t,\boldsymbol\theta)\,dt
-
\int f(z,\boldsymbol\theta)\,\nu^*(dz)
\right]
=
O_{n,\boldsymbol\theta}
((nh_n)^{-\epsilon_0}),
\qquad l=0,1.
\end{align}
The interchange of
$\partial_{\boldsymbol\theta}$ and the $\nu^*$-integral is justified by
Remark \ref{rem:nu-moment}, the uniform polynomial growth of
$\partial_{\boldsymbol\theta}f$, and the dominated convergence theorem.
Lemma \ref{lem:ito-taylor-remainder}(i) now gives
\[
\frac1{nh_n}\int_0^{nh_n}
f(Z_t,\boldsymbol\theta)\,dt
-
\int f(z,\boldsymbol\theta)\,\nu^*(dz)
=
O_n^{\boldsymbol\theta}((nh_n)^{-\epsilon_0}).
\]

\begin{lemma}
\label{lem:discretization-bound}
Let
$f\in C_\uparrow^{1,1}(\mathbb R^{d_z}\times\Theta^2)$.
There exists an $\epsilon>0$ such that
\begin{align}
\frac1n\sum_{j=1}^n f_{n,j-1}(\boldsymbol\theta)
=
\int_{\mathbb R^{d_z}}
f(z,\boldsymbol\theta)\,d\nu^*(z)
+
O_n^{\boldsymbol\theta}(h_n^\epsilon).
\end{align}
\end{lemma}

\begin{proof}
First, from [A3], the preceding uniformization argument, and
Lemma \ref{lem:ito-taylor-remainder}(i),
\[
\frac1{nh_n}\int_0^{nh_n}
f(Z_t,\boldsymbol\theta)\,dt
-
\int_{\mathbb R^{d_z}}
f(z,\boldsymbol\theta)\,d\nu^*(z)
=
O_n^{\boldsymbol\theta}((nh_n)^{-\epsilon_0}).
\]

Set
\[
R_n(\boldsymbol\theta)
:=
\frac1{nh_n}
\sum_{j=1}^n
\int_{t_{n,j-1}}^{t_{n,j}}
\left\{
f(Z_s,\boldsymbol\theta)
-
f(Z_{t_{n,j-1}},\boldsymbol\theta)
\right\}\,ds.
\]
Lemma \ref{lem:uniform-difference}(ii) gives, uniformly in
$\boldsymbol\theta\in\Theta^2$,
\begin{align}
f(Z_s,\boldsymbol\theta)
-
f(Z_{t_{n,j-1}},\boldsymbol\theta)
=
O_{n,j,s}^{\boldsymbol\theta}
\bigl((s-t_{n,j-1})^{1/2}\bigr).
\label{eq:discretization-difference}
\end{align}
For every $M\ge1$, Minkowski's inequality therefore yields
\begin{align}
\left\|
\sup_{\boldsymbol\theta\in\Theta^2}
|R_n(\boldsymbol\theta)|
\right\|_{L^M}
&\le
\frac1{nh_n}
\sum_{j=1}^n
\int_{t_{n,j-1}}^{t_{n,j}}
\left\|
\sup_{\boldsymbol\theta\in\Theta^2}
\left|
f(Z_s,\boldsymbol\theta)
-
f(Z_{t_{n,j-1}},\boldsymbol\theta)
\right|
\right\|_{L^M}\,ds\\
&\lesssim
\frac1{nh_n}
\sum_{j=1}^n
\int_{t_{n,j-1}}^{t_{n,j}}
(s-t_{n,j-1})^{1/2}\,ds\\
&=
\frac23h_n^{1/2}.
\label{eq:discretization-remainder}
\end{align}
Hence
\begin{align}
R_n(\boldsymbol\theta)
=
O_n^{\boldsymbol\theta}(h_n^{1/2}).
\label{eq:discretization-rate}
\end{align}
Since
\[
R_n(\boldsymbol\theta)
=
\frac1{nh_n}\int_0^{nh_n}
f(Z_s,\boldsymbol\theta)\,ds
-
\frac1n\sum_{j=1}^n
f_{n,j-1}(\boldsymbol\theta),
\]
we obtain
\begin{align}
\frac1n\sum_{j=1}^n f_{n,j-1}(\boldsymbol\theta)
&=
\int_{\mathbb R^{d_z}}
f(z,\boldsymbol\theta)\,d\nu^*(z)
+
O_n^{\boldsymbol\theta}
\left((nh_n)^{-\epsilon_0}+h_n^{1/2}\right)\\
&=
\int_{\mathbb R^{d_z}}
f(z,\boldsymbol\theta)\,d\nu^*(z)
+
O_n^{\boldsymbol\theta}(h_n^\epsilon)
\label{eq:discretization-completion}
\end{align}
for some $\epsilon>0$, where the last step follows from \eqref{eq:bumpeq-consequence}.
\end{proof}

\section{It\^{o}-Taylor expansion}
In addition to $L$, define an operator $M$ for a $C^2$ function $f(z,\theta) = f(x,y,\theta)$,  as:
\begin{align}
 Mf(z,\theta) :=\partial_x f(z,\theta) \cdot B(z,\theta_1).
\end{align}
Note that if $f$ takes values in $\mathbb{R}^m$, then $Mf$ takes values in $\mathbb{R}^m \otimes \mathbb{R}^r$. We treat $L$ and $M$ as formal symbols and call a finite sequence $W$ of terms, each being either $L$ or $M$, a word. For a word $W = (W_1,W_2,\cdots)$, we use the same symbol $W$ to denote the composition operator $W_1\circ W_2 \circ \cdots$. Following word convention, we write $LLLMMLLM = L^3M^2L^2M$, etc. Let $\len(W)$ denote the length of the finite sequence $W$, and $\len_L(W)$, $\len_M(W)$ denote the number of $L$'s and $M$'s in $W$ respectively. Further, define $\ord(W) := \len_L(W) + \frac{1}{2} \len_M(W)$. For example, for $W = LM$, $\len(W) = 2$, $\len_L(W) = 1$, $\len_M(W) = 1$, $\ord(W) = \frac{3}{2} $ and for a sufficiently smooth $f$, $W f = LMf$. For tensors $\mathcal{B},\mathcal{A}_1,\mathcal{A}_2,\cdots$, we say $\mathcal{B} = \pol(\mathcal{A}_1,\mathcal{A}_2,\cdots)$ if each component of $\mathcal{B}$ can be expressed as a polynomial of the components of $\mathcal{A}_1,\mathcal{A}_2,\cdots$. The following lemma follows from straightforward calculations, and thus we omit the proof.
\begin{lemma}\label{lem:word-derivative-regularity}Let $k = 0,1,\cdots,k_0$. Then the following statements hold:
    \begin{enumerate}[label = (\roman*)]
        \item \begin{align}
            L^{k+1}\pi_x = \pol(\{\partial_z^l A\}_{l=0}^{2k},\{\partial_z^l B \}_{l = 0}^{2k -2},\{\partial_z^l H\}_{l = 0}^{2k -2}) .
        \end{align}
In particular $\begin{aligned}
            L^{k+1}\pi_x \in C_\uparrow^{2k_0 - 2k ,3}
        \end{aligned} $.
        \item For a word $W'$ with $\len(W') = k+1$ and $\len_M(W') \geq 1$, \begin{align}
            W'\pi_x = \pol(\{\partial^l_z A\}_{l=0}^{2k -1},\{\partial_z^l B\}_{l=0}^{2k },\{\partial_z^lH\}_{l=0}^{2k -2}).
        \end{align}
In particular $\begin{aligned}
            W' \pi_x \in C_\uparrow^{2k_0 -  2k+1,3}
        \end{aligned}$.
        \item \begin{align}
            L^{k+2}\pi_y = \pol(\{\partial_z^l A\}_{l=0}^{2k},\{\partial_z^l B \}_{l = 0}^{2k },\{\partial_z^l H\}_{l = 0}^{2k+2}).
        \end{align}
In particular $\begin{aligned}
            L^{k +2} \pi_y \in C_\uparrow^{ 2k_0 - 2k ,3}
        \end{aligned} $.
        \item For a word $W'$ with $\len(W') = k+2$ and $\len_M(W')  \geq 1$,\begin{align}
            W'\pi_y = \pol(\{\partial^l_z A\}_{l=0}^{2k -1},\{\partial_z^l B\}_{l=0}^{2k },\{\partial_z^l H\}_{l=0}^{2k +1}).
        \end{align}
In particular $\begin{aligned}
            W' \pi_y \in C_\uparrow^{2k_0 - 2k +1,3}
        \end{aligned}$.

    \end{enumerate}
\end{lemma}
\begin{remark}
In Lemma~\ref{lem:word-derivative-regularity}, when an upper index is negative (e.g., $2k-2=-2$ for $k=0$),
we interpret $\{\partial_z^l B\}_{l=0}^{2k-2}$ and similar collections as the empty set.
Accordingly, $\pol(\mathcal{A}_1,\ldots,\mathcal{A}_m,\emptyset)$ is understood as a polynomial
in the components of $\mathcal{A}_1,\ldots,\mathcal{A}_m$ only.
\end{remark}
Also, for $s \in \mathbb{R}_+$, let $s^L = s$, $s^M = w_s$. For a word $W = (W_1,\cdots,W_l)$ of length $l$, an $\mathbb{R}^m \otimes  (\mathbb{R}^r)^{\otimes \len_M(W)} $-valued ($m \geq 1$)
progressively measurable process $\Phi=\{\Phi_t\}_t$ satisfying
$\int_0^T|\Phi_s|^2\,ds<\infty$ almost surely for every $0<T<\infty$,
and $n,j \in \mathbb{N} $, we define the iterated integral $I^W_{n,j} (\Phi)$ which takes values in $\mathbb{R}^m$ as follows:
\begin{align}
    I^W_{n,j} (\Phi) &:= \int_{t_{n,j-1} }^{t_{n,j}}( \int_{ t_{n,j-1}}^{s_{l}} \cdots (\int_{t_{n,j-1} }^{s_3} (\int_{t_{n,j-1} }^{s_{2}} \Phi_{s_1} \cdot \,ds_{1}^{W_1}) \cdot ds_2^{W_2}) \cdots ds_{l-1}^{W_{l-1} } ) \cdot ds_l^{W_l}.
\end{align}
We also define $I^W_{n,j}$ as a $(\mathbb{R}^r)^{\otimes \len_M(W)}$-valued random variable by setting
\begin{align}
    I^W_{n,j} := \int_{t_{n,j-1} }^{t_{n,j}}\int_{ t_{n,j-1}}^{s_{l}} \cdots \int_{t_{n,j-1} }^{s_3} \int_{t_{n,j-1} }^{s_{2}} ds_{1}^{W_1} ds_2^{W_2} \cdots ds_{l-1}^{W_{l-1} } ds_l^{W_l}.
\end{align}
For instance, $ I_{n,j}^{L^k} = \frac{h_n^k}{k!}$ and the $(l_1,l_2)$-th component of $I^{M^2}_{n,j} $ is
\begin{align}
    \int_{t_{n,j-1}}^{t_{n,j} } \int_{t_{n,j-1} }^t dw^{l_1}_s dw^{l_2}_t,
\end{align}
where $w^l_t$ is the $l$-th component of $w_t$.

\begin{definition}\label{def:one-step-increment}
Given a stochastic process $\Phi$, we define a new process $\Delta^n \Phi$ by
\begin{align}
    \Delta^n_t \Phi := \Phi_t - \Phi_{t_{n,j-1}} && (t_{n,j-1} \leq t < t_{n,j}).
\end{align}In particular, if $g$ is a function on $ \mathbb{R}^{d_z}$, we write
\[
\Delta_t^n g(Z,\theta^*)
:= g(Z_t,\theta^*)-g(Z_{t_{n,j-1}},\theta^*),
\qquad t_{n,j-1}\le t<t_{n,j}.
\]
\end{definition}

Before stating the It\^o--Taylor expansion, we recall the notation
introduced in \eqref{eq:l0-definition}:
\begin{align}
L_0^l f
=\begin{cases}
L^l f / l! & (l\ge 0),\\
0 & (l<0).
\end{cases}
\end{align}
\begin{lemma}\label{lem:ito-taylor-one-step}
Let $f \in C^\infty(\mathbb{R}^{d_z} )  $ and $ k\in\mathbb N\cup\{0\}$. For every word $W$ with $\len(W) \le k+1$, assume that $W f(\cdot , \theta^*) $ is well-defined, continuous and It\^o-integrable on each interval $[t_{n,j-1},t_{n,j}]$. Under these assumptions, we have
\begin{align}
    \begin{aligned}
    \MoveEqLeft f(Z_{n,j} ) - \sum_{l = 0}^k h_n^l L_{0}^l f(Z_{n,j-1},\theta^*) \\ &= \begin{aligned}[t]
&    \sum_{\substack{\len(W) \le k+1,\\ \len _M(W) \ge 1}}\Big( W f(Z_{n,j-1},\theta^*)\cdot I_{n,j}^W \Big) \\ & + I_{n,j}^{L^{k+1} } ( L^{k+1} f(Z,\theta^*)) +  \sum_{\substack{\len(W) = k+1,\\ \len _M(W) \ge 1} } \Big(I_{n,j}^{W} (\Delta^n Wf(Z,\theta^*)) \Big) .
\end{aligned}
\end{aligned}\label{eq:ito-taylor-word-form}
\end{align}
\end{lemma}
\begin{proof}
Set $t_0:=t_{n,j-1}$ and $t_1:=t_{n,j}=t_0+h_n$, and write $z_0:=Z_{t_0}$. We prove by induction on $m=0,1,\ldots,k$ that
\begin{equation}
\begin{aligned}
\MoveEqLeft f(Z_{t_1})-\sum_{l=0}^{m} h_n^l L_0^l f(z_0,\theta^*) \\
&=
\sum_{\substack{\len(W)\le m+1\\ \len_M(W)\ge1}}
Wf(z_0,\theta^*)\,I_{n,j}^W
+
I_{n,j}^{L^{m+1}}\!\big(L^{m+1}f(Z,\theta^*)\big)
+
\sum_{\substack{\len(W)=m+1\\ \len_M(W)\ge1}}
I_{n,j}^{W}\!\big(\Delta^n Wf(Z,\theta^*)\big).
\end{aligned}\label{eq:ito-taylor-induction}
\end{equation}
Taking $m=k$ gives \eqref{eq:ito-taylor-word-form}.

\step{Base case: $m=0$}
By It\^o's formula on $[t_0,t_1]$,
\[
f(Z_{t_1})-f(z_0)
=
I_{n,j}^{L}\big(Lf(Z,\theta^*)\big)+I_{n,j}^{M}\big(Mf(Z,\theta^*)\big).
\]
Freezing the $M$-term at $t_0$, we obtain
\[
I_{n,j}^{M}\big(Mf(Z,\theta^*)\big)
=
Mf(z_0,\theta^*)\,I_{n,j}^{M}
+
I_{n,j}^{M}\big(\Delta^n Mf(Z,\theta^*)\big).
\]
Hence
\[
f(Z_{t_1})-f(z_0)
=
Mf(z_0,\theta^*)\,I_{n,j}^{M}
+
I_{n,j}^{L}\big(Lf(Z,\theta^*)\big)
+
I_{n,j}^{M}\big(\Delta^n Mf(Z,\theta^*)\big),
\]
which is exactly \eqref{eq:ito-taylor-induction} for $m=0$.

\step{Induction step}
Assume that \eqref{eq:ito-taylor-induction} holds for some $m\in\{0,\ldots,k-1\}$.
We first expand the pure-$L$ remainder:
\begin{align}
I_{n,j}^{L^{m+1}}\!\big(L^{m+1}f(Z,\theta^*)\big)
&=
h_n^{m+1}L_0^{m+1}f(z_0,\theta^*)
+
I_{n,j}^{L^{m+1}}\!\big(\Delta^n L^{m+1}f(Z,\theta^*)\big). \label{eq:pure-lsplit}
\end{align}

Next, using It\^o's formula, we obtain
\begin{align}
\begin{aligned}
    I_{n,j}^{L^{m+1}}\!\big(\Delta^n L^{m+1}f(Z,\theta^*)\big)
&=
I_{n,j}^{L^{m+2}}\!\big(L^{m+2}f(Z,\theta^*)\big)
+
I_{n,j}^{ML^{m+1}}\!\big(ML^{m+1}f(Z,\theta^*)\big),
\\
I_{n,j}^{W}\!\big(\Delta^n Wf(Z,\theta^*)\big)
&=
I_{n,j}^{LW}\!\big(LWf(Z,\theta^*)\big)
+
I_{n,j}^{MW}\!\big(MWf(Z,\theta^*)\big)
\end{aligned}
\label{eq:word-concatenation}
\end{align}
for every word $W$ with $\len(W)=m+1$ and $\len_M(W)\ge1$.

For every word $W'$ of length $m+2$ with $\len_M(W')\ge1$, we now freeze the integrand at $t_0$:
\[
I_{n,j}^{W'}\!\big(W'f(Z,\theta^*)\big)
=
W'f(z_0,\theta^*)\,I_{n,j}^{W'}
+
I_{n,j}^{W'}\!\big(\Delta^n W'f(Z,\theta^*)\big).
\]
Substituting \eqref{eq:word-concatenation} into the induction hypothesis
\eqref{eq:ito-taylor-induction}, and collecting the resulting terms, we obtain
\begin{align}
\MoveEqLeft    f(Z_{t_1})-\sum_{l=0}^{m+1} h_n^l L_0^l f(z_0,\theta^*)
=\\ &
\sum_{\substack{\len(W)\le m+2\\ \len_M(W)\ge1}}
Wf(z_0,\theta^*)\,I_{n,j}^W
+
I_{n,j}^{L^{m+2}}\!\big(L^{m+2}f(Z,\theta^*)\big)
+
\sum_{\substack{\len(W)=m+2\\ \len_M(W)\ge1}}
I_{n,j}^{W}\!\big(\Delta^n Wf(Z,\theta^*)\big),
\end{align}
which is exactly \eqref{eq:ito-taylor-induction} with $m$ replaced by $m+1$.

The induction is complete.
\end{proof}

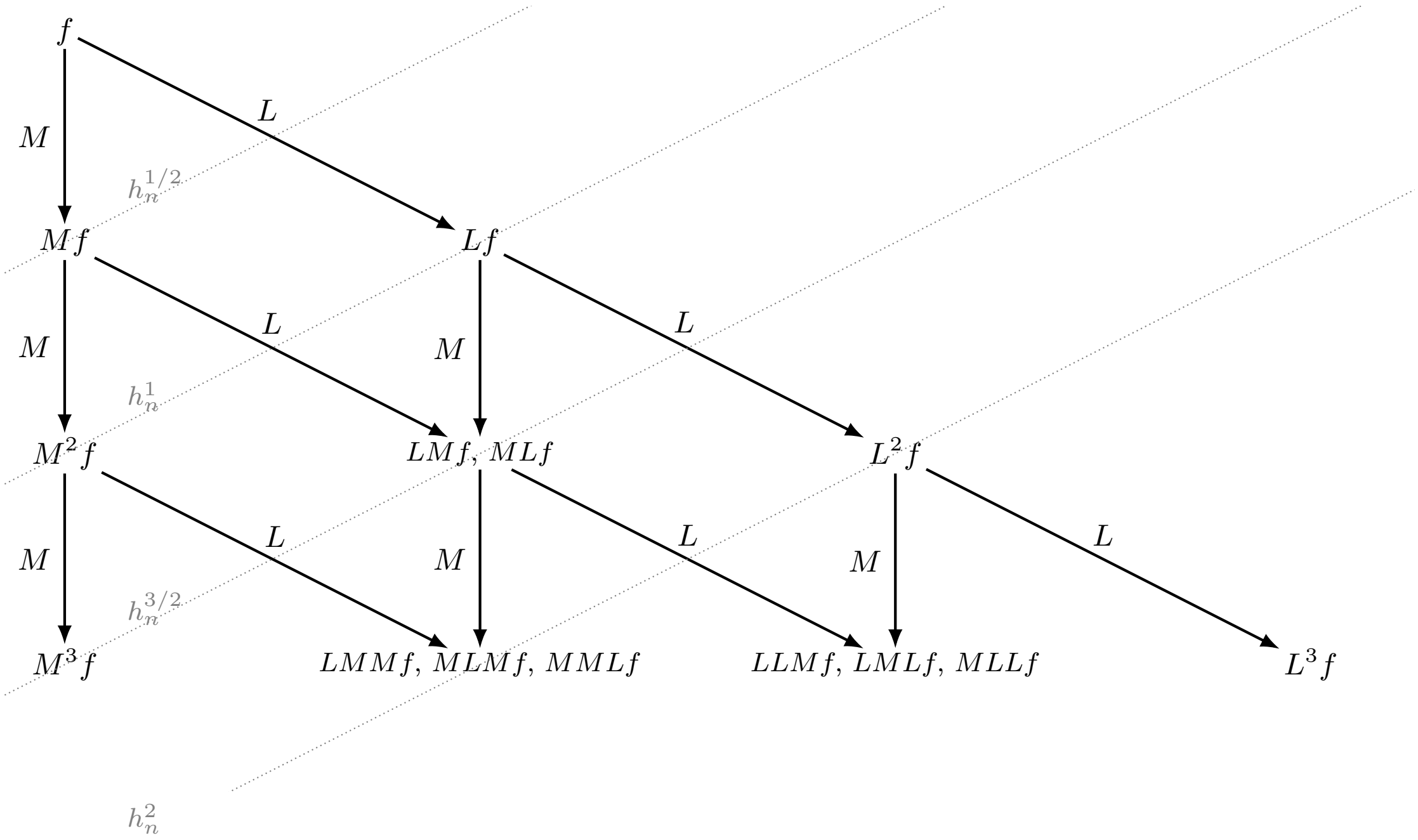
\begin{figure}[H]
\centering
\begin{tikzpicture}[x=25mm,y=22mm, font=\footnotesize]
\pgfmathsetmacro{\dxL}{1.732} %
\tikzset{
  op/.style={inner sep=1.0pt, align=center},
  opT/.style={inner sep=1pt, align=center, font=\scriptsize, text width=39mm},
  edge/.style={-{Latex[length=2mm]}, thick},
  ordline/.style={densely dotted, gray},
}

\node[op] (f)   at (0,0) {$f$};
\node[op] (Mf)  at (0,-1) {$Mf$};
\node[op] (Lf)  at ({\dxL},-1) {$Lf$};
\node[op] (MMf) at (0,-2) {$M^2f$};
\node[opT] (LMf) at ({\dxL},-2) {%
  $LMf,\,MLf$};
\node[op] (LLf) at ({2*\dxL},-2) {$L^2f$};
\node[op]  (MMMf) at (0,-3) {$M^3f$};
\node[opT] (LMMf) at ({\dxL},-3) {%
  $LMMf,\,MLMf,\,MMLf$};
\node[opT] (LLMf) at ({2*\dxL},-3) {%
  $LLMf,\,LMLf,\,MLLf$};
\node[op]  (LLLf) at ({3*\dxL},-3) {$L^3f$};

\draw[edge] (f)  -- node[left]  {$M$} (Mf);
\draw[edge] (f)  -- node[above] {$L$} (Lf);
\draw[edge] (Mf) -- node[left]  {$M$} (MMf);
\draw[edge] (Mf) -- node[above] {$L$} (LMf);
\draw[edge] (Lf) -- node[left]  {$M$} (LMf);
\draw[edge] (Lf) -- node[above] {$L$} (LLf);
\draw[edge] (MMf) -- node[left]  {$M$} (MMMf);
\draw[edge] (MMf) -- node[above] {$L$} (LMMf);
\draw[edge] (LMf) -- node[left]  {$M$} (LMMf);
\draw[edge] (LMf) -- node[above] {$L$} (LLMf);
\draw[edge] (LLf) -- node[left]  {$M$} (LLMf);
\draw[edge] (LLf) -- node[above] {$L$} (LLLf);

\pgfmathsetmacro{\xmin}{-0.25}
\pgfmathsetmacro{\xmax}{3.25*\dxL}
\begin{scope}
  \clip (\xmin,-3.6) rectangle (\xmax,0.12);
  \foreach \c in {1,2,3,4}{
    \pgfmathsetmacro{\yA}{\xmin/\dxL - \c}
    \pgfmathsetmacro{\yB}{\xmax/\dxL - \c}
    \draw[ordline] (\xmin,\yA) -- (\xmax,\yB);
  }
\end{scope}
\pgfmathsetmacro{\xlab}{0.12*\dxL} \node[gray, font=\scriptsize, anchor=west] at (\xlab, \xlab/\dxL - 1 + 0.15) {$h_n^{1/2}$}; \node[gray, font=\scriptsize, anchor=west] at (\xlab, \xlab/\dxL - 2 + 0.15) {$h_n^{1}$}; \node[gray, font=\scriptsize, anchor=west] at (\xlab, \xlab/\dxL - 3 + 0.15) {$h_n^{3/2}$}; \node[gray, font=\scriptsize, anchor=west] at (\xlab, \xlab/\dxL - 4 + 0.15) {$h_n^{2}$};

\end{tikzpicture}
\caption{\label{fig:word-lattice-ito-taylor}
Illustration of the expansion in Lemma \ref{lem:ito-taylor-one-step} with $k = 2$.
Each node lists the coefficients $Wf$ for words $W$ with the same numbers of $L$'s and $M$'s.
A slanted edge corresponds to applying $L$ (a $dt$-integration), and a vertical edge corresponds to applying $M$ (a $dw$-integration).
The dotted lines indicate the scaling $I_{n,j}^W=O\!\big(h_n^{\ord(W)}\big)$ with $\ord(W)=\len_L(W)+\tfrac12\len_M(W)$.
The remainder terms are given explicitly in \eqref{eq:ito-taylor-word-form}.
}
\end{figure}

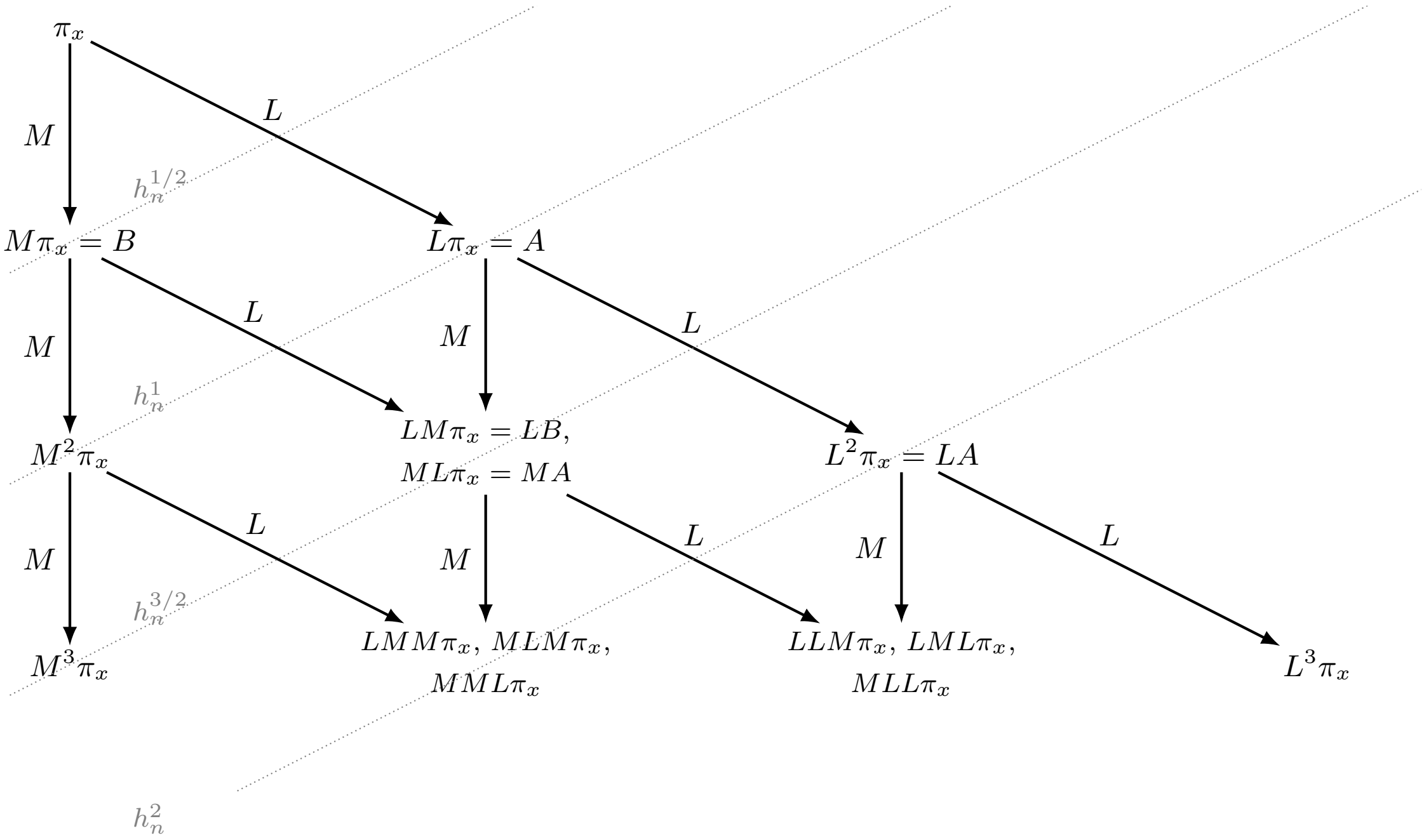
\begin{figure}[H]
\centering
\begin{tikzpicture}[x=25mm,y=22mm, font=\footnotesize]
\pgfmathsetmacro{\dxL}{1.732} %

\tikzset{
  op/.style={inner sep=1.0pt, align=center},
  opT/.style={inner sep=1pt, align=center, font=\scriptsize, text width=39mm},
  edge/.style={-{Latex[length=2mm]}, thick},
  ordline/.style={densely dotted, gray},
}

\node[op] (f)   at (0,0) {$\pi_x$};

\node[op] (Mf)  at (0,-1) {$M\pi_x=B$};
\node[op] (Lf)  at ({\dxL},-1) {$L\pi_x=A$};

\node[op]  (MMf) at (0,-2) {$M^2\pi_x$};
\node[opT] (LMf) at ({\dxL},-2) {%
  $\begin{aligned}LM\pi_x&=LB,\\ML\pi_x&=MA\end{aligned}$};
\node[op]  (LLf) at ({2*\dxL},-2) {$L^2\pi_x=LA$};

\node[op]  (MMMf) at (0,-3) {$M^3\pi_x$};
\node[opT] (LMMf) at ({\dxL},-3) {%
  $\begin{gathered}LMM\pi_x,\,MLM\pi_x,\\MML\pi_x\end{gathered}$};
\node[opT] (LLMf) at ({2*\dxL},-3) {%
  $\begin{gathered}LLM\pi_x,\,LML\pi_x,\\MLL\pi_x\end{gathered}$};
\node[op]  (LLLf) at ({3*\dxL},-3) {$L^3\pi_x$};

\draw[edge] (f)  -- node[left]  {$M$} (Mf);
\draw[edge] (f)  -- node[above] {$L$} (Lf);

\draw[edge] (Mf) -- node[left]  {$M$} (MMf);
\draw[edge] (Mf) -- node[above] {$L$} (LMf);

\draw[edge] (Lf) -- node[left]  {$M$} (LMf);
\draw[edge] (Lf) -- node[above] {$L$} (LLf);

\draw[edge] (MMf) -- node[left]  {$M$} (MMMf);
\draw[edge] (MMf) -- node[above] {$L$} (LMMf);

\draw[edge] (LMf) -- node[left]  {$M$} (LMMf);
\draw[edge] (LMf) -- node[above] {$L$} (LLMf);

\draw[edge] (LLf) -- node[left]  {$M$} (LLMf);
\draw[edge] (LLf) -- node[above] {$L$} (LLLf);

\pgfmathsetmacro{\xmin}{-0.25}
\pgfmathsetmacro{\xmax}{3.25*\dxL}
\begin{scope}
  \clip (\xmin,-3.6) rectangle (\xmax,0.12);
  \foreach \c in {1,2,3,4}{
    \pgfmathsetmacro{\yA}{\xmin/\dxL - \c}
    \pgfmathsetmacro{\yB}{\xmax/\dxL - \c}
    \draw[ordline] (\xmin,\yA) -- (\xmax,\yB);
  }
\end{scope}

\pgfmathsetmacro{\xlab}{0.12*\dxL}
\node[gray, font=\scriptsize, anchor=west] at (\xlab, \xlab/\dxL - 1 + 0.15) {$h_n^{1/2}$};
\node[gray, font=\scriptsize, anchor=west] at (\xlab, \xlab/\dxL - 2 + 0.15) {$h_n^{1}$};
\node[gray, font=\scriptsize, anchor=west] at (\xlab, \xlab/\dxL - 3 + 0.15) {$h_n^{3/2}$};
\node[gray, font=\scriptsize, anchor=west] at (\xlab, \xlab/\dxL - 4 + 0.15) {$h_n^{2}$};

\end{tikzpicture}
\caption{$f=\pi_x$ case.}
\label{fig:word-lattice-pi-x}
\end{figure}

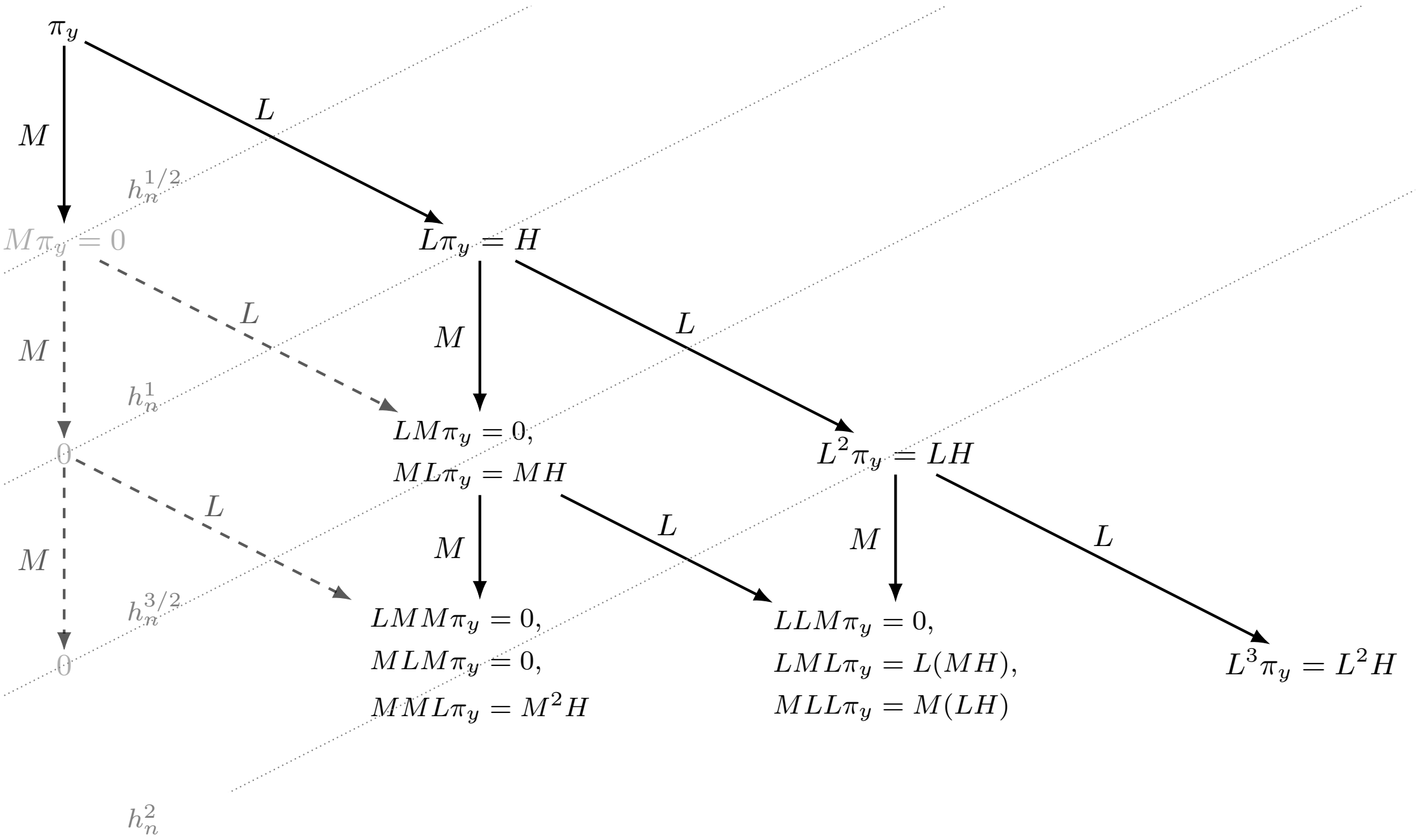
\begin{figure}[H]
\centering
\begin{tikzpicture}[x=25mm,y=22mm, font=\footnotesize]
\pgfmathsetmacro{\dxL}{1.732} %

\tikzset{
  op/.style={inner sep=1.0pt, align=center},
  opT/.style={inner sep=1pt, align=center, font=\scriptsize, text width=39mm},
  dead/.style={inner sep=1.0pt, align=center, text=gray, opacity=.65},
  deadT/.style={inner sep=0.6pt, align=center, font=\tiny, text width=24mm, text=gray, opacity=.65},
  edge/.style={-{Latex[length=2mm]}, thick},
  dege/.style={-{Latex[length=2mm]}, thick, dashed, opacity=.65},
  ordline/.style={densely dotted, gray},
}

\node[op] (f)   at (0,0) {$\pi_y$};

\node[dead] (Mf)  at (0,-1) {$M\pi_y=0$};
\node[op]   (Lf)  at ({\dxL},-1) {$L\pi_y=H$};

\node[dead] (MMf) at (0,-2) {$0$};
\node[opT]  (LMf) at ({\dxL},-2) {%
  $\begin{aligned}LM\pi_y&=0,\\ML\pi_y&=MH\end{aligned}$};
\node[op]   (LLf) at ({2*\dxL},-2) {$L^2\pi_y=LH$};

\node[dead]  (MMMf) at (0,-3) {$0$};
\node[opT]   (LMMf) at ({\dxL},-3) {%
  $\begin{aligned}LMM\pi_y&=0,\\MLM\pi_y&=0,\\MML\pi_y&=M^2H\end{aligned}$};
\node[opT] (LLMf) at ({2*\dxL},-3) {%
  $\begin{aligned}LLM\pi_y&=0,\\LML\pi_y&=L(MH),\\MLL\pi_y&=M(LH)\end{aligned}$};
\node[op]    (LLLf) at ({3*\dxL},-3) {$L^3\pi_y=L^2H$};

\draw[edge] (f)  -- node[left]  {$M$} (Mf);
\draw[edge] (f)  -- node[above] {$L$} (Lf);

\draw[dege] (Mf) -- node[left]  {$M$} (MMf);
\draw[dege] (Mf) -- node[above] {$L$} (LMf);

\draw[edge] (Lf) -- node[left]  {$M$} (LMf);
\draw[edge] (Lf) -- node[above] {$L$} (LLf);

\draw[dege] (MMf) -- node[left]  {$M$} (MMMf);
\draw[dege] (MMf) -- node[above] {$L$} (LMMf);

\draw[edge] (LMf) -- node[left]  {$M$} (LMMf);
\draw[edge] (LMf) -- node[above] {$L$} (LLMf);

\draw[edge] (LLf) -- node[left]  {$M$} (LLMf);
\draw[edge] (LLf) -- node[above] {$L$} (LLLf);

\pgfmathsetmacro{\xmin}{-0.25}
\pgfmathsetmacro{\xmax}{3.25*\dxL}
\begin{scope}
  \clip (\xmin,-3.6) rectangle (\xmax,0.12);
  \foreach \c in {1,2,3,4}{
    \pgfmathsetmacro{\yA}{\xmin/\dxL - \c}
    \pgfmathsetmacro{\yB}{\xmax/\dxL - \c}
    \draw[ordline] (\xmin,\yA) -- (\xmax,\yB);
  }
\end{scope}

\pgfmathsetmacro{\xlab}{0.12*\dxL}
\node[gray, font=\scriptsize, anchor=west] at (\xlab, \xlab/\dxL - 1 + 0.15) {$h_n^{1/2}$};
\node[gray, font=\scriptsize, anchor=west] at (\xlab, \xlab/\dxL - 2 + 0.15) {$h_n^{1}$};
\node[gray, font=\scriptsize, anchor=west] at (\xlab, \xlab/\dxL - 3 + 0.15) {$h_n^{3/2}$};
\node[gray, font=\scriptsize, anchor=west] at (\xlab, \xlab/\dxL - 4 + 0.15) {$h_n^{2}$};

\end{tikzpicture}
\caption{$f=\pi_y$ case. Note $M\pi_y=0$ and hence words ending in $M$ give zero when applied to $\pi_y$.}
\label{fig:word-lattice-pi-y}
\end{figure}

Figure~\ref{fig:word-lattice-ito-taylor} shows the coefficients $Wf$ in \eqref{eq:ito-taylor-word-form} for $k=2$.
For the $X$-component, the leading stochastic term is of order $h_n^{1/2}$, with coefficient $M\pi_x=B$ (Figure~\ref{fig:word-lattice-pi-x}).
For the $Y$-component, $M\pi_y=0$, and the leading stochastic term is of order $h_n^{3/2}$, with coefficient $ML\pi_y=MH$ (Figure~\ref{fig:word-lattice-pi-y}).

Recall \eqref{def:dk}, \eqref{def:dkbar}:
\begin{align}
    \mathcal{D}_{n,j}^k(\theta^*)  & = \mathcal{D}_{n,j}^k(\theta_2^*,\theta_3^*,\theta^*) \\ & =  \begin{pmatrix}
h_n^{-1/2}\Big(X_{n,j}-\sum_{l=0}^{k}h_n^{l}(L_0^{l}\pi_x)_{n,j-1}(\theta^*)\Big)\\
h_n^{-3/2}\Big(Y_{n,j}-\sum_{l=0}^{k+1}h_n^{l}(L_0^{l}\pi_y)_{n,j-1}(\theta^*)\Big)
\end{pmatrix}.
\end{align}
For $k =0, \cdots,k_0$, let
\begin{align}
     \mathcal{M}^{k} _{n,j}(z,\theta) &:=  \begin{pmatrix}
        \mathcal{M}^{k,x}_{n,j}(z,\theta) \\ \mathcal{M}_{n,j}^{k,y}(z,\theta)
    \end{pmatrix} \\ & := \begin{pmatrix}
        h_n^{-1/2}
              \sum_{\substack{\len(W) \leq k +1\\ \len_M(W) \geq 1}} W\pi_x(z,\theta) \cdot I^W_{n,j}   \\ h_n^{-3/2} \sum_{\substack{ \len(W) \leq k+2  \\ \len_M(W) \geq 1, \len_L(W) \ge 1 }}W\pi_y(z,\theta)\cdot I_{n,j}^W
        \end{pmatrix},
        \\ \mathcal{M}_{n,j}^{k} (\theta)& :=\begin{pmatrix}
        \mathcal{M}^{k,x}_{n,j}(\theta) \\ \mathcal{M}_{n,j}^{k,y}(\theta)
    \end{pmatrix}\\ & :=  \mathcal{M}_{n,j}^{k} (Z_{n,j-1},\theta),  \\       \mathcal{R}^{L,k} _{n,j}  & := \begin{pmatrix}
        \mathcal{R}_{n,j}^{L,k,x}  \\ \mathcal{R}_{n,j}^{L,k,y}
    \end{pmatrix}\\ &:= \begin{pmatrix}
\begin{aligned}
    h_n^{-1/2}  I_{n,j}^{L^{k+1}}(L^{k+1} \pi_x(Z,\theta^*))
\end{aligned}    \\
\begin{aligned}
    h_n^{-3/2}
I_{n,j}^{L^{k+2 }}( L^{k+2}\pi_{y}(Z,\theta^*))
\end{aligned}
    \end{pmatrix} \\
              \mathcal{R}^{M,k} _{n,j}  & := \begin{pmatrix}
        \mathcal{R}_{n,j}^{M,k,x}  \\ \mathcal{R}_{n,j}^{M,k,y}
    \end{pmatrix}\\ &:= \begin{pmatrix}
\begin{aligned}
    h_n^{-1/2}\sum_{\substack{\len(W) = k+1 \\ \len_M(W) \geq 1}} I_{n,j}^{W}\big(\Delta^n W \pi_x(Z ,\theta^*)\big)
\end{aligned}    \\
\begin{aligned}
    h_n^{-3/2}   \sum_{\substack{ \len(W) = k +2 \\ \len_M(W)\geq 1 , \len_L(W) \ge 1 }}I_{n,j}^{W}\big(\Delta^n W\pi_y(Z ,\theta^*)\big)
\end{aligned}
    \end{pmatrix}\\ \mathcal{R}_{n,j}^{k} &  : = \begin{pmatrix}
        \mathcal{R}_{n,j}^{k,x}  \\ \mathcal{R}_{n,j}^{k,y}
    \end{pmatrix} \\ & =  \mathcal{R}^{L,k}_{n,j} + \mathcal{R}^{M,k}_{n,j}
\end{align}
Lemma \ref{lem:word-derivative-regularity} ensures the above definitions. Apply Lemma~\ref{lem:ito-taylor-one-step} (componentwise) to $f=\pi_x$ with parameter $k =0,\cdots,k_0$, and multiply both sides of \eqref{eq:ito-taylor-word-form} by $h_n^{-1/2}$:
\[
h_n^{-1/2}\Big(X_{n,j}-\sum_{l=0}^{k}h_n^{l}\,(L_0^{l}\pi_x)_{n,j-1}(\theta^*)\Big) = \mathcal M_{n,j}^{k,x}(\theta^*)\;+\;\mathcal R_{n,j}^{k,x}.
\]
Similarly, apply Lemma~\ref{lem:ito-taylor-one-step} to $f=\pi_y$ with parameter $k+1$, and multiply both sides of \eqref{eq:ito-taylor-word-form} by $h_n^{-3/2}$. Since $M\pi_y=0$, every word $W$ with $\len_L(W)=0$ satisfies $W\pi_y=0$. Hence, in the $y$-component, we may restrict the summation to words satisfying $\len_L(W)\ge1$. This yields the following equation:
\[
h_n^{-3/2}\Big(Y_{n,j}-\sum_{l=0}^{k+1}h_n^{l}\,(L_0^{l}\pi_y)_{n,j-1}(\theta^*)\Big)
=
\mathcal M_{n,j}^{k,y}(\theta^*)+\mathcal R_{n,j}^{k,y}.
\]
Stacking the two components gives
\begin{align}
    \mathcal D_{n,j}^{k}(\theta^*)=\mathcal M_{n,j}^{k}(\theta^*)+\mathcal R_{n,j}^{k}. \label{eq:normalized-increment-decomposition}
\end{align}
\begin{lemma}\label{lem:word-combinatorics}
For each $n\in\mathbb N$, let $\Phi^n=\{\Phi^n_t\}_{t\ge0}$ be a progressively measurable process with values in $\mathbb R^m\otimes(\mathbb R^r)^{\otimes\len_M(W)}$ ($m\ge1$).
Suppose that for some deterministic $\alpha_n\ge0$,
\begin{align}
    \Phi_t^{n} = {O}_{{t,n}}(\alpha_{n}).
\end{align}
    \begin{enumerate}[label = (\roman*)]
        \item For a word $W$, $
            I^W_{n,j} (\Phi^n) = O_{n,j}( \alpha_n h_n^{\ord(W)} )
$.
        \item \label{item:word-combinatorics-condition} For words $W_1,W_2$,\begin{align}
      \MoveEqLeft       E_{n,j-1} [I^{W_1}_{n,j} \otimes I^{W_2}_{n,j}(\Phi^n) ] \\ & = \begin{cases}
         O_{n,j} (\alpha_n h_n^{\ord(W_1) + \ord(W_2)}) & (\len_M(W_1) \geq  \len_M(W_2)) \\ 0 & (\text{otherwise})
            \end{cases}
        \end{align}
        \item There exists $c(W_1,W_2)$ depending only on words $W_1,W_2$ such that \\$E_{n,j-1}[I^{W_1}_{n,j} \otimes I^{W_2}_{n,j}] = h_n^{\ord(W_1) + \ord(W_2)} \delta_{\len_M(W_1),\len_{M}(W_2) }c(W_1,W_2) $.
    \end{enumerate}
\end{lemma}
\begin{proof}
\step{(i)}By Lemma~\ref{lem:uniform-difference}(i),
    \begin{align}
      \sum_{j = 1}^\infty  \int_{t_{n,j-1} }^{t} \Phi_s^n \, ds 1_{(t_{n,j-1} ,t_{n,j} ]}(t) = O_{n,t}(\alpha_n h_n),\\ \sum_{j = 1}^\infty  \int_{t_{n,j-1} }^{t} \Phi_s^n \, dw_s 1_{(t_{n,j-1} ,t_{n,j}]}(t) = O_{n,t}(\alpha_n h_n^{1/2}).
    \end{align}
The desired result then follows by mathematical induction.

\step{(ii)} For a word $W = W_1 W_2 \cdots W_{\len(W)} $, let $l^W_1,  \cdots, l^W_{\len_L(W)}$ and $m^W_1, \cdots, m^W_{\len_M(W)}$ list the indices $i$ where $W_i = L$ and $W_i = M$, respectively. For example, consider a word $W = LMLMMMLLLMM$. In this case: The sequence $l^W_1,  \cdots, l^W_{\len_L(W)}$ represents the positions where $L$ appears, which are ${1, 3, 7, 8, 9}$. Similarly, the sequence $m^W_1, \cdots, m^W_{\len_M(W)}$ represents the positions where $M$ appears, which are ${2, 4, 5, 6, 10, 11}$.

To simplify, we prove the case where $r = 1, m = 1$. Then, $I_{n,j}^W = I_{n,j}^W \boldsymbol{1}$, where $\boldsymbol{1}$ denotes the constant function identically equal to 1.
Fix $n$ and write $\Phi=\Phi^n$. For a word $W$, stochastic Fubini gives
\begin{align}
    I_{n,j}^{W} (\Phi) &=  \int_{t_{n,j-1} }^{t_{n,j}}\cdots\int_{t_{n,j-1} }^{s_{2}}\Phi_{s_1}  ds_{1}^{W_1}  \cdots  ds_l^{W_l} \\ & = \int_{t_{n,j-1} }^{t_{n,j}}\cdots \int_{t_{n,j-1} }^{s_{m^W_3} }\int_{t_{n,j-1} }^{s_{m^W_2} } \Phi^W_{s_{m^W_1 },s_{m^W_2 },\cdots,s_{m^W_{\len_M(W)} } } dw_{s_{m^W_1}} d w_{s_{m^W_2}} \cdots dw_{s_{m^W_{\len_M(W)} }},
\end{align}
where
\begin{align}
\Phi^W_{s_{m^W_1 },s_{m^W_2 },\cdots,s_{m^W_{\len_M(W)} } }    =  \int_{[t_{n,j-1},t_{n,j}]^{\len_L(W) } }\Phi_{s_1} 1_{ \{t_{n,j-1} \leq  s_1 \leq s_2 \leq \cdots \leq s_l \leq t_{n,j}\} }  ds_{l^W_1} \cdots ds_{l^W_{\len_L(W) } }.
\end{align}
In particular, $\boldsymbol{1}^W_{s_{m^W_1 },s_{m^W_2 },\cdots,s_{m^W_{\len_M(W)} } }  $ is a deterministic function. We write $l_1 := \len_M(W_1)  $ and $l_2 := \len_M(W_2)$ respectively. Then, when $l_1 <l_2$, by the It\^{o} isometry,
\begin{align}
& E_{n,j-1}[I_{n,j}^{W_1} \cdot I_{n,j}^{W_2} (\Phi^n) ] \notag \\
&= E_{n,j-1}\Bigg[\int_{t_{n,j-1} }^{t_{n,j}} {\scriptstyle\cdots} \int_{t_{n,j-1} }^{s_{l_2 - l_1 +2} } \Bigg(\boldsymbol{1}^{W_1} _{\scriptstyle s_{l_2 - l_1 +1} ,\cdots,s_{l_2} }
    \int_{t_{n,j-1} }^{s_{l_2 - l_1  +1} }{\scriptstyle\cdots} \int_{t_{n,j-1} }^{s_{2 } }
    \Phi^{W_2}_{\scriptscriptstyle s_1,\cdots,s_{l_2} }
    d w_1 {\scriptstyle\cdots} d  w_{l_2 - l_1 } \Bigg) \notag \\
& \hspace{2cm} ds_{l_2  - l_1 +1} {\scriptstyle\cdots} ds_{l_2} \Bigg] \notag \\
&= \int_{t_{n,j-1} }^{t_{n,j}}{\scriptstyle\cdots} \int_{t_{n,j-1} }^{s_{l_2 - l_1 +2} }
    \Bigg(\boldsymbol{1}^{W_1} _{\scriptstyle s_{l_2 - l_1 +1} ,\cdots,s_{l_2} }
    E_{n,j-1}\Bigg[\int_{t_{n,j-1} }^{s_{l_2 - l_1  +1} }{\scriptstyle\cdots} \int_{t_{n,j-1} }^{s_{2 }}
    \Phi^{W_2}_{\scriptscriptstyle s_1,\cdots,s_{l_2} }
    d w_1 {\scriptstyle\cdots} d  w_{l_2 - l_1 } \Bigg]\Bigg) \notag \\
& \hspace{2cm} ds_{l_2  - l_1 +1}{\scriptstyle\cdots} ds_{l_2}   \notag \\
&= 0.
\end{align}
When $l_1 \geq l_2$, the conclusion follows from part (i).

\step{(iii)} We prove the case where $r = 1$ using the same notation in the proof of part (ii). The same calculation applies componentwise for $r>1$. When $l_1 \ne l_2 $, $c(W_1,W_2) = 0$. Furthermore, when $l_1=l_2\ge1$,
\begin{align}
    c(W_1,W_2) = h_n^{-\ord(W_1)-\ord(W_2)} \int_{t_{n,j-1}}^{t_{n,j}} \cdots \int_{t_{n,j-1} }^{s_2}  \boldsymbol{1}^{W_1} _{s_1,\cdots, s_{l_1} }\boldsymbol{1}^{W_2} _{s_1,\cdots, s_{l_2} } ds_1 \cdots ds_{l_1}
\end{align}
by the It\^o isometry.
For any two words $W_i=(W_{i,1},\ldots,W_{i,k_i})$, $i=1,2$, we have
\[
\begin{aligned}
c(W_1,W_2)
&=h_n^{-\ord(W_1)-\ord(W_2)}
  E_{n,j-1}\!\left[I_{n,j}^{W_1} I_{n,j}^{W_2}\right]\\
&=E\!\left[
  \left(\int_{0<u_1<\cdots<u_{k_1}<1}
    du_1^{W_{1,1}}\cdots du_{k_1}^{W_{1,k_1}}\right)
  \left(\int_{0<v_1<\cdots<v_{k_2}<1}
    dv_1^{W_{2,1}}\cdots dv_{k_2}^{W_{2,k_2}}\right)
  \right].
\end{aligned}
\]
The last equality follows by substituting $s=t_{n,j-1}+h_nu$ in the time integrals.
\end{proof}
\paragraph{Formal and evaluated covariance coefficients.}
We distinguish the following formal polynomials and their evaluations.

First, $\mathscr T^l,\mathscr U^l,\mathscr S^l$ (defined in \eqref{eq:tu-formal-polynomials}) and $\tilde{\mathscr S}^l$ (defined below in \eqref{def:tilde-s}) are \emph{formal} matrix-valued polynomials in the formal symbols
$\{\partial_z^r A,\partial_z^r B,\partial_z^r H\}_{r\ge0}$.

Second, for the original model, we obtain the corresponding \emph{evaluated} objects
$T^l(z,\theta), U^l(z,\theta), S^l(z,\theta)$ (defined in the text below \eqref{eq:tu-formal-polynomials}) and
$\tilde S^l(z,\theta)$ (defined in the text below \eqref{def:tilde-s}) by substituting the actual derivatives of $A,B,H$ at $(z,\theta)$.

Third, for an auxiliary smooth model $(A^\circ,B^\circ,H^\circ)$ (defined below), we similarly define
$T_\circ^l(z),U_\circ^l(z),S_\circ^l(z)$ and $\tilde S_\circ^l(z)$.

The role of these objects is as follows: $\tilde S^l$ is introduced from the conditional covariance expansion of the actual increment,
whereas $S^l$ is defined algebraically from the formal expressions $\mathscr S^l$.
The auxiliary smooth model is used to prove $\mathscr{S}^l = \tilde{\mathscr{S}}^l $ and as a result, $S^l = \tilde{S}^l $ for $l =0,\cdots,k_0$.

\[
\begin{array}{c|c|c}
\text{level} & \text{original model} & \text{auxiliary model} \\
\hline
\text{formal} & \mathscr T^l,\mathscr U^l,\mathscr S^l,\tilde{\mathscr S}^l & \text{same formal objects} \\
\text{evaluated} & T^l,U^l,S^l,\tilde S^l & T_\circ^l,U_\circ^l,S_\circ^l,\tilde S_\circ^l
\end{array}
\]

Recall that, for $l=-3,-2,\ldots,k_0$, the objects
$\mathscr T^l,\mathscr U^l,\mathscr S^l$ are formal matrix-valued polynomials
in the formal variables
\[
\{\partial_z^{r}A,\partial_z^{r}B,\partial_z^{r}H\}_{r\ge0}
\]
(and $z=(x,y)$), introduced earlier in \eqref{eq:tu-formal-polynomials}.
For the original model, the evaluated objects
$T^l(z,\theta),U^l(z,\theta)$ and $S^l(z,\theta)$ are obtained by evaluating the formal polynomials
$\mathscr T^l,\mathscr U^l$ and $\mathscr{S}^l $, respectively, at
\[
 \partial_z^{r}A(z,\theta),\qquad
 \partial_z^{r}B(z,\theta),\qquad
 \partial_z^{r}H(z,\theta),
\]
together with $z$, \emph{with the convention that any derivative not required to exist by Assumption~[A4] is set to $0$.}

Next, let $\tilde{\mathscr S}^l$ $(l\ge0)$ be the formal matrix-valued polynomials defined through
\begin{align}
    E_{n,j-1}\!\left[(\mathcal M_{n,j}^{k_0})^{\otimes2}(z,\theta)\right]
=
\sum_{l=0}^\infty h_n^l\,\tilde{\mathscr S}^l .\label{def:tilde-s}
\end{align}
By Lemma~\ref{lem:word-combinatorics}(iii), each coefficient $\tilde{\mathscr S}^l$ is explicitly computable.
We define $\tilde S^l(z,\theta)$ by the literal evaluation of the formal polynomial $\tilde{\mathscr{S}}^l$ at
\[
 \partial_z^{r}A(z,\theta),\qquad
\partial_z^{r}B(z,\theta),\qquad
\partial_z^{r}H(z,\theta),
\qquad (r\ge0),
\]
using the derivatives provided by Assumption~[A4]. In particular, every derivative that actually appears in $\tilde{\mathscr S}^l$
is guaranteed to exist by Assumption~[A4]. Moreover, $\tilde S^l\in C_\uparrow^{0,3}$ and $\tilde S^l=0$ for all sufficiently large $l$.

\paragraph{Auxiliary smooth model.}
Let
\[
A^\circ \in C_c^\infty(\mathbb{R}^{d_z}; \mathbb{R}^{d_x}),\qquad
B^\circ \in C_c^\infty(\mathbb{R}^{d_z}; \mathbb{R}^{d_x}\otimes \mathbb{R}^r),\qquad
H^\circ \in C_c^\infty(\mathbb{R}^{d_z}; \mathbb{R}^{d_y}),
\]
and let $Z^\circ=(X^\circ,Y^\circ)$ be the unique strong solution of the corresponding auxiliary SDE:
\begin{align}
   dZ^\circ_t =
   \begin{pmatrix}
       dX^\circ_t \\ dY^\circ_t
   \end{pmatrix}
   =
   \begin{pmatrix}
       A^\circ(Z^\circ_t) \\ H^\circ(Z^\circ_t)
   \end{pmatrix}dt
   +
   \begin{pmatrix}
       B^\circ(Z^\circ_t) \\ O
   \end{pmatrix}dw_t,
   \qquad
   Z_0^\circ=z\in\mathbb R^{d_z}.
\end{align}
Since the coefficient functions have compact supports, the solution $Z^\circ$ is bounded. We define the operators $L^\circ$ and $M^\circ$ from $A^\circ,B^\circ,H^\circ$ in the same way as $L$ and $M$, and set
\begin{align}
L_0^{\circ,l} f
:=\begin{cases}
L^{\circ,l} f / l! & (l\ge 0),\\
0 & (l<0).
\end{cases}
\end{align}
For a word $W$ in the alphabet $\{L,M\}$, we write $W^\circ$ for the operator
obtained by replacing each occurrence of $L$ and $M$ in $W$ by $L^\circ$ and $M^\circ$, respectively.
We also define the iterated integrals
\[
I_h^{\circ,W},\qquad I_h^{\circ,W}(\Phi),
\]
on the interval $[0,h]$ in exactly the same way as in the original model, with $L,M,Z$
replaced by $L^\circ,M^\circ,Z^\circ$.

Likewise, $T_\circ^l(z),U_\circ^l(z)$ and $S_\circ^l(z)$ are obtained by evaluating the formal polynomials
$\mathscr T^l,\mathscr U^l$ and $\mathscr S^l$, respectively, at
\[
\partial_z^r A^\circ(z),\qquad \partial_z^r B^\circ(z),\qquad \partial_z^r H^\circ(z)
\qquad (r\ge0),
\]
together with $z$. Similarly, $\tilde S_\circ^l(z)$ is obtained by evaluating the formal polynomial $\tilde{\mathscr S}^l$
under the same substitution.
Since $A^\circ,B^\circ$ and $H^\circ$ are $C_c^\infty$, all derivatives appearing in these evaluations exist.
\emph{In particular, unlike the definition of $S^l(z,\theta)$ for the original model, no derivative is assigned the value $0$ by convention.}

For later use, we record the following Dynkin-type consequence of the It\^o--Taylor expansion for the auxiliary smooth model.
\begin{lemma}\label{lem:dynkin-tu-circ}
For every $q\in\mathbb N\cup\{0\}$ and every smooth function $f$,
\begin{align}\label{eq:dynkin-circ}
E[f(Z_h^\circ)]
=
\sum_{m=0}^{q} h^m L_0^{\circ,m} f(z)
+
O(h^{q+1}).
\end{align}
In particular,
\begin{align}
  & E\left[
  \begin{pmatrix}
      h^{-1/2}X^\circ_h \\
      h^{-3/2}Y^\circ_h
  \end{pmatrix}^{\otimes 2}
  \right]
  = \sum_{l = -3}^{k_0} h^l T_\circ^l(z) + O(h^{k_0+1}),  \label{eq:tcirc-compact}\\
  & \left(
  E\left[
  \begin{pmatrix}
      h^{-1/2}X^\circ_h \\
      h^{-3/2}Y^\circ_h
  \end{pmatrix}
  \right]\right)^{\otimes 2}
  = \sum_{l = -3}^{k_0} h^l U_\circ^l(z) + O(h^{k_0+1}).\label{eq:ucirc-compact}
\end{align}
Hence, by the variance decomposition formula,
\begin{align}\label{eq:variance-decomposition}
E\left[
   \begin{pmatrix}
       h^{-1/2}(X_h^\circ - E[X_h^\circ]) \\
       h^{-3/2}(Y_h^\circ - E[Y_h^\circ])
   \end{pmatrix}^{\otimes 2}
   \right]  =       \sum_{l =-3}^{k_0} h^l S^l_\circ(z)
+ O(h^{k_0+1}).
\end{align}
\end{lemma}
\begin{proof}
Applying Lemma~\ref{lem:ito-taylor-one-step} to the auxiliary model on $[0,h]$
(that is, replacing $L,M,Z,I^W_{n,j},\Delta^n$ there by
$L^\circ,M^\circ,Z^\circ,I_h^{\circ,W},\Delta^\circ$, respectively), we obtain
\begin{align*}
f(Z_h^\circ)
&=
\sum_{m=0}^{q} h^m L_0^{\circ,m} f(z)
+\sum_{\substack{\len(W)\le q+1\\ \len_M(W)\ge1}} (W^\circ f)(z)\cdot I_h^{\circ,W} \\
&\quad
+ I_h^{\circ,L^{q+1}}\big((L^\circ)^{q+1}f(Z^\circ)\big)
+\sum_{\substack{\len(W)=q+1\\ \len_M(W)\ge1}}
I_h^{\circ,W}\big(\Delta^\circ W^\circ f(Z^\circ)\big),
\end{align*}
where
\[
\Delta_t^\circ g(Z^\circ):=g(Z_t^\circ)-g(Z_0^\circ)=g(Z_t^\circ)-g(z).
\]
Taking expectation, every term containing at least one $M^\circ$ vanishes,
since it is an iterated It\^o integral with at least one $dw$-integration. Hence
\[
E[f(Z_h^\circ)]
=
\sum_{m=0}^{q} h^m L_0^{\circ,m} f(z)
+
E\big[I_h^{\circ,L^{q+1}}\big((L^\circ)^{q+1}f(Z^\circ)\big)\big].
\]
Since $A^\circ,B^\circ,H^\circ\in C_c^\infty$, the remainder is $O(h^{q+1})$, and
\eqref{eq:dynkin-circ} follows.

Applying \eqref{eq:dynkin-circ} componentwise to
\[
\pi_x^{\otimes2},\qquad
\pi_x\otimes\pi_y,\qquad
\pi_y\otimes\pi_x,\qquad
\pi_y^{\otimes2},
\]
up to orders $k_0+1$, $k_0+2$, $k_0+2$, and $k_0+3$, respectively, and then multiplying by
$h^{-1},h^{-2},h^{-2},h^{-3}$, we obtain \eqref{eq:tcirc-compact} after collecting equal powers of $h$.
Indeed, for $l = -3, -2,\cdots,k_0$, the coefficient of $h^l$ is exactly
\[
\begin{pmatrix}
L_0^{\circ,l+1}\pi_x^{\otimes2}(z) & L_0^{\circ,l+2}(\pi_x\otimes\pi_y)(z)\\
L_0^{\circ,l+2}(\pi_y\otimes\pi_x)(z) & L_0^{\circ,l+3}\pi_y^{\otimes2}(z)
\end{pmatrix}
=
T_\circ^l(z).
\]

Similarly, applying \eqref{eq:dynkin-circ} to $\pi_x$ and $\pi_y$
up to orders $k_0+2$ and $k_0+3$, respectively, and then taking the tensor square,
we obtain \eqref{eq:ucirc-compact}. Indeed, the coefficient of $h^l$ is exactly
\[
\begin{pmatrix}
\sum_{m_1+m_2=l+1}L_0^{\circ,m_1}\pi_x\otimes L_0^{\circ,m_2}\pi_x &
\sum_{m_1+m_2=l+2}L_0^{\circ,m_1}\pi_x\otimes L_0^{\circ,m_2}\pi_y \\
\sum_{m_1+m_2=l+2}L_0^{\circ,m_1}\pi_y\otimes L_0^{\circ,m_2}\pi_x &
\sum_{m_1+m_2=l+3}L_0^{\circ,m_1}\pi_y\otimes L_0^{\circ,m_2}\pi_y
\end{pmatrix}(z)
=
U_\circ^l(z).
\]
The last claim follows from the variance decomposition formula and the identity
$S_\circ^l=T_\circ^l-U_\circ^l$.
\end{proof}

For $n,j$, set
\begin{align}
\begin{aligned}
\varepsilon_{n,j}^x
&:=h_n^{-1/2}\bigl(X_{n,j}-E_{n,j-1}[X_{n,j}]\bigr),\\
\varepsilon_{n,j}^y
&:=h_n^{-3/2}\bigl(Y_{n,j}-E_{n,j-1}[Y_{n,j}]\bigr),\\
\varepsilon_{n,j}
&:=\begin{pmatrix}
\varepsilon_{n,j}^x\\
\varepsilon_{n,j}^y
\end{pmatrix}.
\end{aligned}
\label{def:epsilon}
\end{align}

\begin{lemma}\label{lem:increment-decomposition}
For $k =0,\cdots,k_0$, the following hold:
\begin{enumerate}[label = (\roman*)]
    \item \begin{align}
     \mathcal{D}_{n,j}^k(\theta^* )  =   \begin{pmatrix}         h_n^{-1/2}(X_{n,j} - E_{n,j-1}[X_{n,j}]) \\ h_n^{-3/2} (Y_{n,j} - E_{n,j-1}[Y_{n,j}])     \end{pmatrix} + O_{n,j}(h_n^{k+1/2}),
    \end{align}
    \item \begin{align}
         \MoveEqLeft \mathcal{D}_{n,j}^{k}(\theta^*) ^{\otimes 2} - \sum_{l =0}^{k} h_n^l S_{n,j-1}^l(\theta^*) \\&=\begin{aligned}[t]
&\begin{pmatrix}         h_n^{-1/2}(X_{n,j} - E_{n,j-1}[X_{n,j}]) \\ h_n^{-3/2} (Y_{n,j} - E_{n,j-1}[Y_{n,j}])     \end{pmatrix}^{\otimes 2} - E_{n,j-1}\left[   \begin{pmatrix}         h_n^{-1/2}(X_{n,j} - E_{n,j-1}[X_{n,j}]) \\ h_n^{-3/2} (Y_{n,j} - E_{n,j-1}[Y_{n,j}])     \end{pmatrix}^{\otimes 2} \right]\\ & +2 E_{n,j-1}[\mathcal{D}_{n,j}^k(\theta^*)] \odot \begin{pmatrix}         h_n^{-1/2}(X_{n,j} - E_{n,j-1}[X_{n,j}]) \\ h_n^{-3/2} (Y_{n,j} - E_{n,j-1}[Y_{n,j}])     \end{pmatrix} \\ & + O_{n,j }(h_n^{(p/2) \wedge (k+1)}),\end{aligned}\end{align}
\item \begin{align}
        \mathscr{S}^k = \tilde{\mathscr{S}}^k, \qquad     S^k = \tilde{S}^k.
    \end{align}
\end{enumerate}
\end{lemma}

\begin{remark}
The normalized increments have the following moment bounds, uniformly for
$0\le k\le k_0$:
\begin{align}
\varepsilon_{n,j}=O_{n,j}(1),
\qquad
\mathcal D_{n,j}^{k}(\theta^*)=O_{n,j}(1).
\label{eq:increment-uniform-order}
\end{align}
Indeed, \eqref{eq:normalized-increment-decomposition}, the iterated-integral
estimates in Lemma~\ref{lem:word-combinatorics}(i), and the regularity of the
coefficients give
$\mathcal M_{n,j}^0(\theta^*)=O_{n,j}(1)$ and
$\mathcal R_{n,j}^0=O_{n,j}(h_n^{1/2})$.
Thus $\mathcal D_{n,j}^0(\theta^*)=O_{n,j}(1)$.
Since
$\varepsilon_{n,j}
=\mathcal D_{n,j}^0(\theta^*)-
E_{n,j-1}[\mathcal D_{n,j}^0(\theta^*)]$,
the first estimate follows, and Lemma~\ref{lem:increment-decomposition}(i)
implies the second.
\end{remark}

\begin{remark}
    From Lemma \ref{lem:increment-decomposition}(i), it immediately follows that
    \begin{align} \label{eq:conditional-increment-mean}
        E_{n,j-1}[\mathcal{D}_{n,j}^k(\theta^*)] =  O_{n,j }(h_n^{k+1/2}).
    \end{align}
\end{remark}
\begin{remark}\label{rem:formal-polynomial}
    From Lemma \ref{lem:increment-decomposition}(iii), for $k =0,\cdots,k_0$, every derivative that actually appears in $\mathscr S^k$
is guaranteed to exist by Assumption~[A4]. This ensures the higher-order terms cancel \eqref{eq:s-tu-difference}.
\end{remark}
\begin{proof}[Proof of Lemma \ref{lem:increment-decomposition}]
\step{(i)} Considering $ E_{n, j-1}[\mathcal{M}^k_{n,j}(\theta^*)] = E_{n,j-1}[\mathcal{R}^{M,k}_{n,j} ] =  0$, by the definition of $\mathcal{D}^k_{n,j} $ in \eqref{def:dkbar} and the decomposition \eqref{eq:normalized-increment-decomposition}, we have\begin{align} \label{eq:increment-decomposition} \begin{aligned}
            \mathcal{D}_{n,j}^k (\theta^*) -  \begin{pmatrix}         h_n^{-1/2}(X_{n,j} - E_{n,j-1}[X_{n,j}]) \\ h_n^{-3/2} (Y_{n,j} - E_{n,j-1}[Y_{n,j}])     \end{pmatrix} &=\begin{pmatrix}
        h_n^{-1/2}\Big(E_{n,j-1}[X_{n,j}] - \sum_{l =0}^{k} h_n^{l} (L_0^{l} \pi_x)_{n,j-1} ({\theta}^*) \Big)\\ h_n^{-3/2} \Big(E_{n,j-1}[ Y_{n,j}] - \sum_{l =0}^{k +1} h_n^{l} (L_0^{l} \pi_y)_{n,j-1}({\theta}^*)\Big)
    \end{pmatrix} \\  & = E_{n,j-1}[\mathcal{D}_{n,j}^k(\theta^*)] \\ & = E_{n,j-1}[\mathcal{R}_{n,j}^{L,k } ] .
\end{aligned}
    \end{align}
From Lemma \ref{lem:word-derivative-regularity}, $L^{k+1}\pi_x $ and $L^{k+2} \pi_y $ belong to the class $C_\uparrow^{0,3}$. Therefore, we obtain
\begin{align}\label{eq:increment-remainder-bound}
 \mathcal{R}_{n,j}^{L,k} = O_{n,j}(h_n^{k+1/2}),
\end{align}
which concludes (i).

\step{(ii) and (iii)}
We divide the proof into three steps.
In Step~1, we show that $\tilde S^l$ appears as the coefficient
in the conditional covariance expansion of the actual increment.
In Step~2, using the auxiliary smooth model, we prove (iii).
Finally, in Step~3, we combine these two results to obtain (ii).
\substep{Step 1}First, we show that
\begin{align} \label{eq:remainder-moment-goal}
    \sum_{l =0}^{k_0}  h_n^l\tilde{S}_{n,j-1}^l(\theta^*)
    =E_{n,j-1}\left[   \begin{pmatrix}         h_n^{-1/2}(X_{n,j} - E_{n,j-1}[X_{n,j}]) \\ h_n^{-3/2} (Y_{n,j} - E_{n,j-1}[Y_{n,j}])     \end{pmatrix}^{\otimes 2} \right] + O_{n,j }(h_n^{k_0+1/2}).
\end{align}
With \eqref{eq:normalized-increment-decomposition} and \eqref{eq:increment-decomposition}, observe that
\begin{align}\label{eq:remainder-variance-decomposition}\begin{aligned}
        \begin{pmatrix}         h_n^{-1/2}(X_{n,j} - E_{n,j-1}[X_{n,j}]) \\ h_n^{-3/2} (Y_{n,j} - E_{n,j-1}[Y_{n,j}])     \end{pmatrix}  & =\mathcal{D}_{n,j}^{k_0}(\theta^*)  - E_{n,j-1}[\mathcal{D}_{n,j}^{k_0}(\theta^*)] \\ & = \mathcal{M}_{n,j}^{k_0} (\theta^*) + \mathcal{R}_{n,j}^{k_0 }- E_{n,j-1}[ \mathcal{R}_{n,j}^{k_0} ].
\end{aligned}
\end{align}
By the definition of $\tilde{S} ^l$, our task reduces to showing that
\begin{align}
\begin{aligned}
     \MoveEqLeft  2  E_{n,j-1}[\mathcal{M}_{n,j}^{k_0} (\theta^*) \odot (\mathcal{R}_{n,j}^{k_0 }- E_{n,j-1}[ \mathcal{R}_{n,j}^{k_0} ]) ] + E_{n,j-1}[(\mathcal{R}_{n,j}^{k_0 }- E_{n,j-1}[ \mathcal{R}_{n,j}^{k_0} ])^{\otimes 2} ] \\ &  = O_{n,j}(h_n^{k_0+1/2}).
\end{aligned}\label{eq:remainder-variance-expansion}
\end{align}

By Lemma \ref{lem:word-derivative-regularity}, for a word $W$ such that $\len(W) = k_0+1$ and $ \len_M(W) \ge 1,$
it holds that $W\pi_x \in C^{1,3} _\uparrow $ hence $\Delta^n W \pi_x(Z_t,\theta^*) = O_{t,n}(h_n^{1/2}) $ . Similarly, for a word $ W$ such that $\len(W) = k_0 +2 ,\len_M(W) \ge 1$ and $\len_L(W) \geq 1 $, it holds that $W \pi_y  \in C_\uparrow ^{1,3} $ hence $\Delta^n W \pi_y(Z_t,\theta^*) = O_{t,n}(h_n^{1/2})$. Thus, by Lemma \ref{lem:word-combinatorics}(i),
\begin{align}
    \mathcal{R}_{n,j}^{M,k_0} = O_{n,j}(h_n^{(k_0+1)/2}), \label{eq:martingale-remainder-order}
\end{align}
hence with \eqref{eq:increment-remainder-bound}, \begin{align}
    \mathcal{R}^{k_0}_{n,j} = O_{n,j}(h_n^{(k_0+1)/2}),
\end{align}
which yields
\begin{align}
 E_{n,j-1}[(\mathcal{R}_{n,j}^{k_0 }- E_{n,j-1}[ \mathcal{R}_{n,j}^{k_0} ])^{\otimes 2} ]  = O_{n,j}(h_n^{k_0+1}) . \label{eq:remainder-second-moment}
\end{align}

Hence, for \eqref{eq:remainder-variance-expansion}, it suffices to prove that
\begin{align}
    E_{n,j-1}[\mathcal{M}_{n,j}^{k_0}(\theta^*) \odot(\mathcal{R}_{n,j}^{k_0 }- E_{n,j-1}[ \mathcal{R}_{n,j}^{k_0} ] )] =  O_{n,j}(h_n^{k_0+1/2}). \label{eq:remainder-cross-moment}
\end{align}
By  $E_{n,j-1} [\mathcal{R}_{n,j}^{M,k_0}  ] = 0$, note that
\begin{align}
    \mathcal{R}^{k_0}_{n,j} -E_{n,j-1}[\mathcal{R }_{n,j}^{k_0} ] =      \mathcal{R}^{L,k_0}_{n,j} -E_{n,j-1}[\mathcal{R }_{n,j}^{L,k_0} ]  + \mathcal{R}_{n,j}^{M,k_0}.
\end{align}
From Lemma \ref{lem:word-combinatorics}(i), $\mathcal{M}^{k_0}_{n,j}(\theta) = O_{n,j}^\theta(1) $ holds. By \eqref{eq:increment-remainder-bound}
\begin{align}
      E_{n,j-1}[\mathcal{M}_{n,j}^{k_0}(\theta^*) \odot(\mathcal{R}_{n,j}^{L,k_0 }- E_{n,j-1}[ \mathcal{R}_{n,j}^{L,k_0} ] )] =  O_{n,j}(h_n^{k_0 + 1/2}).
\end{align}
Thus, for \eqref{eq:remainder-cross-moment}, we show
\begin{align}
      E_{n,j-1}[\mathcal{M}_{n,j}^{k_0}(\theta^*) \odot\mathcal{R}_{n,j}^{M,k_0 } ] = O_{n,j}(h_n^{k_0 +1/2}). \label{eq:martingale-remainder-product}
\end{align}
The argument is essentially the same so it suffices to consider the $(y,y)$-component of \eqref{eq:martingale-remainder-product}:
\begin{align}
     E_{n,j-1}[\mathcal{M}_{n,j}^{k_0,y}(\theta^*) \odot\mathcal{R}_{n,j}^{M,k_0,y } ] =  O_{n,j}(h_n^{k_0+1/2}).\label{eq:martingale-remainder-y-product}
\end{align}
For notational convenience, we rewrite
\begin{align}
       \mathcal{M}_{n,j}^{k_0,y}(\theta^*) & = h_n^{-3/2}\sum_{\alpha}( W_\alpha \pi_y)_{n,j-1} (\theta^*) \cdot I_{n,j}^{W_\alpha}, \\ \mathcal{R}_{n,j}^{M,k_0,y}  & = h_n^{-3/2} \sum_{\beta } I_{n,j}^{W_\beta} \big(\Delta^n W_\beta \pi_y(Z,\theta^*)\big).
\end{align}
Consider the typical term in $ E_{n,j-1}[\mathcal{M}_{n,j}^{k_0,y}(\theta^*) \odot \mathcal{R}_{n,j}^{M,k_0,y} ] $:
\begin{align}
\MoveEqLeft    h_n^{-3} E_{n,j-1}\Big[ ( W_\alpha \pi_y)_{n,j-1} (\theta^*) \cdot I_{n,j}^{W_\alpha} \odot I_{n,j}^{W_\beta} \big(\Delta^n W_\beta \pi_y(Z,\theta^*) \big)\Big]\\ &= h_n^{-3}  ( W_\alpha \pi_y)_{n,j-1} (\theta^*) \cdot E_{n,j-1}\Big[ I_{n,j}^{W_\alpha} \odot I_{n,j}^{W_\beta} \big(\Delta^n W_\beta \pi_y(Z,\theta^*) \big)\Big].
\end{align}
By Lemma \ref{lem:word-combinatorics}(ii), note that this term vanishes unless $\len_M(W_\alpha) \geq \len_M(W_\beta)$. Moreover, since $\len_L(W_\alpha) \geq 1$ and $\len(W_\beta) = k_0 + 2$, we can assume $\text{ord}(W_\alpha) + \text{ord}(W_\beta) \ge k_0 + 3$ since
\begin{align}
    \text{ord}(W_\alpha) + \text{ord}(W_\beta) &=  \frac{1}{2}\text{len}_M(W_{\alpha}) + \frac{1}{2}\len_M(W_\beta) + \len_{L}(W_\alpha) + \len_{L}(W_\beta)   \\ & \ge   \frac{1}{2}\text{len}_M(W_{\beta}) + \frac{1}{2}\len_M(W_\beta) + 1 + \len_{L}(W_\beta) \\& = \len(W_\beta) +1  = k_0+3.
\end{align}
 Furthermore, by Lemma \ref{lem:word-derivative-regularity}(iv), $    W_\beta \pi_y \in  C_\uparrow^{1,3}$ holds since $\len_M(W_\beta ) \ge 1$. Hence $  \Delta^n_t W_\beta \pi_y(Z, \theta^*)  = O_{n,t}(h_n^{1/2} )$. Therefore, we have
\begin{align}
h_n^{-3} (W_\alpha \pi_y)_{n, j-1} (\theta^*) \cdot E_{n, j-1}
  \Big[ I_{n, j}^{W_\alpha} \odot I_{n, j}^{W_\beta}
  \big(\Delta^n W_\beta \pi_y(Z, \theta^*) \big) \Big]
  &=
  \begin{aligned}[t]
  &    h_n^{-3} O_{n, j}\Big(  h_n^{1/2}\times h_n^{k_0 + 3}\Big)  \\
    &\text{(by Lemma \ref{lem:word-combinatorics}(ii))}
  \end{aligned} \\
  &= O_{n, j}(h_n^{k_0+1/2}),
\end{align}
which proves \eqref{eq:martingale-remainder-y-product}.

Combining \eqref{eq:remainder-second-moment} and \eqref{eq:remainder-cross-moment}, we conclude \eqref{eq:remainder-variance-expansion}, which yields \eqref{eq:remainder-moment-goal}.

\substep{Step 2}
We now prove (iii). Fix an arbitrary triple of coefficient functions
\[
A^\circ \in C_c^\infty(\mathbb{R}^{d_z}; \mathbb{R}^{d_x}),\qquad
B^\circ \in C_c^\infty(\mathbb{R}^{d_z}; \mathbb{R}^{d_x}\otimes \mathbb{R}^r),\qquad
H^\circ \in C_c^\infty(\mathbb{R}^{d_z}; \mathbb{R}^{d_y}),
\]
and an initial point $z\in\mathbb R^{d_z}$, and let $Z^\circ=(X^\circ,Y^\circ)$ be the corresponding solution as in
Lemma~\ref{lem:dynkin-tu-circ}. Then, by the same argument as in Step~1, we have
\begin{align}\label{eq:word-remainder-bound}
   \sum_{l =0}^{k_0}  h^l\tilde{S}^l_\circ(z)
   =E\left[
   \begin{pmatrix}
       h^{-1/2}(X_h^\circ - E[X_h^\circ]) \\
       h^{-3/2}(Y_h^\circ - E[Y_h^\circ])
   \end{pmatrix}^{\otimes 2}
   \right] + O(h^{k_0+  \frac{1}{2}}).
\end{align}
Comparing \eqref{eq:word-remainder-bound} and \eqref{eq:variance-decomposition}, we obtain
\[
S_\circ^l(z)=\tilde S_\circ^l(z), \qquad l=0,\ldots,k_0.
\]
Since $A^\circ,B^\circ,H^\circ$ and $z$ are arbitrary, the corresponding formal coefficients must agree:
\[
\mathscr S^l=\tilde{\mathscr S}^l, \qquad l=0,\ldots,k_0.
\]
Thus, for $l =0,\cdots,k_0$, every derivative that actually appears in $\mathscr S^l$
is guaranteed to exist by Assumption~[A4]. Thus, we have
\begin{align}
    S^l = \tilde{S}^l. \label{eq:s-tilde-s-identity}
\end{align}

\substep{Step 3}
From \eqref{eq:increment-decomposition},
\begin{align}
      \mathcal{D}_{n,j}^k (\theta^*)  = \begin{pmatrix}
        h_n^{-1/2}\Big(X_{n,j} - E_{n,j-1}[X_{n,j}] \Big)\\ h_n^{-3/2} \Big( Y_{n,j} - E_{n,j-1}[Y_{n,j}] \Big)
    \end{pmatrix}  +E_{n,j-1}[\mathcal{D}_{n,j}^k(\theta^*)] .
\end{align}
From this and \eqref{eq:conditional-increment-mean}, for the proof of (ii), it suffices to show that
\begin{align}\label{eq:conditional-remainder-bound}
    \sum_{l =0}^{k}  h_n^lS_{n,j-1}^l(\theta^*)
    =E_{n,j-1}\left[   \begin{pmatrix}         h_n^{-1/2}(X_{n,j} - E_{n,j-1}[X_{n,j}]) \\ h_n^{-3/2} (Y_{n,j} - E_{n,j-1}[Y_{n,j}])     \end{pmatrix}^{\otimes 2} \right] + O_{n,j }(h_n^{(p/2) \wedge (k+1)}).
\end{align}
Combining the results from \eqref{eq:remainder-moment-goal} and (iii), we obtain
\begin{align}
    \sum_{l =0}^{k_0}  h_n^lS_{n,j-1}^l(\theta^*)
    =E_{n,j-1}\left[   \begin{pmatrix}         h_n^{-1/2}(X_{n,j} - E_{n,j-1}[X_{n,j}]) \\ h_n^{-3/2} (Y_{n,j} - E_{n,j-1}[Y_{n,j}])     \end{pmatrix}^{\otimes 2} \right] + O_{n,j}(h_n^{k_0+1/2}).
\end{align}
Note that $p/2 \le k_0+1/2$ and $S^l_{n,j-1}(\theta^*) = O_{n,j}(1) $ by definition. Thus
\begin{align}
    \sum_{l =0}^{k}  h_n^lS_{n,j-1}^l(\theta^*)
&    =E_{n,j-1}\left[   \begin{pmatrix}         h_n^{-1/2}(X_{n,j} - E_{n,j-1}[X_{n,j}]) \\ h_n^{-3/2} (Y_{n,j} - E_{n,j-1}[Y_{n,j}])     \end{pmatrix}^{\otimes 2} \right] -      \sum_{l =k+1}^{k_0}  h_n^lS_{n,j-1}^l(\theta^*)+ O_{n,j}(h_n^{p/2}) \\ & = E_{n,j-1}\left[   \begin{pmatrix}         h_n^{-1/2}(X_{n,j} - E_{n,j-1}[X_{n,j}]) \\ h_n^{-3/2} (Y_{n,j} - E_{n,j-1}[Y_{n,j}])     \end{pmatrix}^{\otimes 2} \right] + O_{n,j}(h_n^{(p/2) \wedge(k+1)}) .
\end{align}
\end{proof}
\begin{proof}[Proof of Proposition \ref{prop:clt}]
We write $\mathscr M_{n,j}$ for $\mathcal{R}_{n,j}^0-E_{n,j-1}[\mathcal{R}_{n,j}^0]$.

Recall \eqref{def:epsilon}.
As \eqref{eq:remainder-variance-decomposition}, with \eqref{eq:normalized-increment-decomposition}, we have
\begin{align}
    \varepsilon_{n,j}=\mathcal M_{n,j}^0(\theta^*)+\mathscr M_{n,j}. \label{eq:epsilon-decomposition}
\end{align}
Hence
\begin{align}
\varepsilon_{n,j}^{\otimes2}-E_{n,j-1}[\varepsilon_{n,j}^{\otimes2}]
&=
\mathcal M_{n,j}^0(\theta^*)^{\otimes2}
-E_{n,j-1}\!\left[\mathcal M_{n,j}^0(\theta^*)^{\otimes2}\right]
+\mathcal E_{n,j}, \label{eq:decomp-quad}
\end{align}
where
\begin{align}
\mathcal E_{n,j}
&:=
2\Big(
\mathcal M_{n,j}^0(\theta^*)\odot\mathscr M_{n,j}
-E_{n,j-1}[\mathcal M_{n,j}^0(\theta^*)\odot\mathscr M_{n,j}]
\Big) \notag\\
&\quad+
\Big(
\mathscr M_{n,j}^{\otimes2}
-E_{n,j-1}[\mathscr M_{n,j}^{\otimes2}]
\Big). \label{eq:def-enj}
\end{align}
By construction,
\begin{align}
\qquad
E_{n,j-1}[\mathscr M_{n,j}]=0, \qquad     E_{n,j-1}[\mathcal{E}_{n,j}  ] = 0. \label{eq:epsilon-orthogonality}
\end{align}
Moreover, Lemma~\ref{lem:word-combinatorics} yields
\begin{align}
    \mathcal M_{n,j}^0(\theta^*)=O_{n,j}(1),
\qquad
\mathscr M_{n,j}=O_{n,j}(h_n^{1/2}) ,\qquad \mathcal{E}_{n,j} = O_{n,j}(h_n^{1/2}).  \label{eq:epsilon-order}
\end{align}

By the definition of $\mathcal{M}^0_{n,j}(\theta^*) $, note that
\begin{align}
    \mathcal{M}_{n,j}^{0}(\theta^*) = \begin{pmatrix}
        h_n^{-1/2} B_{n,j-1} (\theta_1^*)\cdot I_{n,j}^M \\ h_n^{-3/2}\big( (\partial_x H)B \big)_{n,j-1}(\theta_1^*,\theta_3^*) \cdot I_{n,j}^{ML}.
    \end{pmatrix} \label{def:epsilon-martingale}
\end{align}
Moreover, with \eqref{eq:s0-matrix}, we have
\begin{align}
    E_{n,j-1}[\mathcal{M}^0_{n,j}(\theta^*) ^{\otimes2} ] =  S_{n,j-1}^0(\theta^*) \label{eq:epsilon-martingale-second-moment}.
\end{align}
Thus, we have
\begin{align}
    M_n^1& = \begin{aligned}[t]
       &  - \frac{1}{2n^{1/2}} \sum_{j=1}^n (\partial_{\theta_1} (S^0)^{-1})_{n,j-1}(\theta_1^*,\theta^*_3)\left[    \varepsilon_{n,j}^{\otimes 2} - E_{n,j-1}[\varepsilon_{n,j}^{\otimes 2} ]  \right]
     \end{aligned}   \\ & = \begin{aligned}[t]
       &  - \frac{1}{2n^{1/2}} \sum_{j=1}^n (\partial_{\theta_1} (S^0)^{-1})_{n,j-1}(\theta_1^*,\theta^*_3)\left[ \mathcal M_{n,j}^0(\theta^*)^{\otimes2}
-E_{n,j-1}\!\left[\mathcal M_{n,j}^0(\theta^*)^{\otimes2}\right]
+\mathcal E_{n,j}  \right]   \\ & (\text{by \eqref{eq:decomp-quad}})
     \end{aligned}  \\ & =  \begin{aligned}[t]
       &  - \frac{1}{2n^{1/2}} \sum_{j=1}^n (\partial_{\theta_1} (S^0)^{-1})_{n,j-1}(\theta_1^*,\theta^*_3)\left[ \mathcal M_{n,j}^0(\theta^*)^{\otimes2}
-S_{n,j-1}^0(\theta^*)
\right]   \\ &  - \frac{1}{2n^{1/2}} \sum_{j=1}^n (\partial_{\theta_1} (S^0)^{-1})_{n,j-1}(\theta_1^*,\theta^*_3)\left[\mathcal{E}_{n,j}
\right]  \\ & (\text{by \eqref{eq:epsilon-martingale-second-moment})}
     \end{aligned} \\ & =   \begin{aligned}[t]
       &  - \frac{1}{2n^{1/2}} \sum_{j=1}^n (\partial_{\theta_1} (S^0)^{-1})_{n,j-1}(\theta_1^*,\theta^*_3)\left[ \mathcal M_{n,j}^0(\theta^*)^{\otimes2}
-S_{n,j-1}^0(\theta^*)
\right]     + O_n(h_n^{1/2}),\end{aligned}
\end{align}
where the last equality follows from a standard martingale estimate, \eqref{eq:epsilon-orthogonality} and \eqref{eq:epsilon-order}. By similar calculations with \eqref{eq:epsilon-decomposition}, \eqref{eq:epsilon-orthogonality}, \eqref{eq:epsilon-order} and \eqref{def:epsilon-martingale}, we have
\begin{align}
      M^2_n &= \begin{aligned}[t]
          & \frac{1}{n^{1/2} } \sum_{j=1}^n C^{-1}_{n,j-1} (\theta_1^*) [ \partial_{\theta_2} A_{n,j-1}(\theta_2^*) \odot h_n^{-1/2}B_{n,j-1}(\theta_1^*)\cdot I_{n,j}^M ] \\ & + O_{n }(h_n^{1/2}),
      \end{aligned}   \\
       M_n^3 &= \begin{aligned}[t]
      &   \frac{ 1}{n^{1/2}} \sum_ {j=1}^n  12 V^{-1}_{n,j-1} (\theta_1^*,\theta_3^*)\Big[\partial_{\theta_3} H_{n,j-  1}(\theta_3^*) \odot h_n^{-3/2}\Big( \big( (\partial_x H)B \big)_{n,j-1}(\theta_1^*,\theta_3^*) \cdot I_{n,j}^{ML}\Big) \Big] \\ & -\frac{1}{n^{1/2}} \sum_ {j=1}^n    6\big((\partial_x H)^\star V^{-1}\big)_{n,j-1}(\theta_1^*,\theta_3^*)\big[      h_n^{-1/2} (B_{n,j-1} (\theta_1^*)\cdot I_{n,j}^M)\otimes \partial_{\theta_3} H_{n,j-1} (\theta_3^*) \big] \\ & + O_{n}(h_n^{1/2}).
    \end{aligned}
\end{align}

Therefore, $(M_n^1,M_n^2,M_n^3)$ is asymptotically equivalent to the normalized sum of a martingale difference array consisting of centred quadratic forms and linear terms in $(I_{n,j}^M,I_{n,j}^{ML})$. Its predictable quadratic characteristic converges to $\Gamma$. Hence, by the martingale central limit theorem,
\[
M_n \xrightarrow{d} N(0,\Gamma).
\]
\end{proof}

\section{Proof of Proposition \ref{prop:adaptive-estimation-error}}
For the proofs of \textup{($1'$)} and \textup{($1$)}, fix
$1\le k\le k_0+1$. For the proofs of \textup{($2$)} and \textup{($3$)}
below, we instead take $1\le k\le k_0$, as stated in
Proposition~\ref{prop:adaptive-estimation-error}.

To avoid repeatedly writing long expressions of the form
$f(u,v)-f(u',v)$, we introduce the shorthand
\[
f(u\backslash u',v):=f(u,v)-f(u',v),
\]
where only the displayed argument is replaced and all other arguments are
kept fixed. When $f$ is a composite expression, the notation applies to
the whole map. For example,
\[
\log\det C(u\backslash u')
:=\log\det C(u)-\log\det C(u'),
\qquad
C^{-1}(u\backslash u')
:=C(u)^{-1}-C(u')^{-1}.
\]
In particular,
\begin{align}
    \sum_{l=1}^{k-1} h_n^l (L_0^l \pi_x)_{n,j-1}(\bar{\theta}\backslash\theta^*)
    =
    \sum_{l=1}^{k-1} h_n^l
    \Bigl(
        (L_0^l \pi_x)_{n,j-1}(\bar{\theta})
        -
        (L_0^l \pi_x)_{n,j-1}(\theta^*)
    \Bigr).
    \label{eq:prop-main-shorthand-example}
\end{align}

Define the following matrices:
\begin{align}
    \Gamma^{1}(\bar{\theta}_3)
    &:=
    \Gamma^{1'}
    +\frac{1}{2}
    \int
    \Tr\Bigl(
        V^{-1}(\partial_{\theta_1}V)
        V^{-1}(\partial_{\theta_1}V)
        (z,\theta_1^*,\bar{\theta}_3)
    \Bigr)\nu^*(dz),
    \label{eq:prop-main-gamma1}
    \\
    \Gamma^{2}(\bar{\theta}_1)
    &:=
    \int
    C^{-1}(z,\bar{\theta}_1)
    \bigl[(\partial_{\theta_2}A)^{\otimes 2}(z,\theta_2^*)\bigr]
    \nu^*(dz),
    \label{eq:prop-main-gamma2}
    \\
    \Gamma^{3}(\bar{\theta}_1,\bar{\theta}_3)
    &:=
    \int
    12V^{-1}(z,\bar{\theta}_1,\bar{\theta}_3)
    \bigl[(\partial_{\theta_3}H)^{\otimes 2}(z,\theta_3^*)\bigr]
    \nu^*(dz).
    \label{eq:prop-main-gamma3}
\end{align}
By \eqref{def:gamma},
\begin{align}
\Gamma^1(\theta_3^*)=\Gamma^1,
\qquad
\Gamma^2(\theta_1^*)=\Gamma^2,
\qquad
\Gamma^3(\theta_1^*,\bar{\theta}_3)=\Gamma^3(\bar{\theta}_3).
\label{eq:prop-main-gamma-identities}
\end{align}

\subsection{Estimation of $\mathbb Y_n^{1',k}$, $\mathbb Y_n^{1,k}$,
and their derivatives}

Recall \eqref{def:dkbar}. Put
\begin{align}
b_{n,j}^{k-1,x}(\bar\theta)
&:=h_n^{-1/2}\sum_{l=1}^{k-1}h_n^l
(L_0^l\pi_x)_{n,j-1}(\bar\theta\backslash\theta^*),
\label{eq:prop-main-bx}
\\
b_{n,j}^{k-1}(\bar\theta)
&:=
\begin{pmatrix}
b_{n,j}^{k-1,x}(\bar\theta)
\\[1mm]
h_n^{-3/2}\Bigl(
h_nH_{n,j-1}(\bar\theta_3\backslash\theta_3^*)
+\displaystyle\sum_{l=2}^{k}h_n^l
(L_0^l\pi_y)_{n,j-1}(\bar\theta\backslash\theta^*)
\Bigr)
\end{pmatrix},
\label{eq:prop-main-b}
\\
m_{n,j}^{k-1}
&:=E_{n,j-1}\bigl[\mathcal D_{n,j}^{k-1}(\theta^*)\bigr],
\qquad
m_{n,j}^{k-1,x}:=\pi_xm_{n,j}^{k-1}.
\label{eq:prop-main-m}
\end{align}

By Lemma~\ref{lem:word-derivative-regularity}, Assumption~\textup{[A4]}, and
\eqref{eq:tu-formal-polynomials}, for every index $l$ occurring below,
\[
H,\quad L_0^l\pi_x,\quad L_0^l\pi_y,\quad
S^{l,xx},\quad S^l,\quad C,\quad S^0
\in C_\uparrow^{0,3}
\]
with respect to their parameter arguments. The determinant bounds in \textup{[A5]} and the block formula \eqref{14sita} then give
\[
C^{-1},\quad V^{-1},\quad (S^0)^{-1}\in C_\uparrow^{0,3}.
\]
For $f\in C_\uparrow^{0,1}$ and $\theta,\theta'\in\Theta$, Taylor's formula gives
\[
\begin{aligned}
f_{n,j-1}(\theta\backslash\theta')
&=\int_0^1
  \partial_\theta f\bigl(Z_{n,j-1},\theta'+u(\theta-\theta')\bigr)
  [\theta-\theta']\,du\\
&=O_{n,j}^{\theta,\theta'}\bigl(|\theta-\theta'|\bigr),
\end{aligned}
\]
where the last estimate follows from \textup{[A2]} and the uniform polynomial growth of $\partial_\theta f$ in $z$.
For subsequent estimates of this form, we write ``by Taylor's formula'' with \textup{[A2]} understood.

Since $L_0^0\pi_x=\pi_x$ and $L_0^0\pi_y=\pi_y$ are parameter-free,
whereas $L_0^1\pi_y=H$ depends only on $\theta_3$, comparison with
\eqref{def:dkbar} gives
\begin{align}
\mathcal D_{n,j}^{k-1,x}(\bar\theta)
&=\mathcal D_{n,j}^{k-1,x}(\theta^*)-b_{n,j}^{k-1,x}(\bar\theta),
\label{eq:prop-main-y1-dx-expand}
\\
\mathcal D_{n,j}^{k-1}(\bar\theta)
&=\mathcal D_{n,j}^{k-1}(\theta^*)-b_{n,j}^{k-1}(\bar\theta).
\label{eq:prop-main-y1-d-expand}
\end{align}
By \eqref{eq:conditional-increment-mean},
\begin{align}
m_{n,j}^{k-1}=O_{n,j}(h_n^{k-1/2}).
\label{eq:prop-main-m-order}
\end{align}
By Taylor's formula,
\begin{align}
b_{n,j}^{k-1,x}(\bar\theta)
&=O_{n,j}^{\bar\theta}
\bigl(h_n^{1/2}\bar\delta\,1_{\{k\ge2\}}\bigr),
\label{eq:prop-main-bx-order}
\\
b_{n,j}^{k-1}(\bar\theta)
&=O_{n,j}^{\bar\theta}
\bigl(h_n^{-1/2}\bar\delta_3+h_n^{1/2}\bar\delta\bigr).
\label{eq:prop-main-b-order}
\end{align}

The identity \eqref{eq:increment-decomposition} with $k-1$, together with
\eqref{def:epsilon} and \eqref{eq:prop-main-m}, gives
\begin{align}
\mathcal D_{n,j}^{k-1}(\theta^*)-\varepsilon_{n,j}
&=
E_{n,j-1}\bigl[\mathcal D_{n,j}^{k-1}(\theta^*)\bigr]
=m_{n,j}^{k-1}.
\label{eq:prop-main-dstar-centered-identity}
\end{align}
Consequently,
\begin{align}
\mathcal D_{n,j}^{k-1}(\theta^*)
&=\varepsilon_{n,j}+m_{n,j}^{k-1},
&
\mathcal D_{n,j}^{k-1,x}(\theta^*)
&=\varepsilon_{n,j}^x+m_{n,j}^{k-1,x}.
\label{eq:prop-main-dstar-epsilon-m}
\end{align}

We first consider the $x$-component. By
\eqref{eq:prop-main-y1-dx-expand},
\begin{equation}
\begin{aligned}
& (\mathcal D_{n,j}^{k-1,x})^{\otimes2}(\bar\theta)
-C_{n,j-1}(\theta_1^*)
-\sum_{l=1}^{k-1}h_n^lS_{n,j-1}^{l,xx}(\bar\theta)
\\
&\quad=
\Bigl\{
(\mathcal D_{n,j}^{k-1,x})^{\otimes2}(\theta^*)
-C_{n,j-1}(\theta_1^*)
-\sum_{l=1}^{k-1}h_n^lS_{n,j-1}^{l,xx}(\theta^*)
\Bigr\}
\\
&\qquad
-2b_{n,j}^{k-1,x}(\bar\theta)
 \odot\mathcal D_{n,j}^{k-1,x}(\theta^*)
+\bigl(b_{n,j}^{k-1,x}(\bar\theta)\bigr)^{\otimes2}
\\
&\qquad
-\sum_{l=1}^{k-1}h_n^l
\Bigl(
S_{n,j-1}^{l,xx}(\bar\theta)-S_{n,j-1}^{l,xx}(\theta^*)
\Bigr).
\end{aligned}\label{eq:prop-main-y1-prime-expand}
\end{equation}
Each term on the right-hand side is treated separately. First, Lemma
\ref{lem:increment-decomposition}(ii), applied with $k-1$ and projected onto
the $x$-component, together with $S^{0,xx}=C$ from
\eqref{eq:s0-matrix}, yields
\begin{align}
& (\mathcal D_{n,j}^{k-1,x})^{\otimes2}(\theta^*)
-C_{n,j-1}(\theta_1^*)
-\sum_{l=1}^{k-1}h_n^lS_{n,j-1}^{l,xx}(\theta^*)
\notag\\
&\quad=
(\varepsilon_{n,j}^x)^{\otimes2}
-E_{n,j-1}\bigl[(\varepsilon_{n,j}^x)^{\otimes2}\bigr]
+2m_{n,j}^{k-1,x}\odot\varepsilon_{n,j}^x
+O_{n,j}\bigl(h_n^{(p/2)\wedge k}\bigr).
\label{eq:prop-main-y1-prime-true-part}
\end{align}
Second, by \eqref{eq:prop-main-dstar-epsilon-m},
\begin{align}
&-2b_{n,j}^{k-1,x}(\bar\theta)
 \odot\mathcal D_{n,j}^{k-1,x}(\theta^*)
+\bigl(b_{n,j}^{k-1,x}(\bar\theta)\bigr)^{\otimes2}
\notag\\
&\quad=
-2b_{n,j}^{k-1,x}(\bar\theta)\odot\varepsilon_{n,j}^x
+\bigl(b_{n,j}^{k-1,x}(\bar\theta)\bigr)^{\otimes2}
-2b_{n,j}^{k-1,x}(\bar\theta)\odot m_{n,j}^{k-1,x}.
\label{eq:prop-main-y1-prime-b-expand}
\end{align}
Since the parameter sets are bounded, $\bar\delta^2\lesssim\bar\delta$.
Hence \eqref{eq:prop-main-m-order} and
\eqref{eq:prop-main-bx-order} imply
\begin{align}
\bigl(b_{n,j}^{k-1,x}(\bar\theta)\bigr)^{\otimes2}
&=
O_{n,j}^{\bar\theta}
\bigl(h_n\bar\delta^2\,1_{\{k\ge2\}}\bigr)
=
O_{n,j}^{\bar\theta}
\bigl(h_n\bar\delta\,1_{\{k\ge2\}}\bigr),
\label{eq:prop-main-y1-prime-b-square-order}
\\
b_{n,j}^{k-1,x}(\bar\theta)\odot m_{n,j}^{k-1,x}
&=
O_{n,j}^{\bar\theta}
\bigl(h_n^k\bar\delta\,1_{\{k\ge2\}}\bigr)
=
O_{n,j}^{\bar\theta}
\bigl(h_n\bar\delta\,1_{\{k\ge2\}}\bigr).
\label{eq:prop-main-y1-prime-bm-order}
\end{align}
Consequently,
\begin{align}
&-2b_{n,j}^{k-1,x}(\bar\theta)
 \odot\mathcal D_{n,j}^{k-1,x}(\theta^*)
+\bigl(b_{n,j}^{k-1,x}(\bar\theta)\bigr)^{\otimes2}
\notag\\
&\quad=
-2b_{n,j}^{k-1,x}(\bar\theta)\odot\varepsilon_{n,j}^x
+O_{n,j}^{\bar\theta}
\bigl(h_n\bar\delta\,1_{\{k\ge2\}}\bigr).
\label{eq:prop-main-y1-prime-b-part}
\end{align}
Finally, by Taylor's formula,
\begin{align}
\sum_{l=1}^{k-1}h_n^l
\Bigl(
S_{n,j-1}^{l,xx}(\bar\theta)-S_{n,j-1}^{l,xx}(\theta^*)
\Bigr)
=
O_{n,j}^{\bar\theta}
\bigl(h_n\bar\delta\,1_{\{k\ge2\}}\bigr).
\label{eq:prop-main-y1-prime-s-part}
\end{align}
Combining \eqref{eq:prop-main-y1-prime-expand}, \eqref{eq:prop-main-y1-prime-true-part}, \eqref{eq:prop-main-y1-prime-b-part}, and \eqref{eq:prop-main-y1-prime-s-part} we obtain
\begin{equation}
\begin{aligned}
& (\mathcal D_{n,j}^{k-1,x})^{\otimes2}(\bar\theta)
-C_{n,j-1}(\theta_1^*)
-\sum_{l=1}^{k-1}h_n^lS_{n,j-1}^{l,xx}(\bar\theta)
\\
&\quad=
(\varepsilon_{n,j}^x)^{\otimes2}
-E_{n,j-1}\bigl[(\varepsilon_{n,j}^x)^{\otimes2}\bigr]
+2m_{n,j}^{k-1,x}\odot\varepsilon_{n,j}^x
-2b_{n,j}^{k-1,x}(\bar\theta)\odot\varepsilon_{n,j}^x
\\
&\qquad
+O_{n,j}^{\bar\theta}
\Bigl(h_n^{(p/2)\wedge k}+h_n\bar\delta\,1_{\{k\ge2\}}\Bigr).
\end{aligned}
\label{eq:prop-main-y1-prime-prep}
\end{equation}

For the full increment, \eqref{eq:prop-main-y1-d-expand} similarly gives
\begin{equation}
\begin{aligned}
& (\mathcal D_{n,j}^{k-1})^{\otimes2}(\bar\theta)
-S^0_{n,j-1}(\theta_1^*,\bar\theta_3)
-\sum_{l=1}^{k-1}h_n^lS_{n,j-1}^{l}(\bar\theta)
\\
&\quad=
\Bigl\{
(\mathcal D_{n,j}^{k-1})^{\otimes2}(\theta^*)
-S^0_{n,j-1}(\theta^*)
-\sum_{l=1}^{k-1}h_n^lS_{n,j-1}^{l}(\theta^*)
\Bigr\}
\\
&\qquad
-2b_{n,j}^{k-1}(\bar\theta)
 \odot\mathcal D_{n,j}^{k-1}(\theta^*)
+\bigl(b_{n,j}^{k-1}(\bar\theta)\bigr)^{\otimes2}
\\
&\qquad
-\Bigl(
S^0_{n,j-1}(\theta_1^*,\bar\theta_3)-S^0_{n,j-1}(\theta^*)
\Bigr)
\\
&\qquad
-\sum_{l=1}^{k-1}h_n^l
\Bigl(
S_{n,j-1}^{l}(\bar\theta)-S_{n,j-1}^{l}(\theta^*)
\Bigr).
\end{aligned}\label{eq:prop-main-y1-expand}
\end{equation}
Lemma \ref{lem:increment-decomposition}(ii), applied with $k-1$, yields
\begin{align}
& (\mathcal D_{n,j}^{k-1})^{\otimes2}(\theta^*)
-S^0_{n,j-1}(\theta^*)
-\sum_{l=1}^{k-1}h_n^lS_{n,j-1}^{l}(\theta^*)
\notag\\
&\quad=
\varepsilon_{n,j}^{\otimes2}
-E_{n,j-1}\bigl[\varepsilon_{n,j}^{\otimes2}\bigr]
+2m_{n,j}^{k-1}\odot\varepsilon_{n,j}
+O_{n,j}\bigl(h_n^{(p/2)\wedge k}\bigr).
\label{eq:prop-main-y1-true-part}
\end{align}
Moreover, by \eqref{eq:prop-main-dstar-epsilon-m},
\begin{align}
&-2b_{n,j}^{k-1}(\bar\theta)
 \odot\mathcal D_{n,j}^{k-1}(\theta^*)
+\bigl(b_{n,j}^{k-1}(\bar\theta)\bigr)^{\otimes2}
\notag\\
&\quad=
-2b_{n,j}^{k-1}(\bar\theta)\odot\varepsilon_{n,j}
+\bigl(b_{n,j}^{k-1}(\bar\theta)\bigr)^{\otimes2}
-2b_{n,j}^{k-1}(\bar\theta)\odot m_{n,j}^{k-1}.
\label{eq:prop-main-y1-b-expand}
\end{align}
Using $(a+b)^2\lesssim a^2+b^2$, the boundedness of the parameter
sets, \eqref{eq:prop-main-m-order}, and \eqref{eq:prop-main-b-order},
we obtain
\begin{align}
\bigl(b_{n,j}^{k-1}(\bar\theta)\bigr)^{\otimes2}
&=
O_{n,j}^{\bar\theta}
\bigl(
 h_n^{-1}\bar\delta_3^2
 +h_n\bar\delta^2
\bigr)
\notag\\
&=
O_{n,j}^{\bar\theta}
\bigl(
 h_n^{-1}\bar\delta_3^2
 +h_n\bar\delta
\bigr),
\label{eq:prop-main-y1-b-square-order}
\\
b_{n,j}^{k-1}(\bar\theta)\odot m_{n,j}^{k-1}
&=
O_{n,j}^{\bar\theta}
\bigl(h_n^{k-1}\bar\delta_3+h_n^k\bar\delta\bigr)
\notag\\
&=
O_{n,j}^{\bar\theta}
\bigl(\bar\delta_3+h_n\bar\delta\bigr).
\label{eq:prop-main-y1-bm-order}
\end{align}
It follows that
\begin{align}
&-2b_{n,j}^{k-1}(\bar\theta)
 \odot\mathcal D_{n,j}^{k-1}(\theta^*)
+\bigl(b_{n,j}^{k-1}(\bar\theta)\bigr)^{\otimes2}
\notag\\
&\quad=
-2b_{n,j}^{k-1}(\bar\theta)\odot\varepsilon_{n,j}
+O_{n,j}^{\bar\theta}
\bigl(
 h_n^{-1}\bar\delta_3^2
 +\bar\delta_3
 +h_n\bar\delta
\bigr).
\label{eq:prop-main-y1-b-part}
\end{align}
By Taylor's formula, the remaining coefficient differences satisfy
\begin{align}
S^0_{n,j-1}(\theta_1^*,\bar\theta_3)-S^0_{n,j-1}(\theta^*)
&=
O_{n,j}^{\bar\theta}(\bar\delta_3),
\label{eq:prop-main-y1-s0-part}
\\
\sum_{l=1}^{k-1}h_n^l
\Bigl(
S_{n,j-1}^{l}(\bar\theta)-S_{n,j-1}^{l}(\theta^*)
\Bigr)
&=
O_{n,j}^{\bar\theta}
\bigl(h_n\bar\delta\,1_{\{k\ge2\}}\bigr).
\label{eq:prop-main-y1-s-part}
\end{align}
Combining \eqref{eq:prop-main-y1-expand}, \eqref{eq:prop-main-y1-true-part}, \eqref{eq:prop-main-y1-b-part}, and \eqref{eq:prop-main-y1-s-part}, we obtain
\begin{equation}
\begin{aligned}
& (\mathcal D_{n,j}^{k-1})^{\otimes2}(\bar\theta)
-S^0_{n,j-1}(\theta_1^*,\bar\theta_3)
-\sum_{l=1}^{k-1}h_n^lS_{n,j-1}^{l}(\bar\theta)
\\
&\quad=
\varepsilon_{n,j}^{\otimes2}
-E_{n,j-1}\bigl[\varepsilon_{n,j}^{\otimes2}\bigr]
+2m_{n,j}^{k-1}\odot\varepsilon_{n,j}
-2b_{n,j}^{k-1}(\bar\theta)\odot\varepsilon_{n,j}
\\
&\qquad
+O_{n,j}^{\bar\theta}
\Bigl(
 h_n^{(p/2)\wedge k}
 +h_n^{-1}\bar\delta_3^2
 +\bar\delta_3
 +h_n\bar\delta
\Bigr).
\end{aligned}
\label{eq:prop-main-y1-prep}
\end{equation}
By \eqref{def:epsilon},
\begin{align}
E_{n,j-1}[\varepsilon_{n,j}]&=0,
&
E_{n,j-1}[\varepsilon_{n,j}^x]&=0.
\label{eq:prop-main-epsilon-centered}
\end{align}

By \eqref{eq:increment-uniform-order},
\begin{align}
\varepsilon_{n,j}&=O_{n,j}(1),
&
\varepsilon_{n,j}^x&=O_{n,j}(1).
\end{align}

By \eqref{eq:prop-main-epsilon-centered} and
\eqref{eq:increment-uniform-order},

\begin{align}
    \varepsilon_{n,j}^{\otimes2}
-E_{n,j-1}[\varepsilon_{n,j}^{\otimes2}],
\qquad
(\varepsilon_{n,j}^{x})^{\otimes2}
-E_{n,j-1}[(\varepsilon_{n,j}^{x})^{\otimes2}]
\label{sec9:centered quadratic tensors}
\end{align}

are martingale differences and are $O_{n,j}(1)$.

Let $F_{n,j-1}(\boldsymbol{\theta})$ be a $\mathcal{F}_{t_{n,j-1}} $-measurable tensor-valued random field and suppose that
\[
\partial_{\boldsymbol{\theta}}^{r}F_{n,j-1}(\boldsymbol{\theta})
=
O_{n,j}^{\boldsymbol{\theta}}(1),
\qquad r=0,1.
\]

Since $m_{n,j}^{k-1}$ is $\mathcal{F}_{t_{n,j-1}}$-measurable,
\eqref{eq:prop-main-epsilon-centered},
\eqref{eq:increment-uniform-order}, and \eqref{eq:prop-main-m-order} show that
$m_{n,j}^{k-1}\odot\varepsilon_{n,j}$ and
$m_{n,j}^{k-1,x}\odot\varepsilon_{n,j}^x$ are martingale differences with
respect to $\{\mathcal{F}_{t_{n,j}}\}_{j=0}^n$ and are
$O_{n,j}(h_n^{k-1/2})$.
 Applying Lemma~\ref{lem:predictable-martingale-field}(i) to \eqref{sec9:centered quadratic tensors}, $m_{n,j}^{k-1}\odot\varepsilon_{n,j}$ and $m_{n,j}^{k-1,x}\odot\varepsilon_{n,j}^x$, respectively, gives
\begin{align}
\frac1n\sum_{j=1}^n
F_{n,j-1}(\boldsymbol{\theta})
\Bigl[
\varepsilon_{n,j}^{\otimes2}
-E_{n,j-1}[\varepsilon_{n,j}^{\otimes2}]
\Bigr]
&=O_n^{\boldsymbol{\theta}}\bigl(n^{-1/2}\bigr),
\label{eq:prop-main-martingale-quadratic-full}
\\
\frac1n\sum_{j=1}^n
F_{n,j-1}(\boldsymbol{\theta})
\Bigl[
(\varepsilon_{n,j}^{x})^{\otimes2}
-E_{n,j-1}[(\varepsilon_{n,j}^{x})^{\otimes2}]
\Bigr]
&=O_n^{\boldsymbol{\theta}}\bigl(n^{-1/2}\bigr),
\label{eq:prop-main-martingale-quadratic-x}
\\
\frac1n\sum_{j=1}^n
F_{n,j-1}(\boldsymbol{\theta})
\bigl[m_{n,j}^{k-1}\odot\varepsilon_{n,j}\bigr]
&=
O_n^{\boldsymbol{\theta}}\left(\frac{h_n^{k-1/2}}{n^{1/2}}\right)
=O_n^{\boldsymbol{\theta}}\bigl(h_n^{ k}\bigr),
\label{eq:prop-main-martingale-mean-full}
\\
\frac1n\sum_{j=1}^n
F_{n,j-1}(\boldsymbol{\theta})
\bigl[m_{n,j}^{k-1,x}\odot\varepsilon_{n,j}^x\bigr]
&=
O_n^{\boldsymbol{\theta}}\left(\frac{h_n^{k-1/2}}{n^{1/2}}\right)
=O_n^{\boldsymbol{\theta}}\bigl(h_n^{ k}\bigr).
\label{eq:prop-main-martingale-mean-x}
\end{align}
For the two terms involving $m_{n,j}^{k-1}$, we use
\[
\frac{h_n^{k-1/2}}{n^{1/2}}
=\frac{h_n^k}{(nh_n)^{1/2}}
=o(h_n^k).
\]

Recall \eqref{def:M1'} and \eqref{def:M1}. From \eqref{eq:prop-main-martingale-quadratic-full} and \eqref{eq:prop-main-martingale-quadratic-x},
\begin{align}
M_n^{1'}&=O_n(1),
&
M_n^1&=O_n(1).
\label{eq:prop-main-M-order}
\end{align}

To retain the distinct rates of the $H$-term and the remaining terms, write
\[
b_{n,j}^{k-1}(\bar\theta)
=
b_{n,j}^{H}(\bar\theta_3)
+
b_{n,j}^{R}(\bar\theta),
\]
where
\[
b_{n,j}^{H}(\bar\theta_3)
:=
\begin{pmatrix}
0\\[1mm]
h_n^{-1/2}H_{n,j-1}(\bar\theta_3\backslash\theta_3^*)
\end{pmatrix},
\qquad
b_{n,j}^{R}(\bar\theta)
:=
\begin{pmatrix}
b_{n,j}^{k-1,x}(\bar\theta)\\[1mm]
h_n^{-3/2}\displaystyle\sum_{l=2}^{k}h_n^l
(L_0^l\pi_y)_{n,j-1}(\bar\theta\backslash\theta^*)
\end{pmatrix}.
\]
Let $F^b_{n,j-1}(\theta_1,\theta_3)$ be a $\mathcal F_{t_{n,j-1}}$-measurable tensor-valued random field satisfying
\begin{equation}
\partial_{\theta_1}^r\partial_{\theta_3}^s
F^b_{n,j-1}(\theta_1,\theta_3)
=
O_{n,j,\theta_1,\theta_3}(1),
\qquad
r=0,1,\quad s=0,1,2.
\label{eq:prop-main-fb-derivative-bounds}
\end{equation}

For $s=0,1,2$, we have
\begin{equation}
\begin{aligned}
\partial_{\bar\theta_3}^{s}b_{n,j}^{H}(\bar\theta_3)
&=O_{n,j,\bar\theta_3}\bigl(h_n^{-1/2}\bigr),
& b_{n,j}^{H}(\theta_3^*)&=0,\\
\partial_{\bar\theta}^{s}b_{n,j}^{R}(\bar\theta)
&=O_{n,j,\bar\theta}\bigl(h_n^{1/2}1_{\{k\ge2\}}\bigr),
& b_{n,j}^{R}(\theta^*)&=0.
\end{aligned}
\label{eq:prop-main-b-derivative-bounds}
\end{equation}

For a tensor $u$ of the same type as $\varepsilon_{n,j}$, define
\[
G_{n,j-1}^{H}(\theta_1,\bar\theta_3)[u]
:=
F^b_{n,j-1}(\theta_1,\bar\theta_3)
\bigl[
b_{n,j}^{H}(\bar\theta_3)\odot u
\bigr]
\]
and
\[
G_{n,j-1}^{R}(\theta_1,\bar\theta)[u]
:=
F^b_{n,j-1}(\theta_1,\bar\theta_3)
\bigl[
b_{n,j}^{R}(\bar\theta)\odot u
\bigr].
\]
Using \eqref{eq:prop-main-fb-derivative-bounds} and \eqref{eq:prop-main-b-derivative-bounds},
we apply Lemma~\ref{lem:predictable-martingale-field}(ii) with $\zeta_{n,j}=\varepsilon_{n,j}$,
taking $\boldsymbol\theta_{\mathrm{diff}}=\bar\theta_3$ for $G_{n,j-1}^{H}$
and $\boldsymbol\theta_{\mathrm{diff}}=\bar\theta$ for $G_{n,j-1}^{R}$. This gives
\begin{align}
\frac1n\sum_{j=1}^n
F^b_{n,j-1}(\theta_1,\bar\theta_3)
\bigl[b_{n,j}^{k-1}(\bar\theta)\odot\varepsilon_{n,j}\bigr]
&=
O_n^{\theta_1,\bar\theta}
\left(
\frac{\bar\delta_3}{(nh_n)^{1/2}}
+
\frac{h_n^{1/2}}{n^{1/2}}
\bar\delta\,1_{\{k\ge2\}}
\right)
\notag\\*
&=
O_n^{\theta_1,\bar\theta}
\left(
\frac{\bar\delta_3}{(nh_n)^{1/2}}
+
\frac{h_n^{1/2}}{n^{1/2}}\bar\delta
\right).
\label{eq:prop-main-martingale-b-full}
\end{align}

For the $x$-component, define
\[
G_{n,j-1}^{x}(\theta_1,\bar\theta)[u]
:=
F^b_{n,j-1}(\theta_1,\bar\theta_3)
\bigl[
b_{n,j}^{k-1,x}(\bar\theta)\odot u
\bigr].
\]
Since $b_{n,j}^{k-1,x}$ is the $x$-component of $b_{n,j}^{R}$,
the second line of \eqref{eq:prop-main-b-derivative-bounds} applies.
Lemma~\ref{lem:predictable-martingale-field}(ii) with $\boldsymbol\theta_{\mathrm{diff}}=\bar\theta$
and $\zeta_{n,j}=\varepsilon_{n,j}^x$ gives
\begin{align}
\frac1n\sum_{j=1}^n
F^b_{n,j-1}(\theta_1,\bar\theta_3)
\bigl[b_{n,j}^{k-1,x}(\bar\theta)\odot\varepsilon_{n,j}^x\bigr]
&=
O_n^{\theta_1,\bar\theta}
\left(
\frac{h_n^{1/2}}{n^{1/2}}
\bar\delta\,1_{\{k\ge2\}}
\right).
\label{eq:prop-main-martingale-b-x}
\end{align}

\subsubsection{Estimation of $\mathbb{Y}_n^{1',k}(\theta_1|\bar{\theta})$}

By \eqref{def:centered-y} and \eqref{def:vnk},
\begin{align*}
\mathbb{Y}_n^{1',k}(\theta_1|\bar\theta)
&=-\frac1{2n}\sum_{j=1}^n
C^{-1}_{n,j-1}(\theta_1\backslash\theta_1^*)
[C_{n,j-1}(\theta_1^*)]
-\frac1{2n}\sum_{j=1}^n
\log\det C_{n,j-1}(\theta_1\backslash\theta_1^*)
\\
&\quad
-\frac1{2n}\sum_{j=1}^n
C^{-1}_{n,j-1}(\theta_1\backslash\theta_1^*)
\Bigl[
(\mathcal D_{n,j}^{k-1,x})^{\otimes2}(\bar\theta)
-C_{n,j-1}(\theta_1^*)
-\sum_{l=1}^{k-1}h_n^lS_{n,j-1}^{l,xx}(\bar\theta)
\Bigr].
\end{align*}
Substituting \eqref{eq:prop-main-y1-prime-prep} into the last term gives
\begin{equation}
\begin{aligned}
\mathbb{Y}_n^{1',k}(\theta_1|\bar{\theta})
&=
J_{n,1}^{1'}(\theta_1)
+J_{n,2}^{1'}(\theta_1)
+J_{n,3}^{1'}(\theta_1)
+J_{n,4}^{1'}(\theta_1)
\\
&\quad
+J_{n,5}^{1'}(\theta_1,\bar{\theta})
+R_{n,1}^{1'}(\theta_1,\bar{\theta}),
\end{aligned}\label{eq:prop-main-y1-prime-value-decomp}
\end{equation}
where
\begin{align}
J_{n,1}^{1'}(\theta_1)
&:=
-\frac{1}{2n}\sum_{j=1}^n
C^{-1}_{n,j-1}(\theta_1\backslash\theta_1^*)
\bigl[C_{n,j-1}(\theta_1^*)\bigr],
\label{eq:prop-main-y1-prime-value-j1}
\\
J_{n,2}^{1'}(\theta_1)
&:=
-\frac{1}{2n}\sum_{j=1}^n
\log\det C_{n,j-1}(\theta_1\backslash\theta_1^*),
\label{eq:prop-main-y1-prime-value-j2}
\\
J_{n,3}^{1'}(\theta_1)
&:=
-\frac{1}{2n}\sum_{j=1}^n
C^{-1}_{n,j-1}(\theta_1\backslash\theta_1^*)
\Bigl[
(\varepsilon_{n,j}^x)^{\otimes 2}
-E_{n,j-1}\bigl[(\varepsilon_{n,j}^x)^{\otimes 2}\bigr]
\Bigr],
\label{eq:prop-main-y1-prime-value-j3}
\\
J_{n,4}^{1'}(\theta_1)
&:=
-\frac{1}{n}\sum_{j=1}^n
C^{-1}_{n,j-1}(\theta_1\backslash\theta_1^*)
\bigl[m_{n,j}^{k-1,x}\odot\varepsilon_{n,j}^x\bigr],
\label{eq:prop-main-y1-prime-value-j4}
\\
J_{n,5}^{1'}(\theta_1,\bar{\theta})
&:=
\frac{1}{n}\sum_{j=1}^n
C^{-1}_{n,j-1}(\theta_1\backslash\theta_1^*)
\bigl[b_{n,j}^{k-1,x}(\bar\theta)\odot\varepsilon_{n,j}^x\bigr].
\label{eq:prop-main-y1-prime-value-j5}
\end{align}
Here $R_{n,1}^{1'}$ denotes the contribution of the pointwise remainder in
\eqref{eq:prop-main-y1-prime-prep}; hence
\begin{align}
R_{n,1}^{1'}(\theta_1,\bar{\theta})
=
O_n^{\theta_1,\bar{\theta}}
\Bigl(
h_n^{(p/2)\wedge k}
+h_n\bar{\delta}\,1_{\{k\ge2\}}
\Bigr).
\label{eq:prop-main-y1-prime-value-r1}
\end{align}

Let
\begin{align}
f^{1'}(z,\theta_1):=-\frac12\Biggl\{\Tr\bigl(C^{-1}(z,\theta_1)C(z,\theta_1^*)\bigr)-d_x+\log\frac{\det C(z,\theta_1)}{\det C(z,\theta_1^*)}\Biggr\}.
\label{eq:prop-main-y1-prime-value-f}
\end{align}

By Assumptions \textup{[A4]}--\textup{[A5]},
$f^{1'}\in C_\uparrow^{1,1}$. Hence Lemma
\ref{lem:discretization-bound} gives
\begin{align}
J_{n,1}^{1'}(\theta_1)+J_{n,2}^{1'}(\theta_1)
&=
\frac1n\sum_{j=1}^n f^{1'}(Z_{t_{n,j-1}},\theta_1)
\notag\\
&=
\mathbb{Y}^{1'}(\theta_1)+O_n^{\theta_1}(h_n^\epsilon).
\label{eq:prop-main-y1-prime-value-main}
\end{align}
Moreover,
\begin{align}
J_{n,3}^{1'}(\theta_1)
&=O_n^{\theta_1}\bigl(n^{-1/2}\bigr),
\label{eq:prop-main-y1-prime-value-j3-main}
\\
J_{n,4}^{1'}(\theta_1)
&=O_n^{\theta_1}
\left(\frac{h_n^{k-1/2}}{n^{1/2}}\right)
=O_n^{\theta_1}\bigl(h_n^{(p/2)\wedge k}\bigr),
\label{eq:prop-main-y1-prime-value-j4-main}
\\
J_{n,5}^{1'}(\theta_1,\bar\theta)
&=O_n^{\theta_1,\bar\theta}
\left(
\frac{h_n^{1/2}}{n^{1/2}}\bar\delta\,1_{\{k\ge2\}}
\right)
\label{eq:prop-main-y1-prime-value-j5-main}
\end{align}
by \eqref{eq:prop-main-martingale-quadratic-x},
\eqref{eq:prop-main-martingale-mean-x}, and
\eqref{eq:prop-main-martingale-b-x}, respectively. Hence
\begin{align}
J_{n,3}^{1'}(\theta_1)
+J_{n,4}^{1'}(\theta_1)
+J_{n,5}^{1'}(\theta_1,\bar{\theta})
+R_{n,1}^{1'}(\theta_1,\bar{\theta})
=
O_n^{\theta_1,\bar{\theta}}(h_n^\epsilon)
\label{eq:prop-main-y1-prime-value-rem}
\end{align}
for a possibly smaller $\epsilon>0$, by \eqref{eq:bumpeq-consequence} and the
boundedness of the parameter sets. Combining
\eqref{eq:prop-main-y1-prime-value-decomp},
\eqref{eq:prop-main-y1-prime-value-main}, and
\eqref{eq:prop-main-y1-prime-value-rem}, we obtain
\begin{align}
\mathbb{Y}_n^{1',k}(\theta_1|\bar{\theta})
=
\mathbb{Y}^{1'}(\theta_1)+O_n^{\theta_1,\bar{\theta}}(h_n^\epsilon).
\label{eq:prop-main-y1-prime-value-final}
\end{align}

This proves Proposition~\ref{prop:adaptive-estimation-error}\textup{($1'$)}(a).

\subsubsection{Estimation of $\partial_{\theta_1}\mathbb{Y}_n^{1',k}(\theta_1^*|\bar{\theta})$}

For a positive-definite matrix field $M(\theta_1)$,
\begin{align}
\partial_{\theta_1}\log\det M
=
-(\partial_{\theta_1}M^{-1})[M].
\label{eq:prop-main-y1-prime-score-logdet}
\end{align}
Applying \eqref{eq:prop-main-y1-prime-score-logdet} with $M=C$,
\eqref{def:centered-y} and \eqref{def:vnk} imply

\begin{align*}
\partial_{\theta_1}\mathbb{Y}_n^{1',k}(\theta_1^*|\bar\theta)
&=
-\frac1{2n}\sum_{j=1}^n
(\partial_{\theta_1}C^{-1})_{n,j-1}(\theta_1^*)
\Bigl[
(\mathcal D_{n,j}^{k-1,x})^{\otimes2}(\bar\theta)
-\sum_{l=1}^{k-1}h_n^lS_{n,j-1}^{l,xx}(\bar\theta)
-C_{n,j-1}(\theta_1^*)
\Bigr].
\end{align*}
Substituting \eqref{eq:prop-main-y1-prime-prep} gives
\begin{align}
\partial_{\theta_1}\mathbb{Y}_n^{1',k}(\theta_1^*|\bar{\theta})
&=
K_{n,1}^{1'}
+K_{n,2}^{1'}
+K_{n,3}^{1'}(\bar{\theta})
+R_{n,2}^{1'}(\bar{\theta}),
\label{eq:prop-main-y1-prime-score-decomp}
\end{align}
where
\begin{align}
K_{n,1}^{1'}
&:=
-\frac{1}{2n}\sum_{j=1}^n
(\partial_{\theta_1}C^{-1})_{n,j-1}(\theta_1^*)
\Bigl[
(\varepsilon_{n,j}^x)^{\otimes 2}
-E_{n,j-1}\bigl[(\varepsilon_{n,j}^x)^{\otimes 2}\bigr]
\Bigr],
\label{eq:prop-main-y1-prime-score-k1}
\\
K_{n,2}^{1'}
&:=
-\frac{1}{n}\sum_{j=1}^n
(\partial_{\theta_1}C^{-1})_{n,j-1}(\theta_1^*)
\bigl[m_{n,j}^{k-1,x}\odot\varepsilon_{n,j}^x\bigr],
\label{eq:prop-main-y1-prime-score-k2}
\\
K_{n,3}^{1'}(\bar{\theta})
&:=
\frac{1}{n}\sum_{j=1}^n
(\partial_{\theta_1}C^{-1})_{n,j-1}(\theta_1^*)
\bigl[b_{n,j}^{k-1,x}(\bar\theta)\odot\varepsilon_{n,j}^x\bigr].
\label{eq:prop-main-y1-prime-score-k3}
\end{align}
Here $R_{n,2}^{1'}$ denotes the contribution of the pointwise remainder in
\eqref{eq:prop-main-y1-prime-prep}; hence
\begin{align}
R_{n,2}^{1'}(\bar{\theta})
=
O_n^{\bar{\theta}}
\Bigl(
h_n^{(p/2)\wedge k}
+h_n\bar{\delta}\,1_{\{k\ge2\}}
\Bigr).
\label{eq:prop-main-y1-prime-score-r2}
\end{align}

By \eqref{def:M1'},

\begin{align}
K_{n,1}^{1'}
=
n^{-1/2}M_n^{1'}.
\label{eq:prop-main-y1-prime-score-k1-main}
\end{align}

By \eqref{eq:prop-main-martingale-mean-x} and
\eqref{eq:prop-main-martingale-b-x}, respectively, we have

\begin{align}
K_{n,2}^{1'}
&=O_n
\left(\frac{h_n^{k-1/2}}{n^{1/2}}\right)
=O_n\bigl(h_n^{(p/2)\wedge k}\bigr),
\label{eq:prop-main-y1-prime-score-k2-main}
\\
K_{n,3}^{1'}(\bar{\theta})
&=O_n^{\bar{\theta}}
\left(
\frac{h_n^{1/2}}{n^{1/2}}\bar\delta\,1_{\{k\ge2\}}
\right)
=O_n^{\bar{\theta}}
\left(
\frac{h_n^{1/2}}{n^{1/2}}1_{\{k\ge2\}}
\right)
\label{eq:prop-main-y1-prime-score-k3-main}
\end{align}

Combining \eqref{eq:prop-main-y1-prime-score-decomp},
\eqref{eq:prop-main-y1-prime-score-k1-main},
\eqref{eq:prop-main-y1-prime-score-k2-main},
\eqref{eq:prop-main-y1-prime-score-k3-main}, and
\eqref{eq:prop-main-y1-prime-score-r2}
, and using
\eqref{eq:prop-main-M-order} for the second equality, we obtain
\begin{align}
\partial_{\theta_1}\mathbb{Y}_n^{1',k}(\theta_1^*|\bar{\theta})
&=
n^{-1/2}M_n^{1'}
+
O_n^{\bar{\theta}}
\Bigl(
h_n\bar{\delta}\,1_{\{k\ge2\}}
+\frac{h_n^{1/2}}{n^{1/2}}\,1_{\{k\ge2\}}
+h_n^{(p/2)\wedge k}
\Bigr)
\label{eq:prop-main-y1-prime-score-final-1}
\\
&=
O_n^{\bar{\theta}}
\Bigl(
h_n\bar{\delta}\,1_{\{k\ge2\}}
+h_n^{(p/2)\wedge k}
+\frac1{n^{1/2}}
\Bigr).
\label{eq:prop-main-y1-prime-score-final-2}
\end{align}

This proves Proposition~\ref{prop:adaptive-estimation-error}\textup{($1'$)}(b).

\subsubsection{Estimation of $\partial_{\theta_1}^2\mathbb{Y}_n^{1',k}(\theta_1|\bar{\theta})$}

For a positive-definite matrix field $M(\theta_1)$,
\[
\partial_{\theta_1}^2\log\det M
=
-(\partial_{\theta_1}^2M^{-1})[M]
-(\partial_{\theta_1}M^{-1})[\partial_{\theta_1}M].
\]
Using this identity with $M=C$, we decompose
\begin{align}
\partial_{\theta_1}^2\mathbb{Y}_n^{1',k}(\theta_1|\bar{\theta})
=
I_{n,1}^{1'}(\theta_1)
+I_{n,2}^{1'}(\theta_1,\bar{\theta}),
\label{eq:prop-main-y1-prime-hessian-decomp}
\end{align}
where
\begin{align}
I_{n,1}^{1'}(\theta_1)
&:=
\frac{1}{2n}\sum_{j=1}^n
(\partial_{\theta_1}C^{-1})_{n,j-1}(\theta_1)
[\partial_{\theta_1}C_{n,j-1}(\theta_1)],
\label{eq:prop-main-y1-prime-hessian-i1}
\\
I_{n,2}^{1'}(\theta_1,\bar{\theta})
&:=
-\frac{1}{2n}\sum_{j=1}^n
(\partial_{\theta_1}^2C^{-1})_{n,j-1}(\theta_1)
\Bigl[
(\mathcal{D}_{n,j}^{k-1,x})^{\otimes 2}(\bar{\theta})
-C_{n,j-1}(\theta_1)
-\sum_{l=1}^{k-1} h_n^l S_{n,j-1}^{l,xx}(\bar{\theta})
\Bigr].
\label{eq:prop-main-y1-prime-hessian-i2}
\end{align}
By Taylor's formula,
\begin{align}
I_{n,1}^{1'}(\theta_1)
= I_{n,1}^{1'}(\theta_1^*) + O_n^{\theta_1}(\delta_1).
\label{eq:prop-main-y1-prime-hessian-i1-diff}
\end{align}
Moreover,
$\partial_{\theta_1}C^{-1}=-C^{-1}(\partial_{\theta_1}C)C^{-1}$ and
$(\partial_{\theta_1}C^{-1})[\partial_{\theta_1}C]\in C_\uparrow^{1,1}$.
Hence \eqref{def:gamma} and Lemma~\ref{lem:discretization-bound} give
\begin{align}
I_{n,1}^{1'}(\theta_1)
&=
\frac{1}{2n}\sum_{j=1}^n
(\partial_{\theta_1}C^{-1})_{n,j-1}(\theta_1^*)
[\partial_{\theta_1}C_{n,j-1}(\theta_1^*)]
+O_n^{\theta_1}(\delta_1)
\notag\\
&=-\Gamma^{1'}
+O_n^{\theta_1}(h_n^\epsilon+\delta_1).
\label{eq:prop-main-y1-prime-hessian-i1-main}
\end{align}
By Taylor's formula,\[
C_{n,j-1}(\theta_1^*)-C_{n,j-1}(\theta_1)
=O_{n,j}^{\theta_1}(\delta_1).
\]

Moreover,
$(\partial_{\theta_1}^2C^{-1})_{n,j-1}(\theta_1)
=O_{n,j}^{\theta_1}(1)$.
 Hence replacing
$C_{n,j-1}(\theta_1)$ in \eqref{eq:prop-main-y1-prime-hessian-i2} by
$C_{n,j-1}(\theta_1^*)$ contributes
$O_n^{\theta_1,\bar\theta}(\delta_1)$. Substituting
\eqref{eq:prop-main-y1-prime-prep} then gives
\begin{align}
I_{n,2}^{1'}(\theta_1,\bar\theta)
&=
I_{n,2,\varepsilon}^{1'}(\theta_1)
+I_{n,2,m}^{1'}(\theta_1)
+I_{n,2,b}^{1'}(\theta_1,\bar\theta)
+R_{n,3}^{1'}(\theta_1,\bar\theta),
\label{eq:prop-main-y1-prime-hessian-i2-decomp}
\end{align}
where
\begin{align}
I_{n,2,\varepsilon}^{1'}(\theta_1)
&:=
-\frac{1}{2n}\sum_{j=1}^n
(\partial_{\theta_1}^2C^{-1})_{n,j-1}(\theta_1)
\Bigl[
(\varepsilon_{n,j}^x)^{\otimes2}
-E_{n,j-1}[(\varepsilon_{n,j}^x)^{\otimes2}]
\Bigr],
\label{eq:prop-main-y1-prime-hessian-i2-epsilon}
\\
I_{n,2,m}^{1'}(\theta_1)
&:=
-\frac1n\sum_{j=1}^n
(\partial_{\theta_1}^2C^{-1})_{n,j-1}(\theta_1)
[m_{n,j}^{k-1,x}\odot\varepsilon_{n,j}^x],
\label{eq:prop-main-y1-prime-hessian-i2-m}
\\
I_{n,2,b}^{1'}(\theta_1,\bar\theta)
&:=
\frac1n\sum_{j=1}^n
(\partial_{\theta_1}^2C^{-1})_{n,j-1}(\theta_1)
[b_{n,j}^{k-1,x}(\bar\theta)\odot\varepsilon_{n,j}^x].
\label{eq:prop-main-y1-prime-hessian-i2-b}
\end{align}
Here $R_{n,3}^{1'}$ collects the pointwise remainder in
\eqref{eq:prop-main-y1-prime-prep} and the preceding replacement error; hence
\begin{align}
R_{n,3}^{1'}(\theta_1,\bar\theta)
=
O_n^{\theta_1,\bar\theta}
\Bigl(
h_n^{(p/2)\wedge k}
+h_n\bar\delta\,1_{\{k\ge2\}}
+\delta_1
\Bigr).
\label{eq:prop-main-y1-prime-hessian-i2-r}
\end{align}

By \eqref{eq:prop-main-martingale-quadratic-x},
\eqref{eq:prop-main-martingale-mean-x}, and
\eqref{eq:prop-main-martingale-b-x}, respectively, we have

\begin{align}
I_{n,2,\varepsilon}^{1'}(\theta_1)
&=O_n^{\theta_1}(n^{-1/2}),
\label{eq:prop-main-y1-prime-hessian-i2-epsilon-main}
\\
I_{n,2,m}^{1'}(\theta_1)
&=O_n^{\theta_1}
\left(\frac{h_n^{k-1/2}}{n^{1/2}}\right)
=O_n^{\theta_1}\bigl(h_n^{(p/2)\wedge k}\bigr),
\label{eq:prop-main-y1-prime-hessian-i2-m-main}
\\
I_{n,2,b}^{1'}(\theta_1,\bar\theta)
&=O_n^{\theta_1,\bar\theta}
\left(
\frac{h_n^{1/2}}{n^{1/2}}\bar\delta\,1_{\{k\ge2\}}
\right)
\label{eq:prop-main-y1-prime-hessian-i2-b-main}
\end{align}
Consequently,
\begin{align}
I_{n,2}^{1'}(\theta_1,\bar{\theta})
=
O_n^{\theta_1,\bar{\theta}}
\Bigl(
h_n^{(p/2)\wedge k}
+h_n\bar{\delta}\,1_{\{k\ge2\}}
+\delta_1
+\frac1{n^{1/2}}
\Bigr).
\label{eq:prop-main-y1-prime-hessian-i2-main}
\end{align}
Combining \eqref{eq:prop-main-y1-prime-hessian-decomp},
\eqref{eq:prop-main-y1-prime-hessian-i1-main}, and
\eqref{eq:prop-main-y1-prime-hessian-i2-main} with
\eqref{eq:bumpeq-consequence}, we obtain
\begin{align}
\partial_{\theta_1}^2\mathbb{Y}_n^{1',k}(\theta_1|\bar{\theta})
=
-\Gamma^{1'}
+O_n^{\theta_1,\bar{\theta}}
\Bigl(
h_n^\epsilon+\delta_1+\bar{\delta}\,1_{\{k\ge2\}}
\Bigr).
\label{eq:prop-main-y1-prime-hessian-final-1}
\end{align}
Moreover, by \eqref{eq:prop-main-y1-prime-hessian-i1-diff} and
\eqref{eq:prop-main-y1-prime-hessian-i2-main},
\begin{align}
\partial_{\theta_1}^2\mathbb{Y}_n^{1',k}(\theta_1|\bar{\theta})
&=
\partial_{\theta_1}^2\mathbb{Y}_n^{1',k}(\theta_1^*|\bar{\theta})
\notag\\
&\quad
+O_n^{\theta_1,\bar{\theta}}
\Bigl(
h_n^{(p/2)\wedge k}
+h_n\bar{\delta}\,1_{\{k\ge2\}}
+\delta_1
+\frac1{n^{1/2}}
\Bigr).
\label{eq:prop-main-y1-prime-hessian-final-2}
\end{align}

This proves Proposition~\ref{prop:adaptive-estimation-error}\textup{($1'$)}(c).

\subsubsection{Estimation of $\mathbb{Y}_n^{1,k}(\theta_1|\bar{\theta})$}

We first record the block identities for $S^0$ used in the analysis of
$\mathbb{Y}_n^{1,k}$ and its derivatives. By \eqref{eq:s0-matrix},
\[
S^0(z,\theta_1,\theta_3)
=
\begin{pmatrix}
I_{d_x}&0\\[1mm]
\frac12(\partial_xH)(z,\theta_3)&I_{d_y}
\end{pmatrix}
\begin{pmatrix}
C(z,\theta_1)&0\\
0&\frac1{12}V(z,\theta_1,\theta_3)
\end{pmatrix}
\begin{pmatrix}
I_{d_x}&\frac12(\partial_xH)(z,\theta_3)^\star\\[1mm]
0&I_{d_y}
\end{pmatrix}.
\]
The two triangular factors are independent of $\theta_1$. Therefore, for
any $\theta_1,\theta_1'\in\Theta_1$,
\begin{align}
&(S^0)^{-1}(z,\theta_1\backslash\theta_1',\theta_3)
[S^0(z,\theta_1',\theta_3)]
\notag\\
&\qquad=
C^{-1}(z,\theta_1\backslash\theta_1')[C(z,\theta_1')]
+V^{-1}(z,\theta_1\backslash\theta_1',\theta_3)
[V(z,\theta_1',\theta_3)],
\label{eq:prop-main-s0-trace-block}
\\
&\log\det S^0(z,\theta_1\backslash\theta_1',\theta_3)
\notag\\
&\qquad=
\log\frac{\det C(z,\theta_1)}{\det C(z,\theta_1')}
+\log\frac{\det V(z,\theta_1,\theta_3)}{\det V(z,\theta_1',\theta_3)},
\label{eq:prop-main-s0-determinant-block}
\\
&(\partial_{\theta_1}(S^0)^{-1})
[\partial_{\theta_1}S^0]
=
(\partial_{\theta_1}C^{-1})[\partial_{\theta_1}C]
+(\partial_{\theta_1}V^{-1})[\partial_{\theta_1}V].
\label{eq:prop-main-s0-derivative-block}
\end{align}

By \eqref{def:centered-y} and \eqref{def:vnk},
\begin{align*}
\mathbb{Y}_n^{1,k}(\theta_1|\bar\theta)
&=-\frac1{2n}\sum_{j=1}^n
(S^0)^{-1}_{n,j-1}(\theta_1\backslash\theta_1^*,\bar\theta_3)
[S^0_{n,j-1}(\theta_1^*,\bar\theta_3)]
\\
&\quad
-\frac1{2n}\sum_{j=1}^n
\log\det S^0_{n,j-1}(\theta_1\backslash\theta_1^*,\bar\theta_3)
\\
&\quad
-\frac1{2n}\sum_{j=1}^n
(S^0)^{-1}_{n,j-1}(\theta_1\backslash\theta_1^*,\bar\theta_3)
\Bigl[
(\mathcal D_{n,j}^{k-1})^{\otimes2}(\bar\theta)
-S^0_{n,j-1}(\theta_1^*,\bar\theta_3)
-\sum_{l=1}^{k-1}h_n^lS_{n,j-1}^{l}(\bar\theta)
\Bigr].
\end{align*}
Substituting \eqref{eq:prop-main-y1-prep} into the last term gives
\begin{equation}
\begin{aligned}
\mathbb{Y}_n^{1,k}(\theta_1|\bar{\theta})
&=
J_{n,1}^{1}(\theta_1,\bar{\theta}_3)
+J_{n,2}^{1}(\theta_1,\bar{\theta}_3)
+J_{n,3}^{1}(\theta_1,\bar{\theta}_3)
\\
&\quad
+J_{n,4}^{1}(\theta_1,\bar{\theta}_3)
+J_{n,5}^{1}(\theta_1,\bar{\theta})
+R_{n,1}^{1}(\theta_1,\bar{\theta}),
\end{aligned}\label{eq:prop-main-y1-value-decomp}
\end{equation}
where
\begin{align}
J_{n,1}^{1}(\theta_1,\bar{\theta}_3)
&:=
-\frac{1}{2n}\sum_{j=1}^n
(S^0)^{-1}_{n,j-1}(\theta_1\backslash\theta_1^*,\bar{\theta}_3)
\bigl[S^0_{n,j-1}(\theta_1^*,\bar{\theta}_3)\bigr],
\label{eq:prop-main-y1-value-j1}
\\
J_{n,2}^{1}(\theta_1,\bar{\theta}_3)
&:=
-\frac{1}{2n}\sum_{j=1}^n
\log\det S^0_{n,j-1}(\theta_1\backslash\theta_1^*,\bar{\theta}_3),
\label{eq:prop-main-y1-value-j2}
\\
J_{n,3}^{1}(\theta_1,\bar{\theta}_3)
&:=
-\frac{1}{2n}\sum_{j=1}^n
(S^0)^{-1}_{n,j-1}(\theta_1\backslash\theta_1^*,\bar{\theta}_3)
\Bigl[
\varepsilon_{n,j}^{\otimes 2}
-E_{n,j-1}\bigl[\varepsilon_{n,j}^{\otimes 2}\bigr]
\Bigr],
\label{eq:prop-main-y1-value-j3}
\\
J_{n,4}^{1}(\theta_1,\bar{\theta}_3)
&:=
-\frac{1}{n}\sum_{j=1}^n
(S^0)^{-1}_{n,j-1}(\theta_1\backslash\theta_1^*,\bar{\theta}_3)
\bigl[m_{n,j}^{k-1}\odot\varepsilon_{n,j}\bigr],
\label{eq:prop-main-y1-value-j4}
\\
J_{n,5}^{1}(\theta_1,\bar{\theta})
&:=
\frac{1}{n}\sum_{j=1}^n
(S^0)^{-1}_{n,j-1}(\theta_1\backslash\theta_1^*,\bar{\theta}_3)
\bigl[b_{n,j}^{k-1}(\bar\theta)\odot\varepsilon_{n,j}\bigr].
\label{eq:prop-main-y1-value-j5}
\end{align}
Here $R_{n,1}^{1}$ denotes the contribution of the pointwise remainder in
\eqref{eq:prop-main-y1-prep}; hence
\begin{align}
R_{n,1}^{1}(\theta_1,\bar{\theta})
=
O_n^{\theta_1,\bar{\theta}}
\Bigl(
h_n^{(p/2)\wedge k}
+h_n^{-1}\bar{\delta}_3^2
+\bar{\delta}_3
+h_n\bar{\delta}
\Bigr).
\label{eq:prop-main-y1-value-r1}
\end{align}
Let
\begin{align}
f^{1}(z,\theta_1,\bar{\theta}_3)
:=-\frac12\Biggl\{
&\Tr\bigl(C^{-1}(z,\theta_1)C(z,\theta_1^*)\bigr)-d_x
+\log\frac{\det C(z,\theta_1)}{\det C(z,\theta_1^*)}
\notag\\
&+\Tr\bigl(
V^{-1}(z,\theta_1,\bar\theta_3)
V(z,\theta_1^*,\bar\theta_3)
\bigr)-d_y
\notag\\
&+\log\frac{\det V(z,\theta_1,\bar\theta_3)}{\det V(z,\theta_1^*,\bar\theta_3)}
\Biggr\}.
\label{eq:prop-main-y1-value-f}
\end{align}
By \eqref{eq:prop-main-s0-trace-block} and
\eqref{eq:prop-main-s0-determinant-block}, the first two terms in
\eqref{eq:prop-main-y1-value-decomp} are exactly the empirical average of
$f^1$. Moreover, $f^1\in C_\uparrow^{1,1}$ by Assumptions
\textup{[A4]}--\textup{[A5]}. Hence Lemma
\ref{lem:discretization-bound} and the preceding identities yield

\begin{align}
J_{n,1}^{1}(\theta_1,\bar{\theta}_3)
+J_{n,2}^{1}(\theta_1,\bar{\theta}_3)
&=
\frac1n\sum_{j=1}^n f^{1}(Z_{t_{n,j-1}},\theta_1,\bar{\theta}_3)
\notag\\
&=
\int f^1(z,\theta_1,\bar\theta_3)\,\nu^*(dz)
+O_n^{\theta_1,\bar\theta_3}(h_n^\epsilon)
\notag\\
&=
\int f^1(z,\theta_1,\theta_3^*)\,\nu^*(dz)
+O_n^{\theta_1,\bar\theta_3}(h_n^\epsilon+\bar\delta_3)
\notag\\
&=
\mathbb{Y}^{1}(\theta_1)
+O_n^{\theta_1,\bar{\theta}_3}(h_n^\epsilon+\bar{\delta}_3).
\label{eq:prop-main-y1-value-main}
\end{align}
The third equality follows from the $C_\uparrow^{0,3}$ regularity in
$\theta_3$ and Remark \ref{rem:nu-moment}; the last equality follows from
the definition of $\mathbb Y^1$.
 Moreover,
\begin{align}
J_{n,3}^{1}(\theta_1,\bar\theta_3)
&=O_n^{\theta_1,\bar\theta_3}\bigl(n^{-1/2}\bigr),
\label{eq:prop-main-y1-value-j3-main}
\\
J_{n,4}^{1}(\theta_1,\bar\theta_3)
&=O_n^{\theta_1,\bar\theta_3}
\left(\frac{h_n^{k-1/2}}{n^{1/2}}\right)
=O_n^{\theta_1,\bar\theta_3}\bigl(h_n^{(p/2)\wedge k}\bigr),
\label{eq:prop-main-y1-value-j4-main}
\\
J_{n,5}^{1}(\theta_1,\bar\theta)
&=O_n^{\theta_1,\bar\theta}
\left(
\frac{\bar\delta_3}{(nh_n)^{1/2}}
+\frac{h_n^{1/2}}{n^{1/2}}\bar\delta
\right)
\label{eq:prop-main-y1-value-j5-main}
\end{align}
by \eqref{eq:prop-main-martingale-quadratic-full},
\eqref{eq:prop-main-martingale-mean-full}, and
\eqref{eq:prop-main-martingale-b-full}, respectively. Since
$(nh_n)^{-1/2}=o(1)$, we obtain
\begin{align}
J_{n,3}^{1}(\theta_1,\bar{\theta}_3)
+J_{n,4}^{1}(\theta_1,\bar\theta_3)
+J_{n,5}^{1}(\theta_1,\bar{\theta})
+R_{n,1}^{1}(\theta_1,\bar{\theta})
=
O_n^{\theta_1,\bar{\theta}}
\Bigl(
h_n^{-1}\bar{\delta}_3^2+\bar{\delta}_3+h_n^\epsilon
\Bigr)
\label{eq:prop-main-y1-value-rem}
\end{align}
by \eqref{eq:bumpeq-consequence} and the boundedness of the parameter sets.
Therefore, combining \eqref{eq:prop-main-y1-value-decomp},
\eqref{eq:prop-main-y1-value-main}, and
\eqref{eq:prop-main-y1-value-rem}, we obtain
\begin{align}
\mathbb{Y}_n^{1,k}(\theta_1|\bar{\theta})
=
\mathbb{Y}^1(\theta_1)
+
O_n^{\theta_1,\bar{\theta}}
\Bigl(
h_n^{-1}\bar{\delta}_3^2+\bar{\delta}_3+h_n^\epsilon
\Bigr).
\label{eq:prop-main-y1-value-final}
\end{align}

This proves Proposition~\ref{prop:adaptive-estimation-error}\textup{($1$)}(a).

\subsubsection{Estimation of $\partial_{\theta_1}\mathbb{Y}_n^{1,k}(\theta_1^*|\bar{\theta})$}

Applying \eqref{eq:prop-main-y1-prime-score-logdet} with $M=S^0$,
\eqref{def:centered-y} and \eqref{def:vnk} imply

\begin{align*}
\partial_{\theta_1}\mathbb{Y}_n^{1,k}(\theta_1^*|\bar\theta)
&=
-\frac1{2n}\sum_{j=1}^n
(\partial_{\theta_1}(S^0)^{-1})_{n,j-1}
(\theta_1^*,\bar\theta_3)
\Bigl[
(\mathcal D_{n,j}^{k-1})^{\otimes2}(\bar\theta)
-\sum_{l=1}^{k-1}h_n^lS_{n,j-1}^{l}(\bar\theta)
-S^0_{n,j-1}(\theta_1^*,\bar\theta_3)
\Bigr].
\end{align*}
Substituting \eqref{eq:prop-main-y1-prep} gives
\begin{align}
\partial_{\theta_1}\mathbb{Y}_n^{1,k}(\theta_1^*|\bar{\theta})
&=
K_{n,1}^{1}(\bar{\theta}_3)
+K_{n,2}^{1}(\bar\theta_3)
+K_{n,3}^{1}(\bar{\theta})
+R_{n,2}^{1}(\bar{\theta}),
\label{eq:prop-main-y1-score-decomp}
\end{align}
where
\begin{align}
K_{n,1}^{1}(\bar{\theta}_3)
&:=
-\frac{1}{2n}\sum_{j=1}^n
(\partial_{\theta_1}(S^0)^{-1})_{n,j-1}(\theta_1^*,\bar{\theta}_3)
\Bigl[
\varepsilon_{n,j}^{\otimes 2}
-E_{n,j-1}\bigl[\varepsilon_{n,j}^{\otimes 2}\bigr]
\Bigr],
\label{eq:prop-main-y1-score-k1}
\\
K_{n,2}^{1}(\bar\theta_3)
&:=
-\frac{1}{n}\sum_{j=1}^n
(\partial_{\theta_1}(S^0)^{-1})_{n,j-1}(\theta_1^*,\bar{\theta}_3)
\bigl[m_{n,j}^{k-1}\odot\varepsilon_{n,j}\bigr],
\label{eq:prop-main-y1-score-k2}
\\
K_{n,3}^{1}(\bar{\theta})
&:=
\frac{1}{n}\sum_{j=1}^n
(\partial_{\theta_1}(S^0)^{-1})_{n,j-1}(\theta_1^*,\bar{\theta}_3)
\bigl[b_{n,j}^{k-1}(\bar\theta)\odot\varepsilon_{n,j}\bigr].
\label{eq:prop-main-y1-score-k3}
\end{align}
Here $R_{n,2}^{1}$ denotes the contribution of the pointwise remainder in
\eqref{eq:prop-main-y1-prep}; hence
\begin{align}
R_{n,2}^{1}(\bar{\theta})
=
O_n^{\bar{\theta}}
\Bigl(
h_n^{(p/2)\wedge k}
+h_n^{-1}\bar{\delta}_3^2
+\bar{\delta}_3
+h_n\bar{\delta}
\Bigr).
\label{eq:prop-main-y1-score-r2}
\end{align}

The summands in \eqref{eq:prop-main-y1-score-k1} and their
first two derivatives in $\bar\theta_3$ are conditionally centred
and $O_{n,j,\bar\theta_3}(1)$. Hence
Lemma~\ref{lem:high-frequency-order}(ii), with
$\alpha_n=0$ and $\beta_n=1$, gives

\begin{align}
K_{n,1}^{1}(\bar\theta_3)
&=
-\frac{1}{2n}\sum_{j=1}^n
(\partial_{\theta_1}(S^0)^{-1})_{n,j-1}(\theta_1^*,\theta_3^*)
\Bigl[
\varepsilon_{n,j}^{\otimes2}
-E_{n,j-1}[\varepsilon_{n,j}^{\otimes2}]
\Bigr]
+O_n^{\bar\theta_3}(\bar\delta_3n^{-1/2})
\notag\\
&=
\frac{1}{n^{1/2}}M_n^1
+O_n^{\bar\theta_3}(\bar\delta_3n^{-1/2}).
\label{eq:prop-main-y1-score-k1-main}
\end{align}

Here the second equality follows from \eqref{def:M1}.

The $m$- and $b$-terms satisfy
\begin{align}
K_{n,2}^{1}(\bar\theta_3)
&=O_n^{\bar\theta_3}
\left(\frac{h_n^{k-1/2}}{n^{1/2}}\right)
=O_n^{\bar\theta_3}\bigl(h_n^{(p/2)\wedge k}\bigr),
\label{eq:prop-main-y1-score-k2-main}
\\
K_{n,3}^{1}(\bar{\theta})
&=O_n^{\bar{\theta}}
\left(
\frac{\bar\delta_3}{(nh_n)^{1/2}}
+\frac{h_n^{1/2}}{n^{1/2}}\bar\delta
\right)
\label{eq:prop-main-y1-score-k3-main}
\end{align}
Since $(nh_n)^{-1/2}=o(1)$, combining \eqref{eq:prop-main-y1-score-decomp},
\eqref{eq:prop-main-y1-score-k1-main}, \eqref{eq:prop-main-y1-score-k2-main},
\eqref{eq:prop-main-y1-score-k3-main}, and \eqref{eq:prop-main-y1-score-r2}
gives
\begin{align}
\partial_{\theta_1}\mathbb{Y}_n^{1,k}(\theta_1^*|\bar{\theta})
&=
\frac{1}{n^{1/2}}M_n^1
+
O_n^{\bar{\theta}}
\Bigl(
h_n^{-1}\bar{\delta}_3^2
+\bar{\delta}_3
+h_n\bar{\delta}
+h_n^{(p/2)\wedge k}
+\frac{h_n^{1/2}}{n^{1/2}}\bar{\delta}
\Bigr)
\label{eq:prop-main-y1-score-final-1}
\\
&=
O_n^{\bar{\theta}}
\Bigl(
h_n^{-1}\bar{\delta}_3^2
+\bar{\delta}_3
+h_n\bar{\delta}
+h_n^{(p/2)\wedge k}
+\frac1{n^{1/2}}
\Bigr),
\label{eq:prop-main-y1-score-final-2}
\end{align}
where the second equality follows from \eqref{eq:prop-main-M-order}.

This proves Proposition~\ref{prop:adaptive-estimation-error}\textup{($1$)}(b).

\subsubsection{Estimation of $\partial_{\theta_1}^2\mathbb{Y}_n^{1,k}(\theta_1|\bar{\theta})$}

Using the same second-derivative identity as above with $M=S^0$, we decompose
\begin{align}
\partial_{\theta_1}^2\mathbb{Y}_n^{1,k}(\theta_1|\bar{\theta})
=
I_{n,1}^{1}(\theta_1,\bar{\theta}_3)
+I_{n,2}^{1}(\theta_1,\bar{\theta}),
\label{eq:prop-main-y1-hessian-decomp}
\end{align}
where
\begin{align}
I_{n,1}^{1}(\theta_1,\bar{\theta}_3)
&:=
\frac{1}{2n}\sum_{j=1}^n
(\partial_{\theta_1}(S^0)^{-1})_{n,j-1}(\theta_1,\bar{\theta}_3)
[\partial_{\theta_1}S^0_{n,j-1}(\theta_1,\bar{\theta}_3)],
\label{eq:prop-main-y1-hessian-i1}
\\
I_{n,2}^{1}(\theta_1,\bar{\theta})
&:=
-\frac{1}{2n}\sum_{j=1}^n
(\partial_{\theta_1}^2(S^0)^{-1})_{n,j-1}(\theta_1,\bar{\theta}_3)
\Bigl[
(\mathcal{D}_{n,j}^{k-1})^{\otimes 2}(\bar{\theta})
-S^0_{n,j-1}(\theta_1,\bar{\theta}_3)
-\sum_{l=1}^{k-1} h_n^l S_{n,j-1}^{l}(\bar{\theta})
\Bigr].
\label{eq:prop-main-y1-hessian-i2}
\end{align}
By Taylor's formula,
\begin{align}
I_{n,1}^{1}(\theta_1,\bar{\theta}_3)
= I_{n,1}^{1}(\theta_1^*,\bar{\theta}_3)
+ O_n^{\theta_1,\bar\theta_3}(\delta_1).
\label{eq:prop-main-y1-hessian-i1-diff}
\end{align}
By \eqref{eq:prop-main-s0-derivative-block}, the integrand at
$\theta_1^*$ is the sum of the corresponding $C$- and $V$-integrands and
belongs to $C_\uparrow^{1,1}$. Hence
\eqref{eq:prop-main-gamma1} and Lemma~\ref{lem:discretization-bound} give
\begin{align}
I_{n,1}^{1}(\theta_1,\bar{\theta}_3)
&=
\frac{1}{2n}\sum_{j=1}^n
(\partial_{\theta_1}(S^0)^{-1})_{n,j-1}(\theta_1^*,\bar{\theta}_3)
[\partial_{\theta_1}S^0_{n,j-1}(\theta_1^*,\bar{\theta}_3)]
+O_n^{\theta_1,\bar\theta_3}(\delta_1)
\notag\\
&=-\Gamma^1(\bar{\theta}_3)
+O_n^{\theta_1,\bar\theta_3}(h_n^\epsilon+\delta_1).
\label{eq:prop-main-y1-hessian-i1-main}
\end{align}
By Taylor's formula,\[
S^0_{n,j-1}(\theta_1^*,\bar\theta_3)
-S^0_{n,j-1}(\theta_1,\bar\theta_3)
=O_{n,j}^{\theta_1,\bar\theta_3}(\delta_1).
\]

Moreover,
$(\partial_{\theta_1}^2(S^0)^{-1})_{n,j-1}
(\theta_1,\bar\theta_3)
=O_{n,j}^{\theta_1,\bar\theta_3}(1)$.
 Hence replacing
$S^0_{n,j-1}(\theta_1,\bar\theta_3)$ in
\eqref{eq:prop-main-y1-hessian-i2} by
$S^0_{n,j-1}(\theta_1^*,\bar\theta_3)$ contributes
$O_n^{\theta_1,\bar\theta}(\delta_1)$. Substituting
\eqref{eq:prop-main-y1-prep} then gives
\begin{align}
I_{n,2}^{1}(\theta_1,\bar\theta)
&=
I_{n,2,\varepsilon}^{1}(\theta_1,\bar\theta_3)
+I_{n,2,m}^{1}(\theta_1,\bar\theta_3)
+I_{n,2,b}^{1}(\theta_1,\bar\theta)
+R_{n,3}^{1}(\theta_1,\bar\theta),
\label{eq:prop-main-y1-hessian-i2-decomp}
\end{align}
where
\begin{align}
I_{n,2,\varepsilon}^{1}(\theta_1,\bar\theta_3)
&:=
-\frac{1}{2n}\sum_{j=1}^n
(\partial_{\theta_1}^2(S^0)^{-1})_{n,j-1}(\theta_1,\bar\theta_3)
\Bigl[
\varepsilon_{n,j}^{\otimes2}
-E_{n,j-1}[\varepsilon_{n,j}^{\otimes2}]
\Bigr],
\label{eq:prop-main-y1-hessian-i2-epsilon}
\\
I_{n,2,m}^{1}(\theta_1,\bar\theta_3)
&:=
-\frac1n\sum_{j=1}^n
(\partial_{\theta_1}^2(S^0)^{-1})_{n,j-1}(\theta_1,\bar\theta_3)
[m_{n,j}^{k-1}\odot\varepsilon_{n,j}],
\label{eq:prop-main-y1-hessian-i2-m}
\\
I_{n,2,b}^{1}(\theta_1,\bar\theta)
&:=
\frac1n\sum_{j=1}^n
(\partial_{\theta_1}^2(S^0)^{-1})_{n,j-1}(\theta_1,\bar\theta_3)
[b_{n,j}^{k-1}(\bar\theta)\odot\varepsilon_{n,j}].
\label{eq:prop-main-y1-hessian-i2-b}
\end{align}
Here $R_{n,3}^{1}$ collects the pointwise remainder in
\eqref{eq:prop-main-y1-prep} and the preceding replacement error; hence
\begin{align}
R_{n,3}^{1}(\theta_1,\bar\theta)
=
O_n^{\theta_1,\bar\theta}
\Bigl(
h_n^{(p/2)\wedge k}
+h_n^{-1}\bar\delta_3^2
+\delta_1
+\bar\delta_3
+h_n\bar\delta
\Bigr).
\label{eq:prop-main-y1-hessian-i2-r}
\end{align}

By \eqref{eq:prop-main-martingale-quadratic-full} and
\eqref{eq:prop-main-martingale-mean-full}, respectively, we have

\begin{align}
I_{n,2,\varepsilon}^{1}(\theta_1,\bar\theta_3)
&=O_n^{\theta_1,\bar\theta_3}(n^{-1/2}),
\label{eq:prop-main-y1-hessian-i2-epsilon-main}
\\
I_{n,2,m}^{1}(\theta_1,\bar\theta_3)
&=O_n^{\theta_1,\bar\theta_3}
\left(\frac{h_n^{k-1/2}}{n^{1/2}}\right)
=O_n^{\theta_1,\bar\theta_3}\bigl(h_n^{(p/2)\wedge k}\bigr)
\label{eq:prop-main-y1-hessian-i2-m-main}
\end{align}

For the $b$-term, decompose the coefficient at $\theta_3^*$:
\begin{align*}
I_{n,2,b}^{1}(\theta_1,\bar\theta)
&=
\frac1n\sum_{j=1}^n
(\partial_{\theta_1}^2(S^0)^{-1})_{n,j-1}
(\theta_1,\theta_3^*)
[b_{n,j}^{k-1}(\bar\theta)\odot\varepsilon_{n,j}]
\\
&\quad+
\frac1n\sum_{j=1}^n
\Bigl\{
(\partial_{\theta_1}^2(S^0)^{-1})_{n,j-1}
(\theta_1,\bar\theta_3)
-(\partial_{\theta_1}^2(S^0)^{-1})_{n,j-1}
(\theta_1,\theta_3^*)
\Bigr\}
[b_{n,j}^{k-1}(\bar\theta)\odot\varepsilon_{n,j}].
\end{align*}
The first sum is
\[
O_n^{\theta_1,\bar\theta}
\left(
\frac{\bar\delta_3}{(nh_n)^{1/2}}
+\frac{h_n^{1/2}}{n^{1/2}}\bar\delta
\right)
\]
by the argument leading to \eqref{eq:prop-main-martingale-b-full}. For the
second sum, Taylor's formula gives
\[
(\partial_{\theta_1}^2(S^0)^{-1})_{n,j-1}
(\theta_1,\bar\theta_3)
-(\partial_{\theta_1}^2(S^0)^{-1})_{n,j-1}
(\theta_1,\theta_3^*)
=
O_{n,j}^{\theta_1,\bar\theta_3}(\bar\delta_3).
\]

Hence \eqref{eq:prop-main-b-order} and
\eqref{eq:increment-uniform-order} give

\[
O_n^{\theta_1,\bar\theta}
\left(
 h_n^{-1/2}\bar\delta_3^2
 +h_n^{1/2}\bar\delta_3\bar\delta
\right).
\]
Using $h_n\le1$ and the boundedness of the parameter sets, we conclude that
\begin{align}
I_{n,2,b}^{1}(\theta_1,\bar\theta)
&=O_n^{\theta_1,\bar\theta}
\left(
\frac{\bar\delta_3}{(nh_n)^{1/2}}
+\frac{h_n^{1/2}}{n^{1/2}}\bar\delta
+h_n^{-1}\bar\delta_3^2
+\bar\delta_3
\right).
\label{eq:prop-main-y1-hessian-i2-b-main}
\end{align}
Since $(nh_n)^{-1/2}=o(1)$, the
boundedness of the parameter sets gives
\begin{align}
I_{n,2}^{1}(\theta_1,\bar{\theta})
=
O_n^{\theta_1,\bar{\theta}}
\Bigl(
h_n^{(p/2)\wedge k}
+h_n^{-1}\bar{\delta}_3^2
+\delta_1
+\bar{\delta}_3
+h_n\bar{\delta}
+\frac1{n^{1/2}}
\Bigr).
\label{eq:prop-main-y1-hessian-i2-main}
\end{align}
Combining \eqref{eq:prop-main-y1-hessian-decomp},
\eqref{eq:prop-main-y1-hessian-i1-main}, and
\eqref{eq:prop-main-y1-hessian-i2-main}, we obtain
\begin{align}
\partial_{\theta_1}^2\mathbb{Y}_n^{1,k}(\theta_1|\bar{\theta})
=
-\Gamma^1(\bar{\theta}_3)
+O_n^{\theta_1,\bar{\theta}}
\Bigl(
h_n^\epsilon
+\delta_1
+\bar{\delta}_3
+h_n^{-1}\bar{\delta}_3^2
\Bigr).
\label{eq:prop-main-y1-hessian-final-1}
\end{align}

By Taylor's formula,

\begin{align}
\Gamma^1(\bar{\theta}_3)-\Gamma^1
=O^{\bar{\theta}_3}(\bar{\delta}_3).
\label{eq:prop-main-y1-hessian-gamma}
\end{align}
Therefore,
\begin{align}
\partial_{\theta_1}^2\mathbb{Y}_n^{1,k}(\theta_1|\bar{\theta})
=
-\Gamma^1
+O_n^{\theta_1,\bar{\theta}}
\Bigl(
h_n^\epsilon
+\delta_1
+\bar{\delta}_3
+h_n^{-1}\bar{\delta}_3^2
\Bigr).
\label{eq:prop-main-y1-hessian-final-2}
\end{align}
Finally, by \eqref{eq:prop-main-y1-hessian-i1-diff} and
\eqref{eq:prop-main-y1-hessian-i2-main},

\begin{align}
\partial_{\theta_1}^2\mathbb{Y}_n^{1,k}(\theta_1|\bar{\theta})
&=
\partial_{\theta_1}^2\mathbb{Y}_n^{1,k}(\theta_1^*|\bar{\theta})
\notag\\
&\quad
+O_n^{\theta_1,\bar{\theta}}
\Bigl(
h_n^{(p/2)\wedge k}
+h_n^{-1}\bar{\delta}_3^2
+\delta_1
+\bar{\delta}_3
+h_n\bar{\delta}
+\frac1{n^{1/2}}
\Bigr).
\label{eq:prop-main-y1-hessian-final-3}
\end{align}

This proves Proposition~\ref{prop:adaptive-estimation-error}\textup{($1$)}(c).

\subsection{Estimation of $\mathbb{Y}^{2,k}_n$ and its derivatives}

From this subsection onward, fix $1\le k\le k_0$.
Recall that
\begin{align}
    \mathcal{D}_{n,j}^{k,x}(\theta_2,\bar{\theta})
    =
    h_n^{-1/2}
    \Big(
        X_{n,j}- X_{n,j-1}
        - h_n A_{n,j-1} (\theta_2)
        -\sum_{l=2}^{k}h_n^l (L_0^l \pi_x)_{n,j-1}(\bar{\theta})
    \Big).
    \label{eq:prop-main-y2-d-def}
\end{align}
Hence
\begin{align}
    \mathcal{D}_{n,j}^{k,x}(\theta_2\backslash\theta_2^*,\bar{\theta})
    =
    h_n^{1/2}A_{n,j-1}(\theta_2^*\backslash\theta_2).
    \label{eq:prop-main-y2-d-diff}
\end{align}
Thus,
\begin{align}
    (\mathcal{D}_{n,j}^{k,x})^{\otimes 2}(\theta_2\backslash\theta_2^*,\bar{\theta})
    &=
    (\mathcal{D}_{n,j}^{k,x}(\theta_2,\bar{\theta}))^{\otimes 2}
    -
    (\mathcal{D}_{n,j}^{k,x}(\theta_2^*,\bar{\theta}))^{\otimes 2}
    \notag\\
    &=
    2h_n^{1/2}
    A_{n,j-1}(\theta_2^*\backslash\theta_2)
    \odot
    \mathcal{D}_{n,j}^{k,x}(\theta_2^*,\bar{\theta})
    +
    h_n\bigl\{A_{n,j-1}(\theta_2^*\backslash\theta_2)\bigr\}^{\otimes2}
    \label{eq:prop-main-y2-square-diff}
\end{align}
by \eqref{eq:prop-main-y2-d-diff}. Moreover,
\begin{align}
    \mathcal{D}_{n,j}^{k,x}(\theta_2,\bar{\theta})
    &=
    \mathcal{D}_{n,j}^{k,x}(\theta^*) + O_{n,j}^{\theta_2,\bar{\theta} }(h_n^{1/2} \delta_2 + h_n^{3/2} \bar{\delta})  \\ & =  \varepsilon_{n,j}^{x} + O_{n,j}^{\theta_2,\bar{\theta} }(h_n^{k+1/2} + h_n^{1/2} \delta_2 + h_n^{3/2} \bar{\delta})
    \label{eq:prop-main-y2-dstar-bar}
\end{align}
by Lemma \ref{lem:increment-decomposition}(i) with $k$.
\subsubsection{Estimation of $\mathbb{Y}^{2,k}_n(\theta_2|\bar{\theta})$}
From the definition of $\mathbb{Y}^{2,k}_n$ and \eqref{eq:prop-main-y2-square-diff}, we decompose
\begin{align}
    \mathbb{Y}^{2,k}_n(\theta_2|\bar{\theta})
    =
    J^{2}_{n,1}(\theta_2,\bar{\theta})
    +
    J^{2}_{n,2}(\theta_2,\bar{\theta}),
    \label{eq:prop-main-y2-value-decomp}
\end{align}
where
\begin{align}
    J^{2}_{n,1}(\theta_2,\bar{\theta})
    &:=
    -\frac{1}{nh_n^{1/2}}
    \sum_{j=1}^n
    C^{-1}_{n,j-1}(\bar{\theta}_1)
    \bigl[
        A_{n,j-1}(\theta_2^*\backslash\theta_2)
        \odot
        \mathcal{D}^{k,x}_{n,j}(\theta_2^*,\bar{\theta})
    \bigr],
    \label{eq:prop-main-y2-value-j1}
    \\
    J^{2}_{n,2}(\theta_2,\bar{\theta})
    &:=
    -\frac{1}{2n}
    \sum_{j=1}^n
    C^{-1}_{n,j-1}(\bar{\theta}_1)
    \bigl[
        \bigl\{A_{n,j-1}(\theta_2^*\backslash\theta_2)\bigr\}^{\otimes2}
    \bigr].
    \label{eq:prop-main-y2-value-j2}
\end{align}
By \eqref{eq:prop-main-y2-dstar-bar}, Lemma \ref{lem:high-frequency-order}(i) and \eqref{eq:bumpeq-consequence}
\begin{align}
    J^{2}_{n,1}(\theta_2,\bar{\theta})
    =
    O_n^{\theta_2,\bar{\theta}}(h_n^\epsilon).
    \label{eq:prop-main-y2-value-j1-main}
\end{align}
On the other hand,
\begin{align}
    J^{2}_{n,2}(\theta_2,\bar{\theta})
    &=
    - \frac{1}{2n}
    \sum_{j=1}^n
    C^{-1}_{n,j-1}(\theta_1^*)
    \bigl[
        \bigl\{A_{n,j-1}(\theta_2^*\backslash\theta_2)\bigr\}^{\otimes2}
    \bigr]
    +
    O_n^{\theta_2,\bar{\theta}}(\bar{\delta}_1)
    \qquad
    \text{(by Taylor's formula)}
    \label{eq:prop-main-y2-value-j2-1}
    \\
    &=
    \mathbb{Y}^{2}(\theta_2)
    +
    O_n^{\theta_2,\bar{\theta}}(h_n^\epsilon+\bar{\delta}_1)
    \qquad
    \text{(by Lemma \ref{lem:discretization-bound})}.
    \label{eq:prop-main-y2-value-j2-2}
\end{align}
Combining \eqref{eq:prop-main-y2-value-decomp}, \eqref{eq:prop-main-y2-value-j1-main}, and \eqref{eq:prop-main-y2-value-j2-2}, we obtain
\begin{align}
    \mathbb{Y}^{2,k}_n(\theta_2|\bar{\theta})
    =
    \mathbb{Y}^{2}(\theta_2)
    +
    O_n^{\theta_2,\bar{\theta}}(h_n^\epsilon+\bar{\delta}_1).
    \label{eq:prop-main-y2-value-final}
\end{align}

This proves Proposition~\ref{prop:adaptive-estimation-error}\textup{($2$)}(a).

\subsubsection{Estimation of $\partial_{\theta_2}\mathbb{Y}^{2,k}_n(\theta_2^* | \bar{\theta})$}
Since
\begin{align}
    \partial_{\theta_2}\mathcal{D}^{k,x}_{n,j}(\theta_2,\bar{\theta})
    =
    -h_n^{1/2}\partial_{\theta_2}A_{n,j-1}(\theta_2),
    \label{eq:prop-main-y2-score-d-d}
\end{align}
we have
\begin{align}
    \partial_{\theta_2} \mathbb{Y}^{2,k}_n(\theta_2^* | \bar{\theta})
    &=
    - \frac{1}{nh_n}
    \sum_{j=1 }^n
    C^{-1}_{n,j-1}(\bar{\theta}_1)
    \bigl[
        \partial_{\theta_2} \mathcal{D}^{k,x}_{n,j}(\theta_2^*,\bar{\theta})
        \odot
        \mathcal{D}^{k,x}_{n,j}(\theta_2^* ,\bar{\theta})
    \bigr]
    \label{eq:prop-main-y2-score-0}
    \\
    &=
    \frac{1}{nh_n^{1/2}}
    \sum_{j=1}^n
    C^{-1}_{n,j-1} (\bar{\theta}_1)
    \bigl[
        \partial_{\theta_2} A_{n,j-1}(\theta_2^*)
        \odot
        \mathcal{D}^{k,x}_{n,j}(\theta_2^* ,\bar{\theta})
    \bigr]
    \qquad
    \text{(by \eqref{eq:prop-main-y2-score-d-d})}.
    \label{eq:prop-main-y2-score-1}
\end{align}

Setting $\theta_2=\theta_2^*$ in \eqref{eq:prop-main-y2-dstar-bar}, we have
\[
\mathcal D_{n,j}^{k,x}(\theta_2^*,\bar\theta)
=
\varepsilon_{n,j}^x+
O_{n,j}^{\bar\theta}\bigl(h_n^{k+1/2}+h_n^{3/2}\bar\delta\bigr).
\]
Substituting this into \eqref{eq:prop-main-y2-score-1}, we obtain

\begin{equation}
    \begin{aligned}
    \partial_{\theta_2} \mathbb{Y}^{2,k}_n(\theta_2^* | \bar{\theta})
    &=
    \frac{1}{nh_n^{1/2}}
    \sum_{j=1}^n
    C^{-1}_{n,j-1} (\bar{\theta}_1)
    \bigl[
        \partial_{\theta_2} A_{n,j-1}(\theta_2^*)
        \odot
       \varepsilon_{n,j}^x
    \bigr]
    \notag\\
    &\quad
    +
    O^{\bar{\theta}}_{n}
    \Bigl(
        h_n^{k }
        + h_n \bar{\delta}
    \Bigr).
\end{aligned}    \label{eq:prop-main-y2-score-3}
\end{equation}

Applying Lemma \ref{lem:high-frequency-order}(ii) to the preceding display
and using \eqref{def:M2}, we obtain

\begin{align}
    \partial_{\theta_2} \mathbb{Y}^{2,k}_n(\theta_2^* | \bar{\theta})
    &=
    \frac{1}{(nh_n)^{1/2}}M_n^2
    +
    O^{\bar{\theta}} _{n}
    \Bigl(
        h_n^{ k}
        + h_n \bar{\delta}
        + \frac{\bar{\delta}_1}{(nh_n)^{1/2}}
    \Bigr)
    \label{eq:prop-main-y2-score-4}
    \\
    &=
    O^{\bar{\theta}} _{n}
    \Bigl(
        h_n^{k}
        + h_n \bar{\delta}
        + \frac{1}{(nh_n)^{1/2}}
    \Bigr).
    \label{eq:prop-main-y2-score-5}
\end{align}

This proves Proposition~\ref{prop:adaptive-estimation-error}\textup{($2$)}(b).

\subsubsection{Estimation of $\partial_{\theta_2}^2 \mathbb{Y}^{2,k}_n(\theta_2 | \bar{\theta})$}

We decompose
\begin{align}
    \partial_{\theta_2}^2\mathbb{Y}^{2,k}_n(\theta_2 | \bar{\theta})
    =
    I^{2}_{n,1}(\theta_2|\bar{\theta})
    +
    I^{2}_{n,2}(\theta_2|\bar{\theta}),
    \label{eq:prop-main-y2-hessian-decomp}
\end{align}
where
\begin{align}
    I^{2}_{n,1}(\theta_2|\bar{\theta})
    &:=
    \frac{1}{nh_n^{1/2}}
    \sum_{j=1}^n
    C^{-1}_{n,j-1} (\bar{\theta}_1)
    \bigl[
        \partial_{\theta_2} ^2 A_{n,j-1}(\theta_2)
        \odot
        \mathcal{D}^{k,x}_{n,j}(\theta_2 , \bar{\theta})
    \bigr],
    \label{eq:prop-main-y2-hessian-i1}
    \\
    I^{2}_{n,2}(\theta_2|\bar{\theta})
    &:=
    - \frac{1}{n}
    \sum_{j=1}^n
    C^{-1 }_{n,j-1}(\bar{\theta }_1)
    \bigl[
        (\partial_{\theta_2}A)^{\otimes 2}_{n,j-1}(\theta_2)
    \bigr].
    \label{eq:prop-main-y2-hessian-i2}
\end{align}

We first analyse $I^2_{n,2}(\theta_2\mid\bar\theta)$ in
\eqref{eq:prop-main-y2-hessian-i2}. By the regularity of $A$,

\begin{align}
    I^{2}_{n,2}(\theta_2|\bar{\theta})
    &=     I^{2}_{n,2}(\theta_2^*|\bar{\theta}) + O_n^{\theta_2,\bar \theta}(\delta_2)   \label{eq:prop-main-y2-hessian-i2-1-diff} \\ & =
    - \frac{1}{n}
    \sum_{j=1}^n
    C^{-1 }_{n,j-1}(\bar{\theta }_1)
    \bigl[
        (\partial_{\theta_2}A)^{\otimes 2}_{n,j-1}(\theta_2^*)
    \bigr]
    +
    O_{n }^{\theta_2,\bar{\theta}}(\delta_2).
    \label{eq:prop-main-y2-hessian-i2-1}
\end{align}
Applying Lemma \ref{lem:discretization-bound} to the map
\[
z\mapsto -C^{-1 }(z,\bar{\theta }_1)
\bigl[
    (\partial_{\theta_2}A)^{\otimes 2}(z,\theta_2^*)
\bigr],
\]
we obtain
\begin{align}
    I^{2}_{n,2}(\theta_2|\bar{\theta})
    =
    -\Gamma^2(\bar{\theta}_1)
    +
    O_n^{\theta_2,\bar{\theta}}(h_n^\epsilon+\delta_2).
    \label{eq:prop-main-y2-hessian-i2-2}
\end{align}

Next, we analyse $I^2_{n,1}(\theta_2\mid\bar\theta)$ in
\eqref{eq:prop-main-y2-hessian-i1}. By \eqref{eq:prop-main-y2-dstar-bar}, we obtain

\begin{align}
    I^{2}_{n,1}(\theta_2|\bar{\theta})
&    =  \frac{1}{nh_n^{1/2}}
    \sum_{j=1}^n
    C^{-1}_{n,j-1} (\bar{\theta}_1)
    \bigl[
        \partial_{\theta_2} ^2 A_{n,j-1}(\theta_2)
        \odot
       \varepsilon_{n,j}^x
      \bigr]  + O_n^{\theta_2,\bar{\theta} }(h_n \bar{\delta}+ \delta_2  + h_n^{k } )
    \label{eq:prop-main-y2-hessian-i1-1} \\ & = O_n^{\theta_2,\bar{\theta}}(\frac{1}{(nh_n)^{1/2}} + h_n \bar \delta  + \delta_2 +h_n^k)   \qquad
    \text{(by Lemma \ref{lem:high-frequency-order}(i))}. \label{eq:prop-main-y2-hessian-i1-estimate}
 \end{align}

Combining \eqref{eq:prop-main-y2-hessian-decomp},
\eqref{eq:prop-main-y2-hessian-i2-2}, and
\eqref{eq:prop-main-y2-hessian-i1-estimate}, we obtain

\begin{align}
    \partial_{\theta_2}^2\mathbb{Y}^{2,k}_n(\theta_2 | \bar{\theta})
    &=
    -\Gamma^2(\bar{\theta}_1)
    +
    O_{n} ^{\theta_2,\bar{\theta}}
    \Bigl(
        h_n^\epsilon
        + \delta_2
        + h_n \bar{\delta}
        + \frac{1}{(nh_n)^{1/2}}
    \Bigr).
    \label{eq:prop-main-y2-hessian-1}
\end{align}

By Taylor's formula,

\begin{align}
    \Gamma^2(\bar{\theta}_1)-\Gamma^2
    =
    O^{\bar{\theta}}(\bar{\delta}_1),
    \label{eq:prop-main-y2-hessian-gamma}
\end{align}
and hence
\begin{align}
    \partial_{\theta_2}^2\mathbb{Y}^{2,k}_n(\theta_2 | \bar{\theta})
    &=
    -\Gamma^2
    +
    O_{n} ^{\theta_2,\bar{\theta}}
    \bigl(
        h_n^\epsilon+\bar{\delta}_1+\delta_2
    \bigr).
    \label{eq:prop-main-y2-hessian-2}
\end{align}
Finally, by \eqref{eq:prop-main-y2-hessian-i2-1-diff} and \eqref{eq:prop-main-y2-hessian-i1-estimate},
\begin{align}
    \partial_{\theta_2}^2\mathbb{Y}^{2,k}_n(\theta_2 | \bar{\theta})
    &=
    \partial_{\theta_2}^2\mathbb{Y}^{2,k}_n(\theta_2^* | \bar{\theta})
    +
    O_{n} ^{\theta_2,\bar{\theta}}
    \Bigl(
        h_n^{k}
        + h_n \bar{\delta}
        + \frac{1}{(nh_n)^{1/2}}
        + \delta_2
    \Bigr).
    \label{eq:prop-main-y2-hessian-3}
\end{align}

This proves Proposition~\ref{prop:adaptive-estimation-error}\textup{($2$)}(c).

\subsection{Estimation of $\mathbb{Y}^{3,k}_n$ and its derivatives}

Recall
\begin{align}
    \mathcal{D}_{n,j}^{k,y}(\theta_3,\bar{\theta})
    &=
    h_n^{-3/2}
    \Big(
        Y_{n,j}-Y_{n,j-1}
        -  h_nG_{n,j-1}(\bar \theta_1,\bar \theta_2,\theta_3)
        - \sum_{l=3}^{k+1} h_n^l (L_0^l\pi_y)_{n,j-1} (\bar{\theta})
    \Big),
    \label{eq:prop-main-y3-d-def}
    \\
    G_{n,j-1}(\bar \theta_1,\bar \theta_2,\theta_3)
    &=
    H_{n,j-1 } (\theta_3)
    + h_n \frac{1}{2} LH_{n,j-1} (\bar{\theta }_1,\bar{\theta }_2, \theta_3).
    \label{eq:prop-main-y3-g-def}
\end{align}

\subsubsection{Estimation of $\mathbb{Y}_n^{3,k}(\theta_3 | \bar{\theta})$}

We decompose
\begin{align}
   \mathbb{Y}_n^{3,k}(\theta_3 | \bar{\theta})
   =
   J^{3}_{n,1}(\theta_3|\bar{\theta})
   +
   J^{3}_{n,2}(\theta_3|\bar{\theta}),
   \label{eq:prop-main-y3-value-decomp}
\end{align}
where
\begin{align}
   J^{3}_{n,1}(\theta_3|\bar{\theta})
   &:=
   -\frac{h_n}{2n}\sum_{j=1}^n
   12 V^{-1}_{n,j-1} (\bar{\theta}_1,\bar{\theta}_3)
   \bigl[
       (\mathcal{D}^{k,y}_{n,j})^{\otimes 2 } (\theta_3 \backslash \theta_3^* ,\bar{\theta})
   \bigr],
   \label{eq:prop-main-y3-value-j1}
   \\
   J^{3}_{n,2}(\theta_3|\bar{\theta})
   &:=
   \frac{h_n}{2n} \sum_{j=1}^n
   12 (\partial_x H)^\star_{n,j-1}(\bar\theta_3) V^{-1}_{n,j-1} (\bar{\theta}_1,\bar{\theta}_3)
   \bigl[
       \mathcal{D}^{k,x}_{n,j}(\bar{\theta})
       \otimes
       \mathcal{D}_{n,j}^{k,y}(\theta_3 \backslash \theta_3^*,\bar{\theta})
   \bigr].
   \label{eq:prop-main-y3-value-j2}
\end{align}

We have

\begin{align}
    \mathcal{D}_{n,j}^{k,y}(\theta_3\backslash\theta_3^*,\bar{\theta})
    =
    h_n^{-1/2}G_{n,j-1}(\bar{\theta}_1,\bar{\theta}_2,\theta_3^*\backslash\theta_3).
    \label{eq:prop-main-y3-value-ddiff}
\end{align}

Before estimating \(J^3_{n,1}\), we first record an estimate for
\(\mathcal D_{n,j}^{k,y}(\theta_3^*,\bar\theta)\).
By the definition of \(\mathcal D_{n,j}^{k,y}\),
\begin{equation}
\begin{aligned}
\mathcal D_{n,j}^{k,y}(\theta_3^*,\bar\theta)
&=
\mathcal D_{n,j}^{k,y}(\theta_3^*,\theta^*)
-
h_n^{-3/2}
\Bigg[
h_n
\Big\{
G_{n,j-1}(\bar\theta_1,\bar\theta_2,\theta_3^*)
-
G_{n,j-1}(\theta_1^*,\theta_2^*,\theta_3^*)
\Big\}
\\
&\quad
+
\sum_{l=3}^{k+1}h_n^l
(L_0^l\pi_y)_{n,j-1}(\bar\theta\backslash\theta^*)
\Bigg].
\end{aligned}\label{eq:prop-main-y3-value-dy-bar}
\end{equation}

Hence, by \eqref{eq:prop-main-y3-g-def} and the expression
for \(LH\) in \eqref{def:generator},
\begin{align}
&G_{n,j-1}(\bar\theta_1,\bar\theta_2,\theta_3^*)
-
G_{n,j-1}(\theta_1^*,\theta_2^*,\theta_3^*)
\notag\\
&\qquad=
\frac{h_n}{2}
\Big\{
LH_{n,j-1}(\bar\theta_1,\bar\theta_2,\theta_3^*)
-
LH_{n,j-1}(\theta_1^*,\theta_2^*,\theta_3^*)
\Big\}
\notag\\
&\qquad=
\frac{h_n}{2}
\partial_x H_{n,j-1}(\theta_3^*)
A_{n,j-1}(\bar\theta_2\backslash\theta_2^*)
+
O_{n,j}^{\bar\theta}(h_n\bar\delta_1)
=
O_{n,j}^{\bar\theta}(h_n\bar\delta).
\label{eq:prop-main-y3-value-g-bar}
\end{align}

Moreover,

\begin{align}
h_n^{-3/2}
\sum_{l=3}^{k+1}h_n^l
(L_0^l\pi_y)_{n,j-1}(\bar\theta\backslash\theta^*)
=
O_{n,j}^{\bar\theta}(h_n^{3/2}\bar\delta).
\label{eq:prop-main-y3-value-higher-bar}
\end{align}

Therefore, by \eqref{eq:prop-main-y3-value-dy-bar},
\eqref{eq:prop-main-y3-value-g-bar},
\eqref{eq:prop-main-y3-value-higher-bar}, and
Lemma \ref{lem:increment-decomposition}(i),
\begin{align}
\mathcal D_{n,j}^{k,y}(\theta_3^*,\bar\theta)
&=
\mathcal D_{n,j}^{k,y}(\theta_3^*,\theta^*)
-
\frac{h_n^{1/2}}{2}
\partial_x H_{n,j-1}(\theta_3^*)
A_{n,j-1}(\bar\theta_2\backslash\theta_2^*)
\notag\\
&\quad+
O_{n,j}^{\bar\theta}
\bigl(
h_n^{1/2}\bar\delta_1+h_n^{3/2}\bar\delta
\bigr)
\notag\\
&=
\varepsilon_{n,j}^y
+
O_{n,j}^{\bar\theta}
\bigl(
h_n^{k+1/2}+h_n^{1/2}\bar\delta
\bigr)
=
O_{n,j}^{\bar\theta}(1).
\label{eq:prop-main-y3-value-dy-order}
\end{align}

We now expand the square in \(J^3_{n,1}\). By
\eqref{eq:prop-main-y3-value-ddiff},
\begin{equation}
\begin{aligned}
J^{3}_{n,1}(\theta_3|\bar{\theta})
&=
-\frac{h_n^{1/2}}{n}\sum_{j=1}^n
12 V^{-1}_{n,j-1}(\bar\theta_1,\bar\theta_3)
\Big[
\mathcal D_{n,j}^{k,y}(\theta_3^*,\bar\theta)
\odot
G_{n,j-1}(\bar\theta_1,\bar\theta_2,\theta_3^*\backslash\theta_3)
\Big]
\\
&\quad
-\frac{1}{2n}\sum_{j=1}^n
12 V^{-1}_{n,j-1}(\bar\theta_1,\bar\theta_3)
\Big[
G_{n,j-1}(\bar\theta_1,\bar\theta_2,\theta_3^*\backslash\theta_3)^{\otimes2}
\Big].
\end{aligned}\label{eq:prop-main-y3-value-j1-expand}
\end{equation}

By \eqref{eq:prop-main-y3-value-dy-order}, the summand in the first term
of \eqref{eq:prop-main-y3-value-j1-expand} is
\(O_{n,j}^{\theta_3,\bar\theta}(1)\). Therefore,

\begin{align}
&\frac{h_n^{1/2}}{n}\sum_{j=1}^n
12 V^{-1}_{n,j-1}(\bar\theta_1,\bar\theta_3)
\Big[
\mathcal D_{n,j}^{k,y}(\theta_3^*,\bar\theta)
\odot
G_{n,j-1}(\bar\theta_1,\bar\theta_2,\theta_3^*\backslash\theta_3)
\Big]
=
O_n^{\theta_3,\bar\theta}(h_n^{1/2}).
\label{eq:prop-main-y3-value-cross}
\end{align}

For the second term, \eqref{eq:prop-main-y3-g-def} yields

\begin{align}
G_{n,j-1}(\bar\theta_1,\bar\theta_2,\theta_3^*\backslash\theta_3)^{\otimes2}
&=
H_{n,j-1}(\theta_3^*\backslash\theta_3)^{\otimes2}
+
O_{n,j}^{\theta_3,\bar\theta}(h_n).
\label{eq:prop-main-y3-value-g-square}
\end{align}
Also,
\begin{align}
V^{-1}_{n,j-1}(\bar\theta_1,\bar\theta_3)
-
V^{-1}_{n,j-1}(\theta_1^*,\bar\theta_3)
=
O_{n,j}^{\bar\theta}(\bar\delta_1)
\label{eq:prop-main-y3-value-v-replace}
\end{align}

Combining \eqref{eq:prop-main-y3-value-j1-expand},
\eqref{eq:prop-main-y3-value-cross},
\eqref{eq:prop-main-y3-value-g-square}, and
\eqref{eq:prop-main-y3-value-v-replace}, we obtain

\begin{align}
J^{3}_{n,1}(\theta_3|\bar{\theta})
&=
-\frac{1}{2n}\sum_{j=1}^n
12 V^{-1}_{n,j-1}(\theta_1^*,\bar\theta_3)
\Big[
H_{n,j-1}(\theta_3^*\backslash\theta_3)^{\otimes2}
\Big]
+
O_n^{\theta_3,\bar\theta}(\bar\delta_1+h_n^{1/2}).
\label{eq:prop-main-y3-value-j1-1}
\end{align}

For \(J^3_{n,2}\), setting \(\theta_2=\bar\theta_2\) in
\eqref{eq:prop-main-y2-dstar-bar} gives
\begin{align}
\mathcal D_{n,j}^{k,x}(\bar\theta)
=
O_{n,j}^{\bar\theta}(1).
\label{eq:prop-main-y3-value-dx-order}
\end{align}

Together with \eqref{eq:prop-main-y3-value-ddiff}, this implies

\begin{align}
J^{3}_{n,2}(\theta_3|\bar{\theta})
=
O_n^{\theta_3,\bar\theta}(h_n^{1/2}).
\label{eq:prop-main-y3-value-j2-1}
\end{align}

Combining \eqref{eq:prop-main-y3-value-decomp}, \eqref{eq:prop-main-y3-value-j1-1}, and \eqref{eq:prop-main-y3-value-j2-1}, we obtain
\begin{align}
   \mathbb{Y}_n^{3,k}(\theta_3 | \bar{\theta})
   &=
   -\frac{1}{2n}\sum_{j=1}^n
   12 V^{-1}_{n,j-1} (\theta_1^*,\bar{\theta}_3)
   \bigl[
       \bigl\{H_{n,j-1}(\theta_3\backslash\theta_3^*)\bigr\}^{\otimes2}
   \bigr]
   +
   O_{n }^{\theta_3 , \bar{\theta}}(\bar{\delta}_1+h_n^{1/2}).
   \label{eq:prop-main-y3-value-1}
\end{align}
Applying Lemma \ref{lem:discretization-bound} to
\[
z\mapsto
-\frac12 12V^{-1}(z,\theta_1^*,\bar{\theta}_3)
\bigl[
    \bigl\{H(z,\theta_3\backslash\theta_3^*)\bigr\}^{\otimes2}
\bigr],
\]
we obtain
\begin{align}
   \mathbb{Y}_n^{3,k}(\theta_3 | \bar{\theta})
   =
   \mathbb{Y}^3(\theta_3 |\bar{\theta}_3)
   +
   O_{n }^{\theta_3 , \bar{\theta}}(\bar{\delta}_1 + h_n^\epsilon).
   \label{eq:prop-main-y3-value-2}
\end{align}

This proves Proposition~\ref{prop:adaptive-estimation-error}\textup{($3$)}(a).

\subsubsection{Estimation of $\partial_{\theta_3}\mathbb{Y}_n^{3,k}(\theta_3^*|\bar\theta)$}

We start from
\begin{align}
    \partial_{\theta_3} \mathbb{Y}^{3,k}_n(\theta_3^* | \bar{\theta})
    =
    K^{3}_{n,1}(\bar{\theta})
    -
    K^{3}_{n,2}(\bar{\theta}),
    \label{eq:prop-main-y3-score-decomp}
\end{align}
where
\begin{align}
    K^{3}_{n,1}(\bar{\theta})
    &:=
    \frac{h_n^{1/2} }{n} \sum_{j=1}^n
    12 V^{-1}_{n,j-1} (\bar{\theta}_1,\bar{\theta}_3)
    \bigl[
        \partial_{\theta_3} G_{n,j-1}
        (\bar\theta_1,\bar \theta_2, \theta_3^*)
        \odot
        \mathcal{D}^{k,y}_{n,j}(\theta_3^* ,\bar{\theta})
    \bigr],
    \label{eq:prop-main-y3-score-k1}
    \\
    K^{3}_{n,2}(\bar{\theta})
    &:=
    \frac{h_n^{1/2} }{n} \sum_{j=1}^n
    6 (\partial_x H)^\star_{n,j-1}(\bar\theta_3)
    V^{-1}_{n,j-1}(\bar{\theta}_1,\bar{\theta}_3)
    \bigl[
        \mathcal{D}^{k,x}_{n,j}(\bar{\theta})
        \otimes
        \partial_{\theta_3} G_{n,j-1}
        (\bar \theta_1, \bar \theta_2, \theta_3^*)
    \bigr].
    \label{eq:prop-main-y3-score-k2}
\end{align}

Substituting \eqref{eq:prop-main-y3-value-dy-order} into
\eqref{eq:prop-main-y3-score-k1}, we obtain

\begin{align}
    K^{3}_{n,1}(\bar{\theta})
    &=
    \frac{h_n^{1/2} }{n} \sum_{j=1}^n
    12 V^{-1}_{n,j-1} (\bar{\theta}_1,\bar{\theta}_3)
    \bigl[
        \partial_{\theta_3} G_{n,j-1}
        (\bar\theta_1,\bar \theta_2, \theta_3^*)
        \odot
        \mathcal{D}^{k,y}_{n,j}(\theta_3^* ,\theta^*)
    \bigr]
    \notag\\
    &\quad
    -
    \frac{h_n^{1/2} }{n} \sum_{j=1}^n
    12 V^{-1}_{n,j-1} (\bar{\theta}_1,\bar{\theta}_3)
    \biggl[
        \partial_{\theta_3} G_{n,j-1}
        (\bar\theta_1,\bar \theta_2, \theta_3^*)
    \notag\\
    &\quad
        \odot
        \frac{h_n^{1/2}}{2}
        \partial_x H_{n,j-1}(\theta_3^*)
        A_{n,j-1}(\bar\theta_2\backslash\theta_2^*)
    \biggr]
    \notag\\
    &\quad
    +
    O_n^{\bar\theta}
    \bigl(
        h_n\bar\delta_1+h_n^2\bar\delta
    \bigr)
    \notag\\
    &=
    L^{3}_{n,3}(\bar{\theta})
    -
    L^{3}_{n,1}(\bar{\theta})
    +
    O_n^{\bar{\theta}}
    \bigl(
        h_n\bar{\delta}_1+h_n^2\bar{\delta}
    \bigr).
    \label{eq:prop-main-y3-score-k1-to-l}
\end{align}
Here
\begin{align}
    L^{3}_{n,1}(\bar{\theta})
    &:=
    \frac{h_n }{n} \sum_{j=1}^{n}
    6  V^{-1}_{n,j-1}(\bar{\theta}_1,\bar{\theta}_3)
    \bigl[
        \partial_{\theta_3} G_{n,j-1}
        (\bar{\theta}_1,\bar{\theta}_2,\theta^*_3)
        \odot
        \partial_x H_{n,j-1}(\theta_3^*)
        A_{n,j-1}(\bar{\theta}_2\backslash\theta^*_2)
    \bigr],
    \label{eq:prop-main-y3-score-l1}
    \\
    L^{3}_{n,3}(\bar{\theta})
    &:=
    \frac{h_n^{1/2} }{n} \sum_{j=1}^n
    12 V^{-1}_{n,j-1} (\bar{\theta}_1,\bar{\theta}_3)
    \bigl[
        \partial_{\theta_3} G_{n,j-1}
        (\bar\theta_1,\bar \theta_2, \theta_3^*)
        \odot
        \mathcal{D}^{k,y}_{n,j}(\theta_3^* ,\theta^*)
    \bigr].
    \label{eq:prop-main-y3-score-l3}
\end{align}

By the definition of $\mathcal D_{n,j}^{k,x}$,
\begin{align}
    \mathcal{D}^{k,x}_{n,j}(\bar{\theta})
    &=
    \mathcal{D}^{k,x}_{n,j}(\theta^*)
    -
    h_n^{-1/2}
    \sum_{l=1}^{k}h_n^l
    (L_0^l\pi_x)_{n,j-1}(\bar\theta\backslash\theta^*)
    \notag\\
    &=
    \mathcal{D}^{k,x}_{n,j}(\theta^*)
    -
    h_n^{1/2}
    A_{n,j-1}(\bar\theta_2\backslash\theta_2^*)
    +
    O_{n,j}^{\bar\theta}(h_n^{3/2}\bar\delta). \label{eq:prop-main-y3-score-dx-decomposition}
\end{align}
Indeed, $L_0^1\pi_x=A$, and the remaining terms with
$l\ge2$ are bounded by Taylor's formula.

Similarly, substituting \eqref{eq:prop-main-y3-score-dx-decomposition} into
\eqref{eq:prop-main-y3-score-k2}, we obtain
\begin{align}
    K^{3}_{n,2}(\bar{\theta})
    &=
    \frac{h_n^{1/2} }{n} \sum_{j=1}^n
    6 (\partial_x H)^\star_{n,j-1}(\bar\theta_3)
    V^{-1}_{n,j-1}(\bar{\theta}_1,\bar{\theta}_3)
    \bigl[
        \mathcal{D}^{k,x}_{n,j}(\theta^*)
        \otimes
        \partial_{\theta_3} G_{n,j-1}
        (\bar \theta_1, \bar \theta_2, \theta_3^*)
    \bigr]
    \notag\\
    &\quad
    -
    \frac{h_n^{1/2} }{n} \sum_{j=1}^n
    6 (\partial_x H)^\star_{n,j-1}(\bar\theta_3)
    V^{-1}_{n,j-1}(\bar{\theta}_1,\bar{\theta}_3)
    \bigl[
        h_n^{1/2}
        A_{n,j-1}(\bar{\theta}_2\backslash\theta_2^*)
        \otimes
        \partial_{\theta_3} G_{n,j-1}
        (\bar \theta_1, \bar \theta_2, \theta_3^*)
    \bigr]
    \notag\\
    &\quad
    +
    O_n^{\bar{\theta}}
    \bigl(
        h_n^2\bar{\delta}
    \bigr)
    \notag\\
    &=
    L^{3}_{n,4}(\bar{\theta})
    -
    L^{3}_{n,2}(\bar{\theta})
    +
    O_n^{\bar{\theta}}
    \bigl(
        h_n^2\bar{\delta}
    \bigr),
    \label{eq:prop-main-y3-score-k2-to-l}
\end{align}
where
\begin{align}
    L^{3}_{n,2}(\bar{\theta})
    &:=
    \frac{h_n }{n} \sum_{j=1}^n
    6 (\partial_x H)^\star_{n,j-1}(\bar\theta_3)
    V^{-1}_{n,j-1}(\bar{\theta}_1,\bar{\theta}_3)
    \bigl[
        A_{n,j-1}(\bar{\theta}_2\backslash\theta_2^*)
        \otimes
        \partial_{\theta_3} G_{n,j-1}
        (\bar \theta_1, \bar \theta_2, \theta_3^*)
    \bigr],
    \label{eq:prop-main-y3-score-l2}
    \\
    L^{3}_{n,4}(\bar{\theta})
    &:=
    \frac{h_n^{1/2} }{n} \sum_{j=1}^n
    6 (\partial_x H)^\star_{n,j-1}(\bar\theta_3)
    V^{-1}_{n,j-1}(\bar{\theta}_1,\bar{\theta}_3)
    \bigl[
        \mathcal{D}^{k,x}_{n,j}(\theta^*)
        \otimes
        \partial_{\theta_3} G_{n,j-1}
        (\bar\theta_1,\bar \theta_2, \theta_3^*)
    \bigr].
    \label{eq:prop-main-y3-score-l4}
\end{align}
Therefore, by
\eqref{eq:prop-main-y3-score-decomp},
\eqref{eq:prop-main-y3-score-k1-to-l}, and
\eqref{eq:prop-main-y3-score-k2-to-l},
\begin{align}
    \partial_{\theta_3} \mathbb{Y}^{3,k}_n(\theta_3^* | \bar{\theta})
    &=
    \bigl(
        L^{3}_{n,3}(\bar{\theta})
        -
        L^{3}_{n,1}(\bar{\theta})
    \bigr)
    -
    \bigl(
        L^{3}_{n,4}(\bar{\theta})
        -
        L^{3}_{n,2}(\bar{\theta})
    \bigr)
    \notag\\
    &\quad
    +
    O_n^{\bar{\theta}}
    \bigl(
        h_n\bar{\delta}_1+h_n^2\bar{\delta}
    \bigr)
    \notag\\
    &=
    -L^{3}_{n,1}(\bar{\theta})
    +
    L^{3}_{n,2}(\bar{\theta})
    +
    L^{3}_{n,3}(\bar{\theta})
    -
    L^{3}_{n,4}(\bar{\theta})
    \notag\\
    &\quad
    +
    O_n^{\bar{\theta}}
    \bigl(
        h_n\bar{\delta}_1+h_n^2\bar{\delta}
    \bigr).
    \label{eq:prop-main-y3-score-expand}
\end{align}

By Taylor's formula,
\begin{align}
(\partial_xH)_{n,j-1}(\bar\theta_3)
-(\partial_xH)_{n,j-1}(\theta_3^*)
&=O_{n,j}^{\bar\theta_3}(\bar\delta_3),
\notag\\
A_{n,j-1}(\bar\theta_2\backslash\theta_2^*)
&=O_{n,j}^{\bar\theta_2}(\bar\delta_2).
\label{eq:prop-main-y3-score-l2-factor-bounds}
\end{align}

Consequently, by \eqref{eq:prop-main-y3-score-l2}
and \eqref{eq:prop-main-y3-score-l2-factor-bounds}, we obtain

\begin{equation}
\begin{aligned}
L_{n,2}^3(\bar\theta)
&=
\frac{h_n}{n}\sum_{j=1}^n
6(\partial_xH)^\star_{n,j-1}(\theta_3^*)
V^{-1}_{n,j-1}(\bar\theta_1,\bar\theta_3)
\bigl[
A_{n,j-1}(\bar\theta_2\backslash\theta_2^*)
\otimes
\partial_{\theta_3}G_{n,j-1}
(\bar\theta_1,\bar\theta_2,\theta_3^*)
\bigr]
\\
&\quad+
O_n^{\bar\theta}(h_n\bar\delta_2\bar\delta_3).
\end{aligned}\label{eq:prop-main-y3-score-l2-replace}
\end{equation}

Let $V\in\mathbb R^{m\times m}$ be any invertible symmetric matrix,
$P\in\mathbb R^{m\times d}$, and $U\in\mathbb R^m$, $A\in\mathbb R^d$ be vectors.
Then

\begin{align}
V^{-1}[U\odot(PA)]=P^\star V^{-1}[A\otimes U].
\label{eq:prop-main-y3-score-contraction-id}
\end{align}

Indeed, with the Einstein summation convention and
$(V^{-1})_{ab}=(V^{-1})_{ba}$,
\[
\begin{aligned}
V^{-1}[U\odot(PA)]
&=\frac12(V^{-1})_{ab}
\bigl(U^aP^b{}_iA^i+P^a{}_iA^iU^b\bigr)\\
&=P^a{}_i(V^{-1})_{ab}A^iU^b\\
&=(P^\star V^{-1})_{ib}A^iU^b
=P^\star V^{-1}[A\otimes U].
\end{aligned}
\]

Applying \eqref{eq:prop-main-y3-score-contraction-id} with
$V=V_{n,j-1}(\bar\theta_1,\bar\theta_3)$,
$P=(\partial_xH)_{n,j-1}(\theta_3^*)$,
$A=A_{n,j-1}(\bar\theta_2\backslash\theta_2^*)$, and
$U=\partial_{\theta_3}G_{n,j-1}
(\bar\theta_1,\bar\theta_2,\theta_3^*)$
componentwise in the $\theta_3$-derivative index,
the leading sum in \eqref{eq:prop-main-y3-score-l2-replace}
coincides with $L_{n,1}^3(\bar\theta)$. Hence

\begin{align}
L^{3}_{n,1}(\bar{\theta})-L^{3}_{n,2}(\bar{\theta})
&=
O_n^{\bar\theta}
\bigl(h_n\bar\delta_2\bar\delta_3\bigr).
\label{eq:prop-main-y3-score-cancel}
\end{align}
Combining \eqref{eq:prop-main-y3-score-expand} and
\eqref{eq:prop-main-y3-score-cancel}, we obtain
\begin{align}
    \partial_{\theta_3} \mathbb{Y}^{3,k}_n(\theta_3^* | \bar{\theta})
    =
    L^{3}_{n,3}(\bar{\theta})
    -
    L^{3}_{n,4}(\bar{\theta})
    +
    O_n^{\bar{\theta}}
    \bigl(
        h_n\bar{\delta}_1
        +h_n\bar\delta_2\bar\delta_3
        +h_n^2\bar{\delta}
    \bigr).
    \label{eq:prop-main-y3-score-reduced}
\end{align}

By Lemma~\ref{lem:increment-decomposition}(i),
\begin{align}
\mathcal D_{n,j}^{k,y}(\theta_3^*,\theta^*)
&=\varepsilon_{n,j}^{y}+O_{n,j}(h_n^{k+1/2}),
\notag\\
\mathcal D_{n,j}^{k,x}(\theta^*)
&=\varepsilon_{n,j}^{x}+O_{n,j}(h_n^{k+1/2}).
\label{eq:prop-main-y3-score-true-residuals}
\end{align}
Substituting these bounds into \eqref{eq:prop-main-y3-score-l3}
and \eqref{eq:prop-main-y3-score-l4}, we obtain
\begin{equation}
\begin{aligned}
L_{n,3}^{3}(\bar\theta)-L_{n,4}^{3}(\bar\theta)
&=
\frac{h_n^{1/2}}{n}\sum_{j=1}^n
12V^{-1}_{n,j-1}(\bar\theta_1,\bar\theta_3)
\bigl[
\partial_{\theta_3}G_{n,j-1}
(\bar\theta_1,\bar\theta_2,\theta_3^*)
\odot\varepsilon_{n,j}^y
\bigr]
\\
&\quad-
\frac{h_n^{1/2}}{n}\sum_{j=1}^n
6(\partial_xH)^\star_{n,j-1}(\bar\theta_3)
V^{-1}_{n,j-1}(\bar\theta_1,\bar\theta_3)
\bigl[
\varepsilon_{n,j}^x
\otimes
\partial_{\theta_3}G_{n,j-1}
(\bar\theta_1,\bar\theta_2,\theta_3^*)
\bigr]
\\
&\quad+
O_n^{\bar\theta}(h_n^{k+1}).
\end{aligned}\label{eq:prop-main-y3-score-centered}
\end{equation}

Furthermore,
\begin{align}
L^3_{n,3}(\bar\theta)-L^3_{n,4}(\bar\theta)
&=
\frac{h_n^{1/2}}{n}\sum_{j=1}^n
12V^{-1}_{n,j-1}(\bar\theta_1,\bar\theta_3)
\bigl[
\partial_{\theta_3}H_{n,j-1}(\theta_3^*)
\odot\varepsilon_{n,j}^{y}
\bigr]
\notag\\
&\quad-
\frac{h_n^{1/2}}{n}\sum_{j=1}^n
6(\partial_xH)^\star_{n,j-1}(\bar\theta_3)
V^{-1}_{n,j-1}(\bar\theta_1,\bar\theta_3)
\bigl[
\varepsilon_{n,j}^{x}
\otimes\partial_{\theta_3}H_{n,j-1}(\theta_3^*)
\bigr]
\notag\\
&\quad+
O_n^{\bar\theta}\Bigl(
h_n^{k+1}+\frac{h_n^{3/2}}{n^{1/2}}
\Bigr)
\notag\\
&\qquad
\text{(by \eqref{eq:prop-main-y3-score-centered},
\eqref{eq:prop-main-y3-g-def},
and Lemma \ref{lem:high-frequency-order}(i))}
\notag\\
&=
\frac{h_n^{1/2}}{n}\sum_{j=1}^n
12V^{-1}_{n,j-1}(\theta_1^*,\theta_3^*)
\bigl[
\partial_{\theta_3}H_{n,j-1}(\theta_3^*)
\odot\varepsilon_{n,j}^{y}
\bigr]
\notag\\
&\quad-
\frac{h_n^{1/2}}{n}\sum_{j=1}^n
6(\partial_xH)^\star_{n,j-1}(\theta_3^*)
V^{-1}_{n,j-1}(\theta_1^*,\theta_3^*)
\bigl[
\varepsilon_{n,j}^{x}
\otimes\partial_{\theta_3}H_{n,j-1}(\theta_3^*)
\bigr]
\notag\\
&\quad+
O_n^{\bar\theta}\Bigl(
h_n^{k+1}
+\frac{h_n^{1/2}}{n^{1/2}}
(h_n+\bar\delta)
\Bigr)
\notag\\
&\qquad
\text{(by Lemma \ref{lem:high-frequency-order}(ii))}
\notag\\
&=
\frac{h_n^{1/2}}{n^{1/2}}M_n^3
+
O_n^{\bar\theta}\Bigl(
h_n^{k+1}
+\frac{h_n^{1/2}}{n^{1/2}}
(h_n+\bar\delta)
\Bigr)
\qquad\text{(by \eqref{def:M3})}.
\label{eq:prop-main-y3-score-m}
\end{align}

Finally, combining \eqref{eq:prop-main-y3-score-reduced} and
\eqref{eq:prop-main-y3-score-m}, we obtain
\begin{align}
    \partial_{\theta_3} \mathbb{Y}^{3,k}_n(\theta_3^* | \bar{\theta})
    &=
    \frac{h_n^{1/2}}{n^{1/2}}M_n^3
    +
    O_n^{\bar{\theta}}
    \Bigl(
        h_n\bar{\delta}_1
        +
        h_n\bar\delta_2\bar\delta_3
        +
        h_n^2\bar{\delta}
        +
        h_n^{k+1}
        +
        \frac{h_n^{1/2}}{n^{1/2}}
        (h_n+\bar{\delta})
    \Bigr)
    \label{eq:prop-main-y3-score-final-1}
    \\
    &=
    O_n^{\bar{\theta}}
    \Bigl(
        h_n\bar{\delta}_1
        +
        h_n\bar\delta_2\bar\delta_3
        +
        h_n^2\bar{\delta}
        +
        h_n^{k+1}
        +
        \frac{h_n^{1/2}}{n^{1/2}}
    \Bigr).
    \label{eq:prop-main-y3-score-final-2}
\end{align}

This proves Proposition~\ref{prop:adaptive-estimation-error}\textup{($3$)}(b).

\subsubsection{Estimation of $\partial_{\theta_3} ^2\mathbb{Y}_n^{3,k}(\theta_3 | \bar{\theta})$}

We decompose
\begin{align}
    \partial_{\theta_3}^2 \mathbb{Y}_n^{3,k} (\theta_3 | \bar{\theta})
    =
    I^{3}_{n,1}(\theta_3|\bar{\theta})
    +
    I^{3}_{n,2}(\theta_3|\bar{\theta}),
    \label{eq:prop-main-y3-hessian-decomp}
\end{align}
where
\begin{align}
    I^{3}_{n,1}(\theta_3|\bar{\theta})
    &:=
    - \frac{1 }{n} \sum_{j=1}^n
    12 V^{-1}_{n,j-1} (\bar{\theta}_1,\bar{\theta}_3)
    \bigl[
        (\partial_{\theta_3}  G_{n,j-1})^{\otimes 2}(\bar \theta_1,\bar \theta_2,\theta_3)
    \bigr],
    \label{eq:prop-main-y3-hessian-i1}
    \\
    I^{3}_{n,2}(\theta_3|\bar{\theta})
    &:=
    \frac{h_n^{1/2} }{n} \sum_{j=1}^n
    12 V^{-1}_{n,j-1} (\bar{\theta}_1,\bar{\theta}_3)
    \bigl[
        \partial_{\theta_3}^2 G_{n,j-1}(\bar\theta_1,\bar \theta_2, \theta_3)
        \odot
        \mathcal{D}^{k,y}_{n,j}(\theta_3 ,\bar{\theta})
    \bigr]
    \notag\\
    &\quad
    -\frac{h_n^{1/2} }{n} \sum_{j=1}^n
    6 (\partial_x H)^\star_{n,j-1}(\bar\theta_3) V^{-1}_{n,j-1}(\bar{\theta}_1,\bar{\theta}_3)
    \bigl[
        \mathcal{D}^{k,x}_{n,j}(\bar{\theta})
        \otimes
        \partial_{\theta_3}^2 G_{n,j-1}(\bar\theta_1,\bar \theta_2, \theta_3)
    \bigr].
    \label{eq:prop-main-y3-hessian-i2}
\end{align}

We first analyse $I^3_{n,1}(\theta_3\mid\bar\theta)$ in
\eqref{eq:prop-main-y3-hessian-i1}. By \eqref{eq:prop-main-y3-g-def}
and the regularity of $H$ and $LH$,

\begin{align}
    I^{3}_{n,1}(\theta_3|\bar{\theta})
    &=
    - \frac{1 }{n} \sum_{j=1}^n
    12 V^{-1}_{n,j-1} (\bar{\theta}_1,\bar{\theta}_3)
    \bigl[
        (\partial_{\theta_3} H)^{\otimes 2}_{n,j-1}(\theta_3^*)
    \bigr]
    +
    O^{\theta_3 , \bar{\theta}} _{n}( \delta_3 + h_n ).
    \label{eq:prop-main-y3-hessian-i1-1}
\end{align}
Applying Lemma \ref{lem:discretization-bound} to
\[
z\mapsto
-12V^{-1}(z,\bar{\theta}_1,\bar{\theta}_3)
\bigl[
    (\partial_{\theta_3} H)^{\otimes 2}(z,\theta_3^*)
\bigr],
\]
we obtain
\begin{align}
    I^{3}_{n,1}(\theta_3|\bar{\theta})
&    =     I^{3}_{n,1}(\theta_3^*|\bar{\theta}) +    O^{\theta_3 , \bar{\theta}} _{n}(h_n + \delta_3)    \label{eq:prop-main-y3-hessian-i1-2-diff} \\ & =
    - \Gamma^3(\bar{\theta}_1,\bar{\theta}_3)
    +
    O^{\theta_3 , \bar{\theta}} _{n}(h_n^\epsilon + \delta_3).
    \label{eq:prop-main-y3-hessian-i1-2}
\end{align}

Next, we analyse $I^3_{n,2}(\theta_3\mid\bar\theta)$ in
\eqref{eq:prop-main-y3-hessian-i2}.

By \eqref{eq:prop-main-y3-value-ddiff},
\eqref{eq:prop-main-y3-g-def},
\eqref{eq:prop-main-y3-value-dy-order},
\eqref{eq:prop-main-y3-score-dx-decomposition}, and
\eqref{eq:prop-main-y3-score-true-residuals}, we have
\begin{align}
\mathcal D_{n,j}^{k,y}(\theta_3,\bar\theta)
&=\varepsilon_{n,j}^y
+O_{n,j}^{\theta_3,\bar\theta}
\bigl(h_n^{-1/2}\delta_3+h_n^{1/2}\bigr),
\notag\\
\mathcal D_{n,j}^{k,x}(\bar\theta)
&=\varepsilon_{n,j}^x
+O_{n,j}^{\bar\theta}(h_n^{1/2}).
\label{eq:prop-main-y3-hessian-residual-orders}
\end{align}
Substituting \eqref{eq:prop-main-y3-hessian-residual-orders} into
\eqref{eq:prop-main-y3-hessian-i2} and applying
Lemma~\ref{lem:high-frequency-order}(i) to the terms containing
$\varepsilon_{n,j}^x$ and $\varepsilon_{n,j}^y$, we obtain

\begin{align}
    I^{3}_{n,2}(\theta_3|\bar{\theta})
    =
    O^{\theta_3 , \bar{\theta}} _{n}
    \Big(
        \delta_3
        + h_n
        + \frac{h_n^{1/2} }{n^{1/2} }
    \Big)
    \label{eq:prop-main-y3-hessian-i2-1}
\end{align}

Combining \eqref{eq:prop-main-y3-hessian-decomp}, \eqref{eq:prop-main-y3-hessian-i1-2}, and \eqref{eq:prop-main-y3-hessian-i2-1}, we obtain
\begin{align}
    \partial_{\theta_3}^2 \mathbb{Y}_n^{3,k} (\theta_3 | \bar{\theta})
    &=
    - \Gamma^3(\bar{\theta}_1,\bar{\theta}_3)
    +
    O^{\theta_3 , \bar{\theta}} _{n}(h_n^\epsilon + \delta_3).
    \label{eq:prop-main-y3-hessian-1}
\end{align}

By Taylor's formula,

\begin{align}
    \Gamma^3(\bar{\theta}_1,\bar{\theta}_3)-\Gamma^3(\bar{\theta}_3)
    =
    O^{\bar{\theta}}(\bar{\delta}_1),
    \label{eq:prop-main-y3-hessian-gamma}
\end{align}
and hence
\begin{align}
    \partial_{\theta_3}^2 \mathbb{Y}_n^{3,k} (\theta_3 | \bar{\theta})
    &=
    -\Gamma^3(\bar{\theta}_3)
    +
    O_n^{\theta_3,\bar{\theta} }(h_n^\epsilon + \bar{\delta}_1+\delta_3).
    \label{eq:prop-main-y3-hessian-2}
\end{align}
Finally, by \eqref{eq:prop-main-y3-hessian-i1-2-diff} and \eqref{eq:prop-main-y3-hessian-i2-1}, we obtain
\begin{align}
    \partial_{\theta_3}^2 \mathbb{Y}_n^{3,k} (\theta_3 | \bar{\theta})
    &=
    \partial_{\theta_3}^2 \mathbb{Y}_n^{3,k} (\theta_3^* | \bar{\theta})
    +
    O^{\theta_3 , \bar{\theta}} _{n}
    \Big(
        \delta_3
        + h_n
        + \frac{h_n^{1/2} }{n^{1/2} }
    \Big).
    \label{eq:prop-main-y3-hessian-3}
\end{align}

This proves Proposition~\ref{prop:adaptive-estimation-error}\textup{($3$)}(c).

\appendix
\section{Quasi-likelihood analysis}
In this appendix, we present a generic quasi-likelihood analysis (QLA) framework. The main ideas of the quasi-likelihood analysis are already contained in \cite{yoshida2011polynomial,yoshida2025simplified}, and the framework presented here follows that line of work.

In the main paper, the symbols $(\Theta,\theta,\theta^*)$ are already used. Therefore, in Theorem~\ref{thm:qla} we use $(\Theta_\circ,\theta_\circ,\theta_\circ^*)$ for a generic parameter set, its variable, and the true parameter to avoid notational conflict. In this appendix, to reduce notational clutter, we instead adopt the conventional notation
$(\Theta,\theta,\theta^*)$ for these generic objects. Accordingly, Theorem~\ref{thm:qla-supplement} below is exactly Theorem~\ref{thm:qla} restated under the notational substitution $(\Theta_\circ,\theta_\circ,\theta_\circ^*,a_n^\circ,b_n^\circ)\mapsto(\Theta,\theta,\theta^*,a_n,b_n)$. Here $a_n,b_n$ are positive real numbers; the symbol $a_n$ in the main model denotes a block scaling matrix. The generic set $\Theta$ in this appendix is only assumed bounded and open.

Fix \(d\in\mathbb{N}\) and consider a bounded open set \(\Theta\subset\mathbb{R}^d\) with a fixed point \(\theta^*\in\Theta\), where \(\theta\) denotes a variable in \(\Theta\). Let \(a_n\) and \(b_n\) be sequences of positive real numbers satisfying \(a_n\to0\) as \(n\to\infty\), and let \(\Gamma_n\) be a random symmetric \(d\times d\) matrix. Let \(\mathbb{Y}_n\) be a \(C^2\) random field and \(Y_n\) a continuous random field on \(\Theta\), with \(\mathbb{Y}_n(\theta^*)=0\).
Let \(\hat{\theta}_{n}^{\text{M}}\) be a \(\Theta\)-valued measurable function such that if \(\argmax_{\theta \in \Theta} \mathbb{Y}_n(\theta)\) is non-empty, then \(
\hat{\theta}_{n}^{\text{M}} \in \argmax_{\theta \in \Theta} \mathbb{Y}_n(\theta)
\) holds. Assume \(\pi\) is a continuous prior density on \(\Theta\) satisfying \(
0 < \inf_{\theta \in \Theta} \pi(\theta) \leq \sup_{\theta \in \Theta} \pi(\theta) < \infty.
\) Define
\[
\hat{\theta}_{n} ^{\text{B}} := \frac{\int_{\Theta} \theta \exp((a_n) ^{-2}\mathbb{Y}_n (\theta)) \pi(\theta) d\theta }{\int_{\Theta} \exp( (a_n)^{-2}\mathbb{Y}_n (\theta)) \pi(\theta) d\theta}.
\]
Given a \(\Theta\)-valued measurable function \(\hat{\theta}_{n} ^0\), set
\[
\hat{\theta}_{n} ^{\text{S}} :=  \begin{cases}
            \hat{\theta}_{n}^0 - (\partial_{\theta}^2\mathbb{Y}_n(\hat{\theta}_{n}^0) )^{-1}[\partial_{\theta} \mathbb{Y}_n(\hat{\theta}_{n}^0)] & (\text{if $\partial_{\theta }^2 \mathbb{Y}_n(\hat{\theta}_{n}^0) $ is invertible and the update lies in $\Theta$}), \\
            \hat{\theta}^0_{n} & (\text{otherwise}).
        \end{cases}
\]

Let \textup{[R1]}--\textup{[R9]} denote the following conditions:
\begin{enumerate}[label=\textup{[R\arabic*]}]
\item There exists an $\epsilon>0$ such that $Y_n(\theta)\le -\epsilon|\theta-\theta^*|^2$.
\item There exists an $\epsilon>0$ such that $\mathbb{Y}_n(\theta)=Y_n(\theta)+O_n^{\theta}(a_n^{\epsilon})$.
\item $\partial_{\theta}\mathbb{Y}_n(\theta^*)=O_n(a_n)$.
\item There exists an $\epsilon>0$ such that $\lambda_{\min}(\Gamma_n)\ge \epsilon$ a.s.
\item $\Gamma_n=O_n(1)$.
\item There exists an $\epsilon>0$ such that $\partial_{\theta}^2\mathbb{Y}_n(\theta)
= -\Gamma_n + O_n^{\theta}\big(a_n^{\epsilon}+|\theta-\theta^*|\big)$.
\item $\partial_{\theta}^2\mathbb{Y}_n(\theta)
= \partial_{\theta}^2\mathbb{Y}_n(\theta^*)
  + O_n^{\theta}\big(b_n+|\theta-\theta^*|\big)$.
\item $|\hat{\theta}_{n}^0-\theta^*|^2
+ b_n|\hat{\theta}_{n}^0-\theta^*|
= O_n(a_n)$.
\item $|\hat{\theta}_{n}^0-\theta^*|^2
+ b_n|\hat{\theta}_{n}^0-\theta^*|
= o_P(a_n)$.
\end{enumerate}
Let $\mathrm{A}\in\{\mathrm{M},\mathrm{B},\mathrm{S}\}$. We consider the following properties for the estimator $\hat{\theta}_{n}^{\mathrm A}$:
\begin{enumerate}[label=\textup{[Q\arabic*]}]
\item $\hat{\theta}_{n}^{\mathrm A}-\theta^* = O_n(a_n)$.
\item
$a_n^{-1}\big(\hat{\theta}_{n}^{\mathrm A}-\theta^*\big)
-\Gamma_n^{-1}a_n^{-1}\partial_{\theta}\mathbb{Y}_n(\theta^*)
\xrightarrow{P}0$.
\end{enumerate}
\begin{theorem}\label{thm:qla-supplement}
\begin{enumerate}[label=(\roman*)]
\item \textbf{(M- and B-estimators).}
Assume \textup{[R1]}--\textup{[R6]}.
Then, for each $\mathrm A\in\{\mathrm M,\mathrm B\}$, the properties \textup{[Q1]} and \textup{[Q2]} hold.

\item \textbf{(One-step estimator).}
Assume \textup{[R3]}, \textup{[R4]}, \textup{[R6]}, \textup{[R7]}, and \textup{[R8]}.
Then \textup{[Q1]} holds for $\mathrm A=\mathrm S$.
If, in addition, \textup{[R9]} holds, then \textup{[Q2]} holds for $\mathrm A=\mathrm S$.
\end{enumerate}
\end{theorem}

\subsection{Matching our notation with \citet{yoshida2025simplified}}
\label{subsec:match-yoshida}

We explain how Theorem~\ref{thm:qla-supplement} fits into the notation of \cite{yoshida2025simplified}.
Yoshida considered a quasi-log likelihood random field $\mathbb{H}_T(\theta)$ on $\Theta$ and introduced
a scaling matrix $a_T\in GL(\mathbb{R}^d)$ with $|a_T|\to0$, together with
\[
b_T := \{\lambda_{\min}(a_T^\top a_T)\}^{-1},
\qquad
\mathbb{Z}_T(u) := \exp\{\mathbb{H}_T(\theta^*+a_Tu)-\mathbb{H}_T(\theta^*)\},
\qquad
\hat u_T^\mathrm{M} := a_T^{-1}(\hat\theta_T^\mathrm{M}-\theta^*).
\]

In our formulation, we may identify $T=n$ and set
\[
a_T = a_n I_d,
\qquad
b_T = a_n^{-2}.
\]
Moreover, since $\mathbb{Y}_n(\theta^*)=0$ throughout, it is natural to define
\[
\mathbb{H}_n(\theta) := a_n^{-2}\mathbb{Y}_n(\theta).
\]
Then Yoshida's likelihood random field becomes exactly our exponential weight:
\[
\mathbb{Z}_n(u)
= \exp\{\mathbb{H}_n(\theta^*+a_n u)-\mathbb{H}_n(\theta^*)\}
= \exp\{a_n^{-2}\mathbb{Y}_n(\theta^*+a_n u)\}.
\]
With this convention,
\[
\hat u_n^\mathrm{M} := a_n^{-1}(\hat\theta_n^\mathrm{M}-\theta^*),
\qquad
\hat u_n^\mathrm{B} := a_n^{-1}(\hat\theta_n^\mathrm{B}-\theta^*),
\qquad
\hat u_n^\mathrm{S} := a_n^{-1}(\hat\theta_n^\mathrm{S}-\theta^*),
\]
are the normalized versions of the QMLE/QBE/one-step estimators.

Finally, the objects $(\Delta_T,\Gamma)$ in \cite{yoshida2025simplified} correspond to
\[
\Delta_n := a_n^{-1}\partial_\theta\mathbb{Y}_n(\theta^*),
\qquad
\Gamma_n \ \text{(as in Theorem~\ref{thm:qla-supplement})},
\]
and the local quadratic expansion is
\[
\log \mathbb{Z}_n(u)
= \Delta_n[u]-\frac12\Gamma_n[u^{\otimes2}] + r_n(u)
\quad \text{for } |u|\le R
\]
for each fixed $R<\infty$ and all sufficiently large $n$, so that $\theta^*+a_nu\in\Theta$. Here $r_n$ is the remainder field in this local quadratic expansion.
\begin{remark}\label{rem:finite-n-gamma}
In \cite{yoshida2025simplified}, the LAQ condition is often written with a matrix
$\Gamma$ (typically the limit of $\Gamma_T$ as $T\to\infty$).
In Theorem~\ref{thm:qla-supplement}, we allow $\Gamma_n$ to depend on $n$,
so that the first-order expansion is stated as
\[
a_n^{-1}(\hat\theta_n^{\mathrm A}-\theta^*)-\Gamma_n^{-1}\Delta_n \xrightarrow{P}0,
\qquad \mathrm{A}\in\{\mathrm{M},\mathrm{B},\mathrm{S}\}.
\]
If $\Gamma_n\to\Gamma$ in probability, then $\Gamma_n^{-1}\Delta_n-\Gamma^{-1}\Delta_n=o_p(1)$ (when  $\Delta_n = O_n(1) $) and this reduces
to the usual formulation with $\Gamma$.

\end{remark}
\begin{proof}[Proof of Theorem~\ref{thm:qla-supplement}(i)]

We follow the proof strategy of \cite{yoshida2025simplified}.

The matrix $\Gamma$ appearing in the quadratic expansion of
\cite{yoshida2025simplified} corresponds to $\Gamma_n$ in our formulation
(see Remark~\ref{rem:finite-n-gamma}).

\medskip\noindent
\textbf{Preliminary remark (on $\Delta_n$).}
In \cite{yoshida2025simplified}, Theorems~2--3 are stated under an additional assumption that
$\Delta_T$ converges in law, which is used to identify the limiting distribution of the normalized estimators.
In Theorem~\ref{thm:qla-supplement}, we only need [Q1],[Q2] for $\mathrm{A} \in \{\mathrm{M},\mathrm{B}\} $ (i.e.\ $\hat u_n^{\mathrm A}-\Gamma_n^{-1}\Delta_n\to^p0$ together with $\hat u_n^{\mathrm A}=O_n(1)$), and for this purpose the convergence in law of $\Delta_n$ is not required.
Indeed, tracing the proofs of \cite[Theorems~2--3]{yoshida2025simplified}, the convergence of $\Delta_T$
enters only in the final step where the limit distribution is derived; the preceding steps mainly rely on the polynomial-type large deviation inequality (PLDI, (3) in \cite{yoshida2025simplified}).

\medskip\noindent
\textbf{Step 1: Verification of Yoshida's conditions \textup{[S1]}, \textup{[S2]}, \textup{[S3]}(i),(ii).}
Under \textup{[R1]}--\textup{[R5]}, we can choose exponents
$\alpha>0$, $\beta_1,\beta_2>0$, and $\rho_1,\rho_2>0$ in \textup{[S1]} and $\chi_0$ in \textup{[S2]} and \textup{[S3]}(i),(ii)
so that Yoshida's requirements are satisfied. Indeed, [R1] verifies \textup{[S2]}(i) with deterministic $\chi_0$, while [R4] implies \textup{[S2]}(ii) (uniform non-degeneracy of the information matrix).  Moreover, [R3] and [R2] correspond to \textup{[S3]}(i) and \textup{[S3]}(ii), respectively.

\medskip\noindent
\textbf{Step 2: Replacing \textup{[S3]}(iii),(iv) by \textup{[R6].}}
The equation numbers (11), (24), and (33) cited in this step refer to \cite{yoshida2025simplified}.

In the proofs of Theorems~1--3 in \cite{yoshida2025simplified},
conditions \textup{[S3]}(iii),(iv) are used to control the
LAQ remainder. Instead of verifying these conditions, we
directly establish the counterparts of (11) and (24) under
\textup{[R6]}. We also verify (33), which is needed for the
moment bounds of the quasi-Bayesian estimator.

Let $\epsilon>0$ be as in \textup{[R6]}. We choose the
constants in \textup{[S1]} so that
$0<\alpha<\epsilon$ and
$0<\rho_1<\alpha/(1-\alpha)$.

For every $u\in\mathbb{R}^d$ such that $\theta^*+ta_nu\in\Theta$ for all $t\in[0,1]$, Taylor's formula gives the LAQ expansion

\begin{align*}
\log\mathbb{Z}_n(u)
&=\Delta_n[u]-\frac12\Gamma_n[u^{\otimes2}]+r_n(u),\\
r_n(u)
&=\int_0^1(1-t)
\big(\partial_\theta^2\mathbb{Y}_n(\theta^*+ta_nu)+\Gamma_n\big)
[u^{\otimes2}]\,dt.
\end{align*}

By \textup{[R6]}, there exists a sequence of nonnegative random variables $C_n=O_n(1)$ such that

\[
|r_n(u)|\le C_n(a_n^\epsilon+a_n|u|)|u|^2.
\]

In particular, for each fixed $K>0$,
\[
\sup_{|u|\le K}|r_n(u)|
=O_n(a_n^\epsilon+a_n)=o_P(1).
\]
This verifies the counterpart of (24) in
\cite{yoshida2025simplified}.

\medskip\noindent
\textit{Counterpart of (11).}
Set
\[
\mathbb U_n(r):=
\big\{u\in\mathbb R^d:
\theta^*+a_nu\in\Theta,\
r\le |u|\le a_n^{-(1-\alpha)}\big\}.
\]
For sufficiently large $n$, the ball
$\overline B(\theta^*,a_n^\alpha)$ lies in $\Theta$.
For $u\in\mathbb U_n(r)$ we have
$a_n|u|\le a_n^\alpha$, and hence, by the remainder
bound above,
\[
\sup_{u\in\mathbb U_n(r)}
\frac{|r_n(u)|}{1+|u|^2}
\le C_n(a_n^\epsilon+a_n^\alpha)
\le 2C_n a_n^\alpha
\]
for all sufficiently large $n$. If
$1\le r\le a_n^{-(1-\alpha)}$, then
$a_n^\alpha\le r^{-\alpha/(1-\alpha)}$.
Thus, for any $M>0$, Markov's inequality gives
\begin{align*}
&P\left(
\sup_{u\in\mathbb U_n(r)}
\frac{|r_n(u)|}{1+|u|^2}
\ge r^{-\rho_1}
\right)\\
&\qquad\le
P\left(
2C_n\ge r^{\alpha/(1-\alpha)-\rho_1}
\right)
\lesssim
r^{-M(\alpha/(1-\alpha)-\rho_1)}.
\end{align*}
Since $\rho_1<\alpha/(1-\alpha)$, we may choose $M$
arbitrarily large and obtain, for every $L>0$,
\[
P\left(
\sup_{u\in\mathbb U_n(r)}
\frac{|r_n(u)|}{1+|u|^2}
\ge r^{-\rho_1}
\right)\le C_Lr^{-L}.
\]
For $r>a_n^{-(1-\alpha)}$, the set
$\mathbb U_n(r)$ is empty; the range $0<r<1$
and finitely many small values of $n$ are covered
by increasing $C_L$. This is the counterpart of
(11) in \cite{yoshida2025simplified}.

\medskip\noindent
\textit{Verification of (33).}
Let $q>d$. Choose $\delta\in(0,1]$ and $n_0$ such that
$\theta^*+a_nu\in\Theta$ for every $|u|\le\delta$ and $n\ge n_0$.
By the LAQ expansion above, for $|u|\le\delta$ and $n\ge n_0$,
\begin{align*}
&\big|\mathbb H_n(\theta^*+a_nu)
-\mathbb H_n(\theta^*)\big|\\
&\quad\le
\left(
|\Delta_n|+\frac12\|\Gamma_n\|_{\mathrm{op}}
+C_n\delta(a_n^\epsilon+a_n\delta)
\right)|u|.
\end{align*}
The factor in parentheses has uniformly bounded moments
of every order by \textup{[R3]}, \textup{[R5]}, and \textup{[R6]}.
Thus, for some constant $c_q>0$,
\[
\sup_{n\ge n_0}
E\left[
\big|\mathbb H_n(\theta^*+a_nu)
-\mathbb H_n(\theta^*)\big|^q
\right]
\le c_q|u|^q
\qquad(|u|\le\delta),
\]
which verifies (33) of \cite{yoshida2025simplified}.

The counterparts of (11) and (24), together with (33),
replace the estimates derived from \textup{[S3]}(iii),(iv)
at the corresponding steps of \citet[Theorems~1--3]{yoshida2025simplified}.

\medskip\noindent
\textbf{Conclusion.}
Applying the above to the normalized estimators $\hat u_n^\mathrm{M}$ and $\hat u_n^\mathrm{B}$ yields
\[
\hat u_n^{\mathrm A}-\Gamma_n^{-1}\Delta_n \xrightarrow{P}0
\quad\text{and}\quad
\hat u_n^{\mathrm A}=O_n(1),
\qquad \mathrm{A}\in\{\mathrm{M},\mathrm{B}\},
\]
which is exactly [Q1],[Q2].
\end{proof}

\subsection{Quasi-likelihood analysis for the S-estimator}
\begin{definition}[Modulus of continuity]
Let $\Theta\subset\mathbb{R}^d$ be open. For $\varphi\in C^1(\Theta;\mathbb{R}^d)$ define
\[
S_\varphi(\theta):=
\begin{cases}
\theta-(\partial_\theta\varphi(\theta))^{-1}[\varphi(\theta)]
&\text{if $\partial_\theta\varphi(\theta)$ is invertible and the update lies in $\Theta$},\\
\theta &\text{otherwise}.
\end{cases}
\]
For $\theta^*\in\Theta$, set the modulus of continuity at $\theta^*$
\[
w_{\theta^*}(A,\delta):=\sup_{\substack{\theta\in\Theta\\|\theta-\theta^*|\le\delta}}
\|A(\theta)-A(\theta^*)\|_{\mathrm{op}}
\qquad(\delta\ge0),
\]
for matrix fields $A:\Theta\to\mathbb{R}^{d\times d}$.
\end{definition}

\begin{lemma}\label{lem:det-one-step}
Fix $\theta^*\in\Theta$ and $\gamma>0$. Let $\varphi\in C^1(\Theta;\mathbb{R}^d)$ and $\theta\in\Theta$. Define the set
\[
\begin{aligned}
G_\varphi:=\big\{\theta\in\Theta:\ &
\partial_\theta\varphi(\theta)\ \text{invertible},\\
&\|(\partial_\theta\varphi(\theta))^{-1}\|_{\mathrm{op}}\le\gamma^{-1},\\
&\overline{\theta\theta^*}\subset\Theta,\quad
\theta-(\partial_\theta\varphi(\theta))^{-1}[\varphi(\theta)]\in\Theta
\big\},
\end{aligned}
\]
where $\overline{\theta \theta^*}  $ is a line segment between $\theta $ and $\theta^*$. Then the following hold:
\begin{enumerate}[label = (\roman*)]
    \item $\begin{aligned}
        |S_\varphi(\theta)-\theta^*|
\le
\text{diam}(\Theta) \,\mathbf{1}_{G_\varphi^c}
+\frac{1}{\gamma}\Big(|\varphi(\theta^*)|
+2w_{\theta^*}(\partial_\theta\varphi,|\theta-\theta^*|)\,|\theta-\theta^*|\Big),
\label{eq:det-bound-1}
    \end{aligned}$
    \item $\begin{aligned}
        \big|S_\varphi(\theta)-\theta^*+(\partial_\theta\varphi(\theta))^{-1}\varphi(\theta^*)\big|
\le
\frac{1}{\gamma}2w_{\theta^*}(\partial_\theta\varphi,|\theta-\theta^*|)\,|\theta-\theta^*|
\quad\text{on }G_\varphi.
\label{eq:det-bound-2}
    \end{aligned}$
\end{enumerate}
\end{lemma}
\begin{proof}
On $G_\varphi$, by Taylor's formula, there exists a remainder $R_{\varphi}(\theta)$ such that
\begin{align}
    \varphi(\theta^*)
=\varphi(\theta)+\partial_\theta\varphi(\theta)[\theta^*-\theta]+R_{\varphi}(\theta). \label{eq:taylor-remainder}
\end{align}
Since $|(1-t)\theta+t\theta^*-\theta^*|\le|\theta-\theta^*|$ for $0\le t\le1$,
the integral remainder satisfies
\[
\begin{aligned}
|R_\varphi(\theta)|
&=\left|\int_0^1
  \bigl(\partial_\theta\varphi((1-t)\theta+t\theta^*)-\partial_\theta\varphi(\theta)\bigr)
  [\theta^*-\theta]\,dt\right|\\
&\le |\theta-\theta^*|\int_0^1 \Bigl(
  \underbrace{\|\partial_\theta\varphi((1-t)\theta+t\theta^*)-\partial_\theta\varphi(\theta^*)\|_{\mathrm{op}}}
             _{\le w_{\theta^*}(\partial_\theta\varphi,|\theta-\theta^*|)}
  +\underbrace{\|\partial_\theta\varphi(\theta^*)-\partial_\theta\varphi(\theta)\|_{\mathrm{op}}}
              _{\le w_{\theta^*}(\partial_\theta\varphi,|\theta-\theta^*|)}
  \Bigr)\,dt\\
&\le 2w_{\theta^*}(\partial_\theta\varphi,|\theta-\theta^*|)\,|\theta-\theta^*|.
\end{aligned}
\]
On $G_\varphi $, we have $S_\varphi(\theta)=\theta-(\partial_\theta\varphi(\theta))^{-1}[\varphi(\theta)]$ and thus
\[
S_\varphi(\theta)
=\theta^*-(\partial_\theta\varphi(\theta))^{-1}\big[\varphi(\theta^*)-R_{\varphi}(\theta)\big].
\]
Hence, on $G_\varphi$, we have
\begin{align}
|    S_\varphi(\theta) -  \theta^* | &\leq   |(\partial_\theta\varphi(\theta))^{-1}\big[\varphi(\theta^*)-R_{\varphi}(\theta)\big]| \\ &\le \frac{1}{\gamma} \Big(|\varphi(\theta^*)| + 2w_{\theta^*}(\partial_\theta\varphi,|\theta-\theta^*|)\,|\theta-\theta^*|\Big), \\        \big|S_\varphi(\theta)-\theta^*+ (\partial_\theta\varphi(\theta))^{-1}\varphi(\theta^*)\big| &\le   |(\partial_\theta\varphi(\theta))^{-1}R_\varphi(\theta)|  \\ & \le \frac{1}{\gamma} 2w_{\theta^*}(\partial_\theta\varphi,|\theta-\theta^*|)\,|\theta-\theta^*|,
\end{align}
where $\|(\partial_\theta\varphi(\theta))^{-1}\|_{\mathrm{op}}\le 1/\gamma$. This proves (ii). On $G_\varphi^c$, by definition, $S_\varphi(\theta) \in \Theta   $, and thus $|S_{\varphi}(\theta) - \theta^*| \leq \text{diam}(\Theta) $. Combining these yields (i).
\end{proof}
\begin{proof}[Proof of Theorem~\ref{thm:qla-supplement}(ii)]
Define the normalized one-step error
\[
\hat u_n^{\mathrm S}:=a_n^{-1}\big(\hat\theta_n^{\mathrm S}-\theta^*\big).
\]
Fix $\epsilon\in(0,1/2)$ as in the assumptions of Theorem~\ref{thm:qla-supplement}, and set $d$-dimensional random fields
\[
\varphi_n(\theta):=\partial_\theta \mathbb{Y}_n(\theta),
\]
so that, by definition,
\[
\hat\theta_n^{\mathrm S}=S_{\varphi_n}(\hat\theta_n^0).
\]
Let $\gamma:=\epsilon/2$ and consider the event
\begin{align}
    \mathcal{G}_n := \{\hat{\theta}_n^0 \in G_{\varphi_n} \}.
\end{align}
Then,
\begin{align}
    P\big(\mathcal{G}_n^c\big)
&\le \begin{aligned}[t]
&    P\!\left(\lambda_{\min}\big(-\partial_\theta^2\mathbb{Y}_n(\hat\theta_n^0)\big)<\frac{\epsilon}{2}\right)  \\ & + P\Big(\overline{\hat\theta_n^0  \theta^*} \not \subset  \Theta\Big)\\ & +P \Big(\lambda_{\text{min}}\Big(- \partial_\theta^2\mathbb{Y}_n(\hat\theta_n^0)\big) \Big)\ge \frac{\epsilon}{2},\quad  \overline{\hat\theta_n^0  \theta^*} \subset  \Theta,\quad \hat{\theta}_n^0-(\partial_\theta^2 \mathbb{Y}_n(\hat{\theta}_n^0))^{-1} \partial_\theta \mathbb{Y}_n(\hat{\theta}_n^0) \notin \Theta \Big) .
\end{aligned}
\end{align}
We will see\begin{align}
    1_{\mathcal{G}_n^c} = O_n(a_n),\label{eq:good-event}
\end{align}
that is, for any $M>0$, there exists $C_M>0$ such that
\begin{align}
   P\big(\mathcal{G}_n^c\big) \le C_M a_n^M.
\end{align}
\substep{Evaluation of  $ P\!\left(\lambda_{\min}\big(-\partial_\theta^2\mathbb{Y}_n(\hat\theta_n^0)\big)<\frac{\epsilon}{2}\right)$}
By [R6],
\[
\partial_\theta^2\mathbb{Y}_n(\theta)
=
-\Gamma_n+O_n^{\theta}\big(a_n^\epsilon+|\theta-\theta^*|\big),
\]
hence with [R8]
\begin{align}
    \big\|\partial_\theta^2\mathbb{Y}_n(\hat\theta_n^0)+\Gamma_n\big\|_{\text{op}}
=
O_n(a_n^\epsilon). \label{eq:a-plus-b-bound}
\end{align}
Together with [R4], $\lambda_{\min}(\Gamma_n)\ge\epsilon$ a.s., we obtain
\begin{align*}
 P\!\left(\lambda_{\min}\big(-\partial_\theta^2\mathbb{Y}_n(\hat\theta_n^0)\big)<\frac{\epsilon}{2}\right) & \leq  P \Big( \lambda_{\text{min}}(\Gamma_n) - \|\partial_\theta^2 \mathbb{Y}_n(\hat{\theta}_n^0) + \Gamma_n \|_{\text{op} } < \frac{\epsilon}{2} \Big)  \\ & \leq P \Big( \|\partial_\theta^2 \mathbb{Y}_n(\hat{\theta}_n^0) + \Gamma_n \|_{\text{op}} > \frac{\epsilon}{2} \Big) \lesssim a_n^M
\end{align*}
for every $M>0$ (by Markov's inequality applied with a suitable moment order).
\substep{Evaluation of $P\Big(\overline{\hat\theta_n^0  \theta^*} \not \subset  \Theta\Big)$}
Let $\delta_\Theta := \frac12 d(\theta^*,\Theta^c)>0$. Then $\overline B(\theta^*,\delta_\Theta)\subset\Theta$, and if $|\theta-\theta^*|<\delta_\Theta$ then
$\overline{\theta\theta^*}\subset\Theta$. Hence
\[
P(\overline{\hat\theta_n^0\theta^*}\not\subset\Theta)
\le P(|\hat\theta_n^0-\theta^*|\ge\delta_\Theta)
\lesssim a_n^M\qquad(\forall M>0),
\]
by \textup{[R8]} and Markov's inequality with a sufficiently high moment order.
\substep{Evaluation of $P \Big(\lambda_{\text{min}}\Big(- \partial_\theta^2\mathbb{Y}_n(\hat\theta_n^0)\big) \Big)\ge \frac{\epsilon}{2},\quad  \overline{\hat\theta_n^0  \theta^*} \subset \Theta,\quad \hat{\theta}_n^0-(\partial_\theta^2 \mathbb{Y}_n(\hat{\theta}_n^0))^{-1} \partial_\theta \mathbb{Y}_n(\hat{\theta}_n^0) \notin \Theta \Big)$}
Moreover, on event $\{\lambda_{\min}(-\partial_\theta^2\mathbb Y_n(\hat\theta_n^0)) \ge \frac{\epsilon}{2},  \overline{\hat\theta_n^0  \theta^*} \subset \Theta\}$, Taylor's formula yields
\[
\hat{\theta}_n^0 -(\partial_\theta^2\mathbb{Y}_n (\hat{\theta}_n^0 ))^{-1}[\partial_{\theta}\mathbb{Y}_n(\hat{\theta}_n^0) ] \
=\theta^*-(\partial_\theta^2\mathbb Y_n(\hat\theta_n^0))^{-1}
\big[\partial_\theta\mathbb Y_n(\theta^*)-R_{\partial_\theta \mathbb{Y}_n } (\hat{\theta}^0_n) \big],
\]
with
\[
|R_{\partial_\theta \mathbb{Y}_n } (\hat{\theta}^0_n)|\le 2w_{\theta^*}(\partial_\theta^2\mathbb Y_n,|\hat\theta_n^0-\theta^*|)\,|\hat\theta_n^0-\theta^*|.
\]
where, $R_{\partial_\theta \mathbb{Y}_n } $ is defined in \eqref{eq:taylor-remainder}. By \textup{[R3]} we have $|\partial_\theta\mathbb Y_n(\theta^*)|=O_n(a_n)$, and by \textup{[R7]} and \textup{[R8]},
\begin{align}
     w_{\theta^*}(\partial_\theta^2\mathbb Y_n,|\hat\theta_n^0-\theta^*|)\,|\hat\theta_n^0-\theta^*|=O_n(a_n). \label{eq:modulus-control-op}
\end{align}
Therefore,
\begin{align}
\MoveEqLeft    |\hat{\theta}_n^0 -(\partial_\theta^2\mathbb{Y}_n (\hat{\theta}_n^0 ))^{-1}[\partial_{\theta}\mathbb{Y}_n(\hat{\theta}_n^0) ]-\theta^*| 1_{ \{\lambda_{\min}(-\partial_\theta^2\mathbb Y_n(\hat\theta_n^0)) \ge \frac{\epsilon}{2},  \overline{\hat\theta_n^0  \theta^*} \subset \Theta\}}
\\ &\le \frac 2\epsilon \big(|\partial_\theta\mathbb Y_n(\theta^*)|+2w_{\theta^*}(\partial_\theta^2\mathbb Y_n,|\hat\theta_n^0-\theta^*|)\,|\hat\theta_n^0-\theta^*|\big)
=O_n(a_n),
\end{align}
which implies
\begin{align}
\MoveEqLeft      P\Big(\hat{\theta}_n^0 -(\partial_\theta^2\mathbb{Y}_n (\hat{\theta}_n^0 ))^{-1}[\partial_{\theta}\mathbb{Y}_n(\hat{\theta}_n^0) ] \notin \Theta , \lambda_{\min}\big(-\partial_\theta^2\mathbb{Y}_n(\hat\theta_n^0)\big) \ge \frac{\epsilon}{2} , \overline{\hat\theta_n^0  \theta^*} \subset \Theta\Big)  \\ & \leq P \Big( |\hat{\theta}_n^0 -(\partial_\theta^2\mathbb{Y}_n (\hat{\theta}_n^0 ))^{-1}[\partial_{\theta}\mathbb{Y}_n(\hat{\theta}_n^0) ]-\theta^*| 1_{ \{\lambda_{\min}(-\partial_\theta^2\mathbb Y_n(\hat\theta_n^0)) \ge \frac{\epsilon}{2},  \overline{\hat\theta_n^0  \theta^*} \subset \Theta\}} \ge \delta_{\Theta}\Big)  \lesssim a_n^M
\end{align}
again by Markov's inequality.

Thus, we have \eqref{eq:good-event}.

\step{Proof of [Q1]}
From Lemma \ref{lem:det-one-step}(i) with \eqref{eq:good-event}, [R3] and \eqref{eq:modulus-control-op}, we have
\begin{align}
   | \hat{u}_n^\mathrm{S} | &=  \Big|a_n^{-1} \Big(S_{\varphi_n}(\hat{\theta}_n^0)-\theta^*\Big)\Big| \\ & \le a_n^{-1} \bigg( \text{diam}(\Theta) \,\mathbf{1}_{\mathcal{G}_n^c}
+\frac{1}{\gamma}\Big(|\partial_{\theta}\mathbb{Y}_n (\theta^*)|
+ 2w_{\theta^*}(\partial_\theta^2\mathbb Y_n,|\hat\theta_n^0-\theta^*|)\,|\hat\theta_n^0-\theta^*|\Big)\bigg) \\ & = O_n(1),
\end{align}
which yields [Q1].
\step{Proof of [Q2]}
By \textup{[R7]} and \textup{[R9]},
\begin{align}
     w_{\theta^*}(\partial_\theta^2\mathbb Y_n,|\hat\theta_n^0-\theta^*|)\,|\hat\theta_n^0-\theta^*|=o_P(a_n). \label{eq:modulus-control-small-op}
\end{align}

Let $A_n:=\partial_\theta^2\mathbb{Y}_n(\hat\theta_n^0)$.
On $\mathcal{G}_n$, the inverse $A_n^{-1}$ exists and
$\|A_n^{-1}\|_{\mathrm{op}}\le\gamma^{-1}$.
By Lemma~\ref{lem:det-one-step}(ii) and the resolvent identity
$A_n^{-1}+\Gamma_n^{-1}
=A_n^{-1}(A_n+\Gamma_n)\Gamma_n^{-1}$, we obtain on $\mathcal{G}_n$
\begin{align*}
\big|\hat u_n^{\mathrm S}-\Gamma_n^{-1}\Delta_n\big|
&\le
\frac{2}{\gamma a_n}
w_{\theta^*}(\partial_\theta^2\mathbb{Y}_n,
|\hat\theta_n^0-\theta^*|)
|\hat\theta_n^0-\theta^*|\\
&\quad+
\frac{1}{\gamma\epsilon}
\|A_n+\Gamma_n\|_{\mathrm{op}}\,|\Delta_n|.
\end{align*}
By \eqref{eq:modulus-control-small-op}, the first term is $o_P(1)$.
By \eqref{eq:a-plus-b-bound} and \textup{[R3]}, the second term is also $o_P(1)$.
Since the left-hand side is defined on the whole probability space, we conclude that
\[
\mathbf{1}_{\mathcal{G}_n}
\big|\hat u_n^{\mathrm S}-\Gamma_n^{-1}\Delta_n\big|
=o_P(1).
\]
For every $\eta>0$, \eqref{eq:good-event} now gives
\[
P\bigl(\big|\hat u_n^{\mathrm S}-\Gamma_n^{-1}\Delta_n\big|>\eta\bigr)
\le
P(\mathcal{G}_n^c)
+
P\bigl(\mathbf{1}_{\mathcal{G}_n}
\big|\hat u_n^{\mathrm S}-\Gamma_n^{-1}\Delta_n\big|>\eta\bigr)
\longrightarrow0,
\]
which proves \textup{[Q2]}.

\end{proof}

\renewcommand{\arraystretch}{1.15}

\section{Notation}
The numbers shown here are the equation numbers from the main text where each notation is first introduced.
\begin{align}
\tag{\ref{def:cv}}
C(z,\theta_1):=B(z,\theta_1)B(z,\theta_1)^\star,
\qquad
V(z,\theta_1,\theta_3):=(\partial_x H)(z,\theta_3)\,C(z,\theta_1)\,(\partial_x H)(z,\theta_3)^\star.
\end{align}
\begin{align}
\tag{\ref{def:generator}, \ref{eq:l0-definition}}
\begin{aligned}
Lf(z,\theta)
&= A(z,\theta_2)\cdot \partial_x f(z,\theta)
+ H(z,\theta_3)\cdot \partial_y f(z,\theta)
+ \frac12\, C(z,\theta_1)\cdot \partial_x^2 f(z,\theta),\\
L_0^l f &:=\begin{cases}\frac{1}{l!}L^l f,&l\ge0,\\0,&l<0.\end{cases}
\end{aligned}
\end{align}

\begin{align}
\tag{\ref{def:proj}} \pi_x(x,y)=x,\qquad \pi_y(x,y)=y.
\end{align}

\begin{align}
\tag{\ref{def:g}}
G_{n,j-1}(\bar\theta_1,\bar\theta_2,\theta_3)
:= H_{n,j-1}(\theta_3) + \frac{h_n}{2}\,(LH)_{n,j-1}(\bar\theta_1,\bar\theta_2,\theta_3).
\end{align}

\begin{equation}
\tag{\ref{def:dk}}
\begin{aligned}
\mathcal{D}^{k}_{n,j}(\theta_2,\theta_3,\bar{\theta})
&:=
\begin{pmatrix}
\mathcal{D}^{k,x}_{n,j}(\theta_2,\bar{\theta})\\
\mathcal{D}^{k,y}_{n,j}(\theta_3,\bar{\theta})
\end{pmatrix}
\\ & =
\begin{cases}
\begin{pmatrix}
h_n^{-1/2}(X_{n,j}-X_{n,j-1})\\
h_n^{-3/2}(Y_{n,j}-Y_{n,j-1} - h_n H_{n,j-1}(\theta_3) )
\end{pmatrix},
& (k=0),\\[2ex]
\begin{pmatrix}
h_n^{-1/2}\big(X_{n,j}-X_{n,j-1}-h_nA_{n,j-1}(\theta_2)\big)\\
h_n^{-3/2}\big(Y_{n,j}-Y_{n,j-1}-h_nG_{n,j-1}(\bar\theta_1,\bar\theta_2,\theta_3)\big)
\end{pmatrix},
& (k=1),\\[2ex]
\begin{pmatrix}
h_n^{-1/2}\Big(X_{n,j}-X_{n,j-1}-h_nA_{n,j-1}(\theta_2)-\sum_{m=2}^{k}h_n^{m}(L_0^{m}\pi_x)_{n,j-1}(\bar\theta)\Big)\\
h_n^{-3/2}\Big(Y_{n,j}-Y_{n,j-1}-h_nG_{n,j-1}(\bar\theta_1,\bar\theta_2,\theta_3)-\sum_{m=3}^{k+1}h_n^{m}(L_0^{m}\pi_y)_{n,j-1}(\bar\theta)\Big)
\end{pmatrix},
& (k\ge 2).
\end{cases}
\end{aligned}
\end{equation}
\begin{equation}
\tag{\ref{def:dkbar}}
\begin{aligned}
\mathcal{D}_{n,j}^k(\bar\theta) &:=\mathcal{D}_{n,j}^k(\bar\theta_2,\bar\theta_3,\bar\theta)\\ & =  \begin{pmatrix}
h_n^{-1/2}\Big(X_{n,j}-\sum_{m=0}^{k}h_n^{m}(L_0^{m}\pi_x)_{n,j-1}(\bar\theta)\Big)\\
h_n^{-3/2}\Big(Y_{n,j}-\sum_{m=0}^{k+1}h_n^{m}(L_0^{m}\pi_y)_{n,j-1}(\bar \theta)\Big)
\end{pmatrix}.
\end{aligned}
\end{equation}

\begin{equation}
\tag{\ref{def:vnk}}
\begin{aligned}
V^{1',k}_n(\theta_1  | \bar{\theta}) &:= \begin{aligned}[t]
  &  -\frac{1}{2n} \sum_{j=1}^n C^{-1}_{n,j-1}(\theta_1 ) \Big[       (\mathcal{D}_{n,j}^{k-1,x})^{\otimes 2}(\bar{\theta}) -\sum_{l=1}^{k - 1} h_n^l S^{l,xx}  _{n,j-1} (\bar{\theta}) \Big] \\  & -\frac{1}{2n} \sum_{j=1}^n\log \det C_{n,j-1} (\theta_1) ,
\end{aligned}\\
V^{1,k}_n(\theta_1 | \bar{\theta}) & :=
\begin{aligned}[t] & -\frac{1}{2n} \sum_{j=1}^n  (S^0)^{-1}_{n,j-1}(\theta_1 ,\bar{\theta}_3) \Big[       (\mathcal{D}_{n,j}^{k -1} )^{\otimes 2}(\bar{\theta})-\sum_{l=1}^{k-1} h_n^l S^l_{n,j-1} (\bar{\theta}) \Big]  \\ & -\frac{1}{2n} \sum_{j=1}^n\log \det S^0_{n,j-1} (\theta_1,\bar{\theta}_3),
\end{aligned}\\
V^{2,k}_n (\theta_2 | \bar{\theta}) &:= -\frac{1}{2nh_n} \sum_{j=1}^n C^{-1}_{n,j-1} (\bar{\theta}_1)[(\mathcal{D}^{k,x})_{n,j}^{\otimes 2} (\theta_2,\bar{\theta}) ], \\
   V^{3,k}_n(\theta_3| \bar{\theta}) &:=\begin{aligned}[t]
       &-\frac{h_n}{2n}\sum_{j=1}^n 12 V^{-1}_{n,j-1} (\bar{\theta}_1,\bar{\theta}_3)[(\mathcal{D}^{k,y})^{\otimes 2 }_{n,j} (\theta_3,\bar{\theta})] \\ &+\frac{h_n}{2n} \sum_{j=1}^n 12 ((\partial_x H)^\star V^{-1})_{n,j-1} (\bar{\theta}_1,\bar{\theta}_3)[\mathcal{D}^{k,x}_{n,j}(\bar{\theta}_2,\bar{\theta}) \otimes \mathcal{D}_{n,j}^{k,y}(\theta_3,\bar{\theta}) ].
   \end{aligned}
\end{aligned}
\end{equation}

\begin{equation}\tag{\ref{def:gamma}}
\begin{aligned}
    \Gamma^{1'} &  :=  \frac{1}{2} \int
        \Tr\Bigl( C^{-1}(\partial_{\theta_1}C)C^{-1}(\partial_{\theta_1}C)(z,\theta_1^*)\Bigr)  \nu^*(dz), \\
    \Gamma^{1}&: = \Gamma^{1'} + \frac{1}{2} \int  \Tr\Bigl( V^{-1}(\partial_{\theta_1}V) V^{-1} (\partial_{\theta_1} V )(z,\theta_1^*,\theta_3^*)\Bigr)\nu^*(dz),
    \\
    \Gamma^{2}& := \int C^{-1}(z,\theta_1^*)[(\partial_{\theta_2}A)^{\otimes 2}(z,{\theta}^*_2) ] \nu^*(dz),
    \\
    \Gamma^{3}(\bar{\theta}_3) & := \int 12V^{-1}(z,\theta^*_1,\bar{\theta}_3)[(\partial_{\theta_3} H)^{\otimes 2}(z,\theta_3^*) ] \nu^*(dz)
\end{aligned}
\end{equation}

\begin{align}
\tag{\ref{def:centered-y}}
\mathbb{Y}_n^{i',k}(\theta_i\mid\bar\theta)
:=V_n^{i',k}(\theta_i\mid\bar\theta)-V_n^{i',k}(\theta_i^*\mid\bar\theta),
\qquad (i',i)\in\{(1',1),(1,1),(2,2),(3,3)\}.
\end{align}

\begingroup
\setlength{\tabcolsep}{5pt}
\subsection*{(1) Notation for the construction and main result (Theorem~\ref{thm:main})}
\begin{longtable}[c]{@{}P{0.18\linewidth}P{0.52\linewidth}P{0.26\linewidth}@{}}
\toprule
Symbol & Definition & How it is used \\
\midrule
\endhead
$(\Omega,\mathcal{F},(\mathcal{F}_t)_{t\ge 0},P)$ & Stochastic basis & Probability space and filtration for the SDE.\\
$w=(w_t)_{t\ge 0}$ & $r$-dimensional Brownian motion & Drives the diffusion model.\\
$Z_t=(X_t,Y_t)$ & State process; $X_t\in\R^{d_x}$, $Y_t\in\R^{d_y}$, $d_z=d_x+d_y$ & Observed at discrete times; split into non-degenerate ($X$) and degenerate ($Y$) blocks.\\
$A,B,H$ & Coefficient functions in SDE& $A$ and $H$ are drifts; $B$ is diffusion for $X$.\\
$\theta=(\theta_1,\theta_2,\theta_3)$, $\theta^*$ & Parameter and its true value & Target of estimation.\\
$\Theta_i$, $\Theta$ & Bounded open convex parameter domains $\Theta_i$; $\Theta=\Theta_1\times\Theta_2\times\Theta_3$ & Parameter constraints and integration domain for Bayes-type updates.\\
$\bar\theta$, $\boldsymbol{\theta}=(\theta,\bar\theta)$ & Auxiliary (plug-in) parameter; paired index & Plug-in arguments for adaptive updates; $\boldsymbol{\theta}$ used for uniformity over $\Theta^2$.\\
$t_{n,j}=jh_n$ & Observation times & High-frequency sampling scheme.\\
$h_n$, $n$, $p$, $k_0=\lfloor p/2\rfloor$ & Mesh size, sample size, integer $p\ge2$ with $nh_n^p\to0$, and truncation level & Increment levels run up to $k_0$; the final diffusion-parameter update uses level $k_0+1$.\\
$C_\uparrow$, $C_\uparrow^{m,l}$ & Polynomial growth function classes & Regularity assumptions [A4] and uniform bounds.\\
$\nu^*$ & Measure in Assumption [A3] & Defines population contrasts $\mathbb{Y}^i$.\\
$C,V$ & Defined in \eqref{def:cv} & Local covariance blocks used in quasi-likelihoods.\\
$\pi_x,\pi_y$ & Projections, \eqref{def:proj} & Used in $L_0^m\pi_x$, $L_0^m\pi_y$ within $\mathcal{D}_{n,j}^k$.\\
$L$, $L_0^m$ & Generator and normalized powers, \eqref{def:generator}, \eqref{eq:l0-definition}    & Encode It\^{o}--Taylor drift terms.\\
$G_{n,j-1}$ & Defined in \eqref{def:g} & Corrected drift for the $Y$-increment.\\
$\mathcal{D}_{n,j}^k$ & Normalized increments, \eqref{def:dk} and \eqref{def:dkbar} & Used in the quasi-likelihood at level $k$.\\
$S^l,T^l,U^l$ & Matrices obtained by evaluating the formal polynomials in \eqref{eq:tu-formal-polynomials}, with $S^l=T^l-U^l$ & The coefficient $S^l=T^l-U^l$ appears in the conditional covariance expansion.\\
$S^0,(S^0)^{-1}$ & Covariance matrix and inverse, \eqref{eq:s0-matrix} and \eqref{14sita} & Weights for the joint increment in $V_n^{1,k}$.\\
$V_n^{i',k}$ & Quasi log-likelihoods, \eqref{def:vnk} & Blockwise objective functions for updating $\theta_i$.\\
$a_n$ & Block scaling matrix in Theorem~\ref{thm:main}; distinct from the scalar $a_n$ in Appendix A & Normalization in Theorem~\ref{thm:main}.\\
$\pi_i(\theta_i)$ & Prior densities & Used in quasi-Bayes updates $\hat\theta^{\mathrm{B},k}_{i',n}$.\\
$\hat\theta^{\mathrm{M},k}_{i',n}$, $\hat\theta^{\mathrm{B},k}_{i',n}$, $\hat\theta^{\mathrm{S},k}_{i',n}$ & M-, B-, and S-estimators & Three update types in the adaptive estimation procedure.\\
$\Gamma^{1'},\Gamma^1,\Gamma^2,\Gamma^3(\bar\theta_3)$, $\Gamma^3$, $\Gamma$ & Information matrices in \eqref{def:gamma}; $\Gamma^3=\Gamma^3(\theta_3^*)$ & Define the limiting normal law $N(0,\Gamma^{-1})$.\\
$\mathbb{E}$ & Expectation under $N(0,\Gamma^{-1})$ & Appears in the statement of Theorem~\ref{thm:main}.\\
\bottomrule
\end{longtable}

\subsection*{(2) Notation for the proof of Theorem~\ref{thm:main}}
\begin{longtable}[c]{@{}P{0.18\linewidth}P{0.52\linewidth}P{0.26\linewidth}@{}}
\toprule
Symbol & Definition & How it is used \\
\midrule
\endhead
$E^*$ & Outer expectation, Definition~\ref{def:uniform-moment-o} & Handles potential measurability issues in uniform $O$-bounds.\\
$O^{\cdot}_{\cdot}(\alpha)$ & Uniform moment $O$-notation, Definition~\ref{def:uniform-moment-o}; the supremum over upper indices is inside the expectation, and that over lower indices is outside & Tracks rates with multiple indices (time, parameters, sample size).\\
$\Theta_\circ$, $\theta_\circ^*$ & Generic parameter set and true point (Section 5) & Abstract QLA theorem applies to each block update.\\
$\mathbb{Y}_n(\theta_\circ)$, $Y_n(\theta_\circ)$ & Random fields in the QLA conditions & Related by the approximation in \textup{[R2]}.\\
$a_n^\circ$, $b_n^\circ$ & Positive scalar QLA scaling and remainder rates; written $a_n,b_n$ in Appendix A & Specify convergence rate and admissible errors in QLA conditions.\\
$\Gamma_n$ & Random information matrix in QLA & Approximates $-\partial_{\theta_\circ}^2\mathbb{Y}_n(\theta_\circ^*)$ as specified in \textup{[R6]}.\\
$\Bumpeq$ & Relation defined in \eqref{eq:bumpeq-def} & Shorthand for comparing powers of sequences.\\
$M_n^{1'},M_n^1,M_n^2,M_n^3$, $M_n$ & Normalized sums of martingale differences, \eqref{def:M1'}, \eqref{def:M1}, \eqref{def:M2}, and \eqref{def:M3} & CLT input: $M_n\Rightarrow N(0,\Gamma)$.\\
$\mathbb{Y}_n^{i',k}$ & Centered contrasts, \eqref{def:centered-y} & Main objects to which QLA is applied blockwise.\\
$\delta_i$, $\bar\delta_i$, $\bar\delta$ & $\delta_i=|\theta_i-\theta_i^*|$, $\bar\delta_i=|\bar\theta_i-\theta_i^*|$, $\bar\delta=|\bar\theta-\theta^*|$ & Control plug-in errors in Proposition~\ref{prop:adaptive-estimation-error}.\\
$\hat\theta_n^{(k_1,k_2,k_3),0}$ & Abbreviation used only in the proof (Section 6) & Tracks intermediate iterates in the cyclic update scheme.\\
\bottomrule
\end{longtable}

\subsection*{(3) Notation introduced from Section~7 onward}
\begin{longtable}[c]{@{}P{0.18\linewidth}P{0.52\linewidth}P{0.26\linewidth}@{}}
\toprule
Symbol & Definition & How it is used \\
\midrule
\endhead
$f(u\backslash u',v)$ & $f(u,v)-f(u',v)$ (Section 9 preface) & Used to abbreviate differences in Section 9.\\
$Z_t=O_t(1)$ & Uniform moment boundedness (Section 7) & Compact way to invoke [A2].\\
$\xi_{n,j}(\boldsymbol{\theta})$ & Generic adapted summands (Section 7) & High-frequency summation lemmas (rates $n\alpha_n+n^{1/2}\beta_n$).\\
$M$ & First-order differential operator: $Mf=\partial_x f\cdot B$ (Section 8) & Used with $L$ in the It\^{o}--Taylor expansion.\\
$W$ & Word over $\{L,M\}$ (finite sequence) & Indexes iterated derivatives ($Wf$) and iterated integrals ($I_{n,j}^W$).\\
$\len(W)$, $\len_L(W)$, $\len_M(W)$ & Word length and counts of letters & Used to define the order $\ord(W)$.\\
$\ord(W)$ & $\len_L(W)+\frac12\len_M(W)$ & Determines scaling in $h_n$ for each It\^{o}--Taylor term.\\
$\pol(\mathcal{A}_1,\mathcal{A}_2,\ldots)$ & Componentwise polynomial dependence (Section 8) & Expresses the components of $W\pi_x$ and $W\pi_y$ as polynomials in the components of $A,B,H$ and their spatial derivatives (Lemma~\ref{lem:word-derivative-regularity}).\\
$s^L=s$, $s^M=w_s$ & Integration convention (Section 8) & Defines mixed time/Brownian iterated integrals.\\
$I_{n,j}^W(\Phi)$, $I_{n,j}^W$ & Iterated integrals over $[t_{n,j-1},t_{n,j}]$ & Used in the It\^{o}--Taylor expansion.\\
\bottomrule
\end{longtable}
\endgroup

\section*{Acknowledgements}
This work was supported in part by Japan Science and Technology Agency (JST) CREST Grant Number JPMJCR2115;
Japan Society for the Promotion of Science (JSPS) KAKENHI Grant Numbers JP23H03354 and JP25KJ0811; and
a Cooperative Research Program of the Institute of Statistical Mathematics.
The author thanks Yoshito Date (EMC Healthcare Co., Ltd.), Naokatsu Hasegawa (Yayoi Kogyo Co., Ltd.), and
Masaki Nonaka (TAUNS Laboratories, Inc.) for their valuable support.

\bibliographystyle{plainnat}
\bibliography{references}

\end{document}